\documentclass{amsart}
\usepackage{amssymb,mathtools,booktabs,array,longtable,enumitem,xcolor}
\usepackage{tikz,float}
\usetikzlibrary{arrows.meta}

\definecolor{LinkBlue}{HTML}{1F4E79}
\definecolor{CiteWine}{HTML}{7A1E3A}
\definecolor{UrlTeal}{HTML}{006D77}
\definecolor{markA}{HTML}{B45216}
\definecolor{markB}{HTML}{7243AC}
\definecolor{markC}{HTML}{1C69AE}
\definecolor{markD}{HTML}{21774A}
\tikzset{
  colored point/.style={circle,fill=mark#1,draw=white,line width=1pt,
    inner sep=0pt,outer sep=0pt,minimum size=14.5pt,
    font=\sffamily\bfseries\small,text=white},
  triple/.style={draw=black!65,line width=.65pt,line cap=round},
  mixed line/.style={triple,draw=black,line width=1.15pt},
  broken line/.style={triple,dash pattern=on 2.2pt off 1.8pt},
  plane boundary/.style={draw=black!40,line width=.45pt,line join=round},
  sketch label/.style={font=\small,inner sep=1pt},
  motion/.style={draw=markC,line width=.95pt,-{Stealth[length=5pt,width=4pt]}}
}
\usepackage[
  colorlinks=true,
  linkcolor=LinkBlue,
  citecolor=CiteWine,
  urlcolor=UrlTeal,
  bookmarksnumbered=true,
  bookmarksopen=true,
  unicode=true
]{hyperref}
\hypersetup{
  pdftitle={The F-conjecture is false},
  pdfauthor={Valery Alexeev}
}

\setlist{itemsep=2pt,topsep=4pt}
\numberwithin{equation}{section}

\newenvironment{figureintro}
  {\par\vskip 0pt plus 7\baselineskip\penalty0\vskip 0pt plus -7\baselineskip%
   \begin{samepage}}
  {\par\nopagebreak\end{samepage}}

\newtheorem{theorem}{Theorem}[section]
\newtheorem{corollary}[theorem]{Corollary}
\newtheorem{lemma}[theorem]{Lemma}
\newtheorem{proposition}[theorem]{Proposition}
\theoremstyle{definition}
\newtheorem{definition}[theorem]{Definition}
\newtheorem{remark}[theorem]{Remark}
\newtheorem*{acknowledgments}{Acknowledgments}
\newtheorem*{aiacknowledgment}{AI acknowledgment}
\newtheorem*{examplestar}{Example}

\newcommand{\cF}{{\mathcal F}}
\newcommand{\cH}{{\mathcal H}}
\newcommand{\wH}{\widehat{H}}
\newcommand{\cI}{{\mathcal I}}
\newcommand{\cO}{{\mathcal O}}
\newcommand{\cU}{{\mathcal U}}
\newcommand{\bA}{{\mathbb A}}
\newcommand{\bC}{{\mathbb C}}
\newcommand{\bE}{{\mathbb E}}
\newcommand{\bG}{{\mathbb G}}
\newcommand{\bP}{{\mathbb P}}
\newcommand{\bQ}{{\mathbb Q}}
\newcommand{\bR}{{\mathbb R}}
\newcommand{\bZ}{{\mathbb Z}}
\newcommand{\oM}{{\overline M}}
\DeclareMathOperator{\GL}{GL}
\DeclareMathOperator{\vol}{vol}
\newcommand{\ind}{\mathbf 1}
\newcommand{\abs}[1]{\lvert #1\rvert}
\newcommand{\norm}[1]{\lVert #1\rVert}
\newcommand{\eps}{\varepsilon}
\newcommand{\kx}{k^\times}
\newcommand{\colA}{\mathsf A}\newcommand{\colB}{\mathsf B}
\newcommand{\colC}{\mathsf C}\newcommand{\colD}{\mathsf D}
\newcommand{\act}{\{\colB,\colC,\colD\}}
\newcommand{\Om}{\Omega}
\newcommand{\Rtri}{R_{\triangle}}
\newcommand{\Odd}{E_{\mathrm{odd}}}
\newcommand{\hatOdd}{\widehat{E}_{\mathrm{odd}}}
\newcommand{\prb}{\operatorname{Pr}}
\newcommand{\ip}[2]{\langle #1,#2\rangle}
\DeclareMathOperator{\Aff}{Aff}
\newcommand{\pole}{\mathrm{pole}}

\title{The F-conjecture is false}
\date{December 28, 2026}
\author{Valery Alexeev}
\email{valery@uga.edu}
\address{Department of Mathematics, University of Georgia, Athens GA 30602, USA}

\begin{document}
\begin{abstract}
  Over an algebraically closed field of characteristic $0$ (and indeed
  already over an explicit number field $k$) the F-conjecture for
  $\oM_{0,n}$ fails for all sufficiently large $n$.
  Enumerating the points of $\bP^1\bigl(k(t)\bigr)$
  gives an infinite sequence of rational curves in $\oM_{0,n}$ with
  $n\to\infty$.  Assuming that they are all $F$-effective, one obtains
  an invariant measure on the set of four-colorings of
  $\bP^1\bigl(k(t)\bigr)$ and derives a contradiction by obtaining
  incompatible estimates for the mass of a certain set of colorings
  of the Hesse configuration. A separate finite argument gives an
  explicit number of marks, a curve outside the F-cone and an F-nef
  rational divisor of degree $-1$ on that curve.
\end{abstract}
\maketitle
\setcounter{tocdepth}{1}
\tableofcontents
\clearpage

\section{Introduction}\label{sec:intro}

\subsection{The F-conjecture}\label{sec:intro-to-f}
\begin{figure}[H]
\centering
\begin{tikzpicture}[x=1pt,y=1pt,sketch label]
  \draw[mixed line] (-31,0) -- (231,0) node[right=3pt] {spine};
  \tikzset{component/.style={triple,line width=.85pt}}
  \draw[component] (16,-40) -- (-16,40);
  \draw[component] (140,-35) -- (120,35);
  \draw[component] (186,-35) -- (216,40);
  \foreach \x in {0,130,200} \fill (\x,0) circle[radius=2.1pt];
  \node[colored point=C] at (124,21) {C};
  \node[colored point=C] at (136,-21) {C};
  \node[colored point=D] at (192,-20) {D};
  \foreach \x/\y/\sx/\sy/\c in {-10/25/-1/1/A,10/-25/1/-1/A,210/25/1/1/D}{
    \begin{scope}[shift={(\x,\y)},xscale=\sx,yscale=\sy]
      \draw[component] (-39,-15) .. controls (-13,-1) and (13,5) .. (39,3);
      \fill (0,0) circle[radius=2.1pt];
      \node[colored point=\c] at (-26,{-8/3-6}) {\c};
      \node[colored point=\c] at (26,{-8/3+6}) {\c};
    \end{scope}
  }
  \node[colored point=B] at (70,0) {B};
  \foreach \side in {-1,1}
    \draw[markB,line width=1.35pt,-{Stealth[length=5pt,width=5pt]}]
      ({70+8*\side},0) -- ({70+26*\side},0);
\end{tikzpicture}
\setlength{\abovecaptionskip}{6pt}
\caption[A general member of an F-curve in $\oM_{0,10}$]{A general member of an F-curve in $\oM_{0,10}$.}
\label{fig:f-curve}
\end{figure}
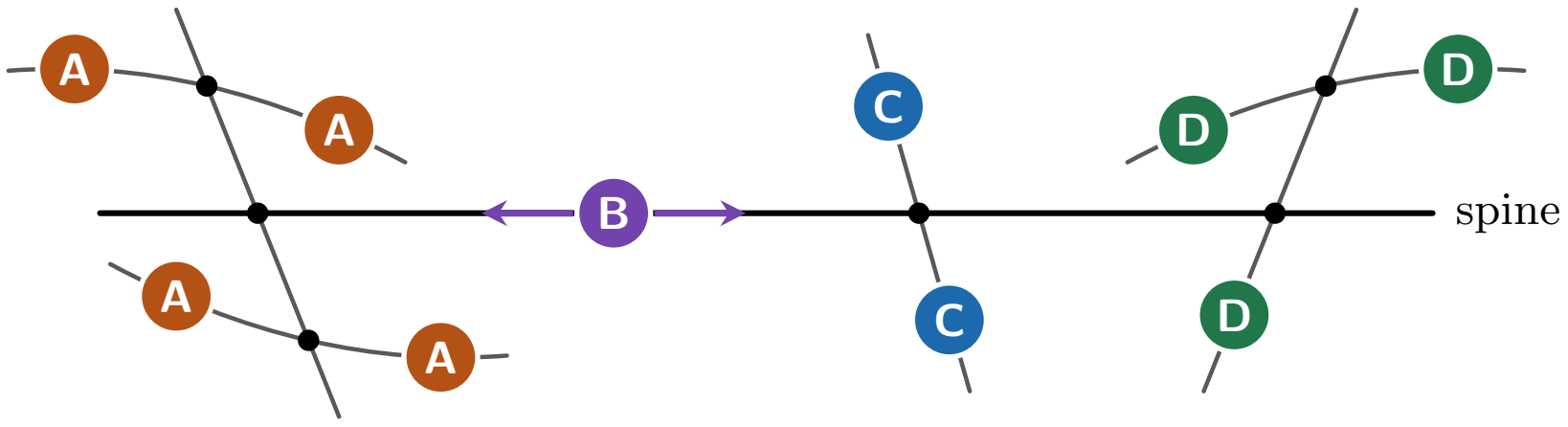

Let $\oM_{0,n}$ be the moduli space of stable $n$-pointed rational
curves over an algebraically closed field. It is stratified by
topological type, and the closures of the one-dimensional strata
(each one isomorphic to $\bP^1$)
are
called \emph{F-curves}. The numerical class of an F-curve depends only
on a partition
$\{1,\dotsc, n\}=\colA \sqcup\colB \sqcup\colC\sqcup\colD$ into four
nonempty parts, cf. Figure~\ref{fig:f-curve}. Each of the $n$ marks is
colored by the part to which it belongs. A singleton lies on the
\emph{spine}.  Each larger part is attached to the spine by a fixed
\emph{tail} carrying all the marks of that color.

\vspace{0pt plus 2pt}

The \emph{F-cone} is the cone spanned by the finitely many classes
of F-curves in the space $N_1(\oM_{0,n},\bR)$ of curves modulo
numerical equivalence, and a divisor is \emph{F-nef} if it has
nonnegative degree on every F-curve.

The \emph{F-conjecture} asserts that the F-cone is the whole cone of
effective curves of $\oM_{0,n}$ or, equivalently, that every F-nef
divisor is nef. The conjecture goes back to Fulton in genus zero and
to Faber \cite[p.~74, Question~(b)]{faber1996intersection} in positive
genus
without marks. Gibney, Keel and Morrison
\cite[Conjecture~0.2]{gibney2002towards} formulated it in full
generality for $\oM_{g,n}$.  In characteristic different from two,
they also reduced it to genus zero.

Keel and McKernan \cite{keel2013contractible} popularized this
conjecture and proved it for $\oM_{0,n}$ with $n\le7$. They also
showed that if a curve meeting the interior $M_{0,n}$ generates an
extremal ray $R$ of the Mori cone and $R$ is an ``edge'', then the
curve is rigid. See \cite[Theorem~2.2]{castravet2012rigid} for the
precise statement. Castravet and Tevelev \cite{castravet2012rigid}
constructed rigid curves on $\oM_{0,n}$ and showed by reduction to
positive characteristic that their classes are F-effective,
i.e. positive combinations
of classes of F-curves.

The F-conjecture would give an explicit polyhedral description of the
ample cone of $\oM_g$. Fedorchuk and Mellit
\cite[Theorem~1.1 and Corollary~1.2]{fedorchuk2025symmetric} showed
that the conjecture for all $\oM_{0,n}$ is equivalent to its symmetric
version for all $n$ and, in characteristic different from two, to the
conjecture for all $\oM_g$.

The F-conjecture is currently known for $\oM_{0,n}$ with $n\le8$
\cite{keel2013contractible,fedorchuk2025symmetric} and hence, in
characteristic different from two, for $\oM_{g,n}$ with $g+n\le8$
\cite[Theorem~0.3]{gibney2002towards}. Fedorchuk
\cite{fedorchuk2026symmetric} proved the $S_n$-symmetric version for
$\oM_{0,n}$ with $n\le80$. In characteristic different from two, he
also proved the full conjecture for $\oM_g$ with $2\le g\le80$,
$\oM_{g,1}$ with $1\le g\le53$, and $\oM_{g,2}$ with $1\le g\le36$.
Apparently, one can also include characteristic two in the above results by
applying Yamaki's formula
\cite[Corollary~1.8]{yamaki2004cornalba-harris} in the proof of
\cite[Lemma~3.5]{gibney2002towards}.  For earlier bounds for $\oM_g$,
see \cite{gibney2009numerical,fedorchuk2025symmetric}.

\subsection{The long search for a counterexample}
\label{sec:counterexample-search}

It was long expected by many, including myself, that the F-conjecture
was false in general. One of the first indications came from the paper
of Pixton \cite{pixton2013nonboundary-divisor}, who gave a
counterexample to a stronger  conjecture, for $n=12$. An
even bigger indication was provided by the papers
\cite{castravet2015mori-dream,gonzalez2016cox-rings,hausen2018weighted-projective-plane,castravet2023blown-up-toric,mullane2025isoresidual,braun2026seven-marked-points}
which in particular show that $\oM_{0,n}$ is not a Mori dream space
for $n\ge7$.

I made many attempts to construct a counterexample, starting in 2011
when I tried hard to push the construction of
\cite{pixton2013nonboundary-divisor} further, and I returned to this
problem again and again over the years. Once the LLMs appeared, I
naturally tried again using new tools. These efforts were fruitless
for many months. Finally, GPT-6.3 Astra was able to find
counterexamples in characteristic $p>0$ (see the companion paper
\cite{alexeev2026counterexamples-f-conjecture}). In characteristic
$0$, however, both Astra and Fable were spinning their
wheels for weeks without getting anywhere. None of my clever
suggestions worked until the following prompt: \emph{Does it make
  sense thinking of $\oM_{0,\infty}$ and proving that there is a
  counterexample there?  And then concluding that there is a
  counterexample for some very large $n$?} That opened the floodgates.

\subsection{The main result}
We work in characteristic zero. Our curves come from a single list of moving points on
a projective line. We start with $\infty,0,1,t$ and add the remaining rational functions
of $t$ over a fixed number field, in any order. We show that every sufficiently long
initial segment gives a curve outside the F-cone.

\begin{theorem}\label{thm:main}
Let $p>2^{816}$ be a prime, let $\zeta_{3p}$ be a primitive root of unity of order $3p$, and put
\[
      k=\bQ(\zeta_{3p}),\qquad K=k(t).
\]
Let $z_1=0$, $z_2=1$, $z_3=t$, $z_4,z_5,\dots$ be any enumeration of $K$ without repetitions.
For every sufficiently large $m$ the class of the curve
\[
   c_m\colon\ \bP^1\to\oM_{0,m+1},\qquad t\longmapsto\bigl(\bP^1;\ \infty,z_1(t),\dots,z_m(t)\bigr),
\]
does not lie in the F-cone of $\oM_{0,m+1}$.
\end{theorem}

The formula defines $c_m$ at the generic point of the base $\bP^1$, and $c_m$ extends uniquely
because $\oM_{0,m+1}$ is proper. Forgetting all marks except $\infty,0,1,t$ gives the identity
$\bP^1\to\oM_{0,4}$, so $c_m$ is a closed embedding and meets the interior. Since the F-cone is a
closed polyhedral cone, the theorem provides an F-nef divisor on $\oM_{0,m+1}$ of negative degree
on $c_m$. Every algebraically closed field of characteristic zero contains a copy of $k$.
The boundary divisors generate the Picard group of $\oM_{0,m+1}$
\cite[\S4, Theorem~1]{keel1992intersection-theory}, and their degrees on
$c_m$ and on F-curves are unchanged by extension of the ground field.

\begin{corollary}\label{cor:zero}
In characteristic zero the F-conjecture fails for $\oM_{0,n}$ for every sufficiently large $n$.
\end{corollary}

In view of the equivalences of \cite{fedorchuk2025symmetric} quoted above, the symmetric
F-conjecture then fails for some $n$, and the F-conjecture for $\oM_g$ fails for some $g$.

The proof of Theorem~\ref{thm:main} is by contradiction and is not constructive. If the curves
$c_m$ were in the F-cone for infinitely many $m$, a compactness argument would produce a
$\sigma$-finite measure on the set of colorings of $K$ by four colors, which records
decompositions of all the curves $c_m$ into F-curves simultaneously. Intersection numbers determine
the mass of certain events exactly, and an analysis of the measure at the places of the number
field $k$ shows that these values are incompatible. The argument shows that a certain infinite
system of linear conditions has no solution, and concludes that a finite subsystem already has
none. This gives no bound on the length of the initial segment.
See Section~\ref{sec:overview} for a detailed outline.

Appendix~\ref{sec:effective} gives an explicit counterexample.
For $p=2^{1279}-1$, Theorem~\ref{thm:effective} specifies a list $L_B$
of polynomials giving a curve outside the F-cone with
$n_0=1+(2B+1)^{2(p-1)(B+1)}$ marks, where $B$ is given by
\eqref{eq:B}. By forgetting marks the F-conjecture therefore fails
for every $n\ge n_0$. 

Lean verifies Theorem~\ref{thm:main} under the standard geometric
assumptions of Section~\ref{sec:geo}. The formalization is available at
\url{https://github.com/valery-uga/F-conjecture-in-char-0}.
Lean also verifies Theorem~\ref{thm:effective} and
Proposition~\ref{prop:effdivisor} under the same assumptions.
The full proofs and formalization is available in the same repository.

\begin{acknowledgments}
  I was partially supported by the NSF grant DMS-2501855. I
  benefited from a free GPT subscription via OpenAI's
  Academic Researchers program and a discounted Claude subscription
  via Anthropic's Team plan for Scientists. I am grateful to
  the many colleagues with whom I discussed this
  conjecture over the years, especially Angela Gibney and Dave Swinarski.
\end{acknowledgments}

\begin{aiacknowledgment}
  The proof was found by GPT-6.3 Astra guided by me (see
  Section~\ref{sec:counterexample-search}). GPT-6.3 Astra and Claude
  Fable-5.2 were used in writing the paper.
  My two overarching goals for this text were: to make sure that the
  solution is correct; and to make it as understandable as possible to
  an algebraic geometer such as myself, with limited but nonempty
  background in probability and measure theory. Making this text short
  was not a goal. Instead, I consciously chose to make it longer
  by adding Appendix~\ref{sec:background} and many
  explanations, figures and examples.
\end{aiacknowledgment}

\section{Overview of the proof}\label{sec:overview}

We fix $p>2^{816}$, $k=\bQ(\zeta_{3p})$ and $K=k(t)$ as in Theorem~\ref{thm:main}.
The prime $p$ controls the sizes of the residue fields of $k$. Our moduli spaces are
defined over an algebraically closed field of characteristic zero.

\subsection{From F-curves to colorings}
As in Figure~\ref{fig:f-curve}, let $\colA$ be the part of an F-curve containing the root mark
$\infty$. We call the other three colors $\colB,\colC,\colD$ active. Suppose that $c_m$ lies in the
F-cone for infinitely many $m$. Forgetting marks maps an F-curve to an F-curve or a point,
so every finite list of at least three elements of $K$ gives a curve in the F-cone.
Compactness gives a single $\sigma$-finite measure $\nu$ on colorings
$\chi\colon K\to\{\colA,\colB,\colC,\colD\}$. For each list, keep the colorings in which all
three active colors occur on the list and restrict them to it. Their masses give the
coefficients of a decomposition of the curve into F-curves. We can
choose $\nu$ to be invariant
under affine changes of the target and of the base. Intersection numbers with $\psi$-classes
determine the masses of many events. Two facts drive the proof.
\begin{description}[leftmargin=1.6em,style=sameline]
\item[Mass four] Place the Hesse configuration $\cH$ ($9$ points, $12$ lines) in the plane
$W_1=k+kt$ of linear polynomials so that the nine slopes are distinct. For every such
placement $H$, the event $\Odd=\Odd(H)$ (``each of $\colB,\colC,\colD$ occurs an odd number of
times'') has mass exactly $4$ (Lemma~\ref{lem:odd}).
\item[A forbidden pattern] A certain pattern of colors on eight linear polynomials has mass
zero (Proposition~\ref{prop:k4}). The proof uses an auxiliary label outside $W_1$.
An F-nef divisor on $\oM_{0,8}$ excludes the pattern because it has degree zero
on the curve defined by six of the eight labels together with the auxiliary one and the root.
\end{description}
On $\Odd$ some color, say $\colB$, occurs exactly once among the nine points, and through that point
there are two lines of the configuration whose other points are colored $\{\colC,\colA\}$ and
$\{\colD,\colA\}$. The forbidden pattern says, roughly, that through a point of color $\colB$ one cannot
have many lines that mix $\colC$ with $\colA$ and many that mix $\colD$ with $\colA$. To turn ``many'' into a
measure one needs the coloring to be defined on a space with a Haar measure. This is the long
part of the proof. We show that a coloring in $\Odd$ either has two of its colors confined to a
line of $W_1$, or determines a finite place $v$ of $k$ at which the
colors extend continuously (in probability) to the $v$-adic plane $k_v^2$; and that the first
alternative carries little mass on average over the placements of $\cH$
(Theorem~\ref{thm:local}). One then places the nine points at random in $\cO_v^2$ and finds that the
expected mass of $\Odd$ is less than one as soon as all residue fields of $k$ are large, which
contradicts mass four. The field $\bQ(\zeta_{3p})$ is chosen because it contains a primitive cube root of
unity (needed for $\cH$), has no real place, and has all residue fields of size
at least $p$.

The lists of linear polynomials alone do not lead to a contradiction: every such list defines a
curve in the F-cone (Remark~\ref{rem:linear}). The obstruction lies in the impossibility of
extending decompositions consistently to all larger lists.

\subsection{How the localization theorem is proved}
The group $\bG$ of symmetries acts on $L^2(\nu)$ by unitary operators. For a one-parameter subgroup
$U$ of $\bG$, parameterized by $k$ or $\kx$, and a place $v$ of $k$, call a vector \emph{continuous at
$v$} if it moves little under parameters that are close to the identity in $k_v$. The union of the
supports of these vectors is a set $Z_v(U)\subseteq\Om$; similarly $Z(U)$ for parameters that are
small at finitely many places, and $Z_0(U)$ for invariant vectors. The proof of
Theorem~\ref{thm:local} determines these sets for the translations and dilations of the plane $W_1$ of
linear polynomials, and then passes from vectors to colors. The steps are as follows.
\begin{enumerate}
\item \emph{No invariance} (Section~\ref{sec:rows}). For every nonzero direction $u$ in $W_1$,
the support $Z_0(T_u)$ of the vectors invariant under translations in that direction is disjoint
from $\Odd$ up to a null set. This follows from a second moment computation on the rows of $W_1$
and the quartet rule.
\item \emph{Continuity from counting} (Section~\ref{sec:sides}). For every triangle with three
different active colors, the dilations about one of its sides have continuous vectors at the
coloring. The input is a lower bound for an ``energy'', obtained by counting, and an arithmetic
theorem that converts energy into continuity (Theorem~\ref{thm:tests}, proved with adeles in
Appendix~\ref{sec:adeles}).
\item \emph{A dichotomy} (Section~\ref{sec:frames}). Either two active colors are confined to one
line of $W_1$, or $W_1$ is \emph{regular}: then all dilations and all translations by polynomials have
continuous vectors at the coloring. The first case is reduced to the second by an explicit change
of the plane.
\item \emph{One place} (Section~\ref{sec:place}). For dilations about the line $kt$, the indicator
of ``$0,1,t$ have three different active colors'' has energy $\frac13(1-\abs F^{-2})$.
The second arithmetic test puts its continuous projection in the closed span of
the single-place subspaces. This helps us find a place for almost every regular
coloring. Corollary~\ref{cor:places}(2) and Proposition~\ref{prop:noinv}(a) give
uniqueness. Grouping these colorings by their place $v$ gives the sets $X_v$.
\item \emph{From vectors to colors} (Sections~\ref{sec:cond} and \ref{sec:obs}). On $X_v$ the color
of every point of $W_1$ is a function of the ``continuous factor'': nearby points have the same color
with high probability. This gives the extension $\hat\chi$ and (L0)--(L2).
\item \emph{Poles} (Sections~\ref{sec:poles} and \ref{sec:arch}). For labels with one simple pole
there are two cases. If the pole is ``present'', points of different active colors are locally
separated in the enlarged space of labels; if it is ``missing'', the coloring of a line has exact
periods. We exclude complex places by varying the pole through rational values $c>1$.
\item \emph{Assembly} (Section~\ref{sec:assembly}). The colorings with two colors confined to a line
correspond to missing poles and contribute $O(q_*^{-1/2})$ to the mass of the odd event of a random
placement. The rest is accounted for by the finite places, which is (L3).
\end{enumerate}
Apart from standard tools, the proof relies on two published theorems: the multidimensional
Szemer\'edi theorem of Furstenberg and Katznelson \cite{furstenberg1978ergodic}, used in Appendix~\ref{sec:finite}, and
the ergodicity of the action of $\kx$ on the adeles of $k$, due to Lagarias and Neshveyev \cite{lagarias2014ergodicity},
used in Appendix~\ref{sec:adeles}.

\subsection{Organization}
\begin{center}\small
\begin{tabular}{@{}lll@{}}
\toprule
Section & Content & Uses\\\midrule
\ref{sec:geo} & geometry $\Rightarrow$ facts (F1)--(F7) about $\nu$ & algebraic geometry\\
\ref{sec:local} & localization theorem $\Rightarrow$ Theorem~\ref{thm:main} & \S\ref{sec:geo}, Theorem~\ref{thm:local}\\
\ref{sec:tools} & Hilbert space tools & Appendix~\ref{sec:adeles}\\
\ref{sec:rows}--\ref{sec:frames} & structure of colorings of a plane & \S\ref{sec:geo}, \S\ref{sec:tools}, Appendix~\ref{sec:finite}\\
\ref{sec:place} & a coloring selects one place of $k$ & \S\ref{sec:tools}--\ref{sec:frames}\\
\ref{sec:cond}--\ref{sec:obs} & colors are continuous at that place & \S\ref{sec:place}\\
\ref{sec:poles}--\ref{sec:arch} & missing poles; exclusion of complex places & \S\ref{sec:obs}\\
\ref{sec:assembly} & proof of Theorem~\ref{thm:local} & all of the above\\
\bottomrule
\end{tabular}
\end{center}
In the proof of Theorem~\ref{thm:main} no further algebraic geometry is
needed after Section~\ref{sec:geo}. The rest of that argument concerns a
measure $\nu$ on colorings with the properties (F1)--(F7) listed in \S\ref{ss:facts}, and shows that
no such measure exists (Theorem~\ref{thm:nomeasure}). A reader who
wants the shortest path to the contradiction should read Sections~\ref{sec:geo} and \ref{sec:local}.
An index of notation is given at the end of the paper.

The analysis that is needed grows gradually, as shown in the next table.
Appendix~\ref{sec:background} recalls what may be unfamiliar to geometers, and \S\ref{ss:guide} is
a guide to the probabilistic language.
\begin{center}\small
\begin{tabular}{@{}l>{\raggedright\arraybackslash}p{.81\linewidth}@{}}
\toprule
Section & Analysis used\\\midrule
\ref{sec:geo} & countable products of compact sets in finite dimensions,
  the Markov--Kakutani fixed point theorem and Kolmogorov's extension theorem\\
\ref{sec:local} & Haar measure on $\cO_v^n$, Fubini's theorem, Chebyshev's inequality\\
\ref{sec:tools} & Hilbert space: unitary operators, orthogonal projections, closed convex sets\\
\ref{sec:rows}--\ref{sec:place} & the results of \S\ref{sec:tools} and conditional probabilities
  given the invariant sets, introduced in \S\ref{ss:statrows}\\
\ref{sec:cond}--\ref{sec:obs} & conditional expectation and conditional independence
  (\S\ref{ss:condexp})\\
\ref{sec:poles}--\ref{sec:assembly} & continuity of maps with values in $L^2$; dominated convergence\\
Appendix~\ref{sec:finite} & invariant means; compact operators; the theorem of
  \cite{furstenberg1978ergodic}, quoted\\
Appendix~\ref{sec:adeles} & characters and the spectral theorem; adeles; the theorem of
  \cite{lagarias2014ergodicity}, quoted\\
\bottomrule
\end{tabular}
\end{center}

\subsection{Conventions}\label{ss:conv}
\begin{itemize}[beginpenalty=10000]
\item An \emph{event} is a measurable subset of the space in question. We call $\nu(E)$ the
\emph{mass} of $E$. The symbols $\prb$ and $\bE$ refer to a probability measure specified
by the context (see \S\ref{ss:guide}).
\item ``Almost surely'' means outside a null set for the measure in use. For colorings this
is $\nu$ unless otherwise specified. Since $K$ is countable, almost sure assertions for each
finite list of labels in $K$ hold simultaneously for all such lists.
\item Sets that are defined only up to null sets, such as the supports $Z_S(U)$ of
\S\ref{ss:supports}, are represented by measurable sets chosen once and for all, so that we may
speak of individual colorings.
\item Constants called \emph{absolute} do not depend on $k$, on $p$, on $\nu$ or on sets of places.
\item Square brackets denote indicators: $[\chi(x)=\colB]$ is $1$ if $\chi(x)=\colB$ and $0$ otherwise.
\end{itemize}

\subsection{Probabilistic language: a guide for geometers}\label{ss:guide}
From Section~\ref{sec:local} on, the paper is written in the language of measure theory and
probability. Only a first course in integration and in Hilbert spaces is assumed. The less
familiar notions are explained where they are first used, and Appendix~\ref{sec:background} collects
the definition of conditional expectation, five elementary arguments which recur throughout,
and standard names and references. Three remarks may help from the start.

\smallskip
\emph{What is random.} Several measures occur, and it is useful to keep track of what varies under
each of them.
\begin{center}\small
\begin{tabular}{@{}>{\raggedright\arraybackslash}p{.17\linewidth}>{\raggedright\arraybackslash}p{.25\linewidth}>{\raggedright\arraybackslash}p{.50\linewidth}@{}}
\toprule
Measure & What varies & Role\\\midrule
$\nu$ & colorings $\chi\in\Om$ & records the weights of F-decompositions; its total mass is
  infinite\\
$\nu_v=\nu|_{X_v}$ & colorings in $X_v$ & masses of local color events in
  Theorem~\ref{thm:local}\\
$\mu$ & colorings in $Z_0(T)$ & invariant probability equivalent to $\nu|_{Z_0(T)}$
  (\S\ref{ss:statrows})\\
$\rho=f^2\nu$ & colorings in $X$ & probability equivalent to $\nu|_X$ for conditioning on
  the continuous factor (\S\ref{ss:setting})\\
$\vol$ & points in $\cO_v$ or $\cO_v^2$ & normalized Haar measure for uniform sampling
  (\S\ref{ss:field})\\
law of $\wH$ & local placements $\wH$ & random position of the Hesse configuration,
  with expectation $\bE_v$ (\S\ref{ss:placement})\\
\bottomrule
\end{tabular}
\end{center}
We use $\nu$ to measure sets of colorings. To take probabilities of such sets we specify
a probability measure on the relevant subset of $\Om$. We sometimes condition further
on an event $E$ of positive probability, as in Proposition~\ref{prop:certain}.
In Section~\ref{sec:local} we sample points and placements independently of the coloring.
We integrate over the product of $\nu_v$ and the sampling law. Thus we can fix a placement
and measure colorings, or fix a coloring and compute a probability over placements.

\smallskip
\emph{A dictionary.} Section~\ref{ss:dictionary} gives analogies from algebraic geometry
and representation theory. Think of ``almost surely'' as ``at a very general point'', of
conditional expectation as the normalized trace for a generically finite dominant map in
characteristic zero, and of projection onto invariant vectors as the Reynolds operator.

\smallskip
\emph{A running example.} For the triangle $T=\{0,1,t\}$, the intersection number
$\psi_\infty\cdot[c_T]=1$ becomes the mass of the event $R_T$ (see the example after
Proposition~\ref{prop:height}). Thus $\ind_{R_T}$ is a unit vector in $L^2(\nu)$.
Proposition~\ref{prop:goodside}(a) computes its energy under two families of dilations.
This identity helps show that almost every coloring $\chi\in\Om_*$ for which $W_1$ is
regular determines a unique place $v=v(\chi)$ of $k$ (Theorem~\ref{thm:place}).

\section{From curves to colorings}\label{sec:geo}

This section contains all the algebraic geometry. Its output is the list (F1)--(F7) in
\S\ref{ss:facts}.

\subsection{F-curves, forgetting and $\psi$-classes}
All moduli spaces are taken over an algebraically closed field of characteristic zero containing
the number field $k$ fixed below; intersection numbers do not depend on this choice.
Let $S$ be a finite set with $\abs S\ge4$. For a partition $\pi$ of $S$ into four nonempty
parts we write $F_\pi\subset\oM_{0,S}$ for an F-curve with that partition. To construct one,
attach to a varying four-pointed spine a fixed trivalent tail for each part of size at least
two. A singleton stays on the spine. The numerical class depends only on $\pi$, since the
tails can vary in connected families. For $S'\subset S$ with $\abs{S'}\ge3$ let
$f\colon\oM_{0,S}\to\oM_{0,S'}$ be the map forgetting the marks outside $S'$ (if $\abs{S'}=3$ the target
is a point).

\begin{lemma}\label{lem:forget}
If all four parts of $\pi$ meet $S'$ then $f$ maps $F_\pi$ isomorphically onto $F_{\pi\cap S'}$, so
$f_*[F_\pi]=[F_{\pi\cap S'}]$. Otherwise $f(F_\pi)$ is a point and $f_*[F_\pi]=0$.
\end{lemma}
\begin{proof}
Forgetting marks on a tail keeps the tail attached to the spine as long as one of its marks
survives (a tail with one surviving mark is contracted to that mark on the spine). So if all four
parts survive, the spine still carries four special points with the same cross-ratio, and the image
is the F-curve of the restricted partition. If some part disappears, the spine is left with at
most three special points and no longer has moduli, while the tails are fixed; so the image is a
point.
\end{proof}

For $i\in S$ let $\mathbb L_i$ be the line bundle on $\oM_{0,S}$ whose fiber at a pointed curve is the
cotangent line at the $i$-th mark, and $\psi_i=c_1(\mathbb L_i)$.

\begin{lemma}\label{lem:psiF}
$\psi_i\cdot F_\pi=1$ if $\{i\}$ is a part of $\pi$, and $\psi_i\cdot F_\pi=0$ otherwise.
\end{lemma}
\begin{proof}
If $i$ lies on a tail, the pointed tail is constant along $F_\pi$ and so is the cotangent line. If
$\{i\}$ is a part, the mark lies on the spine, and $\psi_i$ restricts to the class $\psi$ on
$\oM_{0,4}\cong\bP^1$, which has degree one.
\end{proof}

The next lemma is due to Kapranov \cite{kapranov1993veronese-curves}, who showed that $\psi_\infty$ defines a birational
morphism from $\oM_{0,n}$ to a projective space. We include the short proof of the part we need.

\begin{lemma}\label{lem:kap}
Let $T$ be a finite set with $\abs T\ge3$, and consider $\oM_{0,T\cup\{\infty\}}$. For $i\ne j$ in $T$
there is a section $s_{ij}$ of $\mathbb L_\infty$ with the following properties.
\begin{enumerate}
\item At a smooth curve $(\bP^1;\infty,(x_l)_{l\in T})$, written in an affine coordinate $x$ with the
mark $\infty$ at $x=\infty$, we have $s_{ij}=(x_i-x_j)\,d(1/x)|_\infty$.
\item The sections $s_{ij}$ have no common zero.
\end{enumerate}
\end{lemma}
\begin{proof}
An affine coordinate $x$ as in (1) is unique up to $x\mapsto ax+b$, under which $x_i-x_j$ is
multiplied by $a$ and the cotangent vector $d(1/x)|_\infty$ by $a^{-1}$. So (1) defines a section over
the open set of smooth curves. To extend it, let $\mathcal C=\oM_{0,T\cup\{\infty,*\}}$ be the universal
curve and $w\colon\mathcal C\to\oM_{0,\{\infty,i,j,*\}}\cong\bP^1$ the map forgetting all marks except
$\infty,i,j,*$, with the coordinate on the target for which the marks $\infty,i,j$ are at
$\infty,1,0$. On a smooth fiber, $w=(x-x_j)/(x_i-x_j)$. On every fiber $C$ the map $w$ contracts
$C$ onto $\bP^1$: it is an isomorphism on one component and constant on the others. Define $s_{ij}$
at $C$ as the pull-back under $w|_C$ of the cotangent vector $d(1/w)|_\infty$. On smooth curves
$1/w=(x_i-x_j)/(x-x_j)$, and its differential at $x=\infty$ is $(x_i-x_j)\,d(1/x)|_\infty$; this is (1).

The section $s_{ij}$ does not vanish at $C$ if and only if $w|_C$ is an isomorphism near the root,
that is, if and only if the marks $i$ and $j$ are attached to the component of $C$ carrying the root
at two different points (a mark lying on that component counts as attached at its own position).
By stability this component has at least two special points besides the root, so there is such a
pair $i,j$. This is (2).
\end{proof}

\subsection{Curves from lists of rational functions}\label{ss:lists}
Throughout, $k$ is a number field and $K=k(t)$. A \emph{list} is a finite subset $L\subset K$. For
$\abs L\ge3$ it defines
\[
    c_L\colon\bP^1\to\oM_{0,L\cup\{\infty\}},\qquad t\mapsto(\bP^1;\infty,(x(t))_{x\in L}),
\]
first for those $t$ at which the values are finite and distinct, then everywhere by properness.
We write $[c_L]=(c_L)_*[\bP^1]\in N_1(\oM_{0,L\cup\{\infty\}})$; this class is zero if $c_L$ is constant.
The mark $\infty$ is called the \emph{root}.

Two operations on lists do not change the curve, only the names of the marks:
\begin{itemize}
\item \emph{target affine maps} $R\mapsto uR+v$ with $u\in K^\times$, $v\in K$: for all but finitely
many $t$ the pointed curves $(\bP^1;\infty,x(t))$ and $(\bP^1;\infty,u(t)x(t)+v(t))$ are isomorphic;
\item \emph{substitutions} $R(t)\mapsto R(at+b)$ with $a\in\kx$, $b\in k$: this reparameterizes the
base and does not change $(c_L)_*[\bP^1]$.
\end{itemize}
Let $\bG$ be the group of bijections of $K$ generated by these two families. It is a solvable
group (an extension of $\Aff(k)$ by $\Aff(K)$).

\subsection{Colorings}
A \emph{coloring} of a set $X\subseteq K$ is a map $\chi\colon X\to\{\colA,\colB,\colC,\colD\}$. The colors
$\colB,\colC,\colD$ are called \emph{active}. A coloring of a list $L$ in which all three active colors
occur is the same thing as a partition of $L\cup\{\infty\}$ into four parts with names, the part of
the root being called $\colA$; we write $F_\chi$ for its F-curve. An \emph{F-decomposition} of a list
$L$ with $\abs L\ge3$ is a function $w\ge0$ on such colorings, invariant under permutations of the
names $\colB,\colC,\colD$, with
\[
     \sum_\chi w(\chi)\,[F_\chi]=[c_L].
\]
(An unordered partition with coefficient $a$ in a decomposition of $[c_L]$ gives weight $a/6$ to each of
its six namings.) A list with fewer than three elements has no such colorings, and its only
F-decomposition is the empty one. Let
\begin{align*}
   \Om&=\{\chi\colon K\to\{\colA,\colB,\colC,\colD\}\ :\ \colB,\colC,\colD\text{ all occur}\},\\
   \Om_L&=\{\chi\in\Om:\ \colB,\colC,\colD\text{ all occur on }L\},
\end{align*}
with the Borel structure of the product topology. The group $\bG$ acts on $\Om$ by
$(g\chi)(x)=\chi(g^{-1}x)$, and on functions on $\Om$ by
$(gF)(\chi)=F(g^{-1}\chi)$. With this convention \emph{labels move forward}:
\begin{equation}\label{eq:forward}
     g\,[\chi(x)=i]=[\chi(gx)=i].
\end{equation}

\begin{proposition}[The coloring measure]\label{prop:measure}
Assume that $c_m$ lies in the F-cone for infinitely many $m$. Then there is a $\sigma$-finite Borel
measure $\nu$ on $\Om$ such that
\begin{enumerate}
\item for every list $L$ the mass $\nu(\Om_L)$ is finite and the push-forward of $\nu|_{\Om_L}$
under $\chi\mapsto\chi|_L$ is an F-decomposition of $L$;
\item $\nu$ is invariant under $\bG$ and under permutations of the colors $\colB,\colC,\colD$.
\end{enumerate}
\end{proposition}
\begin{proof}
\emph{Step 1: every list is F-effective.} A list $L$ with $\abs L\ge3$ is contained in
$\{z_1,\dots,z_m\}$ for some $m$ with $c_m$ in the F-cone. Forgetting the other marks maps $[c_m]$ to
$[c_L]$ and F-curves to F-curves or to zero (Lemma~\ref{lem:forget}).

\emph{Step 2: compactness.} Let $D_L$ be the set of F-decompositions of $L$. It is closed and
convex in a finite-dimensional space, and nonempty by Step~1. It is bounded: if $x,y,z\in L$ have
colors $\colB,\colC,\colD$ under $\chi$, the forgetful map to $\oM_{0,\{\infty,x,y,z\}}\cong\bP^1$ maps
$F_\chi$ isomorphically and $c_L$ with some degree $d_{xyz}$; all terms are effective, so
$\sum\{w(\chi):\chi(x)=\colB,\chi(y)=\colC,\chi(z)=\colD\}\le d_{xyz}$, and the total mass is at most
$\sum_{x,y,z}d_{xyz}$. For $L\subset L'$, Lemma~\ref{lem:forget} shows that restriction of colorings,
discarding those that lose an active color, maps $D_{L'}$ to $D_L$. The set of families
$(w_L)_L\in\prod_LD_L$ compatible with all these restriction maps is an intersection of closed sets
with the finite intersection property (use a decomposition of the union of finitely many lists),
hence a nonempty compact convex set $\mathcal D$.

\emph{Step 3: invariance.} An element $g\in\bG$ maps $D_L$ to $D_{gL}$ by relabeling, because
$c_{gL}$ is $c_L$ with the marks renamed (\S\ref{ss:lists}). This gives an action of $\bG$ on
$\mathcal D$ by affine homeomorphisms. By the Markov--Kakutani theorem
\cite[Theorem~1]{kakutani1938fixed-point}, an abelian group of affine
homeomorphisms of a nonempty compact convex set has a fixed point, and the fixed points form a
compact convex set preserved by any group normalizing it. Apply this successively to the target
translations, the target multiplications, the base translations and the base multiplications.
Permutations of $\colB,\colC,\colD$ act trivially by definition of $D_L$.

\emph{Step 4: the measure.} Let $(w_L)$ be a $\bG$-fixed point of $\mathcal D$. Fix a list $L$.
For $L'\supseteq L$ let $w_{L'}^{L}$ be the restriction of $w_{L'}$ to colorings of $L'$ with all
active colors on $L$. No further restriction to a list between $L$ and $L'$ loses an active
color, so compatibility says that these finite measures form a projective system, all of total
mass $w_L(\text{everything})$. By Kolmogorov's extension theorem
\cite[Theorem~6.16 and Proposition~3.2]{kallenberg2002foundations}, there is a unique finite
measure $\nu_L$ on $\Om_L$ with these marginals (normalize and rescale if the mass is positive).
By uniqueness $\nu_{L'}|_{\Om_L}=\nu_L$ for
$L\subset L'$. Since $\Om=\bigcup_m\Om_{\{z_1,\dots,z_m\}}$ is an increasing union, the measures
$\nu_{\{z_1,\dots,z_m\}}$ glue to a $\sigma$-finite measure $\nu$. Every list $L$ is contained in some
$\{z_1,\dots,z_m\}$, so $\nu|_{\Om_L}=\nu_L$; this is property~(1). The uniqueness in Kolmogorov's
theorem and the invariance of $(w_L)$ give $g_*\nu_L=\nu_{gL}$ for $g\in\bG$, which is the
invariance of $\nu$.
\end{proof}

\noindent\emph{From now on we assume, for contradiction, that $c_m$ lies in the F-cone for
infinitely many $m$, and we fix $\nu$ as in Proposition~\ref{prop:measure}.}

\subsection{Heights}
For a list $T$ write all differences $x-y$ $(x,y\in T)$ over a common denominator, $x-y=g_{xy}/g$
with $g,g_{xy}\in k[t]$, and divide the $g_{xy}$ by their greatest common divisor. The
\emph{height} of $T$ is
\[
     \ell(T)=\max_{x,y}\deg g_{xy},
\]
the degree of the morphism $\bP^1\to\bP^{N}$, $t\mapsto[g_{xy}(t)]_{x,y}$. Put $\ell(T)=0$ if
$\abs T\le1$. The height is invariant under $\bG$ and under every M\"obius reparameterization of $t$.

For a list $T$ consider the events
\[
 R_T=\{\chi:\ \chi(T)=\act\},\qquad Q_T=\{\chi:\ \chi(T)\supseteq\act\}.
\]
Thus $R_T$ says that all points of $T$ are active and all three active colors occur on $T$.

\begin{proposition}[Height formula]\label{prop:height}
$\nu(R_T)=\ell(T)$ for every list $T$.
\end{proposition}
\begin{proof}
For $\abs T\le2$ both sides vanish, so let $\abs T\ge3$. A coloring of $T$ lies in $R_T$ exactly
when the part of the root in the corresponding partition of $T\cup\{\infty\}$ is $\{\infty\}$. By
Lemma~\ref{lem:psiF} and Proposition~\ref{prop:measure}(1),
\[
   \nu(R_T)=\sum_\chi w_T(\chi)\,\psi_\infty\cdot F_\chi=\psi_\infty\cdot[c_T].
\]
By Lemma~\ref{lem:kap} the sections $s_{ij}$ define a morphism $\kappa$ from $\oM_{0,T\cup\{\infty\}}$ to
a projective space with $\kappa^*\cO(1)=\mathbb L_\infty$, and at a general point of the base the
composition $\kappa\circ c_T$ is $t\mapsto[x(t)-y(t)]_{x,y\in T}$. Hence $\psi_\infty\cdot[c_T]$ is the
degree of this map, which is $\ell(T)$.
\end{proof}

\begin{examplestar}[The triangle $0,1,t$]
For $T=\{0,1,t\}$ the nonzero differences are $\pm1$, $\pm t$, $\pm(t-1)$, so $\ell(T)=1$ and
$\nu(R_T)=1$. Geometrically, $c_T\colon\bP^1\to\oM_{0,\{\infty,0,1,t\}}\cong\bP^1$ is an isomorphism and
$\psi_\infty$ has degree one. Since $\nu$ is invariant under permutations of the active colors, each
of the six ways of assigning $\colB,\colC,\colD$ to $0,1,t$ has mass $\frac16$. Fix one of them and let
$x$ be a fourth label. The four possible colors of $x$ split the event into four events whose
masses add up to $\frac16$; forgetting the mark $x$ adds these weights back together. On the
other hand, suppose all three active colors occur on $\{0,1,t,x\}$ and one of them
occurs only at $x$. Forgetting $x$ contracts the corresponding F-curve
(Lemma~\ref{lem:forget}), and the restriction to $T$ is absent from the six colorings
above. This explains the use of $\Om_L$ in Proposition~\ref{prop:measure}.

For every positive integer $d$, the set $T=\{0,1,t^d\}$ has height $d$, so $\nu(R_T)=d$.
Since $R_T\subseteq\Om$ for every $d$, it follows that $\nu(\Om)=\infty$.
\end{examplestar}

\subsection{Planes, lines and three basic rules}\label{ss:rules}
The set $W_1=k[t]_{\le 1}=k+kt\subset K$ of polynomials of degree at most one is an affine plane over $k$. We
write the point $at+b$ in coordinates $(a,b)$ and call $a$ its \emph{slope} and $b$ its
\emph{intercept}. A \emph{row} is a line of constant slope, that is, a coset of the constants
$k\subset W_1$. We also call rows \emph{horizontal} lines; a \emph{horizontal pair} is a pair of points
on a common row, and all other lines are \emph{non-horizontal}. A \emph{frame} is a set $b_0+hW_1$ with
$b_0\in K$, $h\in K^\times$; it is the image of $W_1$ under a target affine map and all notions (lines,
rows, slopes) are transported from $W_1$. Every set $x+ku_1+ku_2$ with $u_1/u_2$ a rational function
of degree one is a frame. An \emph{affine line} in $K$ is a set $x+ku$ with $u\ne0$.

\begin{corollary}\label{cor:rules}
\begin{enumerate}
\item[\textup{(a)}] \emph{Heights in a frame.} If $T$ is a list in a frame then $\ell(T)=1$ if $T$
is not contained in a line, and $\ell(T)=0$ otherwise.
\item[\textup{(b)}] \emph{Line rule.} Almost surely no affine line in $K$ contains points of all three
active colors.
\item[\textup{(c)}] \emph{Quartet rule.} Almost surely, no four distinct elements of $K$ whose
cross-ratio is a constant have four different colors.
\end{enumerate}
\end{corollary}
\begin{proof}
(a) By invariance we may take $T\subset W_1$. The differences are polynomials of degree $\le1$. If
$T$ is collinear they are proportional over $k$ and $\ell=0$. Otherwise they span $k+kt$, which has
no common zero, and $\ell=1$. (b) Three points of a line have height $0$, so the event that they
carry $\colB,\colC,\colD$ is null by Proposition~\ref{prop:height}; there are countably many triples.
(c) Let $L=\{x_1,\dots,x_4\}$ and let $f\colon\oM_{0,L\cup\{\infty\}}\to\oM_{0,L}\cong\bP^1$ forget the
root. Since the cross-ratio is constant, $f_*[c_L]=0$. If $\chi$ gives four different colors to $L$
then $f_*[F_\chi]=[\oM_{0,L}]\ne0$ by Lemma~\ref{lem:forget}. All coefficients are nonnegative, so
$w_L(\chi)=0$.
\end{proof}

\begin{lemma}[Counting]\label{lem:count}
Let $T$ be a finite set of points in a frame. If $\abs T=N$ then $\nu(Q_T)\le N^2/2$. If $T$
consists of $N\ge1$ points on a line and one further point off that line, then $\nu(Q_T)=N-1$.
\end{lemma}
\begin{proof}
The assertion is clear for $T=\emptyset$. Let $n_{\colB}=b$, $n_{\colC}=c$, $n_{\colD}=d$ be the
numbers of points of $T$ of the three active colors. A subset $S$ with $\chi\in R_S$ is obtained
by taking a nonempty subset of each active color class. Thus, as a polynomial identity in $u$,
\[
  \sum_{S\subseteq T,\ \abs S\ge3}(-1)^{\abs S-3}u^{\abs S}[\chi\in R_S]
  =-\prod_{i\in\act}\bigl((1-u)^{n_i}-1\bigr).
\]
At $u=1$ the right side is $1$ if all three active colors occur and $0$ otherwise. Hence
\begin{equation}\label{eq:incl}
   \ind_{Q_T}=\sum_{S\subseteq T,\ \abs S\ge3}(-1)^{\abs S-3}\ind_{R_S}.
\end{equation}
Integrate and use Corollary~\ref{cor:rules}(a). If every $S$ with $\abs S\ge3$ had height one the result
would be $\sum_{j\ge3}(-1)^{j-3}\binom{\abs T}j=\binom{\abs T-1}2$. A collinear $S$ lies on a unique line,
so we must subtract $\binom{j-1}2$ for every line containing $j\ge3$ points of $T$. This gives
$\nu(Q_T)=\binom{\abs T-1}2-\sum_{\text{lines}}\binom{j-1}2$. In the second case $\abs T=N+1$ and only
the given line can contain three or more points, so $\nu(Q_T)=\binom N2-\binom{N-1}2=N-1$.
\end{proof}

\begin{lemma}[A point alone in its color]\label{lem:lone}
Let $x\in K$, let $Y\subseteq K\setminus\{x\}$ and let $d\ge0$ be such that
\[
   \ell\bigl(\{0\}\cup\{1/(y-x):y\in Y'\}\bigr)\le d\qquad\text{for every finite }Y'\subseteq Y .
\]
For $M\ge1$ let $E_M(x;Y)$ be the event that $\chi(x)=\colB$, that $\colC$ and $\colD$ both occur on $Y$, and
that at most $M$ points of $Y\cup\{x\}$ have color $\colB$. Then $\nu(E_M(x;Y))\le2^{M+1}d$, and
$\nu(E_1(x;Y))\le d$. The hypothesis holds
\begin{enumerate}
\item[\textup{(a)}] with $d=m-1$ if $Y$ lies on $m\ge1$ lines through $x$ in a frame;
\item[\textup{(b)}] with $d=1$ if $Y\subseteq(x+\kx u_1)\cup(x+\kx u_2)$ and $u_1/u_2$ has degree one.
\end{enumerate}
\end{lemma}
\begin{proof}
If $\abs Y<2$ then $E_M(x;Y)$ is empty. First let $Y$ be finite with $\abs Y\ge2$ and $M=1$.
The M\"obius map $R\mapsto1/(R-x)$ of the fiber identifies
$(\bP^1;\infty,x,(y)_{y\in Y})$ with $(\bP^1;0,\infty,(1/(y-x))_{y\in Y})$. Hence
$\psi_x\cdot[c_{Y\cup\{x\}}]=\ell(\{0\}\cup\{1/(y-x):y\in Y\})\le d$ by the argument of
Proposition~\ref{prop:height} with the mark $x$ as root. By Lemma~\ref{lem:psiF} the left side is
the mass of the event that $x$ is alone in its part, which contains $E_1(x;Y)$.

For general $M$ keep each point of $Y$ independently with probability $\tfrac12$, obtaining $Y'$.
If $\chi\in E_M(x;Y)$, then with probability at least $2^{-M-1}$ the sample keeps one chosen point
of color $\colC$, one of color $\colD$, and drops the at most $M-1$ points of $Y$ of color $\colB$; then
$\chi\in E_1(x;Y')$. Hence $2^{-M-1}\nu(E_M(x;Y))\le\bE\,\nu(E_1(x;Y'))\le d$. For infinite $Y$ exhaust $Y$
by finite sets $Y_n$; a coloring in $E_M(x;Y)$ lies in $E_M(x;Y_n)$ for all large $n$, and Fatou's
lemma gives the bound.

(a) We may assume the frame is $W_1$. The labels $1/(y-x)$ are scalar multiples of
$1/u_1,\dots,1/u_m$ for the directions $u_i\in W_1$ of the lines. After multiplication by $\prod u_i$
all differences are polynomials of degree at most $m-1$. (b) After multiplication by $u_1$ all
differences are combinations of $1$ and $u_1/u_2$.
\end{proof}

\subsection{The Hesse configuration and the odd event}
Let $\zeta\in k$ be a primitive cube root of unity. The \emph{Hesse configuration}
$\cH\subset\bP^2(k)$ consists of the nine points
\begin{equation}\label{eq:hesse}
 (0:1:-\zeta^j),\qquad(-\zeta^j:0:1),\qquad(1:-\zeta^j:0)\qquad(j=0,1,2).
\end{equation}
The three points of a group are collinear, and three points
from different groups are collinear exactly when their exponents add up to $0$ modulo $3$. So there
are $12$ lines containing three of the points, every two points lie on exactly one of them, each
point lies on four, and no four points are collinear. A \emph{placement} is an image $H$ of
$\cH$ under a projective transformation of the coefficient plane such that all nine points
lie in $W_1$ and have distinct slopes. (We never use invariance of $\nu$ under projective
transformations. We regard $H$ simply as a list of nine elements of $W_1$.)

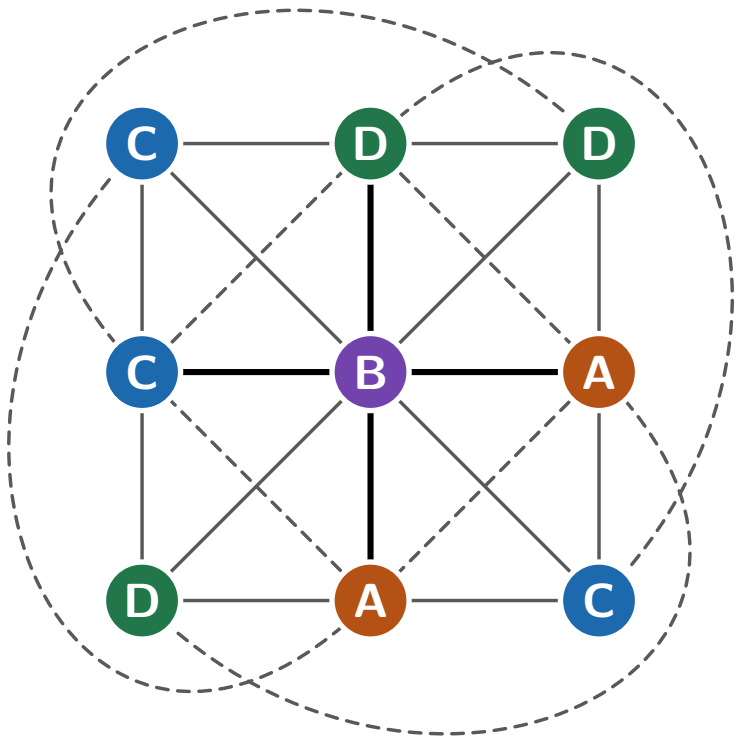
\begin{figure}[H]
\centering
\begin{minipage}[c]{.46\linewidth}
\centering
\begin{tikzpicture}[x=43pt,y=43pt]
  \draw[triple] (-1,-1) rectangle (1,1)
    (-1,1) -- (1,-1) (-1,-1) -- (1,1);
  \foreach \a in {0,90,180,270}
    \draw[broken line,rotate=\a] (0,1) -- (1,0)
      .. controls (2.25,-1.25) and (.27,-2.27) .. (-1,-1);
  \draw[mixed line] (-1,0) -- (1,0) (0,-1) -- (0,1);
  \foreach \i/\j/\c in {-1/1/C,0/1/D,1/1/D,-1/0/C,0/0/B,1/0/A,-1/-1/D,0/-1/A,1/-1/C}
    \node[colored point=\c] at (\i,\j) {\c};
  \pgfresetboundingbox
  \path[use as bounding box] (-1.62,-1.62) rectangle (1.62,1.62);
\end{tikzpicture}
\end{minipage}\hfill
\begin{minipage}[c]{.49\linewidth}
\setlength{\captionindent}{0pt}
\setlength{\abovecaptionskip}{0pt}
\caption[The Hesse configuration]{The Hesse configuration with $(b,c,d)=(1,3,3)$. The dashed curves
represent the four diagonals that wrap around the grid in $\mathbb F_3^2$.
The two bold lines through the center illustrate (2).}
\label{fig:odd}
\end{minipage}
\end{figure}

\begin{lemma}[The odd event]\label{lem:odd}
For a placement $H$ let $\Odd=\Odd(H)$ be the event that each of $\colB,\colC,\colD$ occurs an odd number of
times on $H$. Then $\nu(\Odd)=4$. Almost surely on $\Odd$:
\begin{enumerate}
\item some active color occurs exactly once on $H$;
\item if $\colB$ occurs exactly once, at $x$, then among the four lines of the configuration through
$x$ there is one whose other two points have colors $\{\colC,\colA\}$ and one whose other two points
have colors $\{\colD,\colA\}$ (Figure~\ref{fig:odd}).
\end{enumerate}
\end{lemma}

\begin{proof}
Taking $u=2$ in the polynomial identity in the proof of Lemma~\ref{lem:count} gives
\[
    \sum_{S\subseteq H,\ \abs S\ge3}(-1)^{\abs S-3}\,2^{\abs S}\,[\chi\in R_S]
    =-\prod_{i\in\act}\bigl((-1)^{n_i}-1\bigr),
\]
which is $8$ if $b,c,d$ are all odd and $0$ otherwise. Hence
\[
   \ind_{\Odd}=\tfrac18\sum_{\abs S\ge3}(-1)^{\abs S-3}2^{\abs S}\ind_{R_S}.
\]
By
Corollary~\ref{cor:rules}(a), and since the only collinear subsets with at least three points are
the $12$ lines,
\[
   \nu(\Odd)=\frac18\Bigl(\sum_{j=3}^9(-1)^{j-3}2^j\binom9j-12\cdot2^3\Bigr)=\frac18\,(128-96)=4 .
\]

On $\Odd$ the number $bc$ of pairs (point of color $\colB$, point of color $\colC$) is odd. Each pair
lies on exactly one of the $12$ lines, so some line contains an odd number of such pairs, that is,
exactly one $\colB$ and one $\colC$. Its third point is not $\colD$ by the line rule, so it has color $\colA$.
The same holds for the pairs $(\colB,\colD)$ and $(\colC,\colD)$. In particular some point has color $\colA$, so
at most eight points are active and $b,c,d$ cannot all be at least $3$. This proves (1). If $\colB$
occurs only at $x$, the two lines just found for $(\colB,\colC)$ and $(\colB,\colD)$ pass through $x$.
\end{proof}

\subsection{The five-line star and the forbidden coloring}
\begin{proposition}[Forbidden pattern]\label{prop:k4}
Let $x\in K$, let $U,V\in K^\times$ with $U/V$ of degree one, and let $\lambda,\mu,\eta$ be three
distinct elements of $k\setminus\{0,1\}$. Almost surely the following eight colors do not occur
together, nor does the pattern obtained by permuting $\colB,\colC,\colD$:
\begin{equation}\label{eq:k4}
\begin{array}{lc@{\qquad\qquad}lc}
\toprule
\text{label}&\text{color}&\text{label}&\text{color}\\\midrule
x&\colB& x+(1-\lambda)V&\colD\\
x+\lambda U&\colC& x+(1-\mu)V&\colD\\
x+\mu U&\colA& x+\lambda\mu U+(1-\lambda)(1-\mu)V&\colD\\
x+\eta U&\colC& x+(1-\eta)V&\colA\\\bottomrule
\end{array}
\end{equation}
\end{proposition}
In words: $x$ has color $\colB$; the line $x+kU$ shows $\colC,\colA,\colC$ at the parameters
$\lambda,\mu,\eta$; the line $x+kV$ shows $\colD,\colD,\colA$ at $1-\lambda,1-\mu,1-\eta$; and one further
point has color $\colD$. All eight labels lie in the frame $x+kU+kV$, but the proof uses the label
$P$ below, which does not.
\begin{proof}
In the coordinates $x+XU+YV$ consider the five lines
\[
  \ell_s:\quad (1-s)X+sY=s(1-s),\qquad s\in\{0,1,\lambda,\mu,\eta\}.
\]
For distinct indices $i,j$ the lines $\ell_i,\ell_j$ meet at
$P_{ij}=x+ijU+(1-i)(1-j)V$.

\begin{figureintro}
Figure~\ref{fig:star} shows \eqref{eq:k4}
in projective coordinates for $(\lambda,\mu,\eta)=(-3/2,5/2,1/2)$.
The six points off $\ell_\eta$ correspond to the six edges in Step~2.
\end{figureintro}
\begin{figure}[H]
\centering
\begin{tikzpicture}[x=111pt,y=-145pt,font=\small,inner sep=1pt]
  \coordinate (p01) at (0,0);
  \coordinate (p0m) at (-.65,1);
  \coordinate (p1l) at (.65,1);
  \coordinate (ple) at (-1,{5/13});
  \coordinate (pme) at (1,{5/13});
  \coordinate (p0e) at (-.25,{5/13});
  \coordinate (p1e) at (.25,{5/13});
  \coordinate (p0l) at ({-65/164},{25/41});
  \coordinate (p1m) at ({65/164},{25/41});
  \coordinate (plm) at (0,{25/33});
  \draw[mixed line] (p0m) -- (p01) -- (p1l);
  \draw[triple] (ple) -- (p1l) (pme) -- (p0m);
  \draw[broken line] (ple) -- (pme);
  \node at (-.23,.18) {$\ell_0$};
  \node at ( .23,.18) {$\ell_1$};
  \node at (-.89,.54) {$\ell_\lambda$};
  \node at ( .89,.54) {$\ell_\mu$};
  \node[right=7pt] at (pme) {$\ell_\eta$};
  \foreach \p/\c in {p01/B,p0e/A,p1e/C,p0l/D,p1m/A,p0m/D,p1l/C,plm/D}
    \node[colored point=\c] at (\p) {\c};
  \foreach \p in {ple,pme}
    \draw[triple,fill=white] (\p) circle[radius=3.5pt];
  \node[right=9pt] at (p01) {$x=P_{01}$};
  \node[above=6pt] at (ple) {$P_{\lambda\eta}$};
  \node[above=6pt] at (pme) {$P_{\mu\eta}$};
  \node[above left=6pt] at (p0e) {$P_{0\eta}$};
  \node[above right=6pt] at (p1e) {$P_{1\eta}$};
  \node[left=9pt] at (p0l) {$P_{0\lambda}$};
  \node[right=9pt] at (p1m) {$P_{1\mu}$};
  \node[below=9pt] at (plm) {$P_{\lambda\mu}$};
  \node[left=9pt] at (p0m) {$P_{0\mu}$};
  \node[right=9pt] at (p1l) {$P_{1\lambda}$};
\end{tikzpicture}
\setlength{\abovecaptionskip}{5pt}
\caption[The forbidden coloring of the five-line star]{The forbidden coloring of the five-line star. The two open
circles on $\ell_\eta$ have no prescribed color.}
\label{fig:star}
\end{figure}
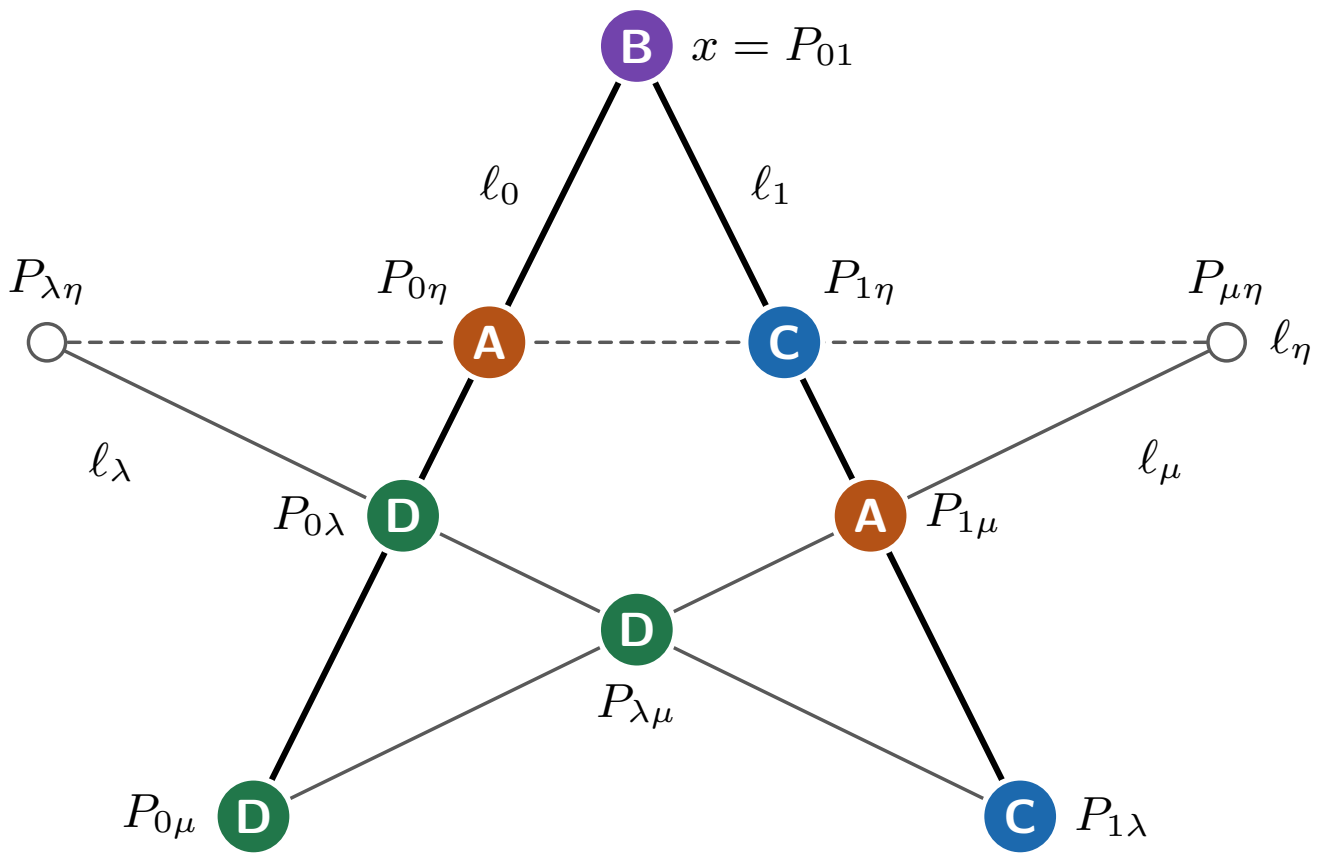

We may take $x=0$. Put
\[
    P=\frac{UV}{U+V},\qquad z=\frac V{U+V}.
\]
\emph{Step 1: $P$ has color $\colB$.} For $s\in k\setminus\{0,1\}$ we have
$\frac1P=s\cdot\frac1{sU}+(1-s)\cdot\frac1{(1-s)V}$, so after the inversion $R\mapsto1/R$ the four
points $0,sU,(1-s)V,P$ become $\infty$, two points, and a constant affine combination of them. Their
cross-ratio is constant. The quartet rule for $s=\lambda,\mu,\eta$ shows that $P$ is not $\colA$
(colors $\colB,\colC,\colD$ at $0,\lambda U,(1-\lambda)V$), not $\colC$ (colors $\colB,\colA,\colD$ for $s=\mu$) and
not $\colD$ (colors $\colB,\colC,\colA$ for $s=\eta$).

\emph{Step 2: a model.} The function $z$ has degree one, so we may use it as the parameter of the
base. Take four ``vertices'' $0,1,\lambda,\mu$ and consider the seven labels
\[
     p=0,\qquad e_{ij}=(z-i)(z-j)\quad(\{i,j\}\subset\{0,1,\lambda,\mu\}).
\]
The target affine map $w\mapsto P+(U+V)w$ sends $p\mapsto P$ and
\begin{gather*}
 e_{01}\mapsto0,\qquad e_{1\lambda}\mapsto\lambda U,\qquad e_{1\mu}\mapsto\mu U,\qquad
 e_{0\lambda}\mapsto(1-\lambda)V,\qquad e_{0\mu}\mapsto(1-\mu)V,\\
 e_{\lambda\mu}\mapsto\lambda\mu U+(1-\lambda)(1-\mu)V .
\end{gather*}
(Use $(U+V)z=V$, $Uz=P$ and $P+Vz=V$.) The height of a list is unchanged by target affine maps
and by M\"obius changes of the parameter. So the heights of all subsets of the seven labels
$\{P,0,\lambda U,\mu U,(1-\lambda)V,(1-\mu)V,\lambda\mu U+(1-\lambda)(1-\mu)V\}$ can be computed in
the model, with $z$ as the parameter; no invariance of $\nu$ is involved. Write $W$ for the set of the seven labels, $E$ for the six edges and $S_i$ for $p$
together with the three edges at the vertex $i$.

\emph{Step 3: heights.} For $T\subseteq W$ with $\abs T\ge4$,
\begin{equation}\label{eq:k4height}
    \ell(T)=2-[T\subseteq E]-\sum_i[T\subseteq S_i].
\end{equation}
Indeed two edges with a common vertex $i$ differ by a nonzero constant times $z-i$, two disjoint
edges differ by a polynomial of degree $\le1$, and an edge minus $p$ has degree two. If $p\notin T$
then $T$ contains two edges with a common vertex, the differences have degree $\le1$, and they have
no common zero because $\abs T\ge4$ edges do not all take the same value at any vertex; so
$\ell=1$. If $p\in T$ the maximal degree is two and a common zero must be a vertex $i$ at which all
labels of $T$ vanish, that is, $T\subseteq S_i$; then $T=S_i$ and the common zero is simple.

\emph{Step 4: a test function.} For $J\subseteq W$ let
\[
     f(J)=\max(\abs J-4,0)+[J=S_i\text{ for some }i].
\]
For a coloring of $W$ with color classes $I,J,L$ of $\colB,\colC,\colD$ put
\[
  \Delta_f=f(I\cup J\cup L)+f(I)+f(J)+f(L)-f(I\cup J)-f(I\cup L)-f(J\cup L).
\]
For $f=e_T:=[T\subseteq\,\cdot\,]$ with $T\ne\emptyset$, inclusion--exclusion gives $\Delta_{e_T}=\ind_{R_T}$. Since $f$
vanishes on sets of size $\le3$, it is a combination $f=\sum_{\abs T\ge4}c_Te_T$, and therefore, by
Proposition~\ref{prop:height} and \eqref{eq:k4height},
\[
  \int\Delta_f\,d\nu=\sum_Tc_T\ell(T)=2f(W)-f(E)-\sum_if(S_i)=2\cdot3-2-4=0 .
\]
\emph{Step 5: $\Delta_f\ge0$ for every coloring.} If one class is empty,
$\Delta_f=0$. Otherwise let $n=\abs{I\cup J\cup L}$ and call the $S_i$ special; two special sets meet in
exactly two labels and all contain $p$; a union of two classes can be special only if it has size
four. For $n\le4$ no negative term occurs. For $n=5$ the first term is $1$ and at most one union is
special, since two four-element subsets of a five-element set meet in three labels. For $n=6$ the
first term is $2$; for class sizes $(4,1,1)$, $(3,2,1)$, $(2,2,2)$ the subtracted terms sum to at
most $2$ (in the last case the three unions have empty common intersection, so they are not all
special). For $n=7$ the first term is $3$; for $(5,1,1)$ the subtracted sum is $4$ and $f(I)=1$; for
$(4,2,1)$, $(3,3,1)$, $(3,2,2)$ the subtracted sum is at most $3$ (in $(3,3,1)$ the two four-element
unions meet in one label).

\emph{Step 6.} By Steps 4 and 5, $\Delta_f=0$ almost surely. In the pattern \eqref{eq:k4}, with $P$ of
color $\colB$, the classes are $I=\{p,e_{01}\}$, $J=\{e_{1\lambda}\}$,
$L=\{e_{0\lambda},e_{0\mu},e_{\lambda\mu}\}$ and $\Delta_f=f(I\cup J\cup L)-f(I\cup L)=2-1=1$. Hence the
pattern has mass zero.
\end{proof}

\begin{remark}\label{rem:HS}
For $S\subseteq W$ with $\abs S\ge2$ let $H_S$ be the pull-back of $\psi_\infty$ from
$\oM_{0,S\cup\{\infty\}}$ to $\oM_{0,W\cup\{\infty\}}$. With the coefficients of Step~4 put
$D_f=\sum_{\abs S\ge4}c_SH_S$. Equivalently, writing $\delta_J$ for the boundary divisor
of the split with $J$ on the side away from the root, we have
\[
  D_f=f(W)\psi_\infty-\sum_{J\subsetneq W,\ \abs J\ge2} f(J)\delta_J .
\]
This follows from the formula for $H_S$ in the next remark and $f(J)=\sum_{S\subseteq J}c_S$.
By Lemmas~\ref{lem:forget} and~\ref{lem:psiF}, $H_S\cdot F_\chi=[\chi\in R_S]$, so
$D_f\cdot F_\chi=\Delta_f$. Step~5 says that $D_f$ is F-nef and Step~4 that it has degree zero
on $c_W$. An F-decomposition of $c_W$ can therefore only use F-curves on which $D_f$ vanishes.
\end{remark}

\begin{remark}\label{rem:linear}
The proof uses a label $P$ outside the frame $kU+kV$. Indeed, after division by $U+V$ the frame
becomes $k+kz$ and $P$ becomes $z(1-z)$. Leaving the frame is essential. For every list $T$ of at
least three points in a frame, $[c_T]$ lies in the F-cone. To see this, order $T$. For $x\in T$
group the later points of $T$ according to the lines through $x$ on which they lie, and number
the groups $L_1,\dots,L_r$. For
$i<r$ let $\pi(x,i)$ be the partition with active parts $\{x\}$, $L_i$ and $\bigcup_{j>i}L_j$, all
other marks being in the part of the root. A subset $S\subseteq T$ with $\abs S\ge3$ satisfies
$\chi(S)=\act$ for exactly one of these partitions if $S$ is not collinear (take for $x$ the first
point of $S$ and for $L_i$ the first group meeting $S$), and for none if $S$ is collinear. By
Corollary~\ref{cor:rules}(a) and the proof of Proposition~\ref{prop:height}, the classes
$\sum_{x,i}[F_{\pi(x,i)}]$ and $[c_T]$ have the same degree on $H_S$ for every such $S$, now with
$T$ in place of $W$. Iterating the pullback formulas for forgetful maps
\cite[Lemma~3.1(ii), (iv)]{arbarello1998calculating-cohomology} gives
\[
     H_S=\psi_\infty-\sum_{S\subseteq J\subsetneq T}\delta_J\qquad(\abs S\ge2),
\]
where $J$ is the set of marks on the side away from the root. Here $H_T=\psi_\infty$ and
$H_S=0$ for $\abs S=2$ since $\oM_{0,3}$ is a point. Solving for $\delta_S$ in decreasing order
of $\abs S$ expresses every boundary class in terms of the $H_S$. Since the boundary classes generate
the Picard group \cite[\S4, Theorem~1]{keel1992intersection-theory}, the two curve classes are equal.
We will not use this particular F-decomposition.
\end{remark}

\subsection{Summary: what is used later}\label{ss:facts}
\begin{enumerate}[leftmargin=3.2em,labelwidth=2.6em]
\item[\textup{(F1)}] $\nu$ is a $\sigma$-finite measure on $\Om$, invariant under $\bG$ and under permutations
of $\colB,\colC,\colD$ (Proposition~\ref{prop:measure}).
\item[\textup{(F2)}] $\nu(R_T)=\ell(T)$; in a frame this is $1$ for non-collinear $T$ and $0$ for collinear
$T$ (Proposition~\ref{prop:height}, Corollary~\ref{cor:rules}).
\item[\textup{(F3)}] the line rule and (F4) the quartet rule (Corollary~\ref{cor:rules}).
\item[\textup{(F5)}] the counting bounds of Lemma~\ref{lem:count}.
\item[\textup{(F6)}] the bounds of Lemma~\ref{lem:lone} for a point alone in its color.
\item[\textup{(F7)}] the forbidden pattern (Proposition~\ref{prop:k4}), and $\nu(\Odd)=4$ with the structure
of Lemma~\ref{lem:odd}.
\end{enumerate}

The rest of the paper derives a contradiction from these seven properties. We state this as a
separate result, because it is the interface between the geometry of this section and the
analysis of the following ones.

\begin{theorem}[No coloring measure]\label{thm:nomeasure}
Let $p>2^{816}$ be a prime and $k=\bQ(\zeta_{3p})$. There is no $\sigma$-finite Borel measure $\nu$
on $\Om$ with the properties \textup{(F1)--(F7)}.
\end{theorem}

Theorem~\ref{thm:nomeasure} involves no algebraic geometry. Its proof occupies
Sections~\ref{sec:local}--\ref{sec:assembly} and Appendices~\ref{sec:finite} and~\ref{sec:adeles}, in which
$\nu$ is used only through (F1)--(F7); the conclusion is drawn in \S\ref{ss:mainproof}.
Theorem~\ref{thm:main} follows at once: if $c_m$ were in the F-cone for infinitely many $m$,
Proposition~\ref{prop:measure} would provide such a measure. A reader who is willing to accept
Theorem~\ref{thm:nomeasure} may stop here.

\begin{remark}\label{rem:F1F2}
Properties (F3)--(F7) are consequences of (F1) and (F2), so Theorem~\ref{thm:nomeasure} holds for
measures satisfying (F1) and (F2) only. Indeed, let $\nu$ satisfy (F1) and (F2), let $L$ be a list
with $\abs L\ge3$, and let $w_L$ be the push-forward of $\nu|_{\Om_L}$ under $\chi\mapsto\chi|_L$. It is a
finite measure, because $\Om_L$ is the union of the events $R_S$ over the three-element subsets
$S\subseteq L$. For $S\subseteq L$ with $\abs S\ge3$ let $H_S$ be the pull-back of $\psi_\infty$ from
$\oM_{0,S\cup\{\infty\}}$ to $\oM_{0,L\cup\{\infty\}}$, as in Remark~\ref{rem:HS}. Then
$H_S\cdot F_\chi=[\chi\in R_S]$ and, by the proof of Proposition~\ref{prop:height},
$H_S\cdot[c_L]=\ell(S)$. Hence
\[
   H_S\cdot\sum_\chi w_L(\chi)\,[F_\chi]=\nu(R_S)=\ell(S)=H_S\cdot[c_L].
\]
As in Remark~\ref{rem:linear}, every boundary class is a combination of the classes $H_S$, and the
boundary classes generate the Picard group. So $\sum_\chi w_L(\chi)[F_\chi]=[c_L]$: the weights $w_L$
form an F-decomposition of $L$. This is Proposition~\ref{prop:measure}(1), from which, together with
(F2), the properties (F3)--(F7) were derived.
\end{remark}

\begin{remark}[Formal verification]\label{rem:lean}
Theorem~\ref{thm:nomeasure}, in the form of Remark~\ref{rem:F1F2}, is the statement that has been
verified in Lean: the formal proof shows that for $k=\bQ(\zeta_{3p})$ with $p>2^{816}$ no
$\sigma$-finite measure on $\Om$ satisfies (F1) and (F2). It follows the strategy of
Sections~\ref{sec:local}--\ref{sec:assembly}, but not always the letter. A direct arithmetic argument
replaces the appeal to \cite{lagarias2014ergodicity} in Appendix~\ref{sec:adeles}, the recurrence
statement used in Appendix~\ref{sec:finite} is derived from the density Hales--Jewett theorem instead
of \cite{furstenberg1978ergodic}, and some of the intermediate statements are proved in a
different form.
\end{remark}

\section{The localization theorem and the contradiction}\label{sec:local}

In this section we state the one result about $\nu$ whose proof is long
(Theorem~\ref{thm:local}) and deduce Theorem~\ref{thm:main} from it. The deduction is a counting
argument at the non-archimedean places and uses only (F7) and the conclusions of
Theorem~\ref{thm:local}. All constants are explicit.

\subsection{Places and the choice of the field}\label{ss:field}
For a finite place $v$ of $k$ let $k_v$ be the completion, $\cO_v$ its ring of integers and
$q_v$ the size of the residue field. Haar measure on $\cO_v$ and on $\cO_v^2$ is normalized to
total mass one and written $\vol$; ``uniform'' means distributed according to it. Subsets of the
group of units $\cO_v^\times$ are always measured with this additive Haar measure, so that
$\vol(\cO_v^\times)=1-1/q_v$; a \emph{uniform unit} is a random element whose law is the
normalized restriction of $\vol$ to $\cO_v^\times$. The \emph{local
plane} is $k_v^2=W_1\otimes_k k_v$, with coordinates (slope, intercept), and $\Lambda_v=\cO_v^2$. Put
\[
     q_*=\min_{v\text{ finite}}q_v .
\]
Readers familiar with $p$-adic integration will recognize this section as an exercise in it. A
\emph{uniform} point of $\cO_v$ is a point distributed according to normalized Haar measure;
equivalently, its residue class modulo every power of the maximal ideal is equidistributed.
Independent uniform points have the product distribution. For such a sample in $\cO_v^n$,
probabilities are volumes and expectations are integrals with respect to $\vol$.
Conditioning on an event of positive volume amounts to restricting this measure to the
event and dividing by its volume.

\begin{lemma}\label{lem:field}
The field $k=\bQ(\zeta_{3p})$, $p>3$ prime, contains a primitive cube root of unity, has no real
place, and has $q_*\ge p$.
\end{lemma}
\begin{proof}
At a place above $p$ the residue field has characteristic $p$. At any other finite place the
residue characteristic $\ell\ne p$ does not divide $p$, so $X^p-1$ is separable modulo $\ell$ and
$\zeta_p$ reduces to an element of exact order $p$; hence $p$ divides $q_v-1$.
\end{proof}

\subsection{Statement of the localization theorem}
\begin{theorem}[Localization]\label{thm:local}
Assume that $k$ contains a primitive cube root of unity and has no real place. For every finite
place $v$ there are a measurable set $X_v\subseteq\Om$ and a jointly measurable map
\[
     X_v\times k_v^2\to\{\colA,\colB,\colC,\colD\},\qquad(\chi,x)\mapsto\hat\chi(x),
\]
with the following properties. Write $\nu_v=\nu|_{X_v}$, and $\hat R_T,\hat Q_T,\hatOdd$ for the
events defined by $\hat\chi$ on finite subsets of $k_v^2$.
\begin{enumerate}
\item[\textup{(L0)}] The sets $X_v$ are pairwise disjoint, and for every $x\in W_1$ we have
$\hat\chi(x)=\chi(x)$ for $\nu_v$-almost every $\chi$.
\item[\textup{(L1)}] \emph{Rules.} For fixed collinear $x_1,x_2,x_3\in k_v^2$, $\nu_v$-almost surely
$\hat\chi$ does not take all three active colors on them. For fixed $x\in k_v^2$, linearly
independent $U,V\in k_v^2$ and distinct $\lambda,\mu,\eta\in k_v\setminus\{0,1\}$, $\nu_v$-almost surely
neither the pattern \eqref{eq:k4} nor any permutation of its active colors occurs for $\hat\chi$.
\item[\textup{(L2)}] \emph{Counting.} Let $\mathcal P$ be a finite set of finite places and let
$T_v\subset k_v^2$ be a finite set for each $v\in\mathcal P$. For every $N\ge0$, if each $T_v$
has at most $N$ points then $\sum_{v\in\mathcal P}\nu_v(\hat Q_{T_v})\le N^2$.
For every $N\ge1$, if each $T_v$ consists of $N$ distinct points on a line and one further
point off that line, the sum is at most $N-1$. If each $T_v$ has three points, the sum is at most $1$.
\item[\textup{(L3)}] \emph{Mass.} Assume $q_*\ge24$. With $\bE_v$ the expectation over the random
placement of \S\ref{ss:placement},
\begin{equation}\label{eq:target}
      4\ \le\ \sum_{v\text{ finite}}\bE_v\,\nu_v(\hatOdd)\;+\;2^{17}\,q_*^{-1/2}.
\end{equation}
\end{enumerate}
\end{theorem}
The sets $T_v$ in (L2) may be different at different places; this is essential. The rules (L1)
hold almost surely for each fixed choice of the points and parameters, not for all choices
simultaneously. By Fubini's theorem (L1) and (L2) also hold when the points and parameters are
chosen at random, independently of $\chi$; this is how they will be used, and it is the reason for
requiring joint measurability.
Explicitly, suppose the pairs $(\chi,\wH)$ satisfying $A(\chi,\wH)$ form a measurable
subset of the product of $X_v$ and the placement space. For example, $A$ may say that
the odd event occurs for $\hat\chi$ on $\wH$. Tonelli's theorem gives
\[
   \bE_v\bigl[\nu_v\{\chi:A(\chi,\wH)\}\bigr]=\int_{X_v}\prb\bigl\{\wH:A(\chi,\wH)\bigr\}\,d\nu_v(\chi).
\]
On the left the placement is fixed and one measures colorings; on the right the coloring is fixed
and one computes the probability of a set of placements. The estimates of this section are
obtained by passing from one side to the other; see also (S1) and (S2) in \S\ref{ss:five}. The proof
of Theorem~\ref{thm:local} occupies
Sections~\ref{sec:tools}--\ref{sec:assembly}.

\subsection{Random placements}\label{ss:placement}
A \emph{local placement} at $v$ is an image $\wH$ of $\cH$ under an element of $\GL_3(k_v)$
such that all nine points lie in $k_v^2$ and have distinct slopes.

Fix a finite place $v$ with $q_v\ge24$ and write $\cO,\Lambda,q$ for $\cO_v,\Lambda_v,q_v$. We need nine
columns
$m_1,\dots,m_9\in\cO^3$ representing a projective image of $\cH$ such that
\begin{equation}\label{eq:unimodular}
  \text{every non-collinear triple $m_i,m_j,m_l$ is a basis of $\cO^3$.}
\end{equation}
One choice works at every finite place. Apply to \eqref{eq:hesse} the matrix
$(r,s,w)\mapsto(r,s,(r+s+w)/(1-\zeta))$ of determinant $1/(1-\zeta)$. Since
$(1-\zeta^j)/(1-\zeta)=b_j$ with $(b_0,b_1,b_2)=(0,1,1+\zeta)$, the new columns are
\[
   m_i:\qquad(0,1,b_j),\qquad(-\zeta^j,0,b_j),\qquad(1,-\zeta^j,b_j)\qquad(j=0,1,2).
\]
Their entries lie in $\bZ[\zeta]$, and the determinant of every non-collinear triple is a unit of
$\bZ[\zeta]$. Indeed, for the columns \eqref{eq:hesse} the determinant of three columns from
different groups is $1-\zeta^{a}$ with $a\not\equiv0$, and for two columns with exponents $a\ne b$ of
one group and one column of another group it is $\pm\zeta^{c}(\zeta^a-\zeta^b)$; each of these is a unit
times $1-\zeta$, and the change of the last coordinate divides all determinants by $1-\zeta$. So
\eqref{eq:unimodular} holds at every finite place, including the places above $3$.

\begin{definition}
Let $g$ be a $3\times3$ matrix whose nine entries are independent and uniform in $\cO$,
conditioned on the event $\mathcal K$ that $\det g$ is a unit and that the last coordinates of all nine
columns $gm_i$ are units. Dividing the columns $gm_i$ by their last coordinates gives nine points
$x_1,\dots,x_9\in\Lambda$. We call $\wH=(x_1,\dots,x_9)$ the \emph{random placement} at $v$
and write $\bE_v$ for expectation with respect to it. Thus a measurable set $B$ of
matrices has conditional probability $\vol(B\cap\mathcal K)/\vol(\mathcal K)$ in $\cO^9$.
\end{definition}
Before conditioning, the reduction of $g$ modulo the maximal ideal is invertible with probability
$\prod_{j=1}^3(1-q^{-j})\ge1-3/q$. Each $m_i$ has a unit coordinate, so the last coordinate of
$gm_i$ is uniform in $\cO$ and fails to be a unit with probability $1/q$. Hence
\[
      \prb(\mathcal K)\ \ge\ 1-\frac{12}q\ \ge\ \frac12 .
\]
Almost surely the nine slopes are distinct, because the zero set
of a nonzero polynomial has Haar measure zero. For every non-collinear triple of indices
$i,j,l$ the matrix with columns $gm_i,gm_j,gm_l$ has unit determinant; consequently
$\det(x_j-x_i,x_l-x_i)$ is a unit and, in particular, the difference of any two points of a
placement is a primitive vector (a vector with a unit coordinate).

\begin{lemma}[Independent model]\label{lem:model}
Let $(i_1,i_2,i_3)$ be a non-collinear triple of indices. Let $x,y,z$ be independent
uniform points of $\Lambda$ and $r_1,r_2,r_3$ independent uniform units, and write $\bE'$, $\prb'$ for the
corresponding expectation and probability. For $i\notin\{i_1,i_2,i_3\}$ write
$m_i=a_1m_{i_1}+a_2m_{i_2}+a_3m_{i_3}$ and put
\begin{equation}\label{eq:bary}
     x_i'=\frac{a_1r_1x+a_2r_2y+a_3r_3z}{a_1r_1+a_2r_2+a_3r_3}.
\end{equation}
Then for every measurable $\Phi\ge0$ on $\Lambda^9$,
\[
  \bE_v\,\Phi(x_1,\dots,x_9)\ \le\ 2\,\bE'\bigl[\Phi(x',\dots)\,;\ G\bigr],
\]
where on the right $x_{i_1},x_{i_2},x_{i_3}$ are replaced by $x,y,z$ and the other $x_i$ by $x_i'$, and
$G$ is the event that $\det(y-x,z-x)\in\cO^\times$ and all six denominators in \eqref{eq:bary} are
units. Moreover:
\begin{enumerate}
\item each $a_j$ is zero or a unit, and $a_3=0$ exactly when $i$ lies on the line $i_1i_2$;
\item if $a_3=0$ then $x_i'=x+\beta(y-x)$ with $\beta=a_2r_2/(a_1r_1+a_2r_2)$. For fixed $r_1$ and every
measurable $S\subseteq\cO$,
\[
    \prb'\bigl(a_1r_1+a_2r_2\in\cO^\times\text{ and }\beta\in S\bigr)\ \le\ 2\vol(S);
\]
the same holds for the points of the lines $i_1i_3$ and $i_2i_3$, with the corresponding indices;
\item the slopes $s_x,s_y,s_z$ of $x,y,z$ are independent and uniform in $\cO$; the probability
that some difference of two of them is not a unit is at most $3/q$; and given $s_y,s_z$ with
$s_z-s_y$ a unit, every residue class of
\begin{equation}\label{eq:cpole}
        c_{\pole}=1-\frac{s_x-s_y}{s_z-s_y}
\end{equation}
has probability $1/q$.
\end{enumerate}
\end{lemma}
The expectation on the right of the inequality is restricted to $G$ and not renormalized. The
same convention applies whenever a condition is retained inside an expectation or an integral
below.
\begin{proof}
By \eqref{eq:unimodular} the matrix with columns $gm_{i_1},gm_{i_2},gm_{i_3}$ is $g$ times a matrix of
$\GL_3(\cO)$, so before conditioning its entries are again independent and uniform. Write its
columns as $(r_1x,r_1)$, $(r_2y,r_2)$, $(r_3z,r_3)$. On the set where the $r_j$ are units the change of
variables (column) $\mapsto$ (point, last coordinate) preserves Haar measure, and the determinant of
the matrix is $\pm r_1r_2r_3\det(y-x,z-x)$. The image of $gm_i$ is given by \eqref{eq:bary}, its last
coordinate being the denominator. So $\mathcal K$ corresponds to the event $G$ together with
$r_1,r_2,r_3\in\cO^\times$, and
\[
   \bE_v\,\Phi=\frac{(1-1/q)^3}{\prb(\mathcal K)}\,\bE'[\Phi\,;G]\ \le\ 2\,\bE'[\Phi\,;G].
\]
(1) Replacing $m_{i_j}$ by $m_i$ in the basis multiplies the determinant by $a_j$, and the new triple
is either collinear or a basis. (2) Here $a_1,a_2$ are units. Put $e=a_2/(a_1r_1)$, a unit; then
$\beta=1-1/(1+er_2)$. The law of $r_2$ is at most $(1-1/q)^{-1}\le2$ times $\vol$. The map
$r_2\mapsto1+er_2$ preserves $\vol$, inversion preserves the restriction of $\vol$ to the units, and
so does $s\mapsto1-s$ on $\cO$. (3) The slope is the first coordinate. For
fixed $s_y,s_z$ the map $s_x\mapsto c_{\pole}$ is affine with unit linear coefficient.
\end{proof}

\subsection{Densities}
For $\chi\in X_v$ let $a,b,c,d$ be the Haar measures of the sets where $\hat\chi$ equals
$\colA,\colB,\colC,\colD$ on $\Lambda_v$. They are measurable functions of $\chi$. An \emph{integral line} is a set
$L=x+\cO_vu$ with $x\in\Lambda_v$ and $u$ primitive, and $a_L,b_L,c_L,d_L$ are the proportions of the
colors on $L$ with respect to Haar measure in the parameter; they do not depend on the choice of
$x$ and $u$. For $x,y\in\Lambda_v$ with $y-x$ primitive let $L_{xy}=x+\cO_v(y-x)$.

\begin{lemma}[Density estimates]\label{lem:dens}
For every finite set $\mathcal P$ of finite places, all $0<\delta,\theta\le\frac12$, and all choices
of integral lines $L=L_v$:
\begin{enumerate}
\item[\textup{(D1)}] $\displaystyle\sum_{v\in\mathcal P}\int bcd\,d\nu_v\le\frac16$;
\item[\textup{(D2)}] $\displaystyle\sum_{v\in\mathcal P}\int_{\{\max(b,c,d)\le\delta\}}bcd\,d\nu_v\le144\,\delta$;
\item[\textup{(D3)}] $\displaystyle\sum_{v\in\mathcal P}\int_{\{\max(b_L,c_L)\le\theta\}}b_Lc_L\,d\,d\nu_v\le16\,\theta$;
\item[\textup{(D4)}] if $x,y$ are independent uniform points of $\Lambda_v$, then
\[
 \sum_{v\in\mathcal P}\int\prb\bigl(\hat\chi(x)=\colB,\ \hat\chi(y)=\colC,\ y-x\text{ primitive},\
     \max(b_{L_{xy}},c_{L_{xy}})\le\theta\bigr)\,d\;d\nu_v\le32\,\theta .
\]
\end{enumerate}
The same holds after any permutation of the active colors.
\end{lemma}
\begin{proof}
We use the following elementary fact: if a color has proportion $\pi$ and $N\pi\le1$, then among
$N$ independent trials it occurs with probability
$1-(1-\pi)^N\ge N\pi/(1+N\pi)\ge N\pi/2$, because $(1-\pi)^N(1+N\pi)\le(1-\pi)^N(1+\pi)^N\le1$.

(D1) Three independent uniform points have colors $\colB,\colC,\colD$ in some order with probability
$6bcd$; apply (L2) for three points and Fubini.

(D2) Let $N=\lfloor1/\delta\rfloor$ and take three independent lists of $N$ independent uniform points.
If $\max(b,c,d)\le\delta\le1/N$, then with probability at least $N^3bcd/8$ the color $\colB$ occurs in
the first list, $\colC$ in the second and $\colD$ in the third; then $\hat Q_T$ holds for the list $T$ of all
$3N$ points. By (L2) and the sampling argument (S1) of \S\ref{ss:five}, the integral in (D2) is at most $8\cdot9N^2/N^3=72/N\le144\,\delta$.

(D3) Let $N=\lfloor1/\theta\rfloor$ and take two lists of $N$ independent uniform points of $L$ and one
uniform point $z$ of $\Lambda_v$. If $\max(b_L,c_L)\le\theta\le1/N$, then with probability at least
$N^2b_Lc_L\,d/4$ the color $\colB$ occurs in the first list, $\colC$ in the second, and $z$ has color $\colD$.
By the second bound of (L2), applied to $2N$ points on a line and one further point, the integral
is at most $4(2N-1)/N^2\le8/N\le16\,\theta$.

(D4) Consider the part where the first coordinate of $y-x$ is a unit; the other part is treated by
exchanging the coordinates, which accounts for the factor two. Write $x=(x_1,x_2)$, $y=(y_1,y_2)$.
The line through $x,y$ is
$L_{w,s}=\{(r,w+sr):r\in\cO_v\}$ with $s=(y_2-x_2)/(y_1-x_1)$, $w=x_2-sx_1$. For fixed $x_1,y_1$ the map
$(x_2,y_2)\mapsto(w,s)$ is a bijection of $\cO_v^2$ preserving Haar measure (its inverse is linear
with determinant $y_1-x_1$). After this change of variables drop the condition that $y_1-x_1$ is a
unit and integrate over $x_1,y_1$ first: this gives at most $b_Lc_L$ for $L=L_{w,s}$, and the
condition on $\max(b_L,c_L)$ depends only on $(w,s)$. Now apply (D3)
for each $(w_v,s_v)_v$ and average.
\end{proof}

\subsection{Two mixed lines through a point are rare}
\begin{lemma}[Mixing]\label{lem:mixing}
Let $S,T\subseteq\cO_v$ be measurable with $\vol S=\alpha$, $\vol T=\beta$. Let $b$ and $r$ be
independent and uniform in $\cO_v$, and put $Z(b,r)=\vol\{x\in S:\ b+rx\in T\}$. Then
\[
    \bE Z=\alpha\beta,\qquad\bE\abs{Z-\alpha\beta}^2\le\frac1{q_v},\qquad\text{and}\quad
    \prb\bigl(Z<\tfrac12h^2\bigr)\le\frac4{q_vh^4}\quad\text{if }\alpha,\beta\ge h>0 .
\]
\end{lemma}
\begin{proof}
For fixed $x$ and $r$ the point $b+rx$ is uniform, so $\bE Z=\alpha\beta$. Also
$\bE Z^2=\int_{S\times S}\prb(b+rx\in T,\ b+ry\in T)\,dx\,dy$. If $x-y$ is a unit, the map
$(b,r)\mapsto(b+rx,b+ry)$ is an automorphism of $\cO_v^2$, so the two points are independent and
uniform and the probability is $\beta^2$. The pairs $(x,y)$ with non-unit difference have measure
$1/q_v$ in $\cO_v^2$ and at most $1/q_v$ in $S\times S$. Hence $\bE Z^2\le\alpha^2\beta^2+1/q_v$.
The last assertion is Chebyshev's inequality, since
$Z<\frac12h^2$ implies $\abs{Z-\alpha\beta}\ge\frac12h^2$.
\end{proof}
Note that the slope $r$ ranges over all of $\cO_v$, not only over the units.

\begin{proposition}[Two mixed lines]\label{prop:mixed}
Let $0<h<1$ and let $v$ be a finite place with $q_v\ge2^{16}h^{-10}$. Let $x\in\Lambda_v$ and let $u,v'$
be a basis of $\Lambda_v$ over $\cO_v$. For
$i\in\cO_v$ put $v_i=v'+iu$ and $L_i=x+\cO_vv_i$, and let $L=x+\cO_vu$. Then for $\nu_v$-almost every
$\chi$ with
\[
     \hat\chi(x)=\colB,\qquad c_L\ge h,\qquad a_L\ge h
\]
we have $\vol\{i\in\cO_v:\ d_{L_i}\ge h\text{ and }a_{L_i}\ge h\}<h$. Consequently this holds for
$\nu_v$-almost every $\chi$ and almost every $(x,u)$, for any measurable choice of $v'$.
\end{proposition}
In words: if a point of color $\colB$ has a line through it on which both $\colC$ and $\colA$ have
proportion at least $h$, then only a proportion $<h$ of the other lines through it can have both
$\colD$ and $\colA$ of proportion at least $h$.
\begin{proof}
Write $\cO=\cO_v$, $q=q_v$, $\epsilon=1/q$, and let $J$ be the set of $i$ in question. Consider
parameters $(i,l,s,p,r,\eta)\in\cO^6$ with the product Haar measure. On the measurable set of
parameters for which the formulas below define admissible data $U,V,\lambda,\mu,\eta$, each
fixed parameter gives a $\nu_v$-null set of colorings for which the pattern \eqref{eq:k4} occurs,
by (L1). By joint measurability and Tonelli's theorem, for $\nu_v$-almost every $\chi$ the set of
parameters for which the pattern occurs has measure zero. Fix such a $\chi$ with
$\hat\chi(x)=\colB$, $c_L,a_L\ge h$, and suppose $\vol J\ge h$. We will find a set of parameters of
positive measure for which the pattern occurs. Let
\begin{gather*}
  C_0=\{p\in\cO^\times:\hat\chi(x+u/p)=\colC\},\qquad A_0=\{r\in\cO^\times:\hat\chi(x+u/r)=\colA\},\\
  D_i=\{s\in\cO^\times:\hat\chi(x+v_i/s)=\colD\}.
\end{gather*}
Inversion preserves Haar measure on $\cO^\times$, so $\vol C_0,\vol A_0\ge h-\epsilon$, and
$\vol D_i\ge h-\epsilon$ for $i\in J$. As $\epsilon\le h/2$, these volumes are at least $h/2$.

\emph{The parameters.} Let $(i,l,s,p,r)\in\cO^5$ and put $j=i+l$, $m=s-lp$, $n=s-lr$. Consider the
conditions
\begin{equation}\label{eq:six}
  i,j\in J,\quad l\in\cO^\times,\quad s\in D_j,\quad p\in C_0,\quad r\in A_0,\quad m\in D_i,\quad n\in D_i .
\end{equation}
When they hold, all of $l,s,p,r,m,n$ are units and we define
\[
 \lambda=\frac{lr}s,\qquad\mu=\frac{lp}s,\qquad\sigma=\frac s{lpr},\qquad\tau=\frac s{mn},\qquad
 U=\sigma u,\qquad V=\tau v_i .
\]
Then $1-\lambda=n/s$, $1-\mu=m/s$, and one checks that
\begin{gather*}
 \lambda U=\frac up,\quad\mu U=\frac ur,\quad(1-\lambda)V=\frac{v_i}m,\quad(1-\mu)V=\frac{v_i}n,\\
 \lambda\mu U+(1-\lambda)(1-\mu)V=\frac{v_i+lu}s=\frac{v_j}s .
\end{gather*}
So by \eqref{eq:six} the points $x$, $x+\lambda U$, $x+\mu U$, $x+(1-\lambda)V$, $x+(1-\mu)V$,
$x+\lambda\mu U+(1-\lambda)(1-\mu)V$ have colors $\colB,\colC,\colA,\colD,\colD,\colD$: six of the eight entries of
\eqref{eq:k4}. Here $U,V$ are linearly independent, $\lambda,\mu,1-\lambda,1-\mu$ are units, and
$\lambda\ne\mu$ because $C_0\cap A_0=\emptyset$.
With $\eta=w/\sigma$ the remaining two entries read
\begin{equation}\label{eq:lasttwo}
    \hat\chi(x+wu)=\colC,\qquad\hat\chi\bigl(x+(\tau-(\tau/\sigma)w)v_i\bigr)=\colA .
\end{equation}
\begin{figureintro}
Figure~\ref{fig:mixing-star} shows the two affine maps to which we apply
the mixing lemma. In reciprocal coordinates, projection from $Q=x+v_j/s$
maps $p$ to $m=s-lp$ and $r$ to $n=s-lr$. Indeed,
\[
 Q-x=\frac{lp}{s}\,\frac{u}{p}+\frac{m}{s}\,\frac{v_i}{m},
 \qquad \frac{lp}{s}+\frac{m}{s}=1,
\]
and likewise for $r,n$. In the original coordinates along $u,v_i$, the
last pair in \eqref{eq:lasttwo} is given by $w\mapsto\tau-(\tau/\sigma)w$.
\end{figureintro}
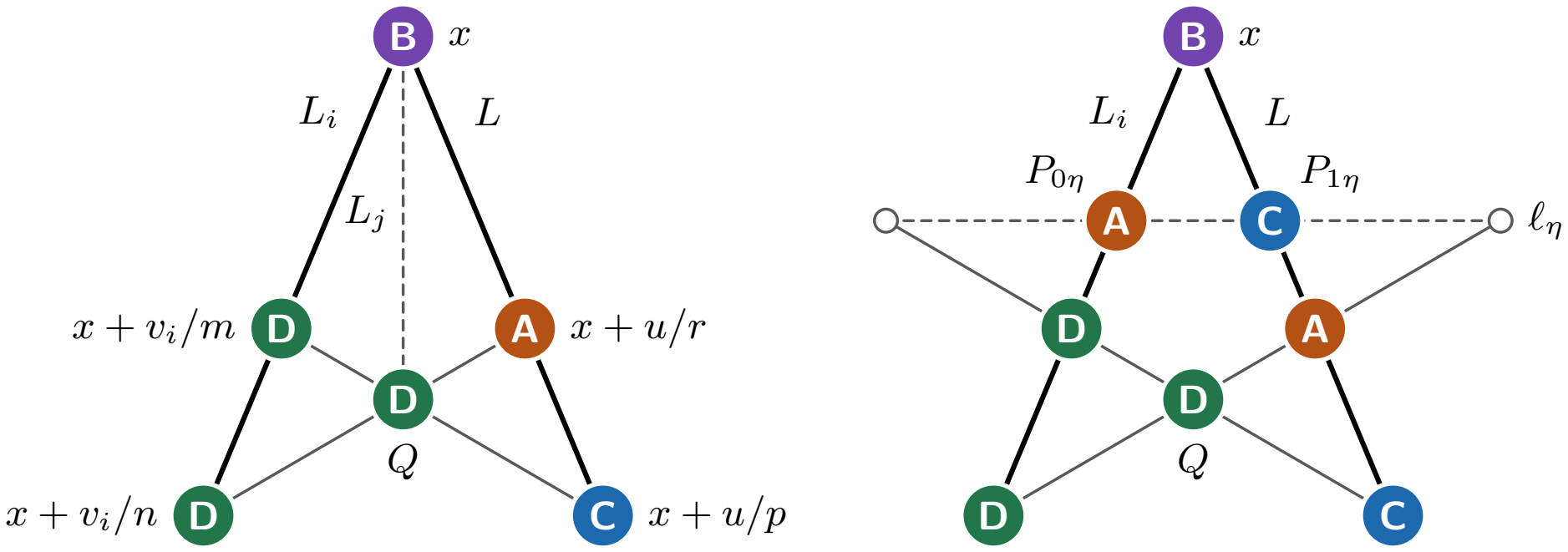
\begin{figure}[H]
\centering
\begin{tikzpicture}[x=1pt,y=1pt,sketch label]
  \foreach \offset in {0,178}{
    \begin{scope}[xshift=\offset pt]
      \coordinate (X) at (0,108);
      \coordinate (N) at (-45,0);
      \coordinate (R) at ({-45*25/41},{108*16/41});
      \coordinate (M) at (45,0);
      \coordinate (S) at ({45*25/41},{108*16/41});
      \coordinate (Q) at (0,{108*8/33});
      \draw[mixed line] (N) -- (X) -- (M);
      \ifnum\offset=0
        \draw[triple] (R) -- (M) (S) -- (N);
        \draw[broken line] (X) -- (Q);
        \node[left=2pt] at (0,68) {$L_j$};
        \node[left=9pt] at (R) {$x+v_i/m$};
        \node[left=9pt] at (N) {$x+v_i/n$};
        \node[right=9pt] at (S) {$x+u/r$};
        \node[right=9pt] at (M) {$x+u/p$};
        \node at (0,-22) {(a) Projection from $Q$};
      \else
        \coordinate (E) at ({-45*20/13},{108*8/13});
        \coordinate (F) at ({45*20/13},{108*8/13});
        \draw[triple] (E) -- (M) (F) -- (N);
        \draw[broken line] (E) -- (F);
        \foreach \p in {E,F} \draw[triple,fill=white] (\p) circle[radius=2.6pt];
        \node[colored point=A] at ({-45*5/13},{108*8/13}) {A};
        \node[colored point=C] at ({45*5/13},{108*8/13}) {C};
        \node at (-31,77) {$P_{0\eta}$};
        \node at ( 31,77) {$P_{1\eta}$};
        \node[right=5pt] at (F) {$\ell_\eta$};
        \node at (0,-22) {(b) The last two points};
      \fi
      \node at (-19,91) {$L_i$};
      \node at (19,91) {$L$};
      \node[right=9pt] at (X) {$x$};
      \node[below=9pt] at (Q) {$Q$};
      \foreach \p/\c in {X/B,R/D,N/D,S/A,M/C,Q/D}
        \node[colored point=\c] at (\p) {\c};
    \end{scope}
  }
\end{tikzpicture}
\setlength{\abovecaptionskip}{6pt}
\caption[Constructing the five-line star by affine maps]{Building the star of Figure~\ref{fig:star}. In (a) the two
transversals through $Q$ pair $p$ with $m$ and $r$ with $n$.
In (b) the dashed line joins the two new points from \eqref{eq:lasttwo}.}
\label{fig:mixing-star}
\end{figure}

\emph{Many parameters satisfy \eqref{eq:six}.} Fix $i\in J$. The set of pairs $(l,s)$ with $l$ a unit,
$i+l\in J$ and $s\in D_{i+l}$ has measure at least $(h-\epsilon)^2\ge h^2/4$. Apply
Lemma~\ref{lem:mixing} with intercept $s$ and slope $-l$ to the pairs of sets $(C_0,D_i)$ and
$(A_0,D_i)$, all of volume at least $h/2$: outside a set of pairs $(l,s)$ of measure at most
$2\cdot4\epsilon/(h/2)^4=128\,\epsilon/h^4\le h^2/8$, both
\[
   \vol\{p\in C_0:\ s-lp\in D_i\}\ge h^2/8\qquad\text{and}\qquad\vol\{r\in A_0:\ s-lr\in D_i\}\ge h^2/8 .
\]
Hence, for every $i\in J$, the set $\Sigma_i$ of $(l,s,p,r)$ satisfying \eqref{eq:six} has measure at
least
\[
    \bigl(h^2/4-h^2/8\bigr)\cdot(h^2/8)^2=(h^2/8)^3 .
\]

\emph{Few of them have no admissible $w$.} Let
$C_0'=\{w\in\cO:\hat\chi(x+wu)=\colC\}$ and $A_i'=\{y\in\cO:\hat\chi(x+yv_i)=\colA\}$; both have measure at least
$h$ when $i\in J$. In the notation of Lemma~\ref{lem:mixing}, with $(S,T)=(C_0',A_i')$, the set of $w$
satisfying \eqref{eq:lasttwo} has measure $Z(\tau,-\tau/\sigma)$. We claim that for fixed $i$ the map
\[
     (l,s,p,r)\longmapsto(\tau,\,-\tau/\sigma,\,\lambda,\,\mu)
\]
is injective and preserves Haar measure on the set where $l,s,p,r,m,n$ are units. Indeed, for fixed
$(l,s)$ the map $(p,r)\mapsto(\mu,\lambda)$ is a scaling by the unit $l/s$. With
$e=(1-\lambda)(1-\mu)$ we have $\tau=1/(se)$ and $-\tau/\sigma=-\lambda\mu/(le)$, so for fixed
$(\lambda,\mu)$ the pair $(\tau,-\tau/\sigma)$ is obtained from $(s,l)$ by an inversion and a scaling
by a unit in each coordinate. By Lemma~\ref{lem:mixing} the set of $(b,r)\in\cO^2$ with $Z(b,r)<h^2/2$
has measure at most $4\epsilon/h^4$. Therefore
\[
    \vol\{(l,s,p,r)\in\Sigma_i:\ Z(\tau,-\tau/\sigma)=0\}\ \le\ 4\epsilon/h^4\ <\ (h^2/8)^3\ \le\ \vol\Sigma_i ,
\]
the strict inequality because $\epsilon\le2^{-16}h^{10}$. So for every $i\in J$ there is a subset of
$\Sigma_i$ of positive measure on which \eqref{eq:lasttwo} holds for a set of $w$ of positive measure.
The map $w\mapsto\eta=w/\sigma$ preserves Haar measure, and the four values
$\eta\in\{0,1,\lambda,\mu\}$ may be removed. As $\vol J\ge h$, we obtain a set of
parameters $(i,l,s,p,r,\eta)$ of positive measure realizing the
whole pattern \eqref{eq:k4}. This contradicts the choice of $\chi$.

The last assertion of the proposition follows by Fubini's theorem, because the exceptional set of
$(\chi,x,u)$ is measurable.
\end{proof}

\subsection{The odd event has small expected mass}
\begin{proposition}\label{prop:small}
Let $0<\delta\le\frac1{12}$ and suppose that $q_*\ge\max(24,\,2^{16}\delta^{-40})$. Then
\[
      \sum_{v\text{ finite}}\bE_v\,\nu_v(\hatOdd)\ \le\ 3024\cdot290\,\delta .
\]
\end{proposition}
\begin{proof}
Put $\eta=\delta^2$, $\theta=\delta^3$, $h=\delta^4$; thus $q_v\ge2^{16}h^{-10}$ at every finite place.
It is enough to bound the sum over an arbitrary finite set $\mathcal P$ of places. By (L1) and Fubini
the line rule holds almost surely on the twelve lines of the random placement, so conclusions (1)
and (2) of Lemma~\ref{lem:odd} hold for $\hat\chi$ on $\hatOdd$.

A \emph{choice} is an ordered triple $(x,y,z)$ of distinct points of the placement (that is, of
indices) together with a naming of the three active colors as $\colB,\colC,\colD$; there are
$9\cdot8\cdot7\cdot6=3024$ choices. For a choice let $y^*$ and $z^*$ be the third points of the
configuration on the lines $xy$ and $xz$, let $b,c,d$ be the densities of the colors named
$\colB,\colC,\colD$, and let $L=L_{xy}$. We define six events $E_1,\dots,E_6$ for each choice; in all of them
except $E_2$ the points $x,y,z$ have the colors $\colB,\colC,\colD$, in this order, and
\begin{align*}
 E_1&:\ \max(b,c,d)\le\delta; &
 E_2&:\ \hat\chi(x)=\hat\chi(y)=\colB,\ \hat\chi(z)=\colC,\ b<\eta,\ d>\delta;\\
 E_3&:\ c\ge\eta,\ c_L<\theta; &
 E_4&:\ \max(b_L,c_L)\le\theta;\\
 E_5&:\ \hat\chi(y^*)=\colA,\ a_L<\theta; &
 E_6&:\ \hat\chi(z^*)=\colA,\ c_L\ge\theta,\ a_L\ge\theta,\ d\ge\eta .
\end{align*}
Each of these events is null unless $x,y,z$ are non-collinear in the configuration, by the line
rule for $E_1,E_3,\dots,E_6$ and by definition for $E_2$, where we add this requirement. The
\emph{cost} of an event $E$ is $\sum_{v\in\mathcal P}\bE_v\,\nu_v(E)$. By Lemma~\ref{lem:model} it is at
most $2\sum_{v\in\mathcal P}\int\prb'(E\cap G)\,d\nu_v$, where $\prb'$ refers to the independent model for
the triple $(x,y,z)$. We first show that $\hatOdd$ is contained, up to a null set, in the union
of the $6\cdot3024$ events, and then bound their costs.

\emph{Covering.} Let $\hat\chi$ lie in $\hatOdd$.

(i) If all three active densities are at most $\delta$, choose points of the three colors: $E_1$
holds.

(ii) Otherwise some density exceeds $\delta$. Suppose that a color of density less than $\eta$
occurs more than once, hence at least three times. Name it $\colB$, and name the other two colors
so that $d\ge c$; then $d>\delta$. Let $z$ be a point of color $\colC$. No four points of the
configuration are collinear, so two of the points of color $\colB$, say $x,y$, are not collinear
with $z$: $E_2$ holds.

(iii) Otherwise every active color of density less than $\eta$ occurs exactly once, and at most two
colors have density less than $\eta$.

\emph{Case I: at most one active color has density less than $\eta$.} If there is one, name it
$\colB$. If there is none, name $\colB$ a color that occurs exactly once (Lemma~\ref{lem:odd}(1)). In
both cases $\colB$ occurs exactly once, at a point $x$, and $c,d\ge\eta$. Lemma~\ref{lem:odd}(2) provides
points $y,y^*$ of colors $\colC,\colA$ collinear with $x$ and points $z,z^*$ of colors $\colD,\colA$ collinear
with $x$. If $c_L<\theta$ then $E_3$ holds.

\emph{Case II: two active colors have density less than $\eta$.} Both occur exactly once, and the
third color, which we name $\colD$, has $d>\delta\ge\eta$. On the line of the configuration through
the two points, the third point is not $\colD$ by the line rule, so it has color $\colA$. If on the
integral line $L$ through the two points both of their colors have proportion at most $\theta$,
then $E_4$ holds for either naming. Otherwise name $\colC$ the one of the two colors with the larger
proportion on $L$, let $y$ be its point and $x$ the point of the other color $\colB$; then
$c_L>\theta$, the third point $y^*$ of the line $xy$ has color $\colA$, and Lemma~\ref{lem:odd}(2) for
the color $\colB$ provides $z,z^*$ of colors $\colD,\colA$ collinear with $x$.

In both cases, unless $E_3$ or $E_4$ holds, we have found a choice with
\[
  \hat\chi(x,y,y^*,z,z^*)=(\colB,\colC,\colA,\colD,\colA),\qquad c_L\ge\theta,\qquad d\ge\eta .
\]
If $a_L<\theta$ then $E_5$ holds, and otherwise $E_6$ holds.

\emph{Costs.} We use that $\prb'$ makes $x,y,z$ independent and uniform, that $G$ forces $y-x$ to be
primitive, and (D1).

$E_1$: $\prb'(E_1)=bcd$ on $\{\max(b,c,d)\le\delta\}$, so by (D2) the cost is at most
$2\cdot144\,\delta=288\,\delta$.

$E_2$: $\prb'(E_2)\le b^2c\le(\eta/\delta)\,bcd$, so the cost is at most
$2(\eta/\delta)\cdot\frac16=\eta/(3\delta)$.

$E_3$: For fixed $x$ let $\varepsilon$ be a uniform unit independent of $y$. The point
$x+\varepsilon(y-x)$ has the same law as $y$ and defines the same line. Given $y$ with $y-x$ primitive,
the probability that $x+\varepsilon(y-x)$ has color $\colC$ is at most $c_L/(1-1/q_v)\le2c_L$. Hence
$\prb'(\hat\chi(y)=\colC,\ y-x\text{ primitive},\ c_L<\theta\mid x)\le2\theta$, so
$\prb'(E_3\cap G)\le2\theta\,bd\le(2\theta/\eta)\,bcd$ and the cost is at most $2\theta/(3\eta)$.

$E_4$: By (D4) the cost is at most $2\cdot32\,\theta=64\,\theta$.

$E_5$: By Lemma~\ref{lem:model}(2), for fixed $x,y,r_1$ the probability that the denominator of $y^*$
is a unit and $y^*$ has color $\colA$ is at most $2a_L<2\theta$, and $z$ is independent of
$(x,y,r_1,r_2)$. So $\prb'(E_5\cap G)\le2\theta\,bcd$ and the cost is at most $2\theta/3$.

$E_6$: Fix $x,y$ with $u=y-x$ primitive and complete $u$ to a basis $u,v'$ of $\Lambda_v$ by a
coordinate vector. On $G$ the determinant $\det(u,z-x)$ is a unit, so $z-x=\rho(v'+iu)$ with unique
$\rho\in\cO_v^\times$ and $i\in\cO_v$. In the coordinates of the basis this is the map
$(i,\rho)\mapsto(i\rho,\rho)$, whose Jacobian has absolute value $\abs\rho_v=1$; so
$dz=di\,d\rho$, where $di$ and $d\rho$ denote the Haar measure $\vol$ on $\cO_v$, restricted to the
units in the case of $\rho$. The line $xz$ is the line $L_i$ of Proposition~\ref{prop:mixed}, and
$z^*=x+\beta\rho\,(v'+iu)$ with $\beta$ as in Lemma~\ref{lem:model}(2) for the line $xz$. For fixed
$x,z,r_1$, integrating over $r_3$ the test for $\colA$ at $z^*$ together with its unit denominator
gives at most $2a_{L_i}$. The remaining integral over $\rho$ satisfies
\[
    \int_{\cO_v^\times}\bigl[\hat\chi(x+\rho(v'+iu))=\colD\bigr]\,d\rho\ \le\
    \int_{\cO_v}\bigl[\hat\chi(x+\rho(v'+iu))=\colD\bigr]\,d\rho=d_{L_i}.
\]
So the integral over $(z,r_1,r_3)$ of the tests at $z$ and $z^*$ is at most
$\int_{\cO_v}2\,d_{L_i}a_{L_i}\,di$. The conditions on $(x,y)$ in $E_6$ include
$\hat\chi(x)=\colB$, $c_L\ge\theta\ge h$ and $a_L\ge\theta\ge h$, so by Proposition~\ref{prop:mixed} the
product $d_{L_i}a_{L_i}$ is at most $h$ outside a set of $i$ of measure less than $h$, and at most $1$
there. Thus the integral is at most $4h$, and
$\prb'(E_6\cap G)\le4h\,bc\le(4h/\eta)\,bcd$. The cost is at most $4h/(3\eta)$.

\emph{Conclusion.} For each choice the six costs add up to at most
\[
  288\,\delta+\frac{\eta}{3\delta}+\frac{2\theta}{3\eta}+64\,\theta+\frac{2\theta}3+\frac{4h}{3\eta}
   =289\,\delta+\tfrac43\delta^2+\tfrac{194}3\delta^3\ \le\ 290\,\delta .
\]
Summing over the $3024$ choices gives the proposition.
\end{proof}

\subsection{Proof of Theorem~\ref{thm:main}, given Theorem~\ref{thm:local}}\label{ss:mainproof}
Let $p>2^{816}$ be a prime and $k=\bQ(\zeta_{3p})$. By Lemma~\ref{lem:field} the hypotheses of
Theorem~\ref{thm:local} hold and $q_*\ge p>2^{816}$. Suppose that $c_m$ lies in the F-cone for
infinitely many $m$, so that the measure $\nu$ of Proposition~\ref{prop:measure} exists. Apply
Proposition~\ref{prop:small} with $\delta=2^{-20}$, which is allowed because
$2^{16}\delta^{-40}=2^{816}$. Together with \eqref{eq:target} it gives
\[
     4\ \le\ 3024\cdot290\cdot2^{-20}+2^{17}\cdot2^{-408}\ <\ 1 ,
\]
since $3024\cdot290=876\,960<2^{20}$. Only the properties (F1)--(F7) of $\nu$ are used, here and in
the proof of Theorem~\ref{thm:local}; so this contradiction proves Theorem~\ref{thm:nomeasure}. In
particular $c_m$ lies in the F-cone for
only finitely many $m$. If $c_m$ lies outside the F-cone then so does $c_{m'}$ for every $m'>m$,
because forgetting marks maps the F-cone into the F-cone (Lemma~\ref{lem:forget}). Hence $c_m$ lies
outside the F-cone for all sufficiently large $m$. \qed

\smallskip
The estimates of this section use Haar measure on the lattices $\cO_v^2$ in the local planes $k_v^2$. The countable
plane $W_1$ carries no such measure. In Sections~\ref{sec:tools}--\ref{sec:assembly} we prove
Theorem~\ref{thm:local}, which justifies passage from $W_1$ to the local planes and bounds
the loss of mass.

\section{Hilbert space tools}\label{sec:tools}

The group $\bG$ acts on $L^2(\nu)$ by the unitary operators $(gF)(\chi)=F(g^{-1}\chi)$. In this
section we collect the abstract facts used to analyze this representation. Nothing here uses the
geometry; $(\Om,\nu)$ may be any $\sigma$-finite measure space on which the relevant countable
groups act by measure-preserving bijections. Functions are real valued unless said otherwise, and
all statements about sets are modulo null sets.

Events enter through their indicators. For events $E,F$ of finite mass and a measure-preserving
bijection $g$ we have $g\ind_E=\ind_{gE}$ and
\[
   \norm{\ind_E}^2=\nu(E),\qquad\ip{\ind_E}{\ind_F}=\nu(E\cap F),\qquad
   \norm{g\ind_E-\ind_E}^2=\nu(gE\mathbin{\triangle}E).
\]
Thus $\ind_E$ moves little in $L^2(\nu)$ under $g$ exactly when $g$ changes the truth of the event
only on a set of small mass. For example, by Proposition~\ref{prop:height} the indicator of the
triangle event $R_{\{0,1,t\}}$ is a unit vector.

The representation of $\bG$ on $L^2(\nu)$ is known as the Koopman representation of the action,
and several results of this section are versions of classical ones; we indicate the standard names
(see also \S\ref{ss:names}). The following table shows where each result is cited.
\begin{center}\small
\begin{tabular}{@{}ll@{}}
\toprule
Result & Cited in the proofs of\\\midrule
Lemma~\ref{lem:met} (averaging) & \ref{lem:stab}, \ref{lem:rows}, \ref{prop:noinv}, \ref{lem:base},
   \ref{prop:noarch}, \ref{lem:amp}\\
Lemma~\ref{lem:lattice} (supports) & \ref{lem:joint}, \ref{cor:places}, \ref{lem:centres},
   \ref{lem:contract}, \ref{prop:goodside}, \ref{thm:place}, \ref{lem:factor}, \ref{lem:condexp}\\
Lemma~\ref{lem:commute} (commutation) & \ref{cor:places}, \ref{lem:centres}, \ref{lem:contract},
   \ref{lem:base}, \ref{lem:Gn}\\
Lemma~\ref{lem:joint} (joint continuity) & \ref{lem:centres}, \ref{lem:Uspace}, \ref{lem:Gn},
   \ref{thm:place}, \ref{prop:indep}\\
Lemma~\ref{lem:convex} (convexity) & \ref{cor:places}, \ref{lem:centres}\\
Corollary~\ref{cor:places} (places) & \ref{lem:rec}, \ref{thm:place}, \ref{thm:tests}\\
Lemma~\ref{lem:complete} (completion) & \ref{lem:sep}, \ref{lem:ext}, \ref{thm:tests}\\
Lemma~\ref{lem:rec} (recurrence) & \ref{prop:conf}, \ref{lem:base}, \ref{prop:poly},
   \ref{prop:fromsupport}, \ref{lem:twopoles}, \ref{lem:balls}\\
Lemma~\ref{lem:centres} (two centers) & \ref{lem:pencil0}, \ref{prop:conf}, \ref{lem:base},
   \ref{prop:indep}\\
Lemma~\ref{lem:contract} (contraction) & \ref{prop:regular}, \ref{lem:base}, \ref{lem:Htest},
   \ref{thm:place}, \ref{cor:Vc}\\
Lemma~\ref{lem:stab} (two stabilizers) & \ref{cor:oddgeom}, \ref{lem:base}\\
Theorem~\ref{thm:tests} (arithmetic tests) & \ref{prop:goodside}, \ref{prop:conf}, \ref{thm:place}\\
Lemma~\ref{lem:fluct} (fluctuation) & \ref{prop:noinv}, \ref{prop:certain}\\
\bottomrule
\end{tabular}
\end{center}

\subsection{Averaging}
Let $A$ be a countable abelian group acting unitarily on a Hilbert space, $a\mapsto U(a)$, and let
$P_0$ be the projection onto the invariant vectors. A sequence of finitely supported probability
measures $m_n$ on $A$ is \emph{asymptotically invariant} if $\norm{m_n(a\,\cdot)-m_n}_1\to0$ for every
$a\in A$.

\begin{lemma}[Mean ergodic theorem]\label{lem:met}
If $(m_n)$ is asymptotically invariant, then for every vector $f$
\[
     \sum_am_n(a)\,U(a)f\longrightarrow P_0f\qquad\text{in norm}.
\]
\end{lemma}
\begin{proof}
The operators $A_n=\sum_am_n(a)U(a)$ have norm at most one. If $f$ is invariant then
$A_nf=f=P_0f$. If $f=U(b)g-g$ then
\[
   A_nf=\sum_a\bigl(m_n(b^{-1}a)-m_n(a)\bigr)\,U(a)g ,
\]
whose norm is at most $\norm{m_n(b^{-1}\,\cdot)-m_n}_1\norm g\to0$, while $P_0f=0$ because
$\ip{U(b)g-g}{h}=\ip g{U(b)^{-1}h-h}=0$ for every invariant vector $h$. The same identity shows that
a vector orthogonal to all the vectors $U(b)g-g$ is invariant. So the invariant vectors and the
vectors $U(b)g-g$ span a dense subspace, and the statement extends to its closure because the
operators $A_n$ are uniformly bounded.
\end{proof}
Thus the projection onto the invariant vectors is computed by averaging. In this respect $P_0$
plays the role of the Reynolds operator of invariant theory. Lemma~\ref{lem:met} is von Neumann's
mean ergodic theorem, for the amenable group $A$.

Every countable solvable group is amenable and admits a F\o lner sequence
\cite[Theorems~4.6.3 and~4.9.1]{ceccherini2023cellular-automata}.
To obtain a sequence, exhaust the group by increasing finite sets $K_n$ and choose $F_n$ from a
F\o lner net so that $\abs{gF_n\mathbin{\triangle}F_n}<\abs{F_n}/n$ for all $g\in K_n$.
The uniform measures on the F\o lner sets are asymptotically invariant. For the solvable group $\Aff(k)$, push them
forward by $g\mapsto g(0)$ to obtain finitely supported probabilities $\theta_n$ on $k$ asymptotically
invariant under every map $x\mapsto ax+b$ $(a\in\kx,b\in k)$. Then $\theta_n(F)\to0$ for every finite
$F\subset k$. So we may remove the point $0$ and renormalize; on $\kx$ both $\theta_n$ and its image
under $x\mapsto1/x$ are then asymptotically invariant under multiplication.

\subsection{Topologies on the parameter groups}
All one-parameter groups we use are parameterized by the additive group $k$ or the multiplicative
group $\kx$. For a nonempty set $S$ of places of $k$ the \emph{$S$-topology} on $k$ (resp.\ $\kx$) is
induced by the diagonal embedding into $\prod_{v\in S}k_v$ (resp.\ $\prod_{v\in S}k_v^\times$) with the
product topology. Three cases occur: a single place $v$; a finite set; the set of all places,
giving the \emph{full topology}. In the full topology $s_n\to0$ means $s_n\to0$ in every $k_v$. By
weak approximation \cite[Theorem~1.4]{platonov1994algebraic-groups},
$k$ is dense in $\prod_{v\in S}k_v$ for every $S$. In particular:
\begin{equation}\label{eq:wa}
\begin{minipage}{.88\linewidth}
for a finite set $S$, targets $c_v\in k_v$ $(v\in S)$ and $\eps>0$ there is $s\in k$ with
$\abs{s-c_v}_v<\eps$ for all $v\in S$; and there is a sequence in $\kx$ tending to $0$ in the full
topology.
\end{minipage}
\end{equation}

\begin{definition}
Let $U$ be an action of $k$ or $\kx$ by measure-preserving maps and $S$ a set of places. A vector
$f\in L^2(\nu)$ is \emph{$S$-continuous for $U$} if $\norm{U(g)f-f}\to0$ as $g$ tends to the identity
in the $S$-topology. These vectors form a closed $U$-invariant subspace $\mathcal C_S(U)$ with
orthogonal projection $P_S(U)$. We write $\mathcal C(U),P(U)$ for the full topology,
$\mathcal C_v(U),P_v(U)$ for a single place, and $\mathcal C_0(U),P_0(U)$ for the invariant vectors.
\end{definition}
Clearly $\mathcal C_0\subseteq\mathcal C_S\subseteq\mathcal C_{S'}\subseteq\mathcal C$ for $S\subseteq S'$.
The same definitions apply to an action of a group with several parameters, such as the groups
$G_n$ of Section~\ref{sec:place}, with the topology of its coefficients at a place.
By Lemma~\ref{lem:complete} below, $\mathcal C_S(U)$ is the largest closed invariant subspace on
which the action extends to a strongly continuous action of $\prod_{v\in S}k_v$
(resp.\ $\prod_{v\in S}k_v^\times$). For a finite place $v$, compare this with smooth
vectors for a $p$-adic group. Smoothness requires an open stabilizer, a stronger
condition than continuity of the orbit map.

\subsection{Lattices, positivity and supports}\label{ss:supports}
A closed subspace $\mathcal L\subseteq L^2(\nu)$ is a \emph{lattice} if $f\in\mathcal L$ implies
$\abs f\in\mathcal L$. Then $\mathcal L$ is closed under $\max$ and $\min$.
(This is a vector lattice. It has nothing to do with lattices in the sense of discrete subgroups,
which occur in Appendix~\ref{sec:adeles}.)

\begin{lemma}\label{lem:lattice}
\begin{enumerate}
\item $\mathcal C_S(U)$ is a lattice.
\item The projection $P$ onto a lattice is positive: $g\ge0$ implies $Pg\ge0$.
\item \emph{Support.} For a lattice $\mathcal L$ with projection $P$ there is a measurable set
$Z(\mathcal L)$, unique up to null sets, such that every $f\in\mathcal L$ vanishes off $Z(\mathcal L)$ and,
for every $g\ge0$ in $L^2$, $Pg>0$ almost everywhere on $Z(\mathcal L)\cap\{g>0\}$.
\item If $E$ has finite measure and $E\cap Z(\mathcal L)$ is null then $P\ind_E=0$. If
$\ind_E\in\mathcal L$ then $E\subseteq Z(\mathcal L)$.
\item If lattices $\mathcal L_1,\mathcal L_2$ have commuting projections, then
$\mathcal L_1\cap\mathcal L_2$ has projection $P_1P_2$ and support $Z(\mathcal L_1)\cap Z(\mathcal L_2)$.
\end{enumerate}
\end{lemma}
\begin{proof}
(1) $U(g)$ is induced by a point map, so $\abs{U(g)\abs f-\abs f}\le\abs{U(g)f-f}$ pointwise.

(2) For $g\ge0$ we have $\abs{g-\abs y}\le\abs{g-y}$ pointwise, so $\abs{Pg}\in\mathcal L$ is at least as
close to $g$ as $Pg$; by uniqueness of the nearest point $Pg=\abs{Pg}$.

(3) Since $\nu$ is $\sigma$-finite there is $g_0>0$ in $L^2$. Put $Z=\{Pg_0>0\}$. Let $u\ge0$ be in
$\mathcal L$, let $g\ge0$ and $a>0$, and put $w=(u-aPg)_+\in\mathcal L$. On $\{Pg=0\}$ we have $w=u$, hence
\[
   a\int_{\{Pg=0\}}ug\,d\nu\le a\ip gw=a\ip{Pg}w\le\ip uw\le\norm u^2,
\]
because $aPg\le u$ where $w>0$. Letting $a\to\infty$ gives $ug=0$ almost everywhere on $\{Pg=0\}$:
\begin{equation}\label{eq:posrule}
     Pg>0\quad\text{a.e. on }\{u>0\}\cap\{g>0\}\qquad(u\in\mathcal L,\ u\ge0,\ g\ge0).
\end{equation}
With $g=g_0$ this shows that every nonnegative $u\in\mathcal L$, hence every $f\in\mathcal L$, vanishes
off $Z$. With $u=Pg_0$ it shows $Pg>0$ on $Z\cap\{g>0\}$.

(4) $\ip{P\ind_E}f=\ip{\ind_E}f=0$ for all $f\in\mathcal L$. The second claim follows from (3).

(5) $P_1P_2$ is the projection onto $\mathcal L_1\cap\mathcal L_2$. If $g_0>0$ then $P_2g_0>0$ exactly on
$Z(\mathcal L_2)$ and so $P_1P_2g_0>0$ on $Z(\mathcal L_1)\cap Z(\mathcal L_2)$ by (3); conversely elements of
$\mathcal L_1\cap\mathcal L_2$ vanish off both supports.
\end{proof}

\begin{definition}
$Z_S(U)=Z(\mathcal C_S(U))$ is the \emph{$S$-continuous support} of $U$. We write $Z(U)$, $Z_v(U)$,
$Z_0(U)$ for the full topology, a single place, and the invariant vectors.
\end{definition}
Thus $\chi\in Z(U)$ means, informally, that near $\chi$ there is a positive $L^2$ function which
moves little under small parameters. It does \emph{not} say that any particular observable, such as
the color of a label, is continuous; that will be the subject of
Sections~\ref{sec:cond}--\ref{sec:obs}. If $E$ has finite measure and is invariant under $U$ then
$E\subseteq Z_0(U)$.

If $\nu(Z_0(U))>0$, Lemma~\ref{lem:lattice}(3) gives an invariant unit vector $f$ positive on
$Z_0(U)$ and zero off it. Then $f^2\nu$ is an invariant probability equivalent to $\nu|_{Z_0(U)}$.
In what follows, whenever we choose an equivalent probability on a measurable set, we
assume that the set has positive measure. On a null set we omit this normalization. All
almost-sure assertions there are vacuous and all integrals over the set vanish.

\smallskip
\emph{Individual colorings.} The sets $Z_S(U)$ are defined only up to null sets, whereas we shall
speak of individual colorings, as in ``$\chi\in Z_v(U)$''. This is harmless. Only countably many
actions $U$ occur in this paper, and $S$ is always a single place, a finite set of places, or the
set of all places. We fix once and for all a measurable representative of each $Z_S(U)$, and
statements about individual colorings refer to these representatives. Another choice would change
the objects defined in terms of them, such as $\cU(\chi)$, $\Om_*$ and $X_v$ below, only for $\chi$ in
a null set.

\smallskip
\emph{Three assertions to distinguish.} For an event $E$ of finite positive mass and a place $v$,
each of the following assertions implies the next one, by Lemma~\ref{lem:lattice}(3),(4), and neither
implication can be reversed.
\begin{enumerate}
\item[\textup{(i)}] $\ind_E\in\mathcal C_v(U)$: the event itself varies continuously, that is,
$\nu(U(g)E\mathbin{\triangle}E)\to0$ as $g$ tends to the identity at $v$.
\item[\textup{(ii)}] $E\subseteq Z_v(U)$: some vector continuous at $v$ is positive on all of $E$.
\item[\textup{(iii)}] $P_v(U)\ind_E\ne0$: a part of $E$ of positive mass lies in $Z_v(U)$.
\end{enumerate}
Here is one action exhibiting both failures of the converse. Choose a finite place
$w\ne v$. Let $r\in\kx$ act on two points of mass $\frac12$ each, interchanging them
when $\operatorname{ord}_w(r)$ is odd and fixing them when it is even. By weak
approximation there are elements $r$ arbitrarily close to $1$ at $v$ with
$\operatorname{ord}_w(r)=1$. Thus the vectors continuous at $v$ on this pair are
exactly the constants. Adjoin a disjoint copy of $\kx$ with counting measure,
acted on by multiplication. It has no nonzero vectors continuous at $v$, by
the argument in (1) below. Hence $Z_v(U)$ consists of the two points. A singleton
in the pair satisfies (ii) but fails (i). Adding one point of the regular orbit
gives a set satisfying (iii) but failing (ii).

Sections~\ref{sec:sides}--\ref{sec:place} establish assertions of the kind (ii). The passage to (i) is
the work of Sections~\ref{sec:cond} and~\ref{sec:obs}.

\begin{examplestar}[Four model actions]
The following examples show what the supports detect. In each of them $k$ acts by translations
$U(s)$.
\begin{enumerate}
\item \emph{$k$ acting on itself, with the counting measure.} If $s_n\to0$ in the $S$-topology and
$s_n\ne0$, then $s_n$ leaves every finite subset of $k$, so $\ip{U(s_n)f}f\to0$ and
$\norm{U(s_n)f-f}^2\to2\norm f^2$ for every $f\in\ell^2(k)$. There are no continuous vectors except
$0$, and $Z(U)=\emptyset$.
\item \emph{$k$ acting on $k_v$, with Haar measure.} Translation is strongly continuous on
$L^2(k_v)$, so every vector is continuous at $v$ and $Z_v(U)$ is everything. A vector invariant under
the dense subgroup $k$ is invariant under $k_v$, hence zero. So $Z_0(U)=\emptyset$, and
$Z_w(U)=\emptyset$ for $w\ne v$ by Corollary~\ref{cor:places}(2) below.
\item \emph{$k$ acting diagonally on $k_v\times k_w$, $v\ne w$, with product Haar measure.}
Every vector is continuous for
$S=\{v,w\}$, so $Z(U)$ is everything. But $Z_v(U)=Z_w(U)=\emptyset$: by \eqref{eq:wa} there are
$s_n\in k$ tending to $0$ at $v$ and to any prescribed $c\in k_w$ at $w$, so a vector continuous at $v$
is invariant under all translations of the second factor, and it vanishes.
\item \emph{An invariant set of finite mass.} As noted above, it is contained in $Z_0(U)$. On it the
action preserves a finite measure, as in classical ergodic theory.
\end{enumerate}
For almost every $\chi\in\Om_*$ with $W_1$ regular, we have $\chi\notin Z_0(T_1)$
by Proposition~\ref{prop:noinv} and $\chi\in Z(T_1)$ by Propositions~\ref{prop:regular}
and~\ref{prop:poly}. As in (2), there is exactly one place $v$ with $\chi\in Z_v(T_1)$
(Theorem~\ref{thm:place}). This comparison concerns supports. The continuity of
specific observables is proved in Section~\ref{sec:obs}.
\end{examplestar}

\begin{lemma}[Commutation]\label{lem:commute}
Let $U'$ be an action of a topological group $G'$ and let $\gamma$ be a measure-preserving map
such that $\gamma U'(s)\gamma^{-1}=U'(\alpha(s))$ for a homeomorphic automorphism $\alpha$ of $G'$. Then
$\gamma$ commutes with the projection $P'$ onto the continuous vectors of $U'$, and $\gamma$ preserves
their support. If every operator $U(g)$ of another action $U$ has this property, then the
continuous projection of $U$ (for any topology on its parameter group) commutes with $P'$.
\end{lemma}
\begin{proof}
$\gamma$ and $\gamma^{-1}$ map continuous vectors of $U'$ to continuous vectors, so $\gamma$ commutes
with $P'$. In the second statement $P'$ commutes with every $U(g)$, hence maps continuous vectors of
$U$ to continuous vectors of $U$; being self-adjoint it commutes with the projection onto them.
\end{proof}
We say that $\gamma$ (or $U$) \emph{normalizes $U'$ continuously}. For example, a subgroup $D$ with
\[
   D(r)T(s)D(r)^{-1}=T(rs)
\]
normalizes $T$ continuously in every $S$-topology.

\begin{lemma}[Joint continuity]\label{lem:joint}
Let $G$ be a topological group and $G_1,\dots,G_r$ subgroups such that every $g$ near the identity
can be written $g=g_1\cdots g_r$ with $g_i\in G_i$ tending to the identity as $g$ does. Then a
vector continuous for each $G_i$ is continuous for $G$. If the continuous projections $P_i$ of the
$G_i$ commute, the continuous projection of $G$ is $P_1\cdots P_r$ and its support is the
intersection of the supports.
\end{lemma}
\begin{proof}
$\norm{g_1\cdots g_rf-f}\le\sum_i\norm{g_if-f}$ by unitarity. The rest is Lemma~\ref{lem:lattice}(5).
\end{proof}
For example, if $T_1,T_2$ are commuting additive actions then on the range of $P(T_1)P(T_2)$ every
action $s\mapsto T_1(as)T_2(bs)$ with $a,b\in k$ is continuous, because multiplication by a constant
is continuous in every $S$-topology.

\subsection{Finite sets of places}
The next lemma says that the projection onto the continuous vectors can be approximated by
averages over arbitrarily small motions. This is what relates continuity for the full topology
to continuity at finite sets of places (Corollary~\ref{cor:places}).
\begin{lemma}[Convexity]\label{lem:convex}
Let $U$ be a unitary action of a metrizable group $G$ and $P$ the projection onto its continuous
vectors. For every vector $g$ and every neighborhood $N$ of the identity, $Pg$ lies in the closed
convex hull of $\{U(a)g:a\in N\}$.
\end{lemma}
\begin{proof}
Choose symmetric neighborhoods $N\supseteq N_1\supseteq N_2\supseteq\cdots$ of the identity forming a basis,
with $N_{j+1}^2\subseteq N_j$. Let
$C_j$ be the closed convex hull of $U(N_j)g$ and $b_j$ its point of least norm. For $w\in C_j$ we have
$\ip{w-b_j}{b_j}\ge0$, hence
\begin{equation}\label{eq:minnorm}
      \norm{w-b_j}^2\le\norm w^2-\norm{b_j}^2 .
\end{equation}
The norms $\norm{b_j}$ increase to a limit $\sqrt L\le\norm g$, and \eqref{eq:minnorm} with $w=b_i$, $i\ge j$,
shows that $(b_j)$ is Cauchy. Let $b$ be its limit; then $b\in\bigcap_jC_j$ and $\norm b^2=L$. For
$a\in N_{j+1}$ the operator $U(a)$ maps $C_{j+1}$ into $C_j$, so $b$ and $U(a)b$ both lie in $C_j$, and
\eqref{eq:minnorm} gives $\norm{U(a)b-b}\le2\sqrt{L-\norm{b_j}^2}$. Thus $b$ is continuous. If $y$ is
continuous then $\ip{U(a)g}y=\ip g{U(a^{-1})y}\to\ip gy$ as $a\to1$, and since $b\in C_j$ for all $j$ this
gives $\ip by=\ip gy$. Hence $b=Pg$.
\end{proof}

\begin{corollary}\label{cor:places}
Let $U$ be an action of $k$ or $\kx$.
\begin{enumerate}
\item $P_S(U)\to P(U)$ strongly as the finite set $S$ increases to the set of all places, and
$Z(U)=\bigcup_{S\text{ finite}}Z_S(U)$.
\item For two distinct places $v\ne w$ we have $\mathcal C_v(U)\cap\mathcal C_w(U)=\mathcal C_0(U)$, hence
$P_v(U)P_w(U)=P_0(U)$ and $Z_v(U)\cap Z_w(U)=Z_0(U)$.
\end{enumerate}
\end{corollary}
\begin{proof}
(1) Let $g\in\mathcal C(U)$ and $\eps>0$. Some basic neighborhood $N$ of the identity, specified at a
finite set $S$ of places, moves $g$ by at most $\eps$. By Lemma~\ref{lem:convex} for the $S$-topology,
$P_S(U)g$ lies in the closed convex hull of $U(N)g$, so $\norm{P_S(U)g-g}\le\eps$. Hence the increasing
union of the $\mathcal C_S(U)$ is dense in $\mathcal C(U)$. For the supports apply the projections to
a fixed $g_0>0$.

(2) Let $f$ be continuous at $v$ and at $w$ and let $s$ be any parameter. By \eqref{eq:wa} choose
$s_n$ such that $s_n\to s$ at $v$ and $s_n$ tends to the identity at $w$. Then $U(s_n)f\to f$ by continuity
at $w$ and $U(s_n)f\to U(s)f$ by continuity at $v$. The projections commute because the group is
abelian (Lemma~\ref{lem:commute}); use Lemma~\ref{lem:lattice}(5).
\end{proof}

\begin{lemma}[Extension to the completion]\label{lem:complete}
Let $U$ be a unitary action of a group $G$ which is a dense subgroup of a metrizable topological
group $\widehat G$, and let $\mathcal C$ be the space of vectors continuous for the induced topology of
$G$. Then the action of $G$ on $\mathcal C$ extends uniquely to a strongly continuous unitary action
of $\widehat G$.
\end{lemma}
\begin{proof}
The subspace $\mathcal C$ is closed and invariant under $G$, because conjugation by an element of $G$
is continuous. Let $g_j\to g$ in $\widehat G$ with $g_j\in G$, and let $f\in\mathcal C$. Then
$g_i^{-1}g_j\to1$ as $i,j\to\infty$, so $\norm{U(g_j)f-U(g_i)f}=\norm{U(g_i^{-1}g_j)f-f}\to0$. The limit
$\widehat U(g)f$ of the Cauchy sequence $U(g_j)f$ does not depend on the sequence (interleave two
sequences), and $\widehat U(g)$ is an isometry of $\mathcal C$. If also $h_j\to h$ then
$\norm{U(g_j)U(h_j)f-U(g_j)\widehat U(h)f}\to0$, so $\widehat U(gh)=\widehat U(g)\widehat U(h)$; in particular
$\widehat U(g)$ is invertible. Finally, for every open neighborhood $N$ of the identity in
$\widehat G$ and every $g\in N$, we have $g\in\overline{G\cap N}$ by density. Thus
$\norm{\widehat U(g)f-f}\le\sup_{g'\in G\cap N}\norm{U(g')f-f}$, which gives strong continuity.
\end{proof}
The lemma applies to $k\subset\prod_{v\in S}k_v$ and $\kx\subset\prod_{v\in S}k_v^\times$, and to the
affine groups over $k$ inside those over $k_v$ which appear in Section~\ref{sec:assembly}.

\subsection{Recurrence}
For a finite invariant measure, almost every point of a set returns to it infinitely often
(Poincar\'e recurrence). For an infinite invariant measure this may fail, as for $k$ acting on
itself. The next lemma says that recurrence does hold on the continuous support, and with
arbitrarily small parameters.
\begin{lemma}[Recurrence]\label{lem:rec}
Let $U$ be an action of $k$ or $\kx$, let $S$ be a set of places, and let $E\subseteq Z_S(U)$ be
measurable. For almost every $\chi\in E$ and every neighborhood $N$ of the identity in the
$S$-topology there are infinitely many parameters $a\in N$ with $U(a)\chi\in E$. In particular a set
whose translates $U(a)E$ for $a$ different from the identity are disjoint from $E$ is disjoint from $Z(U)$.
\end{lemma}
\begin{proof}
It suffices to treat a countable basis of neighborhoods $N$ and, for each finite set $F$ of
parameters, the set $E'$ of $\chi\in E$ all of whose returns in $N$ lie in $F$; we may assume
$0<\nu(E')<\infty$ and derive a contradiction. Let $f>0$ on $Z_S(U)$ be $S$-continuous. By
\eqref{eq:wa} choose distinct parameters $a_1,a_2,\dots$ tending to the identity in the $S$-topology
such that all quotients $a_ia_j^{-1}$, $i\ne j$, lie in $N$ and outside $F$ (choose them one after
the other). Then the sets $U(a_i)E'$ are pairwise disjoint: a common point of $U(a_i)E'$ and
$U(a_j)E'$ would give a point of $E'$ returning to $E'$ under $a_j^{-1}a_i\in N\setminus F$. But
$\ip f{\ind_{U(a_i)E'}}=\ip{U(a_i^{-1})f}{\ind_{E'}}\to\ip f{\ind_{E'}}>0$, which contradicts Bessel's inequality
for the orthogonal vectors $\ind_{U(a_i)E'}$ of equal norm. The last assertion follows by applying the
first to subsets of finite measure and using Corollary~\ref{cor:places}(1).
\end{proof}

\subsection{Groups of affine type}
Throughout this subsection $D$ is a multiplicative and $T$ an additive action with the
\emph{scaling law}
\begin{equation}\label{eq:scaling}
      D(r)\,T(s)\,D(r)^{-1}=T(rs)\qquad(r\in\kx,\ s\in k).
\end{equation}
(If instead $D(r)T(s)D(r)^{-1}=T(s/r)$, replace $D(r)$ by $D(1/r)$.) For $a\in\kx$ let
\[
     D'(r)=T(a)\,D(r)\,T(-a),
\]
the same dilations about another center. All statements of this subsection hold for the full
topology, for a single place, and for a finite set of places, with the same proofs.

Dilations about two centers differ by a translation: $D(r)^{-1}D'(r)=T(a(r^{-1}-1))$. The next lemma
uses this to pass from the two families of dilations to the translations in the direction joining
the two centers.
\begin{lemma}[Two centers]\label{lem:centres}
If $f\in\mathcal C(D)$ and $g\in\mathcal C(D')$ then
\begin{equation}\label{eq:centres}
     \ip fg=\ip f{P(T)g}.
\end{equation}
Consequently $Z(D)\cap Z(D')\subseteq Z(T)$, and $Z(D)\cap Z(T)=Z(D')\cap Z(T)$.
\end{lemma}
\begin{proof}
By \eqref{eq:scaling}, $D(r)^{-1}D'(r)=T(a(r^{-1}-1))$, so
$\ip{D(r)f}{D'(r)g}=\ip f{T(a(r^{-1}-1))g}$. As $r\to1$ the left side tends to $\ip fg$. The parameters
$a(r^{-1}-1)$ fill out a neighborhood of $0$ (minus the point $-a$), so for every $\eps>0$ there is
a neighborhood $M$ of $0$ with $\abs{\ip f{T(s)g}-\ip fg}\le\eps$ for $s\in M$. By Lemma~\ref{lem:convex},
$P(T)g$ is in the closed convex hull of $T(M)g$. This gives \eqref{eq:centres}.

$P(T)$ commutes with $P(D)$ and $P(D')$ by Lemma~\ref{lem:commute}. Let $g\ge0$ be in $\mathcal C(D')$
and positive on $Z(D')$. From \eqref{eq:centres}, $P(D)g=P(D)P(T)g=P(T)P(D)g$. The left side is positive
on $Z(D)\cap Z(D')$ by Lemma~\ref{lem:lattice}(3) and the right side lies in $\mathcal C(T)$; hence
$Z(D)\cap Z(D')\subseteq Z(T)$. Finally $D'(r)=T(a(1-r))D(r)$, so a vector continuous for $T$ and $D$ is
continuous for $D'$ (Lemma~\ref{lem:joint}), which gives $Z(D)\cap Z(T)\subseteq Z(D')$; exchange
$D$ and $D'$.
\end{proof}

On the continuous support $Z(T)$ for the full topology, the next lemma transfers
invariance, or continuity at a given place, from dilations to the translations
they scale. This is a version of the Mautner phenomenon. We use it in
Section~\ref{sec:place} to pass from one group to another at the same place.
\begin{lemma}[Contraction]\label{lem:contract}
$Z_0(D)\cap Z(T)\subseteq Z_0(T)$, and $Z_v(D)\cap Z(T)\subseteq Z_v(T)$ for every place $v$. Here $Z(T)$
refers to the full topology.
\end{lemma}
\begin{proof}
By Lemma~\ref{lem:commute} the projections commute, so by Lemma~\ref{lem:lattice}(5) it is enough to
show that a vector $f\in\mathcal C(T)$ which is $D$-invariant (resp.\ continuous for $D$ at $v$) is
$T$-invariant (resp.\ continuous for $T$ at $v$). Applying $D(r)$ and \eqref{eq:scaling},
\begin{equation}\label{eq:contract}
   \norm{T(s)f-f}=\norm{T(rs)D(r)f-D(r)f}\le2\norm{D(r)f-f}+\norm{T(rs)f-f}.
\end{equation}
If $f$ is $D$-invariant, let $r\to0$ in the full topology \eqref{eq:wa}; the right side tends to $0$.
Suppose $f$ is continuous for $D$ at $v$ and let $\eps>0$. There are a bounded neighborhood $B$ of
$1$ in $k_v^\times$ with $\norm{D(r)f-f}<\eps$ for $r\in B$, and a finite set $S\ni v$ of places and
$\eta>0$ with $\norm{T(s')f-f}<\eps$ whenever $\abs{s'}_w<\eta$ for all $w\in S$. If $\abs s_v$ is small
enough then $\abs{rs}_v<\eta$ for all $r\in B$. For such $s$ choose by \eqref{eq:wa} an $r\in\kx$ with
$r\in B$ at $v$ and $\abs{rs}_w<\eta$ at the other places of $S$. Then \eqref{eq:contract} is less than
$3\eps$.
\end{proof}

By the next lemma, where the vectors invariant under the dilations about two different centers
overlap, there are vectors invariant under the whole group. It will be used to derive a
contradiction where invariance under translations has been excluded
(Corollary~\ref{cor:oddgeom}), and to produce invariance under a whole affine group
(Lemma~\ref{lem:base}).
\begin{lemma}[Two point stabilizers]\label{lem:stab}
Let the group generated by $D$ and $T$ act as above. Then $Z_0(D)\cap Z_0(D')\subseteq Z_0(D,T)$, the
support of the vectors invariant under the whole group.
\end{lemma}
\begin{proof}
Let $f$ be $D$-invariant and $g=T(a)g_1$ with $g_1$ $D$-invariant. For $s\ne0$ and $r\in\kx$,
\[
   \ip f{T(s)g_1}=\ip{D(r)f}{D(r)T(s)g_1}=\ip f{T(rs)g_1},
\]
so this is constant in $s\ne0$ and equals its average $\ip f{P_0(T)g_1}$ (Lemma~\ref{lem:met}). Hence $\ip fg=\ip{P_0(T)f}{P_0(T)g}$, and $P_0(T)f$,
$P_0(T)g$ are invariant under the whole group since $P_0(T)$ commutes with $D$. Let $Y$ be the
complement of $Z_0(D,T)$, an invariant set. For nonnegative invariant $f$, $g$ as above, $f\ind_Y$ and
$g\ind_Y$ are of the same kind and their $T$-projections vanish (they are invariant under the whole
group and supported in $Y$). So $\ip{f\ind_Y}{g\ind_Y}=0$, that is, $fg=0$ on $Y$.
\end{proof}

\subsection{The arithmetic tests}
Let $D$ be a unitary action of $\kx$ on a Hilbert space and put $D(0)=0$. For a nonempty finite
set $F\subset k$ and a vector $f$ define the \emph{energies}
\begin{align*}
  E_2(F;D,f)&=\bE_a\,\bigl\lVert\bE_b\,D(b-a)f\bigr\rVert^2,\\
  E_{3,\lambda}(F;D,f)&=\bE_{b,c}\,\bigl\lVert\bE_a\,D(a-\lambda b-(1-\lambda)c)f\bigr\rVert^2
          \qquad(\lambda\in k\setminus\{0,1\}),
\end{align*}
where $a,b,c$ are independent and uniform in $F$.

\begin{theorem}[Arithmetic tests]\label{thm:tests}
\begin{enumerate}
\item Let $(D_i,f_i)$, $i=1,\dots,r$, be actions and vectors, and for each $i$ let $E^{(i)}$ be one of
the energies above (with some $\lambda_i$). If $\sum_iE^{(i)}(F;D_i,f_i)\ge\delta$ for all sufficiently
large $F$, then $\sum_i\norm{P(D_i)f_i}^2\ge\delta$.
\item If $\norm f=1$ and $E_2(F;D,f)=\frac13(1-\abs F^{-2})$ for every nonempty finite $F\subset k$, then
$P(D)f$ lies in the closed linear span of the subspaces $\mathcal C_v(D)$, $v$ a place of $k$.
\end{enumerate}
\end{theorem}
The first test gives a nonzero continuous component for at least one vector if the
sum of the energies has a uniform positive lower bound for all sufficiently large $F$.
The second places the continuous component in the closed span of the single-place
subspaces. Appendix~\ref{sec:adeles} proves both tests. To see where $\frac13$ comes from,
take a nontrivial continuous character $\eta$ of $k_v^\times$ and draw independent
samples $a,b,b'$ from the same distribution as in Lemma~\ref{lem:third}. With high
probability their sizes are widely separated. When $a$ is largest,
$\eta(b-a)\overline{\eta(b'-a)}$ is close to $1$. In the other cases averaging
the character of the largest sample gives cancellation in the limit. Each sample
has the same chance of being largest, giving a limiting energy of $\frac13$.

Two extreme cases calibrate the energy. Expanding the square, with $N=\abs F$,
\[
   E_2(F;D,f)=\frac1{N^3}\sum_{a,b,b'\in F}\ip{D(b-a)f}{D(b'-a)f},
\]
so $E_2$ measures correlations between the vectors $D(r)f$. If $D$ is trivial and $\norm f=1$, then
$E_2=(1-1/N)^2\to1$. For the regular representation on $\ell^2(\kx)$, take $f=\delta_1$.
For each fixed $a$ the vectors $D(b-a)f=\delta_{b-a}$ are orthonormal as $b$ runs
over $F\setminus\{a\}$. Thus $E_2=(N-1)/N^2\to0$. This representation has no
nonzero continuous vectors, as in the first model of \S\ref{ss:supports}.
For the indicator of $R_{\{0,1,t\}}$, Proposition~\ref{prop:goodside}(a) gives the
exact value $E_2=\frac13(1-N^{-2})$ for each of the actions $D_0$ and $D_1$.

\subsection{A fluctuation lemma}
Let $m\ge1$ and let $r_1,\dots,r_m\in\kx$ be distinct. Put $\lambda_i=r_i^2$, $\mu_i=1/r_i$ and, for
$d=(d_0,d_1,d_2,d_3)\in k^4$,
\begin{equation}\label{eq:Li}
  L_id=\bigl(d_0+\lambda_id_1,\ d_0+\mu_id_2,\ d_0+\lambda_id_1+\mu_id_2+r_id_3\bigr)\in k^3 .
\end{equation}
Each $L_i\colon k^4\to k^3$ is onto with kernel spanned by $v_i=(1,-1/\lambda_i,-1/\mu_i,1/r_i)$, and
$r_i^2v_i=(r_i^2,-1,-r_i^3,r_i)$; by Vandermonde, any four of the $v_i$ are linearly independent.

Consider random arrays $\bigl(U_{ij}(s)\bigr)$, $1\le i\le m$, $1\le j\le3$, $s\in k$, with values in the
four colors, together with random probability vectors $q_{ij}$ on the four colors. The group $k^4$
acts on arrays by the \emph{shifts} $(d\cdot U)_{ij}(s)=U_{ij}(s+(L_id)_j)$ and trivially on the $q_{ij}$.
Assume that for a sequence of finite sets $\mathcal A\subset k$ and every color $c$,
\begin{equation}\label{eq:profile}
   \sup_{s_0\in k}\Bigl\lVert\frac1{\abs{\mathcal A}}\sum_{s\in\mathcal A}[U_{ij}(s_0+s)=c]-q_{ij}(c)\Bigr\rVert_2\longrightarrow0 .
\end{equation}
For a \emph{pattern} $(c_1,c_2,c_3)$ of colors put
$F_i=\prod_j[U_{ij}(0)=c_j]$ and $Q_i=\prod_jq_{ij}(c_j)$.

The arrays together with the probability vectors form the compact metrizable space
$\mathcal X=\bigl(\{\colA,\colB,\colC,\colD\}^{k}\bigr)^{3m}\times\Delta^{3m}$,
where $\Delta$ is the simplex of probability vectors on the four colors.
The joint law is a Borel probability measure on $\mathcal X$. The $U_{ij}(s)$ and
$q_{ij}$ are the coordinate functions, and $k^4$ acts by homeomorphisms.

The next lemma replaces the given law by a shift-invariant law with the same
distribution of the $q_{ij}$. Under this new law we compare the number $\sum_i F_i$
of rows displaying a pattern with the predicted count $\sum_i Q_i$. A second
moment estimate bounds the probability that the pattern is absent. In
Propositions~\ref{prop:noinv} and~\ref{prop:certain} we apply this to four patterns
which cannot all occur (Lemma~\ref{lem:quartets}).

\begin{lemma}[Fluctuation]\label{lem:fluct}
There is a probability law on arrays, a weak limit of averages of shifts of the given law, which
has the same law of $(q_{ij})$, still satisfies \eqref{eq:profile}, is invariant under shifts, and
for which, for every pattern,
\begin{equation}\label{eq:fluct}
    \bE F_i=\bE Q_i,\qquad\Bigl\lVert\sum_i(F_i-Q_i)\Bigr\rVert_2^2\le3\sum_i\bE Q_i .
\end{equation}
Any closed condition on finitely many entries which holds almost surely for every shift of the
original law holds almost surely for the new law. If for some pattern $0<\ell\le\sum_iQ_i\le u$
almost surely, then
\begin{equation}\label{eq:missing}
     \prb(F_i=0\text{ for all }i)\le3u/\ell^2 .
\end{equation}
\end{lemma}
\begin{proof}
Arrays and probability vectors form a compact metrizable space. Average the law over a F\o lner
sequence of shifts in $k^4$ and take a subsequential weak limit \cite[Theorem~16.3]{kallenberg2002foundations}.
It is shift invariant, and conditions on finitely
many (discrete) entries pass to the limit. The square of the norm in \eqref{eq:profile} is, for
fixed $\mathcal A$ and $s_0$, the expectation of a continuous function, and its value for the new law
is at most the supremum over $s_0$ for the old one. So \eqref{eq:profile} persists.

Let $P$ be the projection of $L^2$ of the new law onto shift-invariant functions. We claim
$PF_i=Q_i$. Since $L_i$ is onto, $PF_i=P\bigl(\prod_j[U_{ij}(s_j)=c_j]\bigr)$ for all $(s_1,s_2,s_3)\in k^3$;
averaging over $s\in\mathcal A^3$ gives $PF_i=P\prod_j\bigl(\abs{\mathcal A}^{-1}\sum_{s\in\mathcal A}[U_{ij}(s)=c_j]\bigr)$,
and the product tends to $Q_i$ in $L^2$ by \eqref{eq:profile}, the factors being bounded by $1$. As
$Q_i$ is invariant, $PF_i=Q_i$. In particular $\bE F_i=\bE Q_i$ and
$\norm{F_i-Q_i}^2=\bE F_i-\bE Q_i^2\le\bE Q_i$.

Let $P_i$ be the projection onto functions invariant under shifts by $kv_i$. The $P_i$ commute, and
the product of any four of them is $P$. The vector $x_i=F_i-Q_i$ satisfies $P_ix_i=x_i$ (because
$L_iv_i=0$) and $Px_i=0$. Decompose the space orthogonally according to $\prod_i(P_i+(1-P_i))$. A
component on which four or more $P_i$ act as the identity lies in the range of $P$, so all $x_i$
have zero component there. On any other component at most three of the $x_i$ have a nonzero
component. By Cauchy--Schwarz on each component,
$\norm{\sum_ix_i}^2\le3\sum_i\norm{x_i}^2\le3\sum_i\bE Q_i$. (This is (S5) of \S\ref{ss:five} with $r=3$.)
Finally, on the event in \eqref{eq:missing} we have $\abs{\sum_i(F_i-Q_i)}\ge\ell$; use Chebyshev.
\end{proof}

\section{Colorings of a plane, I: invariant translations}\label{sec:rows}

From now on we study $\nu$ through the following one-parameter groups of $\bG$ (acting on labels
$R\in K$):
\begin{align*}
  T_u(s)R&=R+su &&(u\in K^\times,\ s\in k) &&\text{target translation},\\
  L_x(r)R&=x+r(R-x) &&(x\in K,\ r\in\kx) &&\text{target homothety about }x,\\
  V(s)R(t)&=R(t+s) &&(s\in k) &&\text{base translation},\\
  U_c(r)R(t)&=R\bigl(c+(t-c)/r\bigr) &&(c\in k,\ r\in\kx) &&\text{base dilation about }c.
\end{align*}
We also put $T_0(s)=\mathrm{id}$ for all $s\in k$. Note the scaling laws
$L_x(r)T_u(s)L_x(r)^{-1}=T_u(rs)$ and $L_y(r)=T_{y-x}(1-r)\,L_x(r)$.

\begin{definition}
Let $\Phi$ be a frame. It is \emph{tricolored} (for $\chi$) if all three active colors occur on
$\Phi$. A \emph{supporting line} is a line of $\Phi$ containing all points of $\Phi$ of two of the
active colors; these two colors are \emph{confined}. By the line rule the third color does not
occur on a supporting line.
\end{definition}

The following fact is proved in Appendix~\ref{sec:finite}; its proof uses the forbidden pattern.
\begin{proposition}[No finite color class]\label{prop:nofinite}
Almost surely on the odd event $\Odd$ of a placement, each active color occurs infinitely often
on $W_1$.
\end{proposition}

\subsection{Two elementary lemmas}
\begin{lemma}\label{lem:transversal}
Let $\Phi$ be a frame and $u$ a direction in it. The event that $\Phi$ is tricolored and every line
of $\Phi$ not parallel to $u$ contains only finitely many active points is null.
\end{lemma}
\begin{proof}
On this event choose a tricolored triangle and a vertex $x$ such that neither of the two sides at
$x$ is parallel to $u$ (if two vertices lie on a line parallel to $u$, take the third). For fixed
$x$, fixed lines $\ell_1,\ell_2$ through $x$ and $M\ge1$ let $E$ be the event that $x$ is active, both
other active colors occur on $\ell_1\cup\ell_2$, and at most $M$ points of $\ell_1\cup\ell_2$ are active.
By Lemma~\ref{lem:lone}(a), $\nu(E)<\infty$, and $E$ is invariant under $L_x$. The group $L_x$ acts
transitively on $\ell_1\setminus\{x\}$, so $\nu(E\cap\{y\text{ active}\})$ is the same for all
$y\in\ell_1\setminus\{x\}$; the sum over $y$ is at most $M\nu(E)<\infty$, so each term is zero. The same
holds on $\ell_2$. But on $E$ some point of $(\ell_1\cup\ell_2)\setminus\{x\}$ is active. Hence $\nu(E)=0$.
The event of the lemma is contained in a countable union of such events.
\end{proof}

\begin{lemma}[A matrix of constant quartets]\label{lem:quartets}
Let $w,u,u'\in k$, $b\in K\setminus k$, and let $r_1,\dots,r_m\in\kx$ be distinct, with
$\lambda_i=r_i^2$, $\mu_i=1/r_i$. Put
\begin{equation}\label{eq:rowsXYZ}
   X_i=w+\lambda_iu,\qquad Y_i=w+\mu_iu',\qquad Z_i=w+\lambda_iu+\mu_iu'+r_ib .
\end{equation}
Almost surely the triples $(\chi(X_i),\chi(Y_i),\chi(Z_i))$, $1\le i\le m$, do not realize all four
patterns
\begin{equation}\label{eq:patterns}
    (\colB,\colC,\colD),\qquad(\colA,\colC,\colD),\qquad(\colB,\colA,\colD),\qquad(\colB,\colC,\colA).
\end{equation}
\end{lemma}
\begin{proof}
If $u=0$ then $X_i=w$ for all $i$ and the first two patterns cannot both occur; similarly if
$u'=0$. Let $uu'\ne0$ and $p=w-uu'/b$. An index with $X_i=Y_i$ realizes no pattern. If $X_i\ne Y_i$,
the M\"obius map $X\mapsto(wX-X_iY_i)/(X+w-X_i-Y_i)$ with constant coefficients fixes $X_i$ and
$Y_i$ and sends $Z_i$ to $p$: with $\alpha=\lambda_iu$ and $\beta=\mu_iu'$ the value at $Z_i$ is
$(wr_ib-\alpha\beta)/(r_ib)=w-uu'/b$, because $\lambda_i\mu_i=r_i$. A M\"obius map with two fixed
points multiplies the cross-ratio coordinate by a constant, so $X_i,Y_i,Z_i,p$ have constant
cross-ratio; they are distinct because $b$ is transcendental over $k$. By the quartet rule a pattern
at an index $i$ forbids one color at the common point $p$: the four patterns forbid
$\colA,\colB,\colC,\colD$ respectively.
\end{proof}

\subsection{Stationary rows}\label{ss:statrows}
Let $\Phi$ be a frame and $u$ a direction in it. Translating a point of $\Phi$ to $0$ and dividing all labels by $u$, we may write
$\Phi=k+kz$ with $z\in K$ of degree one, direction $1$, and rows $rz+k$ $(r\in k)$. Let $T=T_1$.
Assuming $\nu(Z_0(T))>0$, fix a $T$-invariant probability $\mu$ equivalent to $\nu|_{Z_0(T)}$,
and let $\cI$ be the $\sigma$-field of $T$-invariant sets. For a color $i$ and $r\in k$ put
\[
     p_i(r)=\mu\bigl(\chi(rz)=i\mid\cI\bigr)=\mu\bigl(\chi(rz+s)=i\mid\cI\bigr)\qquad(s\in k).
\]
Almost surely $p_i(r)>0$ if and only if the color $i$ occurs on the row $rz+k$ (the event that it
does not occur is invariant).

Here $\mu(E\mid\cI)=\bE_\mu(\ind_E\mid\cI)$ is a function on $Z_0(T)$
(\S\ref{ss:condexp}). If $\cI$ were generated by a finite partition into invariant
sets $B_j$ of positive measure, this function would equal $\mu(E\cap B_j)/\mu(B_j)$
on $B_j$. In general $\bE_\mu(\,\cdot\mid\cI)$ is the orthogonal projection of
$L^2(\mu)$ onto the invariant functions. By Lemma~\ref{lem:met} and \eqref{eq:forward},
\[
    p_i(r)=\lim_{n\to\infty}\ \sum_{s\in k}m_n(s)\,[\chi(rz+s)=i]\qquad\text{in }L^2(\mu)
\]
for every asymptotically invariant sequence $(m_n)$ on $k$. Thus $p_i(r)$ is the
mean-square limit of the weighted frequencies of color $i$ on the row $rz+k$.
It depends on the coloring and is independent of the starting point on the row.

\begin{lemma}[Rows]\label{lem:rows}
For $r\ne r'$, almost surely on $\{p_\colB(r)\,p_\colC(r')>0\}$,
\[
      \sum_{h\in k}p_\colD(h)\le\frac1{p_\colB(r)\,p_\colC(r')} .
\]
The same holds for every permutation of the active colors.
\end{lemma}
\begin{proof}
Let $(x,y)$ be uniform on a F\o lner set of $k^2$, independent of $\chi$, and consider the line through
$rz+x$ and $r'z+y$. It meets the row $h$ in the point $hz+\ell_h(x,y)$,
$\ell_h=x+\frac{h-r}{r'-r}(y-x)$. For $h\ne h'$ the difference $\ell_{h'}-\ell_h$ maps $k^2$ onto $k$,
so its law is asymptotically invariant. Hence, for colors $i,j$ and bounded $\cI$-measurable $M$,
\begin{equation}\label{eq:tworows}
  \bE\int M\,[\chi(hz+\ell_h)=i]\,[\chi(h'z+\ell_{h'})=j]\,d\mu\ \longrightarrow\ \int M\,p_i(h)\,p_j(h')\,d\mu
\end{equation}
along the F\o lner sequence: translate the first indicator back to $hz$ and apply
Lemma~\ref{lem:met} to the second.

Fix a finite set $S$ of rows and an invariant event $E$. Let $N$ be the number of $h\in S$ with
$\chi(hz+\ell_h)=\colD$ and $a=\sum_{h\in S}p_\colD(h)$. If the points on the rows $r,r'$ have colors
$\colB,\colC$ then $N=0$ by the line rule, so $(N-a)^2=a^2$ there. By \eqref{eq:tworows},
\[
  \int_Ea^2\,p_\colB(r)\,p_\colC(r')\,d\mu\le\lim\bE\int_E(N-a)^2\,d\mu=\int_E\sum_{h\in S}p_\colD(h)(1-p_\colD(h))\,d\mu
     \le\int_Ea\,d\mu .
\]
As $E$ is arbitrary, $a^2p_\colB(r)p_\colC(r')\le a$ almost surely. Now let $S$ increase.
\end{proof}

\subsection{No invariant translations}
\begin{proposition}\label{prop:noinv}
Let $u\in W_1\setminus\{0\}$. Up to null sets $Z_0(T_u)$ is disjoint from
\begin{enumerate}
\item[\textup{(a)}] the event that $W_1$ is tricolored and has no supporting line, and
\item[\textup{(b)}] the odd event $\Odd$ of every placement.
\end{enumerate}
By invariance the analog of \textup{(a)} holds in every frame.
\end{proposition}
\begin{proof}
Use the notation above with $\Phi=W_1/u=k+kz$.

\emph{Step 1.} \emph{The event $Y_1$ that $\Phi$ is tricolored and no two active colors are confined
to a common row is disjoint from $Z_0(T)$.} If $\colB$ and $\colC$ are not confined to a common row there
are a point of color $\colB$ and a point of color $\colC$ on different rows, and Lemma~\ref{lem:rows}
gives $\sum_hp_\colD(h)<\infty$. The same holds for the other active colors. A line
not parallel to the rows meets each row once. Count its active points on finitely many
rows and condition on $\cI$. By monotone convergence, the conditional expectation
of the total count is $a=\sum_h(p_\colB+p_\colC+p_\colD)(h)$. On each invariant set
$\{a\le j\}$ the count has integral at most $j$, so it is finite almost surely where
$a<\infty$. Thus on $Y_1\cap Z_0(T)$ almost surely every such line has finitely many
active points, and Lemma~\ref{lem:transversal} applies. This proves (a), and (b) on $Y_1$.

\emph{Step 2.} \emph{If $\colB,\colC$ are confined to a common row of a tricolored $\Phi$ then
$\sum_hp_\colD(h)=\infty$ almost surely on $Z_0(T)$.} Otherwise, on an invariant event of positive
measure, every line not parallel to the rows carries finitely many $\colD$ and at most one $\colB$ and one
$\colC$, contradicting Lemma~\ref{lem:transversal}.

\emph{Step 3: the odd event with $\colB,\colC$ confined to a row.} Translating by a multiple of $z$ we
may assume it is the row $k$. On $\Odd$ the line of the configuration containing exactly one $\colB$,
one $\colC$ and a point of color $\colA$ (Lemma~\ref{lem:odd}) must be this row, and the line containing one
$\colB$, one $\colD$ and an $\colA$ meets the row only in its $\colB$; so $\colA,\colB,\colC$ occur on the row $k$ and
$\colA$ occurs off it. Suppose this part of $\Odd$ met $Z_0(T)$ in positive measure. Then there are $a>0$,
$r_*\ne0$ and an invariant event of positive measure on which $\colD$ occurs, $\colB,\colC$ are confined to
the row $k$, and
\[
     p_\colA(0),\ p_\colB(0),\ p_\colC(0),\ p_\colA(r_*)\ \ge a .
\]
Fix a large number $\Theta$. Enumerate $\kx$ as $r_1=r_*,r_2,\dots$. By Step~2 there is, almost surely,
a first $m$ with $\sum_{i\le m}p_\colD(r_i)\ge\Theta$; restrict to an invariant event of positive measure on
which $m$ is constant and condition $\mu$ on it. Then $\Theta\le\sum_{i\le m}p_\colD(r_i)\le\Theta+1$.

Apply Lemma~\ref{lem:fluct} to the arrays
\[
     U_{i1}(s)=U_{i2}(s)=\chi(s),\qquad U_{i3}(s)=\chi(r_iz+s),
\]
with $q_{i1}=q_{i2}=p_\bullet(0)$ and $q_{i3}=p_\bullet(r_i)$. Hypothesis \eqref{eq:profile} holds along
F\o lner sets by Lemma~\ref{lem:met}, uniformly in $s_0$ by invariance. For a shift $d\in k^4$ the
entries $U_{ij}((L_id)_j)$ are the colors of the labels \eqref{eq:rowsXYZ} with
$(w,u,u',b)=(d_0,d_1,d_2,z+d_3)$, so by Lemma~\ref{lem:quartets} the four patterns \eqref{eq:patterns}
never all occur among the rows $(U_{ij}(0))_j$, for any shift, hence also for the law of
Lemma~\ref{lem:fluct}. Under that law, each of the patterns $(\colB,\colC,\colD)$, $(\colA,\colC,\colD)$,
$(\colB,\colA,\colD)$ has $a^2\Theta\le\sum_iQ_i\le\Theta+1$, so it is absent with probability at most
$3(\Theta+1)/(a^4\Theta^2)$ by \eqref{eq:missing}. The pattern $(\colB,\colC,\colA)$ occurs at $i=1$ with
probability $\bE Q_1\ge a^3$ by \eqref{eq:fluct}, and then one of the other three is absent. So
$a^3\le9(\Theta+1)/(a^4\Theta^2)$, which is false for large $\Theta$.
\end{proof}

\subsection{Consequences}
\begin{corollary}\label{cor:lonecrit}
Let $x$ be a point of a frame and $\ell_1,\ell_2$ lines through $x$. Almost surely, if $x$ is active,
its color occurs only finitely often on $\ell_1\cup\ell_2$, and the two other active colors occur on
$\ell_1\cup\ell_2$, then $\chi\in Z_0(L_x)$.
\end{corollary}
\begin{proof}
For each bound $M$ on the number of occurrences this is an $L_x$-invariant event, of finite measure
by Lemma~\ref{lem:lone}(a).
\end{proof}

\begin{corollary}\label{cor:oddgeom}
Almost surely on the part of $\Odd$ where $W_1$ has no supporting line: no active color is confined
to a line of $W_1$, and the active points of $W_1$ are not contained in the union of two lines.
\end{corollary}
\begin{proof}
Suppose $\colB$ is confined to a line $\ell$. Since $\ell$ is not a supporting line, $\colC$ and $\colD$ both
occur off $\ell$. By Proposition~\ref{prop:nofinite} there are two points $x_1\ne x_2$ of color $\colB$ on
$\ell$. The lines from $x_j$ to a point of color $\colC$ and to a point of color $\colD$ off $\ell$ meet
$\ell$ only in $x_j$, so $\chi\in Z_0(L_{x_1})\cap Z_0(L_{x_2})$ by Corollary~\ref{cor:lonecrit}. By
Lemma~\ref{lem:stab} applied to $D=L_{x_1}$, $T=T_{x_2-x_1}$, the coloring lies in $Z_0(T_{x_2-x_1})$,
contradicting Proposition~\ref{prop:noinv}(b). If all active points lay on $\ell_1\cup\ell_2$, each
color, not being confined to a line, would occur on $\ell_1$ away from $\ell_2$, against the line rule.
\end{proof}

\section{Colorings of a plane, II: dilations about the sides of a triangle}\label{sec:sides}

\subsection{The row-preserving group}
For $(r,p,q)\in\kx\times k\times k$ the element $R\mapsto q+rR((t+p)/r)$ of $\bG$ acts on $W_1$ by
$(a,b)\mapsto(a,\,rb+pa+q)$: it preserves every row and is affine on it. Let $\mathbb B$ be the group of
these maps. It contains:
\begin{itemize}
\item the \emph{shifts} $S_\ell(s)\colon(a,b)\mapsto(a,b+s\ell(a))$ for an affine function
$\ell(a)=\alpha a+\beta$; in particular $S_1=T_1$ and $S_a=V$ (the base translation);
\item for a non-horizontal line $J=\{b=\ell(a)\}$, the \emph{dilations about $J$}
\[
   D_J(r)\colon(a,b)\mapsto\bigl(a,\ \ell(a)+r(b-\ell(a))\bigr).
\]
For the line $J=y+k(t-c)$ through $y\in W_1$ one finds $\ell(a)=y(c)-ca$ and
\begin{equation}\label{eq:DJ}
     D_J(r)R(t)=(1-r)\,y(c)+r\,R\bigl(c+(t-c)/r\bigr)\qquad(R\in K).
\end{equation}
\end{itemize}
\begin{figureintro}
Figure~\ref{fig:row-dilation} illustrates the action of $D_J(r)$ on $W_1$.
\end{figureintro}
\begin{figure}[H]
\centering
\begin{tikzpicture}[x=1pt,y=1pt,sketch label]
  \foreach \y/\slope in {0/a_1,34/a,68/a_2}{
    \draw[triple,black!35] (0,\y) -- (260,\y);
    \node[left=4pt] at (0,\y) {$\slope$};
  }
  \draw[mixed line] (35.176,-12) -- (194.824,80) node[right=2pt] {$J$};
  \foreach \y/\fixed/\start in {0/56/104,34/115/174,68/174/116}{
    \draw[thick,fill=white] (\fixed,\y) circle[radius=2.55pt];
    \fill[markC] (\start,\y) circle[radius=2.3pt];
    \draw[motion] (\start,\y) -- ({2*\start-\fixed},\y);
  }
  \node[above left=3pt] at (115,34) {$\ell(a)$};
  \node[above=4pt] at (174,34) {$b$};
  \node[above=4pt] at (233,34) {$2b-\ell(a)$};
\end{tikzpicture}
\setlength{\abovecaptionskip}{5pt}
\caption[Dilation $D_J(2)$ on three rows]{Dilation $D_J(2)$ on three rows. The slope $a$ is plotted
vertically and the intercept $b$ horizontally. On each row the signed
displacement from its intersection with $J$ (open circle) doubles.}
\label{fig:row-dilation}
\end{figure}
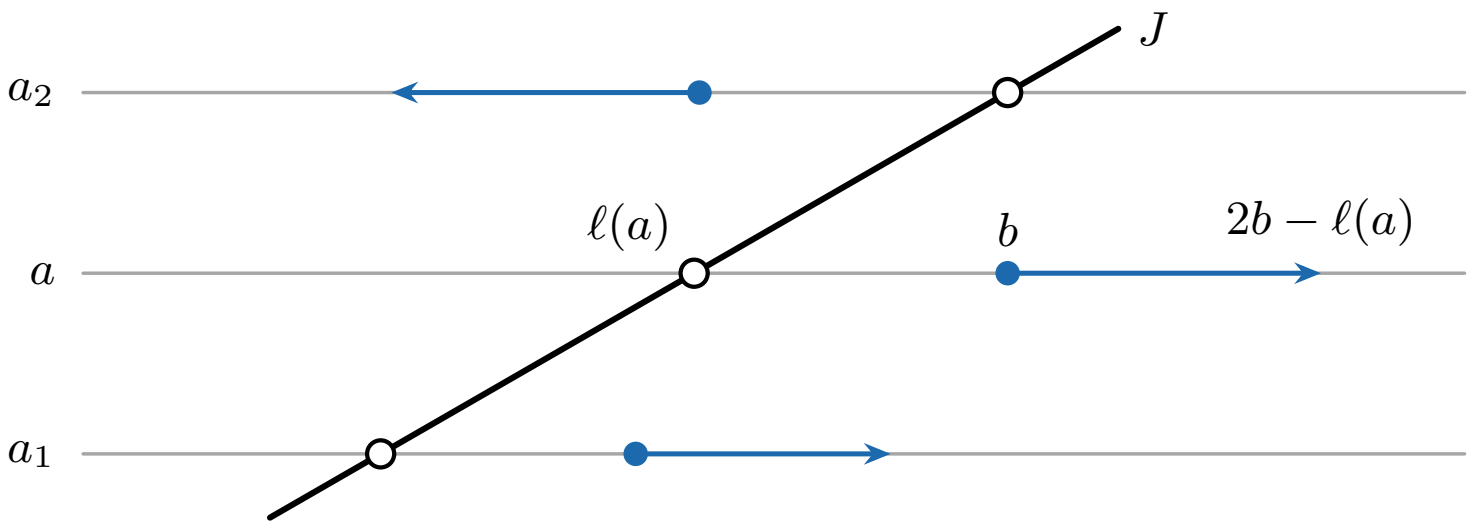

The shifts and dilations satisfy
\begin{equation}\label{eq:DJrel}
   D_J(r)S_m(s)D_J(r)^{-1}=S_m(rs),\qquad D_{J'}(r)=S_{\ell'-\ell}(1)\,D_J(r)\,S_{\ell'-\ell}(-1)
\end{equation}
for lines $J,J'$ with functions $\ell,\ell'$. Let $G_1\supset\mathbb B$ be the group of all maps
$R\mapsto h+rR(at+b)$ with $h\in W_1$, $r,a\in\kx$, $b\in k$. It preserves $W_1$, maps rows to rows and lines
to lines, and $\gamma D_J(r)\gamma^{-1}=D_{\gamma J}(r)$ for $\gamma\in G_1$.

\begin{definition}
For a coloring $\chi$ let
\[
   \cU(\chi)=\{0\}\cup\{u\in K^\times:\chi\in Z(T_u)\},\qquad
   \mathcal S(\chi)=\{\ell:\chi\in Z(S_\ell)\}\cup\{0\}.
\]
\end{definition}
\begin{lemma}\label{lem:Uspace}
Almost surely $\cU(\chi)$ is a $k$-linear subspace of $K$ and $\mathcal S(\chi)$ is a linear subspace of the
two-dimensional space of affine functions. If $g\in\bG$ is $R\mapsto hR+b$ then $\cU(g\chi)=h\,\cU(\chi)$;
if $g$ is a substitution then $\cU(g\chi)=g(\cU(\chi))$.
\end{lemma}
\begin{proof}
The actions $T_u$, $u\in K^\times$, commute. By Lemma~\ref{lem:joint} and the remark after it, on
$Z(T_u)\cap Z(T_{u'})$ there is a positive vector continuous for $T_{au+bu'}$. There are countably many
$u,u'$. The same argument applies to the shifts. The transformation rule follows from
$gT_u(s)g^{-1}=T_{hu}(s)$, resp.\ $T_{g(u)}(s)$.
\end{proof}

\begin{lemma}[Pencil dichotomy]\label{lem:pencil0}
Almost surely the set of affine functions $\ell$ such that $\chi\in Z(D_J)$ for the line
$J=\{b=\ell(a)\}$ is empty or a coset of $\mathcal S(\chi)$. Consequently, either $\chi\in Z(D_J)$ for all non-horizontal lines $J$ and then
$\mathcal S(\chi)$ is everything; or the lines $J$ with $\chi\in Z(D_J)$ all pass through one point of
the projective plane (they form part of a pencil, possibly of parallel lines).
\end{lemma}
\begin{proof}
By \eqref{eq:DJrel} and Lemma~\ref{lem:centres} with $D=D_J$, $T=S_{\ell'-\ell}$: if $\chi\in Z(D_J)\cap Z(D_{J'})$
then $\ell'-\ell\in\mathcal S(\chi)$, and if $\chi\in Z(D_J)$ and $\ell'-\ell\in\mathcal S(\chi)$ then
$\chi\in Z(D_{J'})$. A coset $\ell_0+km$ consists of the lines through the point where $m$ vanishes, or of
parallel lines if $m$ is constant.
\end{proof}

\subsection{A side of every tricolored triangle is good}
Let $\Rtri=R_{\{0,1,t\}}$, an event of mass $1$. The triangle $0,1,t$ has the non-horizontal sides
$kt$ and $1+k(t-1)$, through $t$ and $0$, resp.\ $1$. We write
\[
     D_0=D_{kt},\qquad D_1=D_{1+k(t-1)}
\]
for the dilations about these two lines; by \eqref{eq:DJ},
$D_0(r)R(t)=rR(t/r)$ and $D_1(r)R(t)=1-r+rR\bigl(1+(t-1)/r\bigr)$.

By \eqref{eq:forward}, for $r\ne0$ the vector $D_0(r)\ind_{\Rtri}$ is the indicator of $R_{\{0,r,t\}}$,
and $D_1(r)\ind_{\Rtri}$ is the indicator of $R_{\{1-r,1,t\}}$. Expanding the squared norms in the
energies of $\ind_{\Rtri}$ therefore amounts to computing the masses of the intersections of two such
triangle events. This is how the exact value in part (a) of the next proposition arises.

\begin{proposition}\label{prop:goodside}
\begin{enumerate}
\item[\textup{(a)}] \emph{Exact identity.} For $D=D_0$ and for $D=D_1$, and every nonempty
finite $F\subset k$,
\[
     E_2(F;D,\ind_{\Rtri})=\tfrac13\bigl(1-\abs F^{-2}\bigr).
\]
\item[\textup{(b)}] \emph{Good side.} Almost surely every tricolored triangle in $W_1$ has a
non-horizontal side $J$ with $\chi\in Z(D_J)$.
\end{enumerate}
\end{proposition}
\begin{proof}
For $i\ne j$ in $k$ let $g_{ij}\in\mathbb B$ be the map $(a,b)\mapsto(a,(j-i)b+i(1-a))$, that is
\begin{equation}\label{eq:gij}
      g_{ij}R(t)=i+(j-i)\,R\bigl((t-i)/(j-i)\bigr).
\end{equation}
It fixes $t$ and sends $0,1$ to $i,j$. An element of $\mathbb B$ which fixes two points of a
non-horizontal line $J$ is a dilation about $J$. Hence, for distinct $i,j,l$,
\begin{equation}\label{eq:gijD}
    g_{il}=g_{ij}\,D_0\bigl(\tfrac{l-i}{j-i}\bigr),\qquad g_{ij}=g_{lj}\,D_1\bigl(\tfrac{j-i}{j-l}\bigr):
\end{equation}
the map $g_{ij}^{-1}g_{il}$ fixes $0$ and $t$ and sends $1$ to $(l-i)/(j-i)$, and $g_{lj}^{-1}g_{ij}$ fixes $1$
and $t$ and sends $0$ to $(i-l)/(j-l)=1-(j-i)/(j-l)$. Consequently, for a vector $f$, a finite set
$F\subset k$ with $N$ elements, and fixed $j_0\ne i$, resp.\ $l_0\ne j$, we have (with the convention
$D(0)=0$)
\begin{align*}
  \sum_{j\in F\setminus\{i\}}g_{ij}f&=g_{ij_0}D_0\bigl(\tfrac1{j_0-i}\bigr)\sum_{j\in F}D_0(j-i)f,\\
  \sum_{i\in F\setminus\{j\}}g_{ij}f&=g_{l_0j}D_1\bigl(\tfrac{-1}{j-l_0}\bigr)\sum_{i\in F}D_1(i-j)f .
\end{align*}
The operators in front of the sums are unitary, so
\begin{equation}\label{eq:energyid}
  \sum_{i\in F}\Bigl\lVert\sum_{j\in F\setminus\{i\}}g_{ij}f\Bigr\rVert^2=N^3E_2(F;D_0,f),\qquad
  \sum_{j\in F}\Bigl\lVert\sum_{i\in F\setminus\{j\}}g_{ij}f\Bigr\rVert^2=N^3E_2(F;D_1,f).
\end{equation}

(a) Let $e_{ij}=g_{ij}\ind_{\Rtri}=\ind_{R_{\{i,j,t\}}}$ (by \eqref{eq:forward}); note $e_{ij}=e_{ji}$. For distinct
$i,j,l$ we claim
\[
     e_{ij}e_{il}+e_{ji}e_{jl}+e_{li}e_{lj}=\ind_{R_{\{i,j,l,t\}}}.
\]
Indeed the collinear points $i,j,l$ never carry three active colors. So on $R_{\{i,j,l,t\}}$ they carry
exactly two colors, $t$ carries the third, and exactly one of $i,j,l$ differs in color from the
other two; if it is $i$ then $e_{ij}e_{il}=1$ and the other products vanish. Conversely
$e_{ij}e_{il}=1$ forces this situation. Since $\nu(R_{\{i,j,l,t\}})=\nu(R_{\{i,j,t\}})=1$, for $\abs F=N$
\[
  \int\sum_{i\in F}\Bigl(\sum_{j\in F\setminus\{i\}}e_{ij}\Bigr)^2d\nu=N(N-1)+2\binom N3=\frac{N^3-N}3 .
\]
By \eqref{eq:energyid} the left side is $N^3E_2(F;D_0,\ind_{\Rtri})$. As $e_{ij}=e_{ji}$, the same sum
is $N^3E_2(F;D_1,\ind_{\Rtri})$.

(b) Let $x_1,x_2,x_3$ be a triangle in $W_1$, let $c_1,c_2,c_3$ be the three active colors in some
order, and let $W\subseteq\{\chi(x_\iota)=c_\iota,\ \iota=1,2,3\}$ have mass $\alpha>0$. We show that $W$
meets $Z(D_J)$ for some non-horizontal side $J$; this proves (b) since there are countably many
triangles. Assume the contrary. Then $P(D_J)\ind_W=0$ for these sides (Lemma~\ref{lem:lattice}(4)).

\emph{Horizontal case: two vertices on a row.} Conjugating by an element of $G_1$ we may assume
$(x_1,x_2,x_3)=(0,1,t)$. Let $\abs F=N\ge32/\alpha$ and $W_{ij}=g_{ij}W$ for $i\ne j$ in $F$; thus
$W_{ij}\subseteq\{\chi(i)=c_1,\chi(j)=c_2,\chi(t)=c_3\}$. On $\{\chi(t)=c_3\}$ let $b_1,b_2$ be the numbers of
points of $F$ of colors $c_1,c_2$, and put $b_1=b_2=0$ elsewhere. Let $e$ be the number of pairs $(i,j)$
with $\chi\in W_{ij}$, $d_i$ the number of such pairs with first entry $i$, and $d_j'$ the number with
second entry $j$. Then
\begin{equation}\label{eq:threefacts}
   \int e\,d\nu=\alpha N(N-1),\qquad e\le b_1b_2,\qquad\int b_1b_2\,d\nu\le N^2,
\end{equation}
the last because each term $\nu(\chi(i)=c_1,\chi(j)=c_2,\chi(t)=c_3)$ is at most $1$. Next, for
$2\le h\le N$,
\begin{equation}\label{eq:smallsample}
    \int_{\{b_1+b_2\le h\}}b_1b_2\,d\nu\le4hN .
\end{equation}
Keep each point of $F$ independently with probability $1/h$, obtaining $F'$. We need only consider
$b_1b_2>0$, since the integrand vanishes elsewhere. Then $\chi(t)=c_3$. If $b_1+b_2\le h$,
the probability that $F'$ contains exactly one point of color $c_1$ and exactly one of
color $c_2$ is $(b_1b_2/h^2)(1-1/h)^{b_1+b_2-2}\ge b_1b_2/(4h^2)$, and then $Q_{F'\cup\{t\}}$ holds. By
Lemma~\ref{lem:count}, $\bE\,\nu(Q_{F'\cup\{t\}})\le\bE\abs{F'}=N/h$. The sampling argument (S1) of
\S\ref{ss:five} gives \eqref{eq:smallsample}.

Take $h=\eps N\ge2$ with $\eps=\alpha/16$. By \eqref{eq:threefacts} and \eqref{eq:smallsample} the integral of
$e$ over $\{b_1+b_2>h\}$ is at least $\alpha N^2/4$. On $\{b_2>h/2\}$ we have, by Cauchy--Schwarz,
$e=\sum_{i:\chi(i)=c_1}d_i\le b_1^{1/2}(\sum_id_i^2)^{1/2}$, and
$\int_{\{b_2>h/2\}}b_1\,d\nu\le(2/h)\int b_1b_2\,d\nu\le2N/\eps$. On $\{b_1>h/2\}$ argue with $d_j'$. Together
\[
   \frac{\alpha N^2}4\le\Bigl(\frac{2N}\eps\Bigr)^{1/2}\Bigl[\Bigl(\int\sum_id_i^2\,d\nu\Bigr)^{1/2}
       +\Bigl(\int\sum_jd_j'^2\,d\nu\Bigr)^{1/2}\Bigr].
\]
Now $d_i=\sum_{j\ne i}g_{ij}\ind_W$ and $d_j'=\sum_{i\ne j}g_{ij}\ind_W$, so by \eqref{eq:energyid} the two
integrals are $N^3E_2(F;D_0,\ind_W)$ and $N^3E_2(F;D_1,\ind_W)$. Hence
\[
     E_2(F;D_0,\ind_W)+E_2(F;D_1,\ind_W)\ge\alpha^3/2^{10}\qquad(\abs F\ge32/\alpha).
\]
By Theorem~\ref{thm:tests}(1), $\norm{P(D_0)\ind_W}^2+\norm{P(D_1)\ind_W}^2>0$, a contradiction.

\emph{General case: three distinct slopes $a_1,a_2,a_3$.} Now all three sides are non-horizontal.
Let $\abs F=N\ge192/\alpha$. For $\beta\in F^3$ let $x^\beta_\iota=a_\iota t+\beta_\iota$. An element
$(a,b)\mapsto(a,rb+pa+q)$ of $\mathbb B$ is determined by the images of $x_1,x_2,x_3$, which may be
prescribed arbitrarily in the three rows as long as they are not collinear (collinear images
correspond to $r=0$). So if the points $x^\beta_\iota$ are not collinear there is a unique
$g_\beta\in\mathbb B$ with $g_\beta x_\iota=x^\beta_\iota$, and we put $W_\beta=g_\beta W$; for collinear
$\beta$ put $W_\beta=\emptyset$. At most $N^2$ triples $\beta$ are collinear. Let $b_\iota$ be the
number of points of color $c_\iota$ among $a_\iota t+F$ and $e$ the number of $\beta$ with
$\chi\in W_\beta$. As before,
\[
   \int e\,d\nu\ge\alpha(N^3-N^2),\qquad e\le b_1b_2b_3,\qquad\int b_1b_2b_3\,d\nu\le N^3,
\]
and for $2\le h\le N$
\[
     \int_{\{b_1+b_2+b_3\le h\}}b_1b_2b_3\,d\nu\le24hN^2 :
\]
keep each of the $3N$ points $a_\iota t+\beta$ ($\beta\in F$) with probability $1/h$, obtaining $F'$;
if $b_1+b_2+b_3\le h$ then $Q_{F'}$ holds with probability at least $b_1b_2b_3/(4h^3)$, while
$\nu(Q_{F'})\le\abs{F'}^2/2$ by Lemma~\ref{lem:count} and $\bE\abs{F'}^2\le3N/h+9N^2/h^2\le12N^2/h^2$.

Take $h=\eps N\ge2$ with $\eps=\alpha/96$. Then the integral of $e$ over $\{b_1+b_2+b_3>h\}$ is at
least $\alpha N^3/4$. For $\iota\in\{1,2,3\}$ and fixed $(\beta_\kappa)_{\kappa\ne\iota}$ let
$d_\iota$ be the number of values of $\beta_\iota$ with $\chi\in W_\beta$. On $\{b_1>h/3\}$ we have
$e=\sum_{\beta_2,\beta_3}d_1\le(b_2b_3)^{1/2}(\sum_{\beta_2,\beta_3}d_1^2)^{1/2}$, because $d_1$ vanishes
unless $x_2^\beta,x_3^\beta$ have the colors $c_2,c_3$; and
$\int_{\{b_1>h/3\}}b_2b_3\,d\nu\le(3/h)\int b_1b_2b_3\,d\nu\le3N^2/\eps$. Arguing in the same way on
$\{b_2>h/3\}$ and $\{b_3>h/3\}$ we get
\[
  \frac{\alpha N^3}4\le\Bigl(\frac{3N^2}\eps\Bigr)^{1/2}\sum_{\iota=1}^3\Bigl(\int
     \sum_{(\beta_\kappa)_{\kappa\ne\iota}}d_\iota^2\,d\nu\Bigr)^{1/2},
\]
and hence
\[
  \sum_{\iota=1}^3\int\sum_{(\beta_\kappa)_{\kappa\ne\iota}}d_\iota^2\,d\nu\ \ge\ \frac{\alpha^3N^4}{2^{14}} .
\]

It remains to express these integrals as energies. Consider $\iota=1$, and let $J$ be the side
through $x_2,x_3$, the graph of the affine function $\ell$. Write $x_1=a_1t+b_1^0$ and
$\delta_0=b_1^0-\ell(a_1)\ne0$. Fix $\beta_2,\beta_3\in F$ and let $g\in\mathbb B$ be the shift which maps
$x_2,x_3$ to $x_2^\beta,x_3^\beta$. The line $gJ$ through $x_2^\beta,x_3^\beta$ meets the row $a_1$ at the
intercept $\lambda\beta_2+(1-\lambda)\beta_3$, where $\lambda=(a_3-a_1)/(a_3-a_2)\notin\{0,1\}$. Put
\[
      \delta=\beta_1-\lambda\beta_2-(1-\lambda)\beta_3 ,
\]
so that $\beta$ is collinear exactly when $\delta=0$. If $\delta\ne0$, the map $g^{-1}g_\beta$ fixes
$x_2$ and $x_3$, so it is a dilation about $J$; it moves $x_1$ to the point of its row at
displacement $\delta$ from $J$, so its ratio is $\delta/\delta_0$. Thus
\[
     \ind_{W_\beta}=g\,D_J(\delta/\delta_0)\ind_W=g\,D_J(1/\delta_0)\,D_J(\delta)\ind_W,
\]
and with the convention $D_J(0)=0$ this also holds for $\delta=0$. The unitary operator
$g\,D_J(1/\delta_0)$ does not depend on $\beta_1$. Therefore
\[
  \int\sum_{\beta_2,\beta_3}d_1^2\,d\nu=\sum_{\beta_2,\beta_3\in F}\Bigl\lVert\sum_{\beta_1\in F}
     D_J\bigl(\beta_1-\lambda\beta_2-(1-\lambda)\beta_3\bigr)\ind_W\Bigr\rVert^2=N^4E_{3,\lambda}(F;D_J,\ind_W).
\]
The same holds for $\iota=2,3$ with the other two sides and the corresponding constants
$\lambda$. So the sum of three energies of $\ind_W$, for the dilations about the three sides, is
at least $\alpha^3/2^{14}$ for all $F$ with $\abs F\ge192/\alpha$, and Theorem~\ref{thm:tests}(1) gives
\[
    \sum_J\norm{P(D_J)\ind_W}^2\ge\alpha^3/2^{14}>0,
\]
the sum being over the three sides. This is a contradiction.
\end{proof}

\subsection{Confinement}
\begin{proposition}[Confinement]\label{prop:conf}
Let $\Phi=b_0+hW_1$ be a frame, $\ell$ a line of $\Phi$ with direction $u$. Almost surely, if $\Phi$ is
tricolored, $\ell$ is a supporting line, and both confined colors occur at least twice, then
\begin{enumerate}
\item $\ell$ is the only supporting line of $\Phi$;
\item $\cU(\chi)\cap hW_1=ku$;
\item $\chi\in Z(L_y)$ for every $y\in\ell$.
\end{enumerate}
\end{proposition}
\begin{proof}
(1) Two supporting lines have a confined color in common, and that color occurs twice.

(3) By a target affine map we may assume $\ell=k$, so $\Phi=k+kx_0$ with $x_0$ of degree one. Let
$\colC,\colD$ be confined. It suffices to prove: \emph{for every $y,z\in k$, almost surely on the event
that moreover $\chi(y)=\colC$, $\chi(z)=\colD$, we have $\chi\in Z(L_y)\cup Z(L_z)$.} Indeed then all points of
color $\colC$, or all points of color $\colD$, are centers $y$ with $\chi\in Z(L_y)$; taking two of them,
$y\ne y'$, Lemma~\ref{lem:centres} (with $D=L_y$, $T=T_{y'-y}$) gives $1\in\cU(\chi)$ and then
$\chi\in Z(L_{y''})$ for all $y''\in k$.

By a target affine map over $k$ let $y=0$, $z=1$. Let $x\in\Phi\setminus k$ and let $W$ be a set of
mass $\alpha>0$ contained in the event above intersected with $\{\chi(x)=\colB\}$; we show that $W$ meets
$Z(L_0)\cup Z(L_1)$. For $i\ne j$ in a set $F$ of $N\ge64/\alpha$ constants let $\tau_{ij}R=i+(j-i)R$,
$W_{ij}=\tau_{ij}W$ and $x_{ij}=\tau_{ij}x=i+(j-i)x=j+(j-i)(x-1)$. Let $b_1,b_2$ be the numbers of points of
$F$ of colors $\colC,\colD$, and $e,d_i,d_j'$ as in the previous proof. Let $A_i$ be the event that
$\chi(i)=\colC$, some $x_{ij}$ has color $\colB$, and no point of the ray $i+\kx x$ has color $\colC$; and
$A_j'$ the event that $\chi(j)=\colD$, some $x_{ij}$ has color $\colB$ and no point of $j+\kx(x-1)$ has
color $\colD$. Then $d_i\le b_2\ind_{A_i}$ and $d_j'\le b_1\ind_{A_j'}$, and for $2\le h\le N$
\begin{equation}\label{eq:confsample}
   \int_{A_i\cap\{b_1+b_2\le h\}}b_2\,d\nu\le4h,\qquad\int_{A_j'\cap\{b_1+b_2\le h\}}b_1\,d\nu\le4h .
\end{equation}
For the first, keep each point of $F\setminus\{i\}$ with probability $1/h$, obtaining $F'$, and let
$Y=F'\cup\{x_{ij}:j\in F\setminus\{i\}\}$. On $A_i\cap\{b_1+b_2\le h\}$, with probability at least $b_2/(4h)$ the
set $F'$ contains exactly one point of color $\colD$ and none of color $\colC$; then $i$ is the only
point of its color in $Y\cup\{i\}$ while $\colB$ and $\colD$ occur on $Y$. Since $Y$ lies on the two rays
$i+\kx$ and $i+\kx x$ and $x$ has degree one, Lemma~\ref{lem:lone}(b) bounds the mass of this event by
$1$.

By \eqref{eq:confsample}, $\int_{\{b_1+b_2\le h\}}e\,d\nu\le4hN$, and (taking $h=N$ there)
$\int_{\{b_2>h/2\}}\#\{i:\chi\in A_i\}\,d\nu\le8N^2/h$. With $h=\eps N$, $\eps=\alpha/32$, the Cauchy--Schwarz
argument of Proposition~\ref{prop:goodside} gives
$\int(\sum_id_i^2+\sum_jd_j'^2)\,d\nu\ge c(\alpha)N^3$. Since $\tau_{il}=\tau_{ij}L_0(\frac{l-i}{j-i})$ and
$\tau_{ij}=\tau_{lj}L_1(\frac{j-i}{j-l})$, this is a lower bound for
$E_2(F;L_0,\ind_W)+E_2(F;L_1,\ind_W)$, and Theorem~\ref{thm:tests}(1) shows that $W$ meets
$Z(L_0)\cup Z(L_1)$.

(2) We have seen $u\in\cU(\chi)$. Let $u'\in hW_1\setminus ku$ and let $E$ be the event of the
proposition. For $s\ne0$, $T_{u'}(s)E$ is the corresponding event for the distinct line $\ell+su'$, so it is disjoint from
$E$ by (1). By Lemma~\ref{lem:rec}, $E$ is disjoint from $Z(T_{u'})$. As $\cU(\chi)\cap hW_1$ is a linear
space, it equals $ku$.
\end{proof}

\section{Frames: supporting lines and regular planes}\label{sec:frames}

\subsection{The set $\Om_*$ and the basic dichotomy}
Let
\[
      \Om_*=\Om\setminus\bigcup_{p\in K}Z_0(L_p).
\]
It is $\bG$-invariant, because $\bG$ permutes the groups $L_p$ by conjugation.

\begin{proposition}\label{prop:regular}
Almost surely every odd event $\Odd$ is contained in $\Om_*$. Almost surely for $\chi\in\Om_*$ and every
tricolored frame $\Phi$:
\begin{enumerate}
\item each active color occurs infinitely often on $\Phi$;
\item if $\Phi$ has a supporting line then it is unique and Proposition~\ref{prop:conf} applies to it;
\item if $\Phi$ has no supporting line then no active color is confined to a line of $\Phi$, the
active points of $\Phi$ do not lie on two lines, and in coordinates in which $\Phi=W_1$:
\begin{enumerate}
\item[\textup{(i)}] $\chi\in Z(D_J)$ for every non-horizontal line $J$, and $\chi\in Z(S_\ell)$ for every $\ell$; in
particular $1\in\cU(\chi)$ and $\chi\in Z(V)$;
\item[\textup{(ii)}] $\chi\notin Z_0(T_u)$ for $u\in W_1\setminus\{0\}$ and $\chi\notin Z_0(D_J)$ for every $J$.
\end{enumerate}
\end{enumerate}
\end{proposition}
\begin{proof}
\emph{Step A.} Let $\chi\in\Om_*$ and let $\Phi$ be tricolored. If $x$ is active and $y,z$ are points of
the two other active colors, then the color of $x$ occurs infinitely often on the lines $xy$ and
$xz$ together; otherwise $\chi\in Z_0(L_x)$ by Corollary~\ref{cor:lonecrit}. This gives (1), and then (2)
by Proposition~\ref{prop:conf}. Assume there is no supporting line. If a color, say $\colB$, were
confined to a line $\ell$, then $\colC$ and $\colD$ would both occur off $\ell$, and for $x\in\ell$ of color
$\colB$ the lines to those points would contain only one point of color $\colB$. If the active points lay
on $\ell_1\cup\ell_2$, each active color would occur on $\ell_1\setminus\ell_2$, against the line rule.

\emph{Step B.} Let $W_1$ be tricolored, with no active color confined to a line and the active points not
on two lines. (This holds in the situation of (3), and on $\Odd$ when $W_1$ has no supporting line, by
Corollary~\ref{cor:oddgeom}.) By Proposition~\ref{prop:goodside}(b) some non-horizontal line $J$ has
$\chi\in Z(D_J)$. Suppose not all do. By Lemma~\ref{lem:pencil0} all such lines pass through one point
$p$ of the projective plane. Each active color occurs on at least two lines through $p$ at points
different from $p$, and together the active points different from $p$ occupy at least three such
lines. By Hall's marriage theorem \cite{hall1935representatives} there are three distinct lines through $p$ and on them points
$x_\colB,x_\colC,x_\colD\ne p$ of the three colors. No side of this triangle passes through $p$,
contradicting Proposition~\ref{prop:goodside}(b). So $\chi\in Z(D_J)$ for all $J$ and
$\mathcal S(\chi)$ is everything, which is (i). Proposition~\ref{prop:noinv}(a) gives
$\chi\notin Z_0(T_u)$. By \eqref{eq:DJrel} $D_J$ scales $S_1=T_1$, so
$Z_0(D_J)\cap Z(T_1)\subseteq Z_0(T_1)$ by Lemma~\ref{lem:contract}; hence $\chi\notin Z_0(D_J)$.

\emph{Step C: $\Odd\subseteq\Om_*$.} Let $\chi\in\Odd$. If $W_1$ has no supporting line, Step B gives
$1\in\cU(\chi)$. If it has one, the confined colors occur infinitely often by
Proposition~\ref{prop:nofinite} and Proposition~\ref{prop:conf} gives a direction $u\in\cU(\chi)\cap W_1$.
In both cases there is $u\in W_1\setminus\{0\}$ with $\chi\in Z(T_u)$. Every $L_p$ scales $T_u$, so
$Z_0(L_p)\cap Z(T_u)\subseteq Z_0(T_u)$ by Lemma~\ref{lem:contract}, and $Z_0(T_u)$ is disjoint from $\Odd$
by Proposition~\ref{prop:noinv}(b).
\end{proof}

\begin{definition}
For $\chi\in\Om_*$ a tricolored frame is \emph{regular} if it has no supporting line.
\end{definition}
\begin{figureintro}
So a coloring in $\Odd$ is of one of two kinds: either $W_1$ is regular, or $W_1$ has a (unique)
supporting line (Figure~\ref{fig:two-frames}). Regular planes will be shown to carry a $v$-adic structure. Planes with a
supporting line will be reduced to regular ones by a change of frame
(Proposition~\ref{prop:fromsupport}).
\end{figureintro}
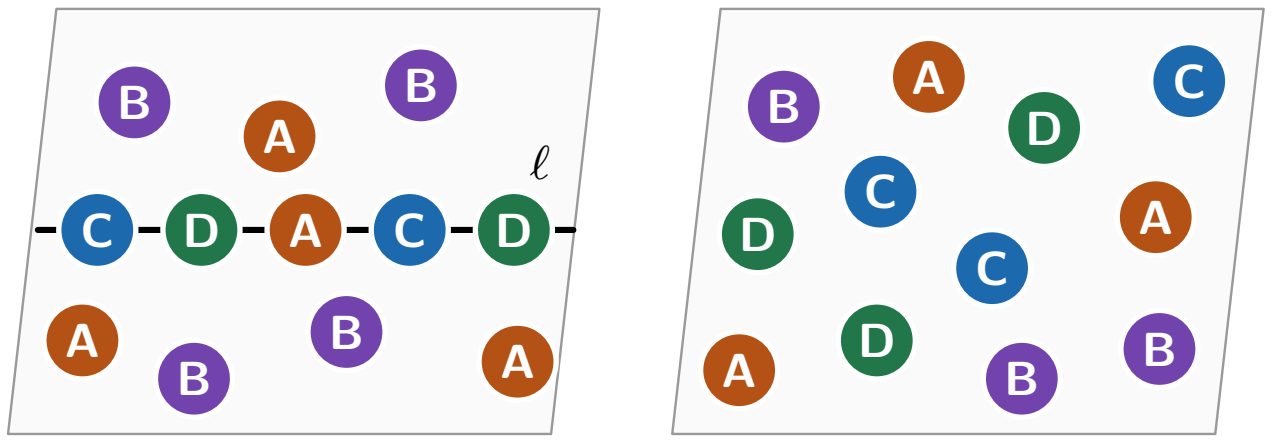
\begin{figure}[H]
\centering
\begin{minipage}[c]{.66\linewidth}
\centering
\begin{tikzpicture}[x=0.7pt,y=0.8pt,sketch label]
  \foreach \offset in {0,125}{
    \begin{scope}[xshift=\offset pt]
      \draw[plane boundary,fill=black!2] (0,0) -- (146,0) -- (159,100)
        -- (13,100) -- cycle;
    \end{scope}
  }
  \draw[mixed line] (8,48) -- (152,48);
  \node at (143,64) {$\ell$};
  \foreach \i/\j/\c in {24/48/C,52/48/D,80/48/A,108/48/C,136/48/D,
      34/78/B,73/70/A,111/82/B,137/17/A,91/24/B,50/13/B,20/22/A}
    \node[colored point=\c] at (\i,\j) {\c};
  \node at (79,-15) {(a) Supporting line $\ell$};
  \begin{scope}[xshift=125pt]
    \foreach \i/\j/\c in {30/77/B,69/84/A,100/72/D,139/83/C,
        23/47/D,56/57/C,86/39/C,130/51/A,
        18/15/A,55/22/D,94/13/B,131/20/B}
      \node[colored point=\c] at (\i,\j) {\c};
    \node at (79,-15) {(b) Regular plane};
  \end{scope}
\end{tikzpicture}
\end{minipage}\hfill
\begin{minipage}[c]{.315\linewidth}
\setlength{\captionindent}{0pt}
\setlength{\abovecaptionskip}{0pt}
\caption[A supporting line and a regular plane]{The alternatives in Proposition~\ref{prop:regular}, shown
schematically. In (a) all $\colC$ and $\colD$ points lie on $\ell$.
In (b) each active color has three noncollinear representatives.}
\label{fig:two-frames}
\end{minipage}
\end{figure}

\subsection{A supporting line gives invariance in the base}
The substitutions $t\mapsto at+b$ form the \emph{base affine group}; it is generated by $V$ and the
dilations $U_c$, with $U_c=V(-c)U_0V(c)$ and $U_0(r)V(s)U_0(r)^{-1}=V(rs)$. For $c\in k$ let
\[
      J_c=k+\frac k{t-c}=\frac1{t-c}\,W_1 ,
\]
a frame containing the line $k$ of constants.

\begin{lemma}\label{lem:base}
Let $\chi\in\Om_*$.
\begin{enumerate}
\item[\textup{(a)}] If $W_1$ is tricolored with supporting line $k$, then $\chi$ lies in the invariant
support $Z_0$ of the base affine group.
\item[\textup{(b)}] If $J_0$ is tricolored with supporting line $k$, then $\chi\in Z(V)$ and
$\chi\in Z(U_c)$ for every $c\in k$. If in addition some $z\in k$ of a confined color and some
$\beta\in\kx$ are such that $z+\beta/t$ has the third color, then $\chi$ lies in the invariant support
of the base affine group.
\end{enumerate}
\end{lemma}
\begin{proof}
Let $\colC,\colD$ be the confined colors, $y,z\in k$ points of these colors and $x$ a point of color
$\colB$ of the plane off $k$. Consider
\[
  E_y=\{\chi(y)=\colC,\ \chi(z)=\colD,\ \colB\text{ occurs on the ray }y+\kx(x-y),\ \colC\text{ does not}\},
\]
and the event $E_z$ defined in the same way with the roles of $(y,\colC)$ and $(z,\colD)$ exchanged. Both
events contain our coloring, and both have mass at most $1$ by Lemma~\ref{lem:lone}(b).

(a) Here $x$ is a non-constant polynomial of degree one. Let $c_y$ be the root of $x-y$. The dilation
$U_{c_y}$ fixes the constants and multiplies $x-y$ by constants, so it preserves $E_y$; hence
$\chi\in Z_0(U_{c_y})$. Similarly $\chi\in Z_0(U_{c_z})$ with $c_z\ne c_y$ the root of $x-z$. Apply
Lemma~\ref{lem:stab} with $D=U_{c_y}$, $T=V$.

(b) \emph{Claim 1: if $J_c$ contains a point of color $\colB$ then $\chi\in Z(U_c)$.} The frame $J_c$ is
tricolored, so all three active color classes on it are infinite (Proposition~\ref{prop:regular}(1)).
Multiplication by $t-c$ maps $J_c$ to $W_1$, the line $k$ to the non-horizontal line $L=k(t-c)$, and
conjugates $U_c$ to $D_L$ by \eqref{eq:DJ}. Let $\chi'$ be the transformed coloring; we must show
$\chi'\in Z(D_L)$. If not, the lines $J$ with $\chi'\in Z(D_J)$ pass through one point $p$
(Lemma~\ref{lem:pencil0}). Choose a point $x'\ne p$ of color $\colB$ (it is not on $L$) and points $y',z'$ of
$L$ of colors $\colC,\colD$ outside the line $x'p$. The triangle $x'y'z'$ has the side $L$ and two sides
not through $p$, contradicting Proposition~\ref{prop:goodside}(b).

\emph{Claim 2: for some $c\ne0$ the frame $J_c$ contains a point of color $\colB$.} Write $x=a+b/t$ with
$b\ne0$.

(i) For $u\in k\setminus\{z\}$ let $E_z(u)$ be the event $E_z$ with $u$ in place of $y$. Then
$L_z(r)E_z(u)=E_z(z+r(u-z))$, and on the event under consideration $\ind_{E_z(u)}=[\chi(u)=\colC]$ for all $u$.
By Lemma~\ref{lem:met} the averages $\sum_u\theta_n(u)\ind_{E_z(u)}$ converge in $L^2$ to
$P_0(L_z)\ind_{E_z(y)}$, which vanishes on $\Om_*$. Hence along a subsequence (see (S3) in \S\ref{ss:five})
$\theta_n\{u:\chi(u)=\colC\}\to0$ almost surely, and likewise for $\colD$. As $\colB$ does not occur on $k$ and
the $\theta_n$ are asymptotically invariant, along a subsequence, for every affine bijection
$\varphi$ of $k$,
\begin{equation}\label{eq:freqA}
       \theta_n\{\lambda\in k:\ \chi(\varphi(\lambda))\ne\colA\}\longrightarrow0 .
\end{equation}
(ii) For $\lambda\in k\setminus\{0,1\}$ put
\[
   P_\lambda=x+\frac{(y-x)(z-x)}{\lambda(z-x)+(1-\lambda)(y-x)},\qquad\text{so}\quad
   \frac1{P_\lambda-x}=\frac\lambda{y-x}+\frac{1-\lambda}{z-x}.
\]
Thus $x,y,z,P_\lambda$ have constant cross-ratio and $P_\lambda$ is active by the quartet rule.

(iii) By Proposition~\ref{prop:conf}(3), $\chi\in Z(L_z)$. By Lemma~\ref{lem:rec} applied to the event
$\{\chi(x)=\colB\}$ there is $r\in k\setminus\{0,1\}$ such that $x_r:=x+r(z-x)$ has color $\colB$.

(iv) Let $\mu=1-r(1-\lambda)$ and $w=\mu y+(1-\mu)z\in k$. Then
\begin{equation}\label{eq:lammu}
    \frac{(P_\lambda-z)(w-x_r)}{(P_\lambda-x_r)(w-z)}=\frac\lambda\mu .
\end{equation}
Indeed, with $Y=y-x$, $Z=z-x$ and $N=\lambda Z+(1-\lambda)Y$ we have $P_\lambda-x=YZ/N$, hence
$P_\lambda-z=\lambda Z(Y-Z)/N$ and $P_\lambda-x_r=Z(\mu Y-r\lambda Z)/N$, while
$w-x_r=\mu Y-r\lambda Z$ and $w-z=\mu(Y-Z)$. So for all but finitely many $\lambda$ the points
$P_\lambda,z,x_r,w$ form a constant quartet. They have
colors $?,\colD,\colB,\chi(w)$. If $\chi(w)=\colA$ then $P_\lambda$ is not $\colC$. Since $\lambda\mapsto w$ is an
affine bijection, \eqref{eq:freqA} gives $\theta_n\{\lambda:\chi(P_\lambda)=\colC\}\to0$. Exchanging the roles
of $(y,\colC)$ and $(z,\colD)$ gives the same for $\colD$. So $P_\lambda$ has color $\colB$ for some $\lambda$ with
$w_\lambda:=y+\lambda(z-y)\ne a$.

(v) For such $\lambda$ one has $P_\lambda\in J_c\setminus k$ with $c=b/(w_\lambda-a)\ne0$. Indeed
$y-x=((y-a)t-b)/t$, $z-x=((z-a)t-b)/t$ and $\lambda(z-x)+(1-\lambda)(y-x)=((w_\lambda-a)t-b)/t$, so
\[
    P_\lambda=a+\frac bt+\frac{((y-a)t-b)((z-a)t-b)}{t\,((w_\lambda-a)t-b)} .
\]
This function is finite at $t=\infty$, its residue at $t=0$ is $b+b^2/(-b)=0$, and it has a simple
pole at $t=c$, because the numerator vanishes at $c$ only if $w_\lambda\in\{y,z\}$, that is,
$\lambda\in\{0,1\}$.

\emph{Conclusion.} By Claims 1 and 2, $\chi\in Z(U_0)\cap Z(U_c)$ with $c\ne0$. By
Lemma~\ref{lem:centres} (with $D=U_0$, $T=V$) $\chi\in Z(V)$ and then $\chi\in Z(U_{c'})$ for all $c'$.
For the last assertion let $x=z+\beta/t$. Then $E_z$ is invariant under $U_0$, since $U_0(r)$ maps $1/t$
to $r/t$; so $\chi\in Z_0(U_0)$. Lemma~\ref{lem:contract} gives $\chi\in Z_0(V)$, and the projections onto
the $U_0$-invariant and the $V$-invariant vectors commute (Lemma~\ref{lem:commute}), so their product
projects onto vectors invariant under the whole base affine group and is positive at $\chi$.
\end{proof}

\subsection{The quadratic fourth point and the second plane}\label{ss:quad}
Let $x,y,z\in W_1$ be non-collinear with three distinct slopes $s_x,s_y,s_z$. Put
\begin{equation}\label{eq:quad}
   \lambda=\frac{s_x-s_y}{s_z-s_y},\qquad w=y+\lambda(z-y),\qquad P=P(x,y,z)=x+\frac{(y-x)(z-x)}{w-x}.
\end{equation}
Here $w$ is the point of the line $yz$ with the slope of $x$, so $w-x$ is a nonzero constant.
\begin{lemma}\label{lem:quad}
\begin{enumerate}
\item $P$ is a polynomial of degree exactly two, and $x,y,z,P$ have constant cross-ratio.
\item Among all $Q\in K\setminus\{x,y,z\}$ such that $x,y,z,Q$ have constant cross-ratio, $P$ is the
unique polynomial. In particular $P(x,y,z)$ is symmetric in $x,y,z$.
\item $P-y=(1-\lambda)(z-y)(y-x)/(w-x)$. Hence $P$ lies in the frame
\begin{equation}\label{eq:second}
      \Phi_2=y+(z-y)W_1 ,
\end{equation}
and in the coordinate $(R-y)/(z-y)$ of $\Phi_2$ the points $y,z,P$ become $0$, $1$ and a polynomial of
degree one.
\end{enumerate}
\end{lemma}
\begin{proof}
(1) $w-x=\lambda(z-x)+(1-\lambda)(y-x)$, so $1/(P-x)=\lambda/(y-x)+(1-\lambda)/(z-x)$: after inversion
about $x$ the fourth point is a constant affine combination of the other two. (2) The points $Q$ in
question are $Q_{\lambda'}=x+(y-x)(z-x)/(\lambda'(z-x)+(1-\lambda')(y-x))$ with $\lambda'\in k\setminus\{0,1\}$.
If the denominator is not constant it has a root. At this root neither $y-x$ nor $z-x$ vanishes
(if one of them did, so would the other, and $x,y,z$ would be collinear), so $Q_{\lambda'}$ has a
pole. The denominator is constant only for
$\lambda'=\lambda$. The set of such $Q$ does not depend on the order of $x,y,z$. (3)
$P-y=(y-x)\bigl((z-x)-(w-x)\bigr)/(w-x)$ and $z-w=(1-\lambda)(z-y)$; note that $y-x$ has degree
exactly one.
\end{proof}

If $x,y,z$ are tricolored then $P$ is active by the quartet rule, so $P$ has the color of one of
the vertices. By symmetry we may \emph{name the vertices so that $\chi(P)=\chi(x)$}. Then $y,z,P$ is a
tricolored triangle of the \emph{second plane} $\Phi_2$, and $y,z$ lie on a row of $\Phi_2$.

\begin{figureintro}
For example, take $x=1+t$, $y=0$ and $z=2t$ as in Figure~\ref{fig:second-plane}.
Then $\lambda=1/2$, $w=t$ and $P=t+t^2$. In the coordinate $R/(2t)$ of
the second plane the new triangle has vertices $0,1,(1+t)/2$.
\end{figureintro}
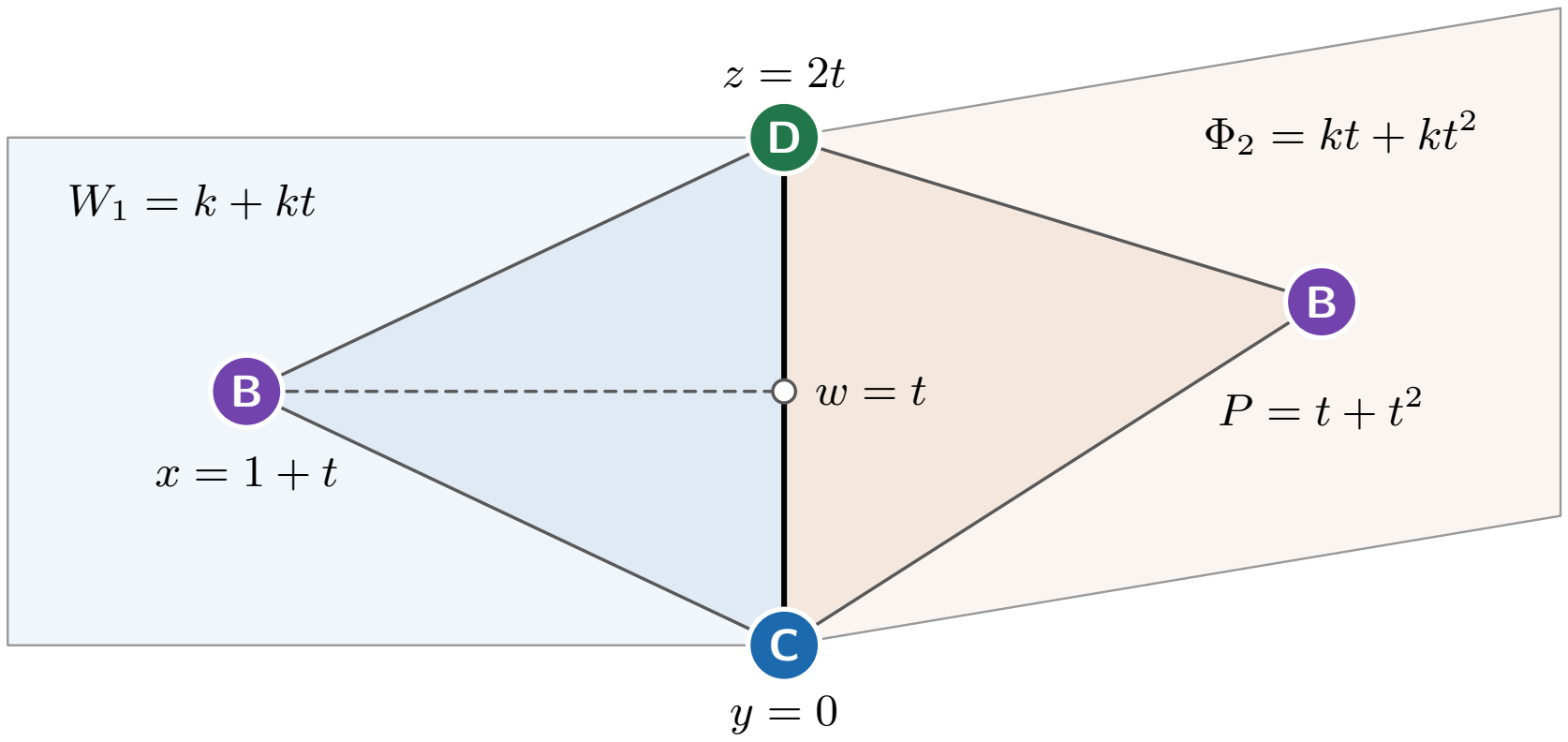
\begin{figure}[H]
\centering
\begin{tikzpicture}[x=1pt,y=1pt,sketch label]
  \coordinate (Y) at (0,0);
  \coordinate (Z) at (0,102);
  \coordinate (W) at (0,51);
  \coordinate (X) at (-108,51);
  \coordinate (P) at (108,69);
  \draw[plane boundary,fill=markC!6] (Y) -- (-156,0) -- (-156,102) -- (Z) -- cycle;
  \draw[plane boundary,fill=markA!6] (Y) -- (156,26) -- (156,128) -- (Z) -- cycle;
  \draw[triple,fill=markC!14] (Y) -- (X) -- (Z) -- cycle;
  \draw[triple,fill=markA!14] (Y) -- (P) -- (Z) -- cycle;
  \draw[mixed line] (Y) -- (Z);
  \draw[broken line] (X) -- (W);
  \draw[triple,fill=white] (W) circle[radius=2.3pt];
  \foreach \p/\c in {X/B,P/B,Y/C,Z/D}
    \node[colored point=\c] at (\p) {\c};
  \node[above=9pt] at (Z) {$z=2t$};
  \node[below=9pt] at (Y) {$y=0$};
  \node[below=12pt] at (X) {$x=1+t$};
  \node[below=16pt] at (P) {$P=t+t^2$};
  \node[right=5pt] at (W) {$w=t$};
  \node at (-119,89) {$W_1=k+kt$};
  \node at (112,103) {$\Phi_2=kt+kt^2$};
\end{tikzpicture}
\setlength{\abovecaptionskip}{6pt}
\caption[Two tricolored triangles with a common side]{Two tricolored triangles in $k[t]_{\le 2}$ share the side
$yz$. The dashed segment lies in a row of $W_1$. The common line $kt$
is a row of $\Phi_2$.}
\label{fig:second-plane}
\end{figure}

\begin{proposition}\label{prop:poly}
Almost surely, if $\chi\in\Om_*$ and $W_1$ is regular, then:
\begin{enumerate}
\item $W_1$ contains a tricolored triangle with three distinct slopes;
\item $k[t]\subseteq\cU(\chi)$;
\item for every tricolored triangle with distinct slopes, named as above, the second plane
\eqref{eq:second} is regular;
\item each active color occurs on infinitely many rows of $W_1$.
\end{enumerate}
\end{proposition}
\begin{proof}
(1) By Proposition~\ref{prop:regular}(3) each active color occurs on at least two rows and the active
points do not lie on two rows. Hall's theorem \cite{hall1935representatives} gives points of the three colors on three different
rows; they are not collinear by the line rule.

(2), first step: $W_1\subseteq\cU(\chi)$. We know $1\in\cU(\chi)$ and $\chi\in Z(V)$. Take a triangle as in
(1). The frame $\Phi_2$ is tricolored, so by Proposition~\ref{prop:regular} (2),(3) applied to
$\Phi_2$ there is a nonzero $q=(z-y)(\alpha t+\beta)\in\cU(\chi)$. If $\alpha=0$ then $z-y\in\cU(\chi)$ and,
as $z-y$ has degree one, $t\in\cU(\chi)$. If $\alpha\ne0$, apply Lemma~\ref{lem:rec} for $V$ to the event
$\{q\in\cU(\chi)\}$: there is $s\ne0$ with $q\in\cU(V(s)\chi)$, that is, $q(t-s)\in\cU(\chi)$
(Lemma~\ref{lem:Uspace}). Then $q(t)-q(t-s)$ has degree exactly one and lies in $\cU(\chi)$, so again
$t\in\cU(\chi)$.

(3) Suppose $\Phi_2$ has a supporting line. Its direction spans $\cU(\chi)\cap(z-y)W_1$
(Proposition~\ref{prop:conf}), which contains $z-y$ by the first step. The supporting line contains
two of the points $y,z,P$, so it is the line $yz$. In the coordinate $R'=(R-y)/(z-y)$ this is the
situation of Lemma~\ref{lem:base}(a), so the transformed coloring lies in the invariant support of
the base affine group, in particular of the dilations about the root $c$ of $z-y$. In the original
coordinates such a dilation is
\[
   R(t)\mapsto y(t)+r\bigl(R(g(t))-y(g(t))\bigr)=(1-r)y(c)+rR(g(t)),\qquad g(t)=c+(t-c)/r,
\]
which is $D_J(r)$ for $J=y+k(t-c)$ by \eqref{eq:DJ}. So $\chi\in Z_0(D_J)$, contradicting
Proposition~\ref{prop:regular}(3)(ii).

(2), conclusion. By (3) and the first step applied in the coordinates of $\Phi_2$ we get
$(z-y)W_1\subseteq\cU(\chi)$. Repeating the argument in $\Phi_2$, and so on, we find regular frames
$b_n+h_nW_1$ with $h_n$ a polynomial of degree $n$, and $h_nW_1\subseteq\cU(\chi)$. So $\cU(\chi)$ contains a
polynomial of every degree.

(4) Since $t\in\cU(\chi)$, Lemma~\ref{lem:rec} for $T_t$ and the event $\{\chi(x)=i\}$ gives infinitely
many $s$ with $\chi(x-st)=i$.
\end{proof}

\subsection{A test with a horizontal pair}
\begin{lemma}\label{lem:Htest}
Let $\chi\in\Om_*$, $p\in K$ and $u,w\in K^\times$ with $w/u\in W_1\setminus k$. Almost surely, if
$p,p+u,p+w$ are tricolored and $u\notin\cU(\chi)$, then with $h=w$ or $h=w-u$ we have $h\in\cU(\chi)$,
and for every $c\in k$:
\[
   h(t-c)\in\cU(\chi)\ \Rightarrow\ \chi\in Z_0(T_{h(t-c)}),\qquad
   h/(t-c)\in\cU(\chi)\ \Rightarrow\ \chi\in Z_0(T_{h/(t-c)}).
\]
Consequently:
\begin{equation*}\tag{H}\label{eq:H}
  \parbox{.82\linewidth}{if $W_1$ is regular, $p,p+u,p+w$ are tricolored, $w\in W_1$ and
  $w/u\in W_1\setminus k$, then $u\in\cU(\chi)$.}
\end{equation*}
\end{lemma}
\begin{proof}
The three points lie in the frame $\Phi=p+uW_1$ and $p,p+u$ lie on a row of it. If $\Phi$ were regular,
Proposition~\ref{prop:poly}(2) in its coordinates would give $u\in\cU(\chi)$. So $\Phi$ has a supporting
line. It contains two of the three points and its direction lies in $\cU(\chi)$
(Proposition~\ref{prop:conf}), so it joins $p+w$ to $p_0\in\{p,p+u\}$; let $h=p+w-p_0$. Then
$h/u=\kappa(t-c_0)$ with $\kappa\in\kx$. In the coordinate $R'=(R-p_0)/h$ the frame becomes $J_{c_0}$, the
supporting line becomes $k$, and the points $p,p+u$ become $0$ and $\pm1/(\kappa(t-c_0))$: a point of a
confined color and a point of the third color. By Lemma~\ref{lem:base}(b) (after a base
translation) the transformed coloring lies in the invariant support of the base affine group. In the
original coordinates the base dilation about $c$ is
$\Gamma_c(r)\colon R\mapsto p_0+h\cdot\bigl((R-p_0)/h\bigr)\circ g$ with $g(t)=c+(t-c)/r$, and
\[
   \Gamma_c(r)T_{h(t-c)}(s)\Gamma_c(r)^{-1}=T_{h(t-c)}(s/r),\qquad
   \Gamma_c(r)T_{h/(t-c)}(s)\Gamma_c(r)^{-1}=T_{h/(t-c)}(rs).
\]
Now apply Lemma~\ref{lem:contract}.

For \eqref{eq:H}: $w\in\cU(\chi)$ by Proposition~\ref{prop:poly}. If $u\notin\cU(\chi)$ then $h=w$ (as
$w-u\in\cU(\chi)$ would give $u\in\cU(\chi)$). If $w$ is not constant let $c$ be its root: then
$h/(t-c)\in\kx\subseteq\cU(\chi)$ and $\chi\in Z_0(T_1)$. If $w$ is constant then $ht\in\cU(\chi)$ and
$\chi\in Z_0(T_t)$. Both contradict Proposition~\ref{prop:regular}(3)(ii).
\end{proof}

\subsection{From a supporting line to a regular plane}
Let $H$ be a placement and consider the part of $\Odd(H)$ on which $W_1$ has a supporting line
$\ell$. The two confined colors occur an odd number of times on $H$, and $\ell$ contains at most
three points of $H$; so each occurs exactly once, at points $y_0,z_0\in\ell\cap H$. Let $x_0\in H$
be a point of the third color and $P_0=P(x_0,y_0,z_0)$ as in \eqref{eq:quad}.

\begin{proposition}\label{prop:fromsupport}
Almost surely in this situation $\chi(P_0)=\chi(x_0)$, the second plane $y_0+(z_0-y_0)W_1$ is
regular, and $\cU(\chi)\cap W_1=k(z_0-y_0)$.
\end{proposition}
\begin{proof}
\emph{Normalization.} Let $z_0-y_0=l(t-c_1)$. Apply $R\mapsto(R-y_0)/(z_0-y_0)$ and then the
substitution $t\mapsto t+c_1$. In the new coordinates $y=0$, $z=1$, the plane $W_1$ has become $J_0$ with
supporting line $k$, the second plane has become $W_1$, and
\[
    x=a+\frac bt,\quad a=\frac{s_x-s_y}{s_z-s_y}\notin\{0,1\},\ b\ne0,\qquad
    P=y+z-a-\frac{(a-y)(a-z)}b\,t .
\]
Here $a\notin\{0,1\}$ because the slopes are distinct, and $b\ne0$ because $x_0,y_0,z_0$ are not
collinear. To compute the image $P$ of $P_0$, use the reciprocal differences in the proof of
Lemma~\ref{lem:quad}(1). The target map multiplies all three by the same factor $z_0-y_0$,
and the base translation fixes the original coefficient $\lambda=a$. Thus
\[
    \frac1{P-x}=\frac a{y-x}+\frac{1-a}{z-x}
       =\frac{a-x}{(y-x)(z-x)} .
\]
Since $y=0$, $z=1$ and $a-x=-b/t$, we get
$P=x+(-x)(1-x)/(a-x)=1-a-a(a-1)t/b$, as claimed. We keep the letters $y,z$ in the
formula for $P$ because the argument is symmetric in them.
Let $\colB,\colC,\colD$ be the colors of $x,y,z$. By Proposition~\ref{prop:conf} for the frame $J_0$,
$1\in\cU(\chi)$ and $1/t\notin\cU(\chi)$; by Lemma~\ref{lem:base}(b), $\chi\in Z(U_0)$; and
$\chi\notin Z_0(T_1)$ by Proposition~\ref{prop:noinv}(b), since the direction $1$ corresponds to a
direction of the original plane $W_1$. This already gives the last assertion.

\emph{Step 1: $P$ has color $\colB$.} $P$ is active. Suppose $\chi(P)=\colC$. Apply
Lemma~\ref{lem:Htest} to $p=z$, $u=x-z$, $w=P-z$: with $c=-b/(a-z)$,
\[
    u=(a-z)\,\frac{t-c}t,\qquad w=-\frac{(a-y)(a-z)}b\,(t-c),
\]
so $w/u\in W_1\setminus k$, and $u\notin\cU(\chi)$ because $1/t\notin\cU(\chi)$. Also $w-u\notin\cU(\chi)$:
otherwise, subtracting a constant, $\alpha t+\beta/t\in\cU(\chi)$ with $\alpha\beta\ne0$, and
Lemma~\ref{lem:rec} for $U_0$ would give $\alpha t/r+\beta r/t\in\cU(\chi)$ for some $r^2\ne1$, hence
$1/t\in\cU(\chi)$. So $h=w$, and since $h/(t-c)\in\kx\subseteq\cU(\chi)$ the lemma gives $\chi\in Z_0(T_1)$, a
contradiction. Exchanging $y$ and $z$ excludes $\colD$.

\emph{Step 2: $W_1$ is regular.} $W_1$ is tricolored by $y,z,P$. Suppose it has a supporting line. By
Proposition~\ref{prop:conf} its direction spans $\cU(\chi)\cap W_1\ni1$, and it contains two of
$y,z,P$; so it is $k$. By Lemma~\ref{lem:base}(a), $\chi$ lies in the invariant support $Z_0$ of the
base affine group. If $\nu(Z_0)=0$ this already excludes the case almost surely. Otherwise
fix an invariant probability $\mu$ equivalent to $\nu|_{Z_0}$. We derive a contradiction in two steps.

\emph{(2a) Many poles.} Let $\mathcal D(\chi)=\{d\in k:\ \chi(J_d\setminus k)\subseteq\{\colA,\colB\}\}$. The base
affine group permutes the frames $J_d$ and fixes the constants, so the law of $\mathcal D$ under
$\mu$ is invariant under affine maps of $k$. We claim: \emph{for every infinite $S\subseteq k$, almost
surely $0\in\mathcal D$ implies $S\cap\mathcal D\ne\emptyset$.} Let $X_i=[i\in\mathcal D]$. By double
transitivity $\ip{X_i}{X_j}$ takes one value for $i=j$ and one for $i\ne j$, so for coefficients with
$\sum a_i=0$ we get $\norm{\sum a_iX_i}^2\le\sum a_i^2$. Hence the averages of $X_i$ over finite sets $F$
converge in $L^2(\mu)$, as $\abs F\to\infty$, to a limit $Y$ which does not depend on the sets and is
invariant. Then $\bE_\mu[X_0\ind_{Y=0}]=\bE_\mu[X_i\ind_{Y=0}]$ for all $i$, so it equals
$\bE_\mu[Y\ind_{Y=0}]=0$. On $\{S\cap\mathcal D=\emptyset\}$ the averages over finite subsets of $S$ vanish,
so $Y=0$ there.

\emph{(2b) Transport along a ray.} In our situation $0\in\mathcal D$. By Lemma~\ref{lem:odd}(2)
applied to the color of $z$ there is a ray $z+\kx(c'+1/t)$ of the plane $J_0$ on which both $\colA$ and
$\colB$ occur. Let $\varphi(\beta)=\chi(z+\beta(c'+1/t))\in\{\colA,\colB\}$ for $\beta\in\kx$. Choose constants
$y_1\ne y_2$ of color $\colC$ and put $\Delta=y_2-y_1$, $\gamma=(y_1-z)/\Delta$. Let
$d\in\mathcal D\setminus\{0\}$ with $1+c'd\ne0$ and $v=\Delta d/(1+c'd)$. For $X=z+\beta(c'+1/t)$ and
$h=X(d)$ the M\"obius map $R\mapsto y_1+z-h-(h-y_1)(h-z)/(R-h)$ fixes $y_1,z$ and sends $X$ to
\begin{equation}\label{eq:transport}
    X'=z+\beta'\Bigl(\frac{c'}{1+c'd}+\frac1{t-d}\Bigr),\qquad\beta'=(1+c'd)^2(\beta-\gamma v).
\end{equation}
Indeed $X-h=-\beta(t-d)/(td)$ and $h-z=\beta(1+c'd)/d$, so
$X'=y_1+z-h+(h-y_1)(1+c'd)\,t/(t-d)$; now write $t/(t-d)=1+d/(t-d)$ and note that
$(h-y_1)(1+c'd)\,d=\beta'$.
If $\beta\ne0,\gamma v$ then $X'\in J_d\setminus k$, so $X'$ has color $\colA$ or $\colB$, and by the quartet
rule for $y_1,z,X,X'$ (colors $\colC,\colD$ and two of $\colA,\colB$) we get $\chi(X')=\chi(X)$. The same step
from $J_d$ back to $J_0$ with $y_2$ in place of $y_1$ leads to $z+(\beta+v)(c'+1/t)$,
provided $\beta+v\ne0$: apply \eqref{eq:transport} in the variable $t-d$, with $-d$, $c'/(1+c'd)$,
$\beta'$ and $y_2$ in place of $d$, $c'$, $\beta$ and $y_1$. The factor $1+c'd$ is replaced by
its inverse, the new amplitude is
$(1+c'd)^{-2}\bigl(\beta'+(y_2-z)\,d\,(1+c'd)\bigr)=\beta+(y_2-y_1)\,d/(1+c'd)=\beta+v$, and the
constant $c'/(1+c'd)$ returns to $c'$. Hence
\begin{equation}\label{eq:phiperiod}
     \varphi(\beta)=\varphi(\beta+v)\qquad(\beta\ne0,\ -v,\ \gamma v).
\end{equation}
Fix $a'\in\kx$. For integers $n\ge1$ put $d_n=a'/(n\Delta-c'a')$, omitting any index for
which the denominator vanishes. At most one index is omitted. These points are distinct and
$1+c'd_n=n\Delta/(n\Delta-c'a')\ne0$, so $d=d_n$ gives $v=a'/n$. By (2a) applied to the
tails of the sequence $(d_n)$, almost surely $d_n\in\mathcal D$ for infinitely many
$n$. If $\beta/a'\notin\bQ$, the points $\beta+ja'/n$ are nonzero, and $\beta+ja'/n=\gamma a'/n$ can
hold for at most one pair $(n,j)$. Choosing $n$ accordingly and applying \eqref{eq:phiperiod} $n$
times gives $\varphi(\beta)=\varphi(\beta+a')$. So $\varphi(\beta_1)=\varphi(\beta_2)$ whenever
$\beta_1/(\beta_2-\beta_1)\notin\bQ$; and if $\beta_2/\beta_1\in\bQ$ both are equal to
$\varphi(\zeta\beta_1)$, where $\zeta\notin\bQ$ is the cube root of unity. Thus $\varphi$ is constant,
a contradiction.
\end{proof}

\section{A regular plane selects one place}\label{sec:place}

\subsection{The groups $G_n$}
Let $W_n=k[t]_{\le n}$ and
\[
   G_n=\bigl\{R(t)\mapsto h(t)+rR(at+b)\ :\ h\in W_n,\ r,a\in\kx,\ b\in k\bigr\}.
\]
For a place $v$ give $G_n$ the topology of the coefficients $(h,r,a,b)$ at $v$. Recall from
Section~\ref{sec:sides} the dilation $D_0(r)R(t)=rR(t/r)$ about the line $kt$.

\begin{lemma}\label{lem:Gn}
A vector is continuous for $G_n$ at $v$ if and only if it is continuous at $v$ for each of the actions
$T_{t^j}$ $(0\le j\le n)$, $L_0$, $D_0$ and $V$. The projections $\prod_{j\le n}P_v(T_{t^j})$, $P_v(L_0)$,
$P_v(D_0)$ and $P_v(V)$ commute, their product is the projection onto $\mathcal C_v(G_n)$, and
\[
   Z_v(G_n)=\bigcap_{j\le n}Z_v(T_{t^j})\cap Z_v(L_0)\cap Z_v(D_0)\cap Z_v(V).
\]
\end{lemma}
\begin{proof}
An element $R\mapsto h+rR(at+b)$ equals $T_h(1)\,L_0(ra)\,D_0(1/a)\,V(b)$, with factors depending
continuously on $(h,r,a,b)$. The translations by $W_n$ commute, so their continuous projection is
$\prod_jP_v(T_{t^j})$, with support $\bigcap_jZ_v(T_{t^j})$ (Lemma~\ref{lem:joint}). Each of $L_0,D_0,V$
normalizes the group of these translations by linear maps of the parameter $h$; $L_0$ and $D_0$
commute, and both normalize $V$ ($L_0$ commutes with it, $D_0$ scales it). Apply
Lemmas~\ref{lem:commute} and~\ref{lem:joint}.
\end{proof}

\subsection{The theorem}
\begin{theorem}[The place]\label{thm:place}
Almost surely, for $\chi\in\Om_*$ with $W_1$ regular:
\begin{enumerate}
\item there is exactly one place $v$ of $k$ with $\chi\in Z_v(T_1)$; we call it the \emph{place} of $\chi$;
\item $\chi\in Z_v(G_n)$ for all $n\ge1$;
\item for every tricolored triangle $x,y,z$ of $W_1$ with distinct slopes and with
$\chi(P(x,y,z))=\chi(x)$, the second plane $y+(z-y)W_1$, in its own coordinates, is regular with the same place $v$.
\end{enumerate}
\end{theorem}
Recall what we know for such $\chi$ (Propositions~\ref{prop:regular}, \ref{prop:poly}):
$k[t]\subseteq\cU(\chi)$; $\chi\in Z(V)$; $\chi\in Z(D_J)$ for all non-horizontal $J$; and
$\chi\notin Z_0(T_u)$ for $u\in W_1\setminus\{0\}$.
\begin{proof}
\emph{Step 0: uniqueness.} If $\chi\in Z_v(T_1)\cap Z_w(T_1)$ with $v\ne w$ then $\chi\in Z_0(T_1)$ by
Corollary~\ref{cor:places}(2), which is excluded.

\emph{Step 1: a triangle with a horizontal pair gives a place.} Suppose first that $0,1,t$ are
tricolored. Let $e=\ind_{\Rtri}$. Since $\chi\in Z(D_0)$ and $e(\chi)=1$, we have $P(D_0)e>0$ at $\chi$
(Lemma~\ref{lem:lattice}(3)). By Proposition~\ref{prop:goodside}(a) and Theorem~\ref{thm:tests}(2), $P(D_0)e$
lies in the closed span of the spaces $\mathcal C_v(D_0)$, whose elements vanish off $Z_v(D_0)$. Hence
\[
     \chi\in Z_v(D_0)\qquad\text{for some place }v .
\]
It is essential here that the exact identity is used for the indicator of the whole event $\Rtri$.
Now $D_0$ scales $T_1$ and $V$, so $\chi\in Z_v(T_1)\cap Z_v(V)$ by Lemma~\ref{lem:contract}; and
$D_J(r)=S_\ell(1-r)D_0(r)$ for a suitable shift $S_\ell$, a combination of $T_1$ and $V$, so
$\chi\in Z_v(D_J)$ for every non-horizontal line $J$ (Lemma~\ref{lem:joint}; the projections commute
because $D_0$ normalizes the shifts). If instead some other tricolored triangle of $W_1$ has two
vertices on a row, move it to $0,1,t$ by an element $\gamma\in G_1$; since $\gamma$ maps $T_1$ to itself
up to a scalar, normalizes the group of shifts generated by $T_1$ and $V$, and permutes the $D_J$,
the conclusion is the same. To summarize:
\begin{equation}\label{eq:step1}
\begin{minipage}{.86\linewidth}
if the regular plane $W_1$ contains a tricolored triangle with two vertices on a row, then for its
place $v$ we have $\chi\in Z_v(T_1)\cap Z_v(V)\cap Z_v(D_J)$ for all non-horizontal $J$.
\end{minipage}
\end{equation}

\emph{Step 2: the theorem when $W_1$ contains a triangle with a horizontal pair.} Let $v$ be as in
\eqref{eq:step1}. Let $x,y,z$ be as in (3) (such triangles exist by Proposition~\ref{prop:poly}(1)),
and $z-y=l(t-c)$. The second plane $\Phi_2$ is regular (Proposition~\ref{prop:poly}(3)) and contains
the triangle $y,z,P$ with a horizontal pair, so \eqref{eq:step1} applies to it, with some place $w$.
In original coordinates this gives
\begin{equation}\label{eq:second-data}
\begin{gathered}
   \chi\in Z_w(T_{z-y}),\qquad\chi\in Z_w(D^{(2)}),\\
   D^{(2)}(r)R=y+r^2\bigl(R\circ g_r-y\circ g_r\bigr),\qquad g_r(t)=c+\frac{t-c}r,
\end{gathered}
\end{equation}
where $D^{(2)}$ is the dilation of $\Phi_2$ about its line through $y$ with direction $(z-y)(t-c)$.

\emph{$w=v$.} Let $J=y+k(t-c)$. By \eqref{eq:DJ}, $D_J(r)$ acts on the translations $T_{(t-c)^2}$ by
$s\mapsto s/r$. As $(t-c)^2\in\cU(\chi)$ and $\chi\in Z_v(D_J)$, Lemma~\ref{lem:contract} gives
$\chi\in Z_v(T_{(t-c)^2})$. The same argument with the line $y+k(t-c-1)$ gives
$\chi\in Z_v(T_{(t-c-1)^2})$. These translations commute with each other and with $T_1$, and
$(t-c)^2-(t-c-1)^2+1=2(t-c)$; so $\chi\in Z_v(T_{t-c})=Z_v(T_{z-y})$ by Lemma~\ref{lem:joint}. Since
$\Phi_2$ is regular, $\chi\notin Z_0(T_{z-y})$. By \eqref{eq:second-data} and
Corollary~\ref{cor:places}(2), $w=v$.

\emph{Target scalars.} By \eqref{eq:DJ}, $D_J(r)R=y+r(R\circ g_r-y\circ g_r)$. So $D_J(r)$ and
$D^{(2)}(r)$ are the products of the commuting maps $B(r)\colon R\mapsto y+(R\circ g_r-y\circ g_r)$ with
$L_y(r)$, resp.\ $L_y(r^2)$. Hence $D_J$ and $D^{(2)}$ commute and $D^{(2)}(r)D_J(r)^{-1}=L_y(r)$. Both have
$\chi$ in their support at $v$, so $\chi\in Z_v(L_y)$ by Lemma~\ref{lem:joint}.

\emph{All polynomial translations.} $L_y$ scales every $T_u$. As $k[t]\subseteq\cU(\chi)$,
Lemma~\ref{lem:contract} gives $\chi\in Z_v(T_u)$ for every $u\in k[t]$. Since $L_0(r)=T_y(r-1)L_y(r)$,
also $\chi\in Z_v(L_0)$. Together with $\chi\in Z_v(D_0)\cap Z_v(V)$ from \eqref{eq:step1} and
Lemma~\ref{lem:Gn} this gives (2), and we have proved (3) for this triangle.

\emph{Step 3: the general case.} Let $W_1$ be regular and $x,y,z$ as in (3). The plane $\Phi_2$ is
regular and contains a triangle with a horizontal pair, so Step~2 applies to $\Phi_2$ in its own
coordinates; let $v$ be its place. Among the elements of its group $G_1$ are the homotheties about
its origin, which are the $L_y(r)$, and the base dilations about $c$, which in original coordinates
are the $D_J(r)$ with $J=y+k(t-c)$ (as in the proof of Proposition~\ref{prop:poly}(3)). Hence
\[
       \chi\in Z_v(L_y)\cap Z_v(D_J).
\]
Contracting with $L_y$ as before, $\chi\in Z_v(T_u)$ for all $u\in k[t]$; in particular
$\chi\in Z_v(T_1)$, so $v$ is the place of $\chi$ and it does not depend on the triangle. This proves
(1) and (3). Contracting with $D_J$, which scales $V$, gives $\chi\in Z_v(V)$. Finally
$L_0(r)=T_y(r-1)L_y(r)$ and $D_0(r)=S_\ell(1-r)D_J(r)$ for a shift $S_\ell$ which is a combination of $T_1$
and $V$; so $\chi\in Z_v(L_0)\cap Z_v(D_0)$, and (2) follows from Lemma~\ref{lem:Gn}.
\end{proof}

\begin{definition}\label{def:Xv}
For a place $v$ let $X_v$ be the set of $\chi\in\Om_*$ such that $W_1$ is regular with place $v$, and
let $\nu_v=\nu|_{X_v}$. For $n\ge1$ let $X_v^{(n)}=G_nX_v$ be its saturation under $G_n$.
\end{definition}
\begin{lemma}\label{lem:sat}
The sets $X_v$ are pairwise disjoint and $G_1$-invariant. Almost surely for $\chi\in X_v^{(n)}$:
$\chi\in\Om_*$, $k[t]\subseteq\cU(\chi)$, $\chi\in Z_v(G_n)$, $W_n$ contains a regular frame $h+W_1$ (so $W_n$
is tricolored), and $v$ is the only place with $\chi\in Z_v(T_1)$.
\end{lemma}
\begin{proof}
$G_1$ preserves $W_1$ and its rows and lines, hence regularity, and $gT_1(s)g^{-1}=T_1(rs)$ for
$g=(R\mapsto h+rR(at+b))$; so $Z_v(T_1)$ and $Z_0(T_1)$ are invariant under $G_n$. The set $Z_v(G_n)$ is
$G_n$-invariant because inner automorphisms are homeomorphisms, and $k[t]\subseteq\cU$ is preserved by
Lemma~\ref{lem:Uspace}. If $\chi\in X_v$ and $g\in G_n$ then the frame $gW_1=h+W_1$ is regular for $g\chi$.
\end{proof}

\subsection{Two poles}
\begin{lemma}\label{lem:twopoles}
Almost surely, if $W_1$ is regular for $\chi\in\Om_*$, $y,z\in k$ have two different active colors and
$x\in W_1\setminus k$ has the third, then $1/(t-c)\in\cU(\chi)$ for the roots $c$ of $x-y$ and of $x-z$.
In particular, if $0,1,t$ are tricolored then $1/t$ and $1/(t-1)$ lie in $\cU(\chi)$.
\end{lemma}
\begin{proof}
By an element of $G_1$ fixing $W_1$ we may assume $(y,z,x)=(0,1,t)$ with colors $\colC,\colD,\colB$, and by
the reflection $R(t)\mapsto1-R(1-t)$ it suffices to treat $c=0$. By Lemma~\ref{lem:rec} for $T_1$
there is $s\in k\setminus\{0,\pm1\}$ such that $s$ and $1+s$ have colors $\colC$ and $\colD$. The M\"obius
map $X\mapsto1+s-s/X$ fixes $s$ and $1$ and sends $t$ to
\[
      R=1+s-s/t ,
\]
so $s,1,t,R$ have constant cross-ratio and $R$ is active. In each case below $p,p+u,p+w$ are
tricolored, $w\in W_1$, and $w/u\in W_1\setminus k$:
\[
\begin{array}{c|ccc|l}
\chi(R)&p&u&w&\text{colors of }p,p+u,p+w\\\hline
\colB&1+s&-s/t&-1&\colD,\colB,\colC\\
\colC&1&s(t-1)/t&t-1&\colD,\colC,\colB\\
\colD&s&(t-s)/t&t-s&\colC,\colD,\colB
\end{array}
\]
By \eqref{eq:H}, $u\in\cU(\chi)$. In each case $u$ is a constant plus a nonzero multiple of $1/t$,
and $1\in\cU(\chi)$; so $1/t\in\cU(\chi)$.
\end{proof}

\section{The continuous factor and conditional independence}\label{sec:cond}

Theorem~\ref{thm:place} provides positive $L^2$ functions that are continuous at a place $v$. It
does not yet say that the color of a given label depends continuously on anything. For instance, in
any probability-preserving action the constant function is a positive invariant vector, although
individual observables need not be continuous. In this section and the next we pass from supports
to observables.

\subsection{Setting}\label{ss:setting}
Throughout this section $v$ is a place, $n\in\{1,2\}$, and $\mathcal G$ is one of the groups
\[
    G_n\qquad\text{or}\qquad G_n^*=\{R(t)\mapsto h(t)+rR(at)\ :\ h\in W_n,\ r,a\in\kx\}\subset G_n ,
\]
with the coefficient topology at $v$. We call $h\in W_n$ \emph{general} if $\deg h=n$ (for $G_n$),
resp.\ if all $n+1$ coefficients of $h$ are nonzero (for $G_n^*$). Let $X\subseteq Z_v(\mathcal G)$ be a
$\mathcal G$-invariant measurable set of positive measure. Fix $f\in\mathcal C_v(\mathcal G)$ with
$f>0$ on $X$, $f=0$ off $X$,
$\norm f=1$, and let $\rho=f^2\nu$, a probability measure on $X$ equivalent to $\nu|_X$. Let $P$ be the
projection onto $\mathcal C_v(\mathcal G)$. (Everything applies equally after a change of coordinates by
an element of $\bG$.)

Since $\nu$ is infinite, $1\notin L^2(\nu)$ and even an indicator may fail to be
square integrable. Under $\rho$ every bounded observable on $X$ is square integrable,
so we can condition by orthogonal projection (\S\ref{ss:condexp}). Multiplication by $f$
identifies $L^2(\rho)$ with $L^2(\nu|_X)$ and sends $1$ to $f$. Although $\rho$ depends
on $f$, the next lemma shows that the factor and the conditional expectations of
bounded observables are independent of this choice.

\begin{lemma}[The continuous factor]\label{lem:factor}
There is a $\sigma$-field $\cF$ on $X$ such that
\begin{equation}\label{eq:factor}
     P(fY)=f\,\bE_\rho(Y\mid\cF)\qquad(Y\in L^2(\rho)).
\end{equation}
It does not depend on $f$, nor do the conditional expectations of bounded functions. For a subgroup
$\mathcal G'\subseteq\mathcal G$ with continuous inclusion, $\cF\subseteq\cF'$. Every $\mathcal G$-invariant
measurable subset $Y\subseteq X$ belongs to $\cF$, and the continuous factor on $Y$ is the trace of
$\cF$.
\end{lemma}
\begin{proof}
$Y\mapsto fY$ is an isometry of $L^2(\rho)$ onto $L^2(\nu|_X)$, which is invariant under $P$. Let
$\mathcal M$ be the preimage of $\mathcal C_v(\mathcal G)$. It is a closed lattice containing the constants,
because $\mathcal C_v(\mathcal G)$ is a lattice (Lemma~\ref{lem:lattice}(1)) which contains $f>0$. Let
$\cF=\{E:\ind_E\in\mathcal M\}$. It is a $\sigma$-field: it is closed under complements because
$\mathcal M$ contains the constants, under finite intersections because $\mathcal M$ is a lattice, and
under increasing countable unions because $\mathcal M$ is closed.
For $Y\in\mathcal M$ and $c\in\bR$ the functions $\min(1,m(Y-c)_+)$ lie in $\mathcal M$ and increase to
$\ind_{\{Y>c\}}$ as $m\to\infty$; so every $Y\in\mathcal M$ is $\cF$-measurable. Conversely the
$\cF$-measurable simple functions lie in $\mathcal M$ and are dense in $L^2(X,\cF,\rho)$. Hence
$\mathcal M=L^2(X,\cF,\rho)$, and the projection onto it is the conditional expectation
(\S\ref{ss:condexp}); this is
\eqref{eq:factor}. If $f'$ is another choice then $f'/f\in\mathcal M$ is $\cF$-measurable, and
$f'\ind_E=f\cdot(f'/f)\ind_E$ shows that $f$ and $f'$ define the same $\cF$; conditional expectations
agree because the density $(f'/f)^2$ is $\cF$-measurable. For a subgroup, $f$ and every $f\ind_E$
with $E\in\cF$ remain continuous vectors, so $\cF\subseteq\cF'$. For an invariant subset $Y$,
multiplication by $\ind_Y$ preserves $\mathcal C_v(\mathcal G)$; hence $Y\in\cF$, and the last
assertion follows by restriction and extension by zero.
\end{proof}

\begin{definition}
For $x\in K$ and a color $i$ let $I_x^i=[\chi(x)=i]$ and
$p_i(x)=\bE_\rho(I_x^i\mid\cF)$. The color $i$ is \emph{possible} at $x$ where $p_i(x)>0$ and
\emph{certain} where $p_i(x)=1$.
\end{definition}
Almost surely the actual color is possible, and a certain color is the actual one.

The function $p_i(x)$ is the best mean-square prediction of $I^i_x$ from the continuous
factor. Since $\int I^i_x\,p_i(x)\,d\rho=\int p_i(x)^2\,d\rho$ and $(I^i_x)^2=I^i_x$, its
mean-square error is
\[
   \norm{fI^i_x-P(fI^i_x)}^2=\int_X\bigl(I^i_x-p_i(x)\bigr)^2\,d\rho=\int_Xp_i(x)\bigl(1-p_i(x)\bigr)\,d\rho .
\]
Its value can depend on $f$, but it vanishes exactly when $p_i(x)\in\{0,1\}$
almost surely, that is, when the continuous factor determines whether $x$ has color $i$.

For $x\in W_n$ there is also a frequency interpretation. Fix a general $h\in W_n$
and pairwise distinct $s_j\in k$ tending to zero at $v$. Then
\[
    \frac1m\sum_{j=1}^m I^i_{x+s_jh}\longrightarrow p_i(x)
       \qquad\text{in }L^2(\rho).
\]
Thus ``possible'' means positive conditional frequency and ``certain'' means
conditional frequency one. The proof of Lemma~\ref{lem:possible}(a) gives this
convergence and hence almost sure convergence along a subsequence.

\begin{lemma}[Witnesses of certainty]\label{lem:witness}
Let $E\subseteq X$. The color $i$ is certain at $x$ almost everywhere on $E$ if and only if there is
$u\ge0$ in $\mathcal C_v(\mathcal G)$ with $u>0$ on $E$ and $u=0$ off $\{\chi(x)=i\}$.
\end{lemma}
\begin{proof}
If certain, take $u=f\ind_{\{p_i(x)=1\}}$. Conversely $u\ind_X/f$ is $\cF$-measurable, so $\{u>0\}\cap X\in\cF$
is contained in $\{\chi(x)=i\}$; hence $p_i(x)=1$ on it.
\end{proof}
The same definitions and lemmas apply to a one-parameter group $T_h$ in place of $\mathcal G$; we
write $P_h=P_v(T_h)$, $\cF_h$ and $p^h_i(x)$.

\subsection{Conditional independence along general directions}
\begin{proposition}\label{prop:indep}
\begin{enumerate}
\item[\textup{(a)}] For every color $i$ the map $x\mapsto p_i(x)$, $W_n\to L^2(\rho)$, is continuous for
the $v$-adic topology of the coefficients.
\item[\textup{(b)}] For general $h$, $x\in W_n$, and bounded $\cF$-measurable $M$,
\begin{equation}\label{eq:fullproj}
      P_h\bigl(fM\,I_x^i\bigr)=P\bigl(fM\,I_x^i\bigr)=fM\,p_i(x).
\end{equation}
\item[\textup{(c)}] If $x,y\in W_n$ and $x-y$ is general, the colors of $x$ and $y$ are conditionally
independent given $\cF$.
\end{enumerate}
\end{proposition}
\begin{proof}
(a) Let $h\in W_n$ be small at $v$. Apply $T_h(1)$ to $P(fI^i_x)=fp_i(x)$. Since $P$ commutes with
$T_h(1)$ and $T_h(1)(fI^i_x)=(T_h(1)f)I^i_{x+h}$, we get
$\norm{fp_i(x+h)-T_h(1)(fp_i(x))}\le\norm{T_h(1)f-f}\to0$, and $T_h(1)(fp_i(x))\to fp_i(x)$ because
$fp_i(x)$ is a continuous vector.

(b) Let $\xi=fMI^i_x$. The stabilizer of the label $x$ in $\mathcal G$ consists of the maps
$R\mapsto x+r(R\circ g-x\circ g)$ with $g(t)=at+b$ (resp.\ $g(t)=at$). It fixes $I^i_x$, and $fM$ is a
continuous vector by \eqref{eq:factor}; so $\xi$ is continuous for the stabilizer. Let $P_W$ be the
continuous projection of the group of translations by $W_n$. The stabilizer normalizes this group
continuously, so $P_W\xi$ is still continuous for the stabilizer; being continuous for the
translations as well, it is continuous for $\mathcal G$ (Lemma~\ref{lem:joint}). Hence $P_W\xi=P\xi$.

Now let $\sigma_s$ be the element of the stabilizer with $r=1$ and $g(t)=t+s$ (resp.\ $g(t)=st$), and
$h_s=h\circ g$. Then $\sigma_sT_h(\cdot)\sigma_s^{-1}=T_{h_s}(\cdot)$, so $\norm{P_{h_s}\xi}=\norm{P_h\sigma_s^{-1}\xi}$, and
\begin{equation}\label{eq:normlimit}
      \norm{P_{h_s}\xi}\to\norm{P_h\xi}\qquad\text{as }s\to0\ (\text{resp. }s\to1)\text{ at }v .
\end{equation}
Since $h$ is general, any $n+1$ of the $h_s$ with distinct $s$ span $W_n$ (Taylor's formula and
Vandermonde in characteristic zero, resp.\ Vandermonde). The projections $P_{h_s}$ commute and the
product of any $n+1$ of them is $P_W$. For distinct $s_1,\dots,s_m$ decompose the space according to
$\prod_j(P_{h_{s_j}}+(1-P_{h_{s_j}}))$. The vector $\xi-P_W\xi$ has no component where $n+1$ or more of the
$P_{h_{s_j}}$ act as the identity, hence (compare (S5) in \S\ref{ss:five})
\[
    \sum_{j=1}^m\bigl(\norm{P_{h_{s_j}}\xi}^2-\norm{P_W\xi}^2\bigr)=\sum_j\norm{P_{h_{s_j}}(\xi-P_W\xi)}^2\le n\norm\xi^2 .
\]
If $\norm{P_h\xi}>\norm{P_W\xi}$, then by \eqref{eq:normlimit} every term on the left exceeds a fixed
positive number for $s_j$ close to $0$ (resp.\ $1$), and $m$ is arbitrary: a contradiction. So
$P_h\xi=P_W\xi=P\xi=fMp_i(x)$.

(c) The vectors $fMI^i_x$ and $fI^j_y$ are continuous at $v$ for $L_x$ and $L_y$ respectively. By
Lemma~\ref{lem:centres} at the place $v$, with $T=T_{x-y}$, and by \eqref{eq:fullproj},
\[
  \int MI^i_xI^j_y\,d\rho=\ip{fMI^i_x}{fI^j_y}=\ip{P_{x-y}(fMI^i_x)}{P_{x-y}(fI^j_y)}=\int Mp_i(x)p_j(y)\,d\rho .
\]
\end{proof}

\subsection{Possible colors}
\begin{lemma}\label{lem:possible}
\begin{enumerate}
\item[\textup{(a)}] Almost surely there are no three points $x_1,x_2,x_3$ (not necessarily distinct) on
an affine line of $W_n$ with $p_\colB(x_1)\,p_\colC(x_2)\,p_\colD(x_3)>0$.
\item[\textup{(b)}] Almost surely on the event that $W_n$ is tricolored, every point of $W_n$ has at
most one possible active color.
\end{enumerate}
\end{lemma}
\begin{proof}
(a) Let the line be $x_1+kh$. First let $h$ be general. Fix $x\in W_n$, a color $i$,
and distinct $s_j\in k$ tending to zero at $v$. By Proposition~\ref{prop:indep}(c)
the indicators $I^i_{x+s_jh}$ are pairwise conditionally independent given $\cF$.
The second moment identity (S4) of \S\ref{ss:five} gives
\[
    \Bigl\lVert\frac1m\sum_{j=1}^m
       \bigl(I^i_{x+s_jh}-p_i(x+s_jh)\bigr)\Bigr\rVert_{L^2(\rho)}
       \le\frac1{2\sqrt m}.
\]
By Proposition~\ref{prop:indep}(a), $p_i(x+s_jh)\to p_i(x)$ in $L^2(\rho)$, so
the Ces\`aro means have the same limit. Thus the averages of the indicators converge
to $p_i(x)$ in $L^2(\rho)$, and a subsequence converges almost surely by (S3).
Where $p_i(x)>0$, the color $i$ therefore occurs on $x+kh$ almost surely.
Apply this with $(x,i)=(x_1,\colB),(x_2,\colC),(x_3,\colD)$. The line rule
shows that the product vanishes. A direction that is not
general is a limit of general ones; move the three points with it. By
Proposition~\ref{prop:indep}(a) the products converge in $L^1(\rho)$.

(b) If two active colors are possible at $x$ on a set of positive measure where $W_n$ is
tricolored, there is a point $z$ where the third color actually occurs on a subset of positive
measure, hence is possible. This contradicts (a) for the line $xz$ (any line if $z=x$).
\end{proof}

\subsection{One color class is certain}
\begin{proposition}\label{prop:certain}
Almost surely on the event that $W_n$ is tricolored there is an active color $i$ such that
$p_i(x)\in\{0,1\}$ for every $x\in W_n$.
\end{proposition}
\begin{proof}
We show that for all $y,z,x\in W_n$, almost surely
\begin{equation}\label{eq:nosix}
     p_\colB(y)\,p_\colA(y)\cdot p_\colC(z)\,p_\colA(z)\cdot p_\colD(x)\,p_\colA(x)=0 .
\end{equation}
This implies the proposition: if every active color $i$ had a point $x_i$ with $0<p_i(x_i)<1$, then
by Lemma~\ref{lem:possible}(b) no other active color would be possible at $x_i$, so $p_\colA(x_i)>0$,
against \eqref{eq:nosix} with $(y,z,x)=(x_\colB,x_\colC,x_\colD)$.

By Proposition~\ref{prop:indep}(a) it suffices to prove \eqref{eq:nosix} for a dense set of triples;
so let $y,z,x$ be non-collinear with $h=z-y$ general. Suppose all six factors exceed $2a>0$ on a set of
positive measure, and fix an integer $m>12/a^6$. Use the \emph{normalized coordinate}
$\xi=(R-y)/h$, in which $y,z,x$ are $0,1,X_0$ with $X_0\in K\setminus k$. Fix $w\in k\setminus\{0,1\}$ and
let
\[
    u=-w,\qquad u'=1-w,\qquad b=X_0-1+w .
\]
For distinct $r_1,\dots,r_m\in\kx$ the labels \eqref{eq:rowsXYZ} are, in normalized coordinates,
\[
   X_i=w(1-r_i^2),\qquad Y_i=w+\frac{1-w}{r_i},\qquad Z_i=X_i+Y_i-w+r_i(X_0-1+w),
\]
which tend to $0,1,X_0$ as $r_i\to1$. In original coordinates they are $c_{i1},c_{i2},c_{i3}\in W_n$,
affine combinations of $y,z,x$ tending to $y,z,x$ at $v$. By Proposition~\ref{prop:indep}(a) we can
choose the $r_i$ so close to $1$ at $v$ that on an event $E\in\cF$ of positive measure
\begin{equation}\label{eq:sixa}
   p_\colB(c_{i1}),\ p_\colA(c_{i1}),\ p_\colC(c_{i2}),\ p_\colA(c_{i2}),\ p_\colD(c_{i3}),\ p_\colA(c_{i3})\ >a\qquad(1\le i\le m).
\end{equation}
For $\tau\in\kx$ consider, under $\rho(\cdot\mid E)$, the random arrays and probability vectors
\[
     U^\tau_{ij}(s)=\chi(c_{ij}+\tau sh)\quad(s\in k),\qquad q_{ij}=p_\bullet(c_{ij}),
\]
and let $\Lambda$ be a weak limit of their laws as $\tau\to0$ at $v$ along a sequence
\cite[Theorem~16.3]{kallenberg2002foundations}. We verify the
hypotheses of Lemma~\ref{lem:fluct} for $\Lambda$.

\emph{Profiles.} Fix $s_0\in k$ and a finite $\mathcal A\subset k$. The points $c_{ij}+\tau(s_0+s)h$,
$s\in\mathcal A$, differ by multiples of the general element $h$, so by Proposition~\ref{prop:indep}(c)
(and $E\in\cF$) the empirical frequency of a color among them differs from the average of the
$p_c(c_{ij}+\tau(s_0+s)h)$ by at most $1/(2\sqrt{\abs{\mathcal A}})$ in $L^2$, by (S4). As $\tau\to0$ that average
tends to $q_{ij}(c)$. So for $\Lambda$ the norm in \eqref{eq:profile} is at most
$1/(2\sqrt{\abs{\mathcal A}})$, for every $s_0$; the supremum over $s_0$ is taken for the law $\Lambda$,
after the bound has been proved for each $s_0$.

\emph{Patterns.} For $d\in k^4$ the entries $U^\tau_{ij}((L_id)_j)$ are the colors of the labels
\eqref{eq:rowsXYZ} for the parameters $(w,u,u',b)+\tau d$, in normalized coordinates. Here
$b+\tau d_3\notin k$. By Lemma~\ref{lem:quartets}, which is invariant under the target affine map
$\xi\mapsto y+h\xi$, the four patterns \eqref{eq:patterns} do not all occur among the rows $i\le m$, for
every $\tau$ and every shift $d$. This passes to $\Lambda$ and all its shifts.

Lemma~\ref{lem:fluct} now gives a law with the same $(q_{ij})$ for which, by \eqref{eq:sixa}, each of
the four patterns has $ma^3\le\sum_iQ_i\le m$ and is therefore absent with probability at most
$3/(ma^6)<\frac14$. So with positive probability all four patterns occur, a contradiction.
\end{proof}

\section{The colors are continuous at the place}\label{sec:obs}

Recall $X_v$, $\nu_v$ and $X_v^{(n)}$ from Definition~\ref{def:Xv}. Let
\[
    e_v=\Rtri\cap X_v,\qquad\alpha_v=\nu(e_v),\qquad\text{so}\quad\sum_v\alpha_v\le\nu(\Rtri)=1 .
\]
A \emph{named part} of $e_v$ is one of its six subsets on which the colors of $0,1,t$ are prescribed.
In this section $e$ denotes the named part with $\chi(0)=\colC$, $\chi(1)=\colD$, $\chi(t)=\colB$.
We may assume $\nu(X_v)>0$.

\subsection{A remark on convergence}
\begin{lemma}\label{lem:conv}
In the setting of \S\ref{ss:setting}, let $E\subseteq X$, $x\in W_n$ and $x_s\to x$ in $W_n$ at $v$. If
$p_j(x)=0$ on $E$ then $\rho(E\cap\{\chi(x_s)=j\})\to0$; if $p_i(x)=1$ on $E$ then
$\rho(E\cap\{\chi(x_s)\ne i\})\to0$. (Convergence to $0$ of $\rho(E_s)$ implies convergence to $0$ of
$\nu(E_s\cap Y)$ for every $Y$ of finite measure, because $\rho$ and $\nu|_X$ are equivalent: the finite
measure $\nu|_{X\cap Y}$ is absolutely continuous with respect to $\rho$, so for every $\eps>0$ there is
$\delta>0$ such that $\rho(E)<\delta$ implies $\nu(E\cap Y)<\eps$.)
\end{lemma}
\begin{proof}
$\rho(E\cap\{\chi(x_s)=j\})\le\int_{\{p_j(x)=0\}}p_j(x_s)\,d\rho\to0$ by Proposition~\ref{prop:indep}(a), because
the set $\{p_j(x)=0\}$ belongs to $\cF$. The second statement follows by taking complements.
\end{proof}

\subsection{Certainty in a triangle with a horizontal pair}
\begin{lemma}\label{lem:horcert}
\begin{enumerate}
\item Almost surely on $e$ the color $\colB$ is certain at $t$ for the factor of $G_2$ on $X_v^{(2)}$.
\item There is $u_1\ge0$, continuous at $v$ for $T_1$ and for $T_{1/t}$, positive on $e$ and zero off
$\{\chi(1)=\colD\}$. There is $u_0\ge0$, continuous at $v$ for $T_1$ and for $T_{1/(t-1)}$, positive on $e$
and zero off $\{\chi(0)=\colC\}$.
\end{enumerate}
\end{lemma}
\begin{proof}
If $e$ is null we may take $u_0=u_1=0$. Assume henceforth that $\nu(e)>0$.

(1) Work in the setting of \S\ref{ss:setting} with $\mathcal G=G_2$ and $X=X_v^{(2)}$
(Lemma~\ref{lem:sat}). For $s\in k\setminus\{0,\pm1\}$ let
\[
     t_s=t+s\,t(t-1)\in W_2 .
\]
\emph{Claim: $\rho(e\cap\{\chi(t_s)\ne\colB\})\to0$ as $s\to0$ at $v$.} On $e$ the colors $\colC,\colD$ are not
possible at $t$ (Lemma~\ref{lem:possible}(b)), so by Lemma~\ref{lem:conv} they occur at $t_s$ only on a
part of vanishing measure. It remains to exclude $\colA$. On the part of $e$ where $p_\colB(t)=1$ this
follows from Lemma~\ref{lem:conv}. Elsewhere, by Proposition~\ref{prop:certain}, either $p_\colC(0)=1$
or $p_\colD(1)=1$. In the first case $\chi(-st)=\colC$ up to vanishing measure, and
\[
    -st,\quad1,\quad t,\quad t_s\qquad\text{have cross-ratio }\frac{(t_s-t)(-st-1)}{(t_s-1)(-st-t)}=\frac s{1+s},
\]
because $t_s-t=st(t-1)$ and $t_s-1=(t-1)(1+st)$. So the quartet rule excludes $\colA$ at $t_s$. In the second case use the image of this
quartet under the reflection $R(t)\mapsto1-R(1-t)$, namely $1+s(1-t),\,0,\,t,\,t_{-s}$.

The differences $t_s-t_{s'}=(s-s')t(t-1)$ are general for $G_2$. By Proposition~\ref{prop:indep}, the
averages of $I^\colB_{t_{s_j}}$ over $j\le m$, for suitable distinct $s_j\to0$, converge in $L^2(\rho)$ to
$p_\colB(t)$; by the claim they converge to $1$ in measure on $e$. Hence $p_\colB(t)=1$ on $e$.

(2) By the reflection it suffices to construct $u_1$. Let $\mathcal G$ be the group $G_2^*$ in the
coordinate $R'=tR$. In original coordinates it is generated by the translations in the directions
$1/t,1,t$, by $L_0$ and by $U_0$. We have $e\subseteq Z_v(\mathcal G)$: for $T_1,T_t,L_0,D_0$ this is
Theorem~\ref{thm:place}(2), $U_0(r)=L_0(1/r)D_0(r)$, and $\chi\in Z_v(T_{1/t})$ follows from
$1/t\in\cU(\chi)$ (Lemma~\ref{lem:twopoles}) by contraction with $L_0$; the projections commute as in
Lemma~\ref{lem:Gn}. Let $X$ be the saturation of $e$ under $\mathcal G$. In the coordinate $R'$ the
labels $0,1,t$ become $0,t,t^2\in W_2$, so $W_2$ is tricolored on $X$. We now work in the coordinate
$R'$; the colors of $0,t,t^2$ are $\colC,\colD,\colB$ on $e$. For $s\in k\setminus\{0,\pm1\}$ let
\[
    z_s=t+s(t-1)\in W_1,\qquad x_s=(1+s)t^2-st\in W_2 .
\]
The quartets $(0,t,z_s,x_s)$ and $(st,t,z_s,t^2)$ have constant cross-ratios: for a quartet
$(y,t,z_s,x)$ the ratio $(x-t)(z_s-y)/\bigl((x-z_s)(t-y)\bigr)$ equals $1+s$, resp.\ $1/(1-s)$, because
\begin{gather*}
   x_s-t=(1+s)\,t(t-1),\qquad x_s-z_s=(t-1)\bigl((1+s)t-s\bigr),\\
   z_s-st=t-s,\qquad t^2-z_s=(t-1)(t-s).
\end{gather*}

\emph{Claim: $\rho(e\cap\{\chi(z_s)\ne\colD\})\to0$.} For the factor of $G_2^*$, the colors $\colC,\colB$ are not
possible at $t$ on $e$. Where $p_\colD(t)=1$ we are done. Elsewhere either $p_\colB(t^2)=1$, and then
$\chi(x_s)=\colB$ up to vanishing measure and the first quartet excludes $\colA$ at $z_s$; or $p_\colC(0)=1$, and
then $\chi(st)=\colC$ up to vanishing measure and the second quartet does.

Now apply Proposition~\ref{prop:indep} to the subgroup $G_1^*$ (same $X$, same $f$). The differences
$z_s-z_{s'}=(s-s')(t-1)$ are general for $G_1^*$, so as before the conditional probability of $\colD$ at
$t$ for the factor of $G_1^*$ equals $1$ on $e$. By Lemma~\ref{lem:witness} there is $u_1\ge0$,
continuous for $G_1^*$, positive on $e$ and zero off the event that the label $t$ has color $\colD$.
The translations of $G_1^*$ are those in the directions $1,t$ of the coordinate $R'$, that is,
$1/t$ and $1$ in the original coordinates, where the label is $1$.
\end{proof}

\subsection{The theorem on observations}
\begin{theorem}\label{thm:obs}
Let $\cF$ be the continuous factor of $G_1$ at $v$ on $X=X_v$ (\S\ref{ss:setting}). Almost surely on
$X_v$, $p_i(x)\in\{0,1\}$ for every $x\in W_1$ and every color $i$; that is, every color indicator
$I^i_x$, $x\in W_1$, is $\cF$-measurable. Consequently:
\begin{enumerate}
\item for a sequence $x_j\to x$ in $W_1$ at $v$, $I^i_{x_j}\to I^i_x$ in $L^2(\rho)$, hence in measure on
every subset of $X_v$ of finite $\nu$-measure;
\item if $Y\subseteq X_v$ has finite measure and is defined by the colors of points of $W_1$, then
$\ind_Y\in\mathcal C_v(G_1)$;
\item the closed subspace $\cH_v\subseteq L^2(\nu)$ of functions that vanish off $X_v$ and are
measurable with respect to the colors of the points of $W_1$ is contained in $\mathcal C_v(G_1)$.
\end{enumerate}
\end{theorem}
\begin{proof}
Let $x,y,z\in W_1$ be a triangle with distinct slopes and $P=P(x,y,z)$, and consider the event
$E\subseteq X_v$ that $x,y,z$ are tricolored with prescribed colors and $\chi(P)=\chi(x)$. Let
$h=z-y$. By Theorem~\ref{thm:place}(3) the second plane, normalized so that $y,z,P$ become $0,1,t$, is
regular with place $v$. So Lemma~\ref{lem:horcert} applies in the normalized coordinates and gives
three nonnegative vectors, positive on $E$, continuous at $v$ for the translations $T_h$ (the
direction $1$ of the normalized coordinates), and vanishing off the events that $y$, $z$, $P$ have
their prescribed colors. We may restrict them to the $T_h$-invariant set $X_v$.

Let $\cF_h\supseteq\cF$ be the factor of $T_h$ on $X_v$, with the same $f$. By
Lemma~\ref{lem:witness} the colors of $y,z,P$ are certain for $\cF_h$ on $E$. Let $S\in\cF_h$ be the
set where the three prescribed colors are certain. On $S$ the points $y,z,P$ have three different
active colors, so $x$ is not $\colA$ by the quartet rule; hence $p^h_\colA(x)=0$ on $S\supseteq E$. Since
$h$ has degree one it is general for $G_1$, and \eqref{eq:fullproj} with $M=1$ says $p^h_i=p_i$ at
points of $W_1$. So on $E$: $p_\colA(x)=0$, and the prescribed colors of $y$ and $z$ are certain for $\cF$.
As $W_1$ is tricolored, only one active color is possible at $x$ (Lemma~\ref{lem:possible}(b)), so it
is certain too.

By Proposition~\ref{prop:poly}(4), every active point of $W_1$ is a vertex of a tricolored triangle
with distinct slopes. Hence for every $x\in W_1$ and active $i$, almost surely $\chi(x)=i$ implies
$p_i(x)=1$. So $I^i_x=\ind_{\{p_i(x)=1\}}$ for the active colors, and then also for $\colA$.

(1) follows from Proposition~\ref{prop:indep}(a). (2) $Y\in\cF$, so $f\ind_Y$ is continuous. For
$g\in G_1$ near the identity
$\norm{f(g\ind_Y-\ind_Y)}\le\norm{g(f\ind_Y)-f\ind_Y}+\norm{gf-f}\to0$; as $f>0$ on $Y$ and $\nu(Y)<\infty$ this
gives $\nu(Y\setminus gY)\to0$, and $\nu(gY\setminus Y)=\nu(Y\setminus gY)$. (3) follows by approximation
with simple functions.
\end{proof}

In terms of colorings, conclusion (1) reads as follows. For $x,y\in W_1$, exactly two of the four
indicators change when the colors of $x$ and $y$ differ, so
$\sum_i(I^i_x-I^i_y)^2=2\,[\chi(x)\ne\chi(y)]$ and
\[
    \rho\{\chi(x)\ne\chi(y)\}=\frac12\sum_i\norm{I^i_x-I^i_y}_{L^2(\rho)}^2 .
\]
Hence $\rho\{\chi(x_j)\ne\chi(x)\}\to0$ whenever $x_j\to x$ in $W_1$ at $v$.
This is \emph{continuity in probability}, a weaker assertion than continuity of
almost every individual coloring. For each fixed $x\in k_v^2$, the extension in
Lemma~\ref{lem:ext}(b) determines $\hat\chi(x)$ up to a $\nu_v$-null set of
colorings. By Tonelli, any two jointly measurable versions agree for Haar-almost
every $x\in k_v^2$ for $\nu_v$-almost every $\chi$.

\section{Separation of colors and missing poles}\label{sec:poles}

\subsection{A union bound}
We use absolute values $\abs\cdot_v$ inducing the topology of $k_v$ and the maximum norm on
coefficient spaces $k_v^d$. A point is \emph{rational} if its coordinates lie in $k$.

\begin{lemma}\label{lem:union}
Let $A,B_1,\dots,B_r\subset k_v^d$ be balls, $\mu$ a finite measure, and $w_j\colon B_j\to L^2(\mu)$
continuous maps. Let $E=\bigcup_\iota E_\iota$ be a countable union of events and, for each $\iota$, let
$g_{\iota1},\dots,g_{\iota r}$ be invertible affine maps defined over $k$ with $g_{\iota j}A\subseteq B_j$ and
$\vol(B_j)\le C_j\vol(g_{\iota j}A)$. Suppose that for every $\iota$ and every rational $u\in A$
\[
      \sum_j\abs{w_j(g_{\iota j}u)}^2\ge1\qquad\mu\text{-almost everywhere on }E_\iota .
\]
Then $\mu(E)\le\sum_jC_j\sup_{y\in B_j}\norm{w_j(y)}^2$.
\end{lemma}
\begin{proof}
Make the $E_\iota$ disjoint. For rational $u$ we have
$\mu(E_\iota)\le\sum_j\norm{\ind_{E_\iota}w_j(g_{\iota j}u)}^2$, and by continuity this holds for all $u\in A$.
Average over $u\in A$: the image of normalized Haar measure of $A$ under $g_{\iota j}$ has density at
most $C_j$ with respect to normalized Haar measure on $B_j$. Summing over $\iota$ and using
$\sum_\iota\norm{\ind_{E_\iota}w}^2\le\norm w^2$ gives the claim.
\end{proof}

\subsection{Separation}
\begin{lemma}[Separation]\label{lem:sep}
In the setting of \S\ref{ss:setting}, on the event that $W_n$ is tricolored, almost surely: for
every $x\in W_n$ at which an active color is possible there is a neighborhood of $x$ in $W_n$ (for
the $v$-adic topology of the coefficients) in which neither of the other two active colors is
possible. In particular, almost surely on $X_v$ every active point of $W_1$ has a neighborhood in $W_1$
containing no point of a different active color.
\end{lemma}
\begin{proof}
The maps $x\mapsto p_i(x)$ extend continuously to the completion $\widehat W_n=k_v[t]_{\le n}$: indeed
$fp_i(x)=T_x(1)\,A\,T_x(-1)f$ where $A$ is the compression to $\mathcal C_v(\mathcal G)$ of multiplication
by $I^i_0$, and the translations act strongly continuously on $\mathcal C_v(\mathcal G)$, hence extend to
$\widehat W_n$ (Lemma~\ref{lem:complete}).

Fix rational $x,z\in W_n$, an integer $m\ge1$ and $\lambda\in k$ with $0<\abs\lambda_v<1$. Let $E^\lambda$ be
the event that $p_\colB(x)\ge1/m$, $p_\colD(z)\ge1/m$ and $p_\colC(x')>0$ for some rational $x'$ with
$\norm{x'-x}\le\abs\lambda_v$. Apply Lemma~\ref{lem:union} with $\mu=\rho$, the events indexed by $x'$,
\[
   A=B_1=B(z,s),\quad g_{x'1}=\mathrm{id},\qquad g_{x'2}(u)=x'+\lambda(u-x'),\quad B_2=B(x,M\abs\lambda_v),
\]
where $0<s\le1$ and $M=4+\norm{z-x}$, and with
$w_1(u)=m(p_\colD(u)-p_\colD(z))$, $w_2(y)=m(p_\colB(y)-p_\colB(x))$. The constants are $C_1=1$ and
$C_2=\vol B(0,M)/\vol B(0,s)$, independent of $\lambda$. For rational $u$ the points $u$, $x'$ and
$g_{x'2}(u)$ are collinear, so by Lemma~\ref{lem:possible}(a) one of $p_\colD(u)$, $p_\colB(g_{x'2}u)$ vanishes
where $p_\colC(x')>0$; thus $\abs{w_1(u)}\ge1$ or $\abs{w_2(g_{x'2}u)}\ge1$ on the event. Hence
\[
   \rho(E^\lambda)\le\sup_{B(z,s)}\norm{w_1}^2+C_2\sup_{B(x,M\abs\lambda_v)}\norm{w_2}^2 .
\]
Choose first $s$ and then $\lambda$ small: $\rho(\bigcap_\lambda E^\lambda)=0$. Since $W_n$ is tricolored
there is a point $z$ where $\colD$ occurs, hence is possible. Taking all $m$, $x$, $z$ and all namings
gives the first assertion. The second follows for $\mathcal G=G_1$, $X=X_v$, because actual colors are possible.
\end{proof}

\begin{definition}
A \emph{pole} $c\in k$ is \emph{present} for $\chi$ if $1/(t-c)\in\cU(\chi)$ and \emph{missing}
otherwise. Let $V_c=W_1+k/(t-c)$, with the norm given by the coefficients.
\end{definition}

\begin{corollary}\label{cor:Vc}
Almost surely on $X_v$, if the pole $c$ is present then $\chi\in Z_v(T_u)$ for every $u\in V_c$, and
every active point of $V_c$ has a neighborhood in $V_c$ containing no point of a different active
color.
\end{corollary}
\begin{proof}
$\chi\in Z_v(T_{1/(t-c)})$ by contraction with $L_0$ (Lemma~\ref{lem:contract}, Theorem~\ref{thm:place}).
Let $\mathcal G_c$ be the group generated by the translations by $V_c$, by $L_0$ and by $U_c$. As in
Lemma~\ref{lem:Gn}, $\chi\in Z_v(\mathcal G_c)$. In the coordinate $R'=(t-c)R$ and the variable
$\tau=t-c$ the group $\mathcal G_c$ is $G_2^*$ and $V_c$ becomes $k[\tau]_{\le2}$, which is tricolored
on the saturation of our event. Apply Lemma~\ref{lem:sep}; actual colors are possible.
\end{proof}

\subsection{An exact period}
Let $e$ be the named part of $e_v$ with $\chi(0)=\colC$, $\chi(1)=\colD$, $\chi(t)=\colB$. By
Lemma~\ref{lem:twopoles} the poles $0$ and $1$ are present on $e$. For $z_0\in\{0,1\}$ let
\[
     F_{z_0}(r)=[\chi(z_0+r(t-z_0))=\colB]\qquad(r\in k).
\]
Thus $F_{z_0}(1)=1$, and by Lemma~\ref{lem:sep} almost surely $F_{z_0}(r)=0$ for all $r$ in a
neighborhood of $0$ at $v$.

\begin{lemma}[Period]\label{lem:period}
Almost surely on $e$: let $z_0\in\{0,1\}$, let $c\in k$ be a missing pole, and let $y_1,y_2\in k$ have
the color of the other constant ($\colD$ if $z_0=0$, $\colC$ if $z_0=1$). Then
\[
     F_{z_0}\Bigl(r+\frac{y_2-y_1}{c-z_0}\Bigr)=F_{z_0}(r)\qquad\text{for all }r\in k .
\]
\end{lemma}
\begin{proof}
Let $y\in k$ have the color of the other constant, and $u=(t-z_0)/(c-z_0)$, so $u(c)=1$ and
$u-1=(t-c)/(c-z_0)$. For $\beta\in k$ put
\[
    x=z_0+\beta u,\qquad x'=z_0+(y-z_0-\beta)\frac u{u-1}.
\]
\emph{Claim: $\chi(x)=\colB$ if and only if $\chi(x')=\colB$.} A direct computation gives
\begin{equation}\label{eq:xprime}
   x'-y=-\frac{x-y}{u-1},\qquad \beta(x'-z_0)=\frac{(y-z_0-\beta)(x-z_0)}{u-1},\qquad x(c)=z_0+\beta .
\end{equation}
First suppose that $\beta\notin\{0,y-z_0\}$. With $h=x(c)$ we have $x'=y+z_0-h-(h-y)(h-z_0)/(x-h)$, the image of $x$ under
a M\"obius map with constant coefficients fixing $y$ and $z_0$. So $x,x',y,z_0$ have constant
cross-ratio. If exactly one of $x,x'$ has color $\colB$, the other is not $\colA$, so it has the color of
$y$ or of $z_0$; let $p\in\{y,z_0\}$ be the point of the remaining color. Then $p,x',x$ are
tricolored, $x-p\in W_1$, and by \eqref{eq:xprime} $x'-p=\kappa(x-p)/(t-c)$ with $\kappa\in\kx$ and
$(x-p)(c)\ne0$. By \eqref{eq:H} (with $u=x'-p$, $w=x-p$) we get $x'-p\in\cU(\chi)$; subtracting a
constant, $1/(t-c)\in\cU(\chi)$, contrary to the assumption.

If $\beta=y-z_0$ then $x'=z_0$ is not $\colB$, and $x$ is not $\colB$ either: otherwise $y,z_0$ and the
non-constant $x\in W_1$ would be tricolored with $x(c)=y$, and Lemma~\ref{lem:twopoles} would make $c$
present. If $\beta=0$ then $x=z_0$ is not $\colB$, and $x'=y+(y-z_0)(c-z_0)/(t-c)$ is not $\colB$: otherwise
\eqref{eq:H} for $y,x',z_0$ gives $x'-y\in\cU(\chi)$ and $c$ would be present.

The claim for $(y_1,\beta)$ and for $(y_2,\beta+y_2-y_1)$ involves the same point $x'$. Hence
$\chi(z_0+\beta u)=\colB$ if and only if $\chi(z_0+(\beta+y_2-y_1)u)=\colB$; put $r=\beta/(c-z_0)$.
\end{proof}

\begin{corollary}\label{cor:archpoles}
If $v$ is archimedean then almost surely on $e$ every pole $c\in k$ is present.
\end{corollary}
\begin{proof}
The pole $0$ is present by Lemma~\ref{lem:twopoles}; let $c\in\kx$. By Theorem~\ref{thm:obs}(2) the
indicator of $e$ is continuous at $v$ for the translations $T_1$. Since $v$ is archimedean,
$c/n\to0$ at $v$ as the integer $n$ tends to infinity, so $\nu(e\setminus T_1(c/n)e)\to0$. On
$e\cap T_1(c/n)e$ the constant $1+c/n$ has color $\colD$. If $c$ is missing for such a coloring,
Lemma~\ref{lem:period} with $z_0=0$, $y_1=1$ and $y_2=1+c/n$ shows that $1/n$ is a period of $F_0$;
applying it $n$ times gives $F_0(0)=F_0(1)=1$. But $F_0(0)=[\chi(0)=\colB]=0$. Hence the event that $c$ is
missing is contained in $e\setminus T_1(c/n)e$ for every $n$, so it is null.
\end{proof}

\begin{corollary}[Few missing residues]\label{cor:residues}
Let $v$ be finite and, for $i\in\{\colC,\colD\}$, let $K_i=K_i(\chi)$ be the closure in $\cO_v$ of the set of
$y\in k\cap\cO_v$ with $\chi(y)=i$. Almost surely on $e$: if $\max(\vol K_\colC,\vol K_\colD)\ge\theta>0$, then
the missing poles $c\in k\cap\cO_v$ such that $c$ and $c-1$ are units lie in at most $1/\theta$ residue
classes modulo the maximal ideal.
\end{corollary}
\begin{proof}
Let $i$ be a color with $\vol K_i\ge\theta$, let $z_0\in\{0,1\}$ be the constant of the other color and
$a=1-z_0$ the constant of color $i$. Choose one missing pole $c$ of the kind in the statement in each
residue class that contains one; let there be $N\ge1$ of them, and put $m_c=1/(c-z_0)$. The $m_c$ are
units, and so are their differences $m_c-m_{c'}=(c'-c)/((c-z_0)(c'-z_0))$ for $c\ne c'$.

Let $\Pi\subseteq\cO_v$ be the closure of the group of all periods $\pi\in k\cap\cO_v$ of $F_{z_0}$. Then
$1\notin\Pi$: a period $\pi$ close to $1$ would give $F_{z_0}(1)=F_{z_0}(1-\pi)=0$, because $F_{z_0}$
vanishes near $0$. So the cosets $\Pi$ and $1+\Pi$ are disjoint, and $p:=\vol\Pi\le\frac12$. By
Lemma~\ref{lem:period} with $y_1=a$, and by continuity, $m_c(K_i-a)\subseteq\Pi$ for every $c$; in
particular $p\ge\vol K_i>0$.

Let $U,V$ be independent and uniform in $\cO_v$. For $c\ne c'$ the map
$(U,V)\mapsto(U+m_cV,\,U+m_{c'}V)$ has unit determinant, so the variables $U+m_cV$ are uniform and
pairwise independent, and (compare (S4) in \S\ref{ss:five})
\[
    \bE\Bigl(\sum_c\bigl(\ind_\Pi(U+m_cV)-p\bigr)\Bigr)^2=Np(1-p).
\]
On the event $V\in K_i-a$, which has probability $\vol K_i$, all the $m_cV$ lie in the group $\Pi$, so
every summand equals $\ind_\Pi(U)-p$; this event alone contributes $\vol(K_i)\,N^2p(1-p)$ to the
expectation. Hence $N\vol K_i\le1$.
\end{proof}

\section{Exclusion of complex places}\label{sec:arch}

In this section $v$ is a complex place, $\abs\cdot=\abs\cdot_v$ is the usual modulus, and $e$ is the
named part of $e_v$ with colors $\colC,\colD,\colB$ at $0,1,t$. For $c\in k\setminus\{0,1\}$ let
\[
    R_c=\frac{(1-c)\,t}{t-c}=(1-c)+\frac{c(1-c)}{t-c}\ \in J_c=k+\frac k{t-c},
\]
and give the plane $J_c$ the norm $\norm{P+\delta/(t-c)}=\max(\abs P,\abs\delta)$ for $P,\delta\in k$. The
plane $J_c$ contains $0$, $1$ and $R_c$, but not $t$. For an integer $M\ge2$ let $\mathcal R_M$ be the
set of $c\in k$ with $\abs c\le M$, $\abs c\ge1/M$ and $\abs{1-c}\ge1/M$.

We will use three \emph{witnesses}: vectors $f_1,f_0,f_t\ge0$ in $L^2(\nu)$, positive on $e$, such that
\begin{itemize}
\item $f_1$ vanishes off $\{\chi(1)=\colD\}$ and is continuous at $v$ for the translations by $k+k/t$;
\item $f_0$ vanishes off $\{\chi(0)=\colC\}$ and is continuous at $v$ for the translations by $k+k/(t-1)$;
\item $f_t$ vanishes off $\{\chi(t)=\colB\}$ and is continuous at $v$ for the translations by $W_1$.
\end{itemize}
They exist by Lemma~\ref{lem:horcert}: $f_1=u_1$ and $f_0=u_0$ are the vectors of part (2), and $f_t$ is
a witness of the certainty in part (1) (Lemma~\ref{lem:witness}), which is continuous for $G_2$ and in
particular for the translations by $W_2\supset W_1$.

\begin{lemma}[Active balls]\label{lem:balls}
Almost surely on $e$, for every $M\ge2$ there is $\eta>0$ such that for all $c\in\mathcal R_M$:
\begin{enumerate}
\item[\textup{(a)}] all points of $J_c$ at distance less than $\eta$ from $R_c$ are active;
\item[\textup{(b)}] either all or none of these points have color $\colB$.
\end{enumerate}
\end{lemma}
\begin{proof}
\emph{Step 1: uniform activity.} Let $c\in\mathcal R_M$ and $P,\delta\in k$ with
$\abs P,\abs\delta<\rho_0\le1/(2M^2)$, and let $Q=R_c+P+\delta/(t-c)$. For $W\in W_1$ and
$s\in k\cup\{\infty\}$ let
\[
    Q_s=t+P-W+\frac{N}{t-s},\qquad N=t(1-t)+\delta+(t-c)W
\]
(with $Q_\infty=t+P-W$). Since $N(c)=c(1-c)+\delta\ne0$, $s\mapsto Q_s$ is a M\"obius map with
coefficients in $K$, so $Q_0,Q_1,Q_\infty,Q_c$ have the same cross-ratio as $0,1,\infty,c$, a constant.
Using $t+t(1-t)/(t-c)=R_c$ one finds
\[
  Q_c=Q,\qquad Q_0=1+\frac{Z_0}t,\qquad Q_1=\frac{Z_1}{t-1},\qquad Q_\infty=t+Z_\infty,
\]
\[
  Z_0=tP+\delta-cW,\qquad Z_1=(t-1)P+\delta+(1-c)W,\qquad Z_\infty=P-W ,
\]
and $Z_0,Z_1,Z_\infty\in W_1$ because $P$ is a constant. For $Z\in W_1$ consider the translated witnesses
\[
    F_0(Z)=T_{Z/t}(1)f_1,\qquad F_1(Z)=T_{Z/(t-1)}(1)f_0,\qquad F_\infty(Z)=T_Z(1)f_t .
\]
They depend continuously on $Z$ for the topology at $v$, uniformly, so they extend continuously to
the completion $\widehat W_1\cong\bC^2$. By \eqref{eq:forward}, $F_0(Z_0)$ vanishes off $\{\chi(Q_0)=\colD\}$,
$F_1(Z_1)$ off $\{\chi(Q_1)=\colC\}$ and $F_\infty(Z_\infty)$ off $\{\chi(Q_\infty)=\colB\}$. So if $\chi(Q)=\colA$, the
quartet rule shows that for every $W\in W_1$ at least one of $F_0(Z_0)$, $F_1(Z_1)$, $F_\infty(Z_\infty)$
vanishes at $\chi$.

Fix $m\ge1$ and let $e^{(m)}$ be the part of $e$ where $f_1,f_0,f_t\ge1/m$; these parts exhaust $e$.
Apply Lemma~\ref{lem:union} with $\mu=\nu|_{e^{(m)}}$ to the event $E^{\rho_0}\subseteq e^{(m)}$ that $\chi(Q)=\colA$
for some $(c,P,\delta)$ as above: $A$ is the ball of radius $\rho_0$ in $\widehat W_1$, the maps are
$W\mapsto Z_0,Z_1,Z_\infty$, the balls $B_j$ have radius $(M+4)\rho_0$, and
\[
     w_j(Z)=m\bigl(F_j(Z)-F_j(0)\bigr)\qquad(j=0,1,\infty).
\]
On the event with data $(c,P,\delta)$, for every rational $W$ some $F_j(Z_j)$ vanishes while
$F_j(0)\ge1/m$, so $\abs{w_j(Z_j)}\ge1$. The linear parts of the three maps are multiplication by $-c$,
$1-c$, $-1$, of modulus at least $1/M$, so $C_j\le((M+4)M)^4$. Hence
\[
    \nu(E^{\rho_0})\le3\,((M+4)M)^4\sup\bigl\{\norm{w_j(Z)}^2:\ \norm Z\le(M+4)\rho_0,\ j=0,1,\infty\bigr\},
\]
which tends to $0$ with $\rho_0$. The events $E^{\rho_0}$ decrease with $\rho_0$, so their intersection
over a sequence $\rho_0\to0$ is null. Hence almost surely on $e^{(m)}$, and therefore on $e$, there
is $\rho_0>0$ such that all points of $J_c$ within $\rho_0$ of $R_c$ are active, for all
$c\in\mathcal R_M$. This is (a) with $\eta=\rho_0$.

\emph{Step 2: the color $\colB$.} By Corollary~\ref{cor:archpoles} every pole is present, so
Corollary~\ref{cor:Vc} applies to every $V_c\supset J_c$. Suppose $x_0,y_0$ are points of $J_c$ within
$\rho_0$ of $R_c$, one of color $\colB$ and the other of a different color, and let $h=y_0-x_0$. By
Corollary~\ref{cor:Vc} and Step~1 there is $\eps>0$ such that $x_0+u$ has the color of $x_0$ and
$y_0+u$ the color of $y_0$ for all $u\in J_c$ with $\norm u<\eps$. So every line $x_0+u+kh$ with
$\norm u<\eps$ misses the third active color, which is $\colC$ or $\colD$. Let $z\in\{0,1\}$ be the constant
of that color; it lies in $J_c$. Since $\chi\in Z_v(T_h)$, Lemma~\ref{lem:rec} gives $b\in\kx$ such
that $z+bh$ has the color of $z$.

Divide the segment from $x_0$ to $y_0$ into $N'$ equal steps. Its points lie in the ball (which is
convex) with a uniform margin, they are active, and they have the color of $x_0$ or of $y_0$. So
there are parameters $\alpha$ and $\beta=\alpha+1/N'$ such that $x=x_0+\alpha h$ and $y=x_0+\beta h$
have different colors. Put
\[
   \lambda=\frac{\alpha-\beta}{b+\alpha-\beta},\qquad p=(1-\lambda)x+\lambda z=(1-\lambda)y+\lambda(z+bh)\in J_c .
\]
For large $N'$, $\lambda$ is small, so $p$ lies in the ball and $\norm{p-x}<\eps$. The line through
$x$ and $z$ misses the color of $y$, and the line through $y$ and $z+bh$ misses the color of $x$.
So $p$, being active, has the color of $z$. But $p$ lies on the line $x_0+(p-x)+kh$, which misses
that color. This contradiction proves (b).
\end{proof}
The restriction to the plane $J_c$ and to the color $\colB$ in (b) guarantees that the third color
has a witness $z\in\{0,1\}$ inside the plane.

\begin{proposition}\label{prop:noarch}
If $v$ is a complex place then $\nu(X_v)=0$.
\end{proposition}
\begin{proof}
\emph{Step 1: almost surely on $e$ some constant has color $\colA$.} On $e$ we have
$[\chi(r)=\colD]\le D_0(r)\ind_{\Rtri}$ for $r\in\kx$, because $D_0(r)$ maps $0,1,t$ to $0,r,t$; and
$[\chi(r)=\colC]\le D_1(1-r)\ind_{\Rtri}$ for $r\ne1$, because $D_1(1-r)$ maps $0,1,t$ to $r,1,t$. By
Lemma~\ref{lem:met} the $\theta_n$-averages over $r$ of the right-hand sides converge in $L^2$ to the
projections of $\ind_{\Rtri}$ onto the invariant vectors of $D_0$ and $D_1$. These projections
vanish on $e$, because $e$ is disjoint from $Z_0(D_0)$ and $Z_0(D_1)$ by
Proposition~\ref{prop:regular}(3)(ii). As $\nu(e)<\infty$, along a subsequence the
$\theta_n$-frequency of the constants of color $\colC$ or $\colD$ tends to $0$ almost surely on $e$. The
color $\colB$ does not occur on $k$ by the line rule. So some constant has color $\colA$.

\emph{Step 2: $[\chi(R_c)=\colB]$ is constant for rational $c>1$.}
Fix a coloring in $e$ satisfying Step~1 and Lemma~\ref{lem:balls}. Choose $z\in k$ of color $\colA$.
For $y\in\{0,1\}$ and distinct $c,d\in\mathcal R_M$ put $\epsilon=d-c$, $A_0=1-c$, $\varrho=c(1-c)$, and
$h=R_c(d)=A_0+\varrho/\epsilon$. For small $\abs\epsilon$ we have $h\ne y,z$. The M\"obius map
$J(X)=y+z-h-(h-y)(h-z)/(X-h)$ has constant coefficients and fixes $y,z$. Since
$R_c-h=-\varrho\,(t-d)/(\epsilon(t-c))$ and $(t-c)/(t-d)=1+\epsilon/(t-d)$, we get
\begin{gather*}
  J(R_c)=A'+\frac{\varrho'}{t-d}\in J_d,\qquad A'=A_0+\epsilon\,\frac{(A_0-y)(A_0-z)}\varrho,\\
  \varrho'=\varrho+(2A_0-y-z)\epsilon+\epsilon^2\,\frac{(A_0-y)(A_0-z)}\varrho .
\end{gather*}
Since $\abs\varrho\ge M^{-2}$, the distance in $J_d$ between $J(R_c)$ and $R_d=(1-d)+d(1-d)/(t-d)$ tends
to $0$ with $\epsilon$, uniformly in $c\in\mathcal R_M$. Suppose that $c,d$ are so close that this
distance is less than the number $\eta$ of Lemma~\ref{lem:balls} for both choices of $y$, and that
exactly one of $R_c,R_d$ has color $\colB$; name them so that it is $R_d$. Then $R_c$, which is active
by Lemma~\ref{lem:balls}(a), has color $\colC$ or $\colD$. Take for $y$ the constant of the other of
these two colors. By Lemma~\ref{lem:balls}(b), $J(R_c)$ has color $\colB$. So $y,z,R_c,J(R_c)$ is a
constant quartet with four colors, which is impossible. Hence there is $\eta'=\eta'(\chi,M,z)>0$ such that
$[\chi(R_c)=\colB]=[\chi(R_d)=\colB]$ whenever $c,d\in\mathcal R_M$ and $\abs{c-d}<\eta'$.

Now take any rational $1<c<d$. Choose $M$ large enough that $[c,d]\cap\bQ\subseteq\mathcal R_M$.
Divide $[c,d]$ into equal subintervals of length less than $\eta'$. Their endpoints are rational,
so the indicator agrees at consecutive endpoints and hence at $c$ and $d$.

\emph{Step 3: $\chi(R_c)=\colB$ for every rational $c>1$.}
Fix $z\in k$ and put $e_z=\{\chi\in e:\chi(z)=\colA\}$. By Step~1 these sets cover $e$ up to a null set.
Let $c$ tend to infinity through the positive integers. For each $y\in\{0,1\}$ use the map $J$ of
Step~2 with $h=R_c(\infty)=1-c$, and denote it by $\varphi_y$. For large $c$ we have $h\notin\{0,y,z\}$.
Since $R_c-h=ch/(t-c)$,
\[
     \varphi_y(R_c)=\frac{yz}h-\frac{(h-y)(h-z)}{ch}\,t\longrightarrow t
     \qquad\text{in } W_1 .
\]
As $\chi(t)=\colB$ on $e$, Theorem~\ref{thm:obs}(1) gives
\[
      \nu\{\chi\in e:\chi(\varphi_y(R_c))\ne\colB\}\longrightarrow0\qquad(y=0,1).
\]
On the part of $e_z$ where the indicator in Step~2 is zero, $R_c$ has color $\colC$ or $\colD$ by
Lemma~\ref{lem:balls}(a). Choose $y\in\{0,1\}$ of the other color. The quartet rule for
$y,z,R_c,\varphi_y(R_c)$ then excludes color $\colB$ at $\varphi_y(R_c)$. Thus for every sufficiently large $c$
this part of $e_z$ lies in the union of the two exceptional sets above and so has measure zero.
The claim follows since $k$ is countable.

\emph{Step 4: a contradiction at the pole $1$.} Put $s_n=1/n$ for $n\ge1$ and
$E_n=\{\chi\in e:\chi(t+s_n)=\colB\}$. Since $t+s_n\to t$ in $W_1$, Theorem~\ref{thm:obs}(1)
again gives $\nu(E_n)\to\nu(e)$.

For $\chi\in E_n$ the coloring $\chi_n=V(s_n)^{-1}\chi$, given by $\chi_n(R)=\chi(R(t+s_n))$,
belongs to $e$ because base translations fix the constants and preserve $X_v$. They also
preserve $\nu$, so outside a single null set we may apply Step~3 to $\chi_n$ for every $n$
with $\chi\in E_n$. Taking the rational pole $c=1+s_n>1$, we find that the label
\[
      R_{1+s_n}(t+s_n)=-s_n-\frac{s_n(1+s_n)}{t-1}\in J_1
\]
has color $\colB$ under $\chi$. These labels tend to $0$ in $J_1\subset V_1$. But the pole $1$ is
present by Lemma~\ref{lem:twopoles}, so by Corollary~\ref{cor:Vc} the point $0$, of color $\colC$,
has a neighborhood in $V_1$ containing no point of color $\colB$. Thus almost every $\chi\in e$
belongs to only finitely many $E_n$. Since $\nu(e)<\infty$, dominated convergence gives
$\nu(E_n)\to0$. Hence $\nu(e)=0$, and the same holds for the other named parts, so $\nu(e_v)=0$.

\emph{Step 5.} For almost every $\chi\in X_v$, Proposition~\ref{prop:poly} and Theorem~\ref{thm:place}(3) give
a tricolored triangle $x,y,z$ with distinct slopes whose second plane is regular with place $v$.
The element of $\bG$ that normalizes $y,z,P(x,y,z)$ to $0,1,t$ maps $\chi$ into $e_v$. There are
countably many such elements, so $\nu(X_v)=0$.
\end{proof}

\section{Proof of the localization theorem}\label{sec:assembly}

We now prove Theorem~\ref{thm:local}. The field $k$ contains a primitive cube root of unity and has no real
place. For a finite place $v$ let $X_v$ and $\nu_v$ be as in Definition~\ref{def:Xv}. By
Proposition~\ref{prop:noarch}, $\nu(X_v)=0$ for the archimedean places, so almost surely
\begin{equation}\label{eq:dichotomy}
\begin{minipage}{.86\linewidth}
if $\chi\in\Om_*$ and $W_1$ is tricolored, then either $W_1$ has a supporting line, or $\chi\in X_v$ for
exactly one finite place $v$.
\end{minipage}
\end{equation}
Recall $e_v=\Rtri\cap X_v$, $\alpha_v=\nu(e_v)$ and $\sum_v\alpha_v\le1$.

\subsection{Covering by copies of $e_v$}
For non-collinear $x,y,z\in W_1$ with distinct slopes let $P=P(x,y,z)$ as in \eqref{eq:quad},
$\tau=(P-y)/(z-y)$ (a polynomial of degree one), and
\[
    g=g_{(x;y,z)}\in\bG,\qquad gR=y+(z-y)\cdot R\circ\tau,\qquad\text{so}\quad g(0,1,t)=(y,z,P).
\]
\begin{lemma}[Covering]\label{lem:cover}
\begin{enumerate}
\item[\textup{(a)}] $X_v\cap R_{\{x,y,z\}}\subseteq g_{(x;y,z)}e_v\cup g_{(y;z,x)}e_v\cup g_{(z;x,y)}e_v$ up to a null set. In
particular $\nu_v(R_{\{x,y,z\}})\le3\alpha_v$.
\item[\textup{(b)}] $x=g(R_c)$ and $W_1=g(J_c)$, where $c=1-\frac{s_x-s_y}{s_z-s_y}$ is the number
$c_{\pole}$ of \eqref{eq:cpole} and $R_c=(1-c)t/(t-c)$.
\item[\textup{(c)}] Let $H$ be a placement and let $x,y,z\in H$ be non-collinear. Consider the part
of $\Odd(H)$ on which $W_1$ has a supporting line, $y$ and $z$ carry the two confined colors, and
$x$ carries the third active color. Up to a null set it is contained in
$\bigcup_{v\text{ finite}}g\bigl(e_v\cap\{\text{the pole }c\text{ is missing}\}\bigr)$, with $g=g_{(x;y,z)}$ and $c$
as in \textup{(b)}.
\end{enumerate}
\end{lemma}
\begin{proof}
(a) Let $\chi\in X_v$ with $x,y,z$ tricolored. Name the vertices so that $\chi(P)=\chi(x)$. By
Theorem~\ref{thm:place}(3) the second plane is regular with place $v$; in the coordinates $g^{-1}$ it
is $W_1$ and $y,z,P$ are $0,1,t$. So $g^{-1}\chi\in e_v$.

(b) Let $\lambda=1-c$ as in \eqref{eq:quad} and $X'=(x-y)/(z-y)$. By Lemma~\ref{lem:quad}(3),
$\tau=(1-\lambda)(y-x)/(w-x)$, and $w-x=(z-y)(\lambda-X')$; hence $\tau=cX'/(X'-\lambda)$, that is,
$X'=(1-c)\tau/(\tau-c)$. This says $x=g(R_c)$. The map $g$ is affine over $k$, the points $0,1,R_c$
span the plane $J_c$ and their images $y,z,x$ span $W_1$; so $g(J_c)=W_1$.

(c) On this part $y$ and $z$ are the only points of $H$ of their colors, and we are in the
situation of Proposition~\ref{prop:fromsupport} with $(x_0,y_0,z_0)=(x,y,z)$. (The hypothesis on the
colors cannot be omitted: the third point of the configuration on the line through $y$ and $z$ has
color $\colA$.) By that proposition $\chi(P)=\chi(x)$, the second plane $y+(z-y)W_1$ is regular, and
$\cU(\chi)\cap W_1=k(z-y)$. Let $\chi'=g^{-1}\chi$. Since $g$ maps $W_1$ onto the second plane and $0,1,t$
to $y,z,P$, the plane $W_1$ is regular for $\chi'$ and $0,1,t$ are tricolored; so by
\eqref{eq:dichotomy}, $\chi'\in e_v$ for a finite place $v$. The linear part $u\mapsto(z-y)\,u\circ\tau$ of
$g$ maps the directions $k+k/(t-c)$ of $J_c$ onto the directions of $W_1$, by (b), and the constants
onto $k(z-y)$; by Lemma~\ref{lem:Uspace} it maps $\cU(\chi')$ onto $\cU(\chi)$. Therefore
$\cU(\chi')\cap(k+k/(t-c))=k$, so the pole $c$ is missing for $\chi'$.
\end{proof}

\subsection{Extension of the colors to the local plane}
If $\nu(X_v)=0$, put $\hat\chi(x)=\colA$ on $X_v\times k_v^2$. All the contributions of this
place vanish. For the extension argument assume $\nu(X_v)>0$.

Let $\cH_v$ be the space of Theorem~\ref{thm:obs}(3) and $\Pi_v$ the projection onto it. $\cH_v$ is a
lattice. $G_1$ preserves it and commutes with $\Pi_v$. Choose $f\in\cH_v$ with $f>0$ on $X_v$ and
$\norm f=1$ (a weighted sum of indicators of the events $X_v\cap R_T$ for the countably many triangles
$T$), and let $\rho=f^2\nu_v$. Let $\widehat G_1$ be the group of maps with coefficients in $k_v$.

\begin{lemma}[Extension]\label{lem:ext}
\begin{enumerate}
\item[\textup{(a)}] The action of $G_1$ on $\cH_v$ extends to a strongly continuous unitary action of
$\widehat G_1$.
\item[\textup{(b)}] For every color $i$ the map $x\mapsto I^i_x$, $W_1\to L^2(\rho)$, extends continuously
to $k_v^2$; the values are indicators, and for each $x$ they sum to $1$. There is a jointly
measurable map $(\chi,x)\mapsto\hat\chi(x)$ on $X_v\times k_v^2$ such that for every $x$ the extended
indicator is $[\hat\chi(x)=i]$ almost surely.
\item[\textup{(c)}] If tuples of points of $W_1$ converge to a tuple of points of $k_v^2$, the indicators
of any event defined by the colors of the tuple converge in $\rho$-measure to the indicator of
the corresponding event for $\hat\chi$.
\item[\textup{(d)}] If triples $T_j\subset W_1$ converge to a non-collinear triple $\hat T\subset k_v^2$ with
distinct slopes, then $\ind_{R_{T_j}}\to\ind_{\hat R_{\hat T}}$ in $L^1(\nu_v)$. If placements $H^{(j)}\subset W_1$
converge to a local placement $\wH\subset k_v^2$, then
$\nu_v(\Odd(H^{(j)}))\to\nu_v(\hatOdd(\wH))$.
\end{enumerate}
\end{lemma}
\begin{proof}
(a) By Theorem~\ref{thm:obs}(3) the action is continuous for the topology at $v$, and $G_1$ is dense in
$\widehat G_1$; apply Lemma~\ref{lem:complete}.

(b) $fI^i_x=T_x(1)\bigl[(T_x(-1)f)\,I^i_0\bigr]$, and $(T_x(-1)f)I^i_0\in\cH_v$. By (a) the right side is
defined and continuous for $x\in k_v^2$. An $L^2(\rho)$-limit of indicators is an indicator. For a
jointly measurable version, partition the closed ball of radius $j$ about $0$ into finitely many
open and closed boxes on each of which every $x\mapsto I^i_x$ varies by less than $2^{-j}$ in
$L^2(\rho)$. Choose $x_B\in W_1\cap B$ for each box $B$ and put $\hat\chi_j(x)=\chi(x_B)$ for $x\in B$
and $\hat\chi_j(x)=\colA$ outside the ball. Let $\hat\chi(x)=\lim_j\hat\chi_j(x)$ where the limit exists
and $\colA$ elsewhere. For each fixed $x$ and all large $j$, the probability that
$[\hat\chi_j(x)=i]$ differs from $I^i_x$ is at most $2^{-2j}$. Thus almost surely the indicators
eventually agree for all four colors.

(c) follows from (b).

(d) Let $r_j=\ind_{X_v\cap R_{T_j}}\in\cH_v$. By Lemma~\ref{lem:cover}(a) and positivity of $\Pi_v$,
\[
    0\le r_j=\Pi_vr_j\le B_j:=\sum_{i=1}^3\Pi_v\,g_{j,i}\ind_{e_v},
\]
where $g_{j,1},g_{j,2},g_{j,3}$ are the three maps of Lemma~\ref{lem:cover} for $T_j$. Each $g=g_{j,i}$
factors as $g=a\,M_t\,d$ with $a,d\in G_1$, where $M_t$ is multiplication of labels by $t$: if
$z-y=l(t-c_1)$ then
\[
    g=\bigl[T_y(1)\,L_0(l)\,V(-c_1)\bigr]\cdot M_t\cdot\bigl[V(c_1)\,(R\mapsto R\circ\tau)\bigr].
\]
Since the limit triple is non-collinear with distinct slopes, $a=a_j$ and $d=d_j$ converge in
$\widehat G_1$. As $\Pi_v$ commutes with $G_1$,
$\Pi_vg_{j,i}\ind_{e_v}=a_j\,(\Pi_vM_t|_{\cH_v})\,d_j\ind_{e_v}$ converges in $L^2$ by (a). So $B_j\to B$ in
$L^2(\nu)$. Since $r_j$ is an indicator, $r_j\le B_j^2\le D_j:=2B^2+2(B_j-B)^2$, and $D_j\to D:=2B^2$ in
$L^1(\nu_v)$. By (c), $r_j\to r:=\ind_{\hat R_{\hat T}}$ in $\rho$-measure, hence almost everywhere along
subsequences; so $r\le D$ and
\[
    \abs{r_j-r}\le\min(\abs{r_j-r},D)+\abs{D_j-D}\longrightarrow0\quad\text{in }L^1(\nu_v)
\]
by dominated convergence. For placements, $\ind_{\Odd(H^{(j)})}$ is at most the sum of the indicators
$r_j$ over the $72$ non-collinear triples of $H^{(j)}$, whose limits are non-collinear triples of $\wH$
with distinct slopes; the same argument applies.
\end{proof}

\subsection{Properties (L0), (L1), (L2)}
\emph{(L0).} The $X_v$ are disjoint because the place is unique, and $\hat\chi(x)=\chi(x)$ almost
surely for $x\in W_1$ by Lemma~\ref{lem:ext}(b).

\emph{(L1).} Approximate the local data over $k$, using a parameterization of the line for a
collinear triple and approximating $x,U,V,\lambda,\mu,\eta$ directly for \eqref{eq:k4}. By (F3)
and (F7) the forbidden events have mass zero for these approximants, including all six namings of
the active colors in \eqref{eq:k4}. By Lemma~\ref{lem:ext}(c) the indicators converge in measure,
so each local event is $\nu_v$-null.

\emph{(L2).} Suppose first that each $T_v$ has at most $N$ points. Omit empty sets, whose
contributions vanish. Order the remaining sets and repeat points as needed to make each tuple
of length $N$. Repetition does not change the event $\hat Q_{T_v}$. By weak approximation
\eqref{eq:wa} applied coordinate by coordinate, choose a sequence of tuples in $W_1^N$ converging
to the prescribed tuples simultaneously at all $v\in\mathcal P$. Let $T^{(j)}$ be the set of
entries of the $j$-th tuple. Since the $X_v$ are disjoint, Lemma~\ref{lem:count} gives
\[
   \sum_{v\in\mathcal P}\nu_v(Q_{T^{(j)}})\le\nu(Q_{T^{(j)}})\le N^2/2 .
\]
For $Y_v\subseteq X_v$ of finite measure, Lemma~\ref{lem:ext}(c) and equivalence of the measures
give $\nu(Y_v\cap\hat Q_{T_v})=\lim_j\nu(Y_v\cap Q_{T^{(j)}})$. Sum over $v$ and let $Y_v\uparrow X_v$.
For sets of three points the same argument gives the bound $1$, since
$\nu(Q_T)=\nu(R_T)\le1$ for every triple $T$.

If each $T_v$ consists of $N$ points on a line and one point off it, write the first $N$ as
$a_v+s_{v,i}u_v$ for $1\le i\le N$. Simultaneously approximate the base point $a_v$, the direction
$u_v$, the $N$ parameters $s_{v,i}$ and the remaining point over $k$. Distinctness and the
condition that the last point lie off the line are open, so for all large $j$ the global set
has the same form. Use the bound $N-1$ of Lemma~\ref{lem:count} and pass to the limit as above.

\subsection{The constants of a named triangle}
Let $v$ be a finite place with maximal ideal $\mathfrak p_v$, let $e$ be the named part of $e_v$ with
colors $\colC,\colD,\colB$ at $0,1,t$, and let $K_\colC,K_\colD$ be the closed sets of
Corollary~\ref{cor:residues}.

\begin{lemma}\label{lem:constants}
For $0<\theta\le\frac12$ let $Y^\theta_v=\{\chi:\max(\vol K_\colC,\vol K_\colD)<\theta\}$. Then
\[
    \sum_{v\in\mathcal P}\nu_v(e\cap Y_v^\theta)\le32\,\theta
\]
for every finite set $\mathcal P$ of finite places (and the same for the other namings).
\end{lemma}
\begin{proof}
For $\ell\ge1$ and $i\in\{\colC,\colD\}$ let $K_i^{(\ell)}\supseteq K_i$ be the union of the residue classes
modulo $\mathfrak p_v^\ell$ that contain a point $y\in k\cap\cO_v$ with $\chi(y)=i$, and let
$Y_{v,\ell}=\{\max(\vol K^{(\ell)}_\colC,\vol K^{(\ell)}_\colD)<\theta\}$. The sets $K_i^{(\ell)}$ decrease to $K_i$,
so the events $Y_{v,\ell}$ increase to $Y_v^\theta$. It suffices to prove the bound for the $Y_{v,\ell}$,
with $\ell$ fixed.

By the Chinese remainder theorem there is a finite list $\Xi\subset k$ of elements, integral at every
$v\in\mathcal P$, that contains exactly one representative of every tuple of residue classes modulo
$\mathfrak p_v^\ell$ $(v\in\mathcal P)$. A uniform random element of $\Xi$ has a uniform residue class
modulo $\mathfrak p_v^\ell$ at each $v\in\mathcal P$. For a coloring $\chi$ let $u$ and $w$ be the
proportions of the elements of $\Xi$ of color $\colC$, resp.\ $\colD$. An element of $\Xi$ of color $\colC$
lies in $K^{(\ell)}_\colC$ at every $v$; so $u\le\vol K_\colC^{(\ell)}<\theta$ on $Y_{v,\ell}$, and likewise
$w<\theta$.

Let $i,j$ be independent uniform elements of $\Xi$. At a given $v\in\mathcal P$ the difference $j-i$ is
a unit with probability $1-1/q_v\ge\frac12$. In that case the map $g_{ij}$ of \eqref{eq:gij} lies in
$G_1$, so it preserves $X_v$; it acts on the constants by $\xi\mapsto i+(j-i)\xi$, which preserves
$k\cap\cO_v$ and permutes the residue classes modulo $\mathfrak p_v^\ell$, so it preserves $Y_{v,\ell}$;
and it fixes $t$ and maps $0,1$ to $i,j$. Hence
\[
   \nu_v(e\cap Y_{v,\ell})=\nu_v\bigl(Y_{v,\ell}\cap\{\chi(i)=\colC,\ \chi(j)=\colD,\ \chi(t)=\colB\}\bigr)
\]
for such $i,j$. Averaging over $(i,j)$ gives
\begin{equation}\label{eq:ijt}
   \tfrac12\,\nu_v(e\cap Y_{v,\ell})\le\int_{Y_{v,\ell}}[\chi(t)=\colB]\;u\,w\;d\nu_v .
\end{equation}
Now let $N=\lfloor1/\theta\rfloor$ and take $2N$ independent uniform elements of $\Xi$. If
$u\le1/N$, the color $\colC$ occurs among the first $N$ of them with probability
$1-(1-u)^N\ge Nu/(1+Nu)\ge Nu/2$, because $(1-u)^N(1+Nu)\le(1-u)^N(1+u)^N\le1$; likewise $\colD$ occurs
among the last $N$ with probability at least $Nw/2$. If moreover $\chi(t)=\colB$, then $Q_T$ holds for
the list $T$ consisting of these constants and $t$. By Lemma~\ref{lem:count}, $\nu(Q_T)\le2N-1$ for
every such list. Since the $X_v$ are disjoint,
\[
    \sum_{v\in\mathcal P}\int_{Y_{v,\ell}}[\chi(t)=\colB]\,\frac{N^2uw}4\,d\nu_v\le2N-1,
\]
so the right-hand sides of \eqref{eq:ijt} sum to at most $4(2N-1)/N^2\le8/N\le16\,\theta$.
\end{proof}

\subsection{Property (L3)}
Assume $q_*\ge24$, so that random placements are defined at all finite places, and put
\[
        \theta=q_*^{-1/2}<\tfrac14 .
\]
Fix $\eps>0$ and choose a nonempty finite set $\mathcal P$ of finite places with
$\sum_{v\notin\mathcal P}\alpha_v<\eps$.

\emph{Random global placements.} For each $v\in\mathcal P$ choose a random local placement $\wH_v$ as in
\S\ref{ss:placement}, independently for different $v$. It is the image of $\cH$ under
a matrix $\hat\gamma_v\in\GL_3(k_v)$ (the product of the random matrix of
\S\ref{ss:placement} and the fixed matrix that defines the columns $m_i$). By weak approximation
choose $\gamma_j\in\GL_3(k)$, $j=1,2,\dots$, with $\gamma_j\to\hat\gamma_v$ at every $v\in\mathcal P$, such that
the nine points of $H^{(j)}=\gamma_j\cH$ form a placement, are integral at every $v\in\mathcal P$, and agree
there with the local placement modulo the maximal ideal. (These are open conditions satisfied by
the limits; take the first admissible matrix in a fixed enumeration of $\GL_3(k)$ to make the choice
measurable.) Then $H^{(j)}$ converges to $\wH_v$ at each $v\in\mathcal P$.

\emph{Splitting the mass.} Let $S$ be the event that $W_1$ has a supporting line. By
Lemma~\ref{lem:odd}, Proposition~\ref{prop:regular} and \eqref{eq:dichotomy},
\begin{equation}\label{eq:split}
    4=\nu(\Odd(H^{(j)}))=\nu\bigl(\Odd(H^{(j)})\cap S\bigr)+\sum_{v\text{ finite}}\nu_v(\Odd(H^{(j)})).
\end{equation}
Indeed $\Odd\subseteq\Om_*$, the plane $W_1$ is tricolored on $\Odd$, and the sets $X_v$ are disjoint
from each other and from $S$.

\emph{The regular part.} On $\Odd$ some triple of the placement is tricolored, and such a triple
is not collinear. There are $\binom93-12=72$ non-collinear triples, so by Lemma~\ref{lem:cover}(a),
$\nu_v(\Odd(H^{(j)}))\le72\cdot3\,\alpha_v$; the places outside $\mathcal P$ contribute at most
$216\,\eps$ to \eqref{eq:split}. For $v\in\mathcal P$, $\nu_v(\Odd(H^{(j)}))\to\nu_v(\hatOdd(\wH_v))$
by Lemma~\ref{lem:ext}(d), and $\sum_{v\in\mathcal P}\nu_v(\Odd(H^{(j)}))\le4$.

\emph{The part with a supporting line.} On $\Odd(H^{(j)})\cap S$ the two confined colors occur
exactly once on the placement, at points $y,z$ of the supporting line, and some point $x$ of the
placement has the third color (see the discussion before Proposition~\ref{prop:fromsupport}); the
triple $x,y,z$ is not collinear. By Lemma~\ref{lem:cover}(c) and the invariance of $\nu$,
\begin{equation}\label{eq:supported}
  \nu\bigl(\Odd(H^{(j)})\cap S\bigr)\ \le\ \sum_{(x,y,z)}\ \sum_{\text{namings}}\ \sum_{v\text{ finite}}
      \nu_v\bigl(e\cap\{c_{\pole}(x,y,z)\text{ is missing}\}\bigr),
\end{equation}
the first sum being over the $432$ ordered non-collinear triples of $H^{(j)}$. Here
$c_{\pole}=1-\frac{s_x-s_y}{s_z-s_y}\in k$ is computed from the slopes of the \emph{global} placement,
and $e$ denotes the named part of $e_v$ for the naming in question. Although the maps $g$ depend
on the placement, the events on the right involve only the number $c_{\pole}$. For each triple
the sum over the namings and the places outside $\mathcal P$ is at most
$\sum_{v\notin\mathcal P}\alpha_v<\eps$; these terms contribute at most $432\,\eps$.

Fix a triple of indices, a naming and a place $v\in\mathcal P$, and consider the expectation of
$\nu_v(e\cap\{c_{\pole}\text{ is missing}\})$ over the random placements. We split it into three
parts.
\begin{enumerate}
\item The part of the placements for which some difference of two of the three slopes is not a
unit at $v$. The global slopes agree with the local ones modulo the maximal ideal, so by
Lemma~\ref{lem:model} this has probability at most $2\cdot3/q_v$. It contributes at most
$6\,\nu_v(e)/q_*$.
\item The colorings in $Y_v^\theta$. They contribute at most $\nu_v(e\cap Y_v^\theta)$.
\item The rest. For the remaining placements $c_{\pole}$ and
$c_{\pole}-1=-(s_x-s_y)/(s_z-s_y)$ are units of $k\cap\cO_v$. For $\chi\in e\setminus Y_v^\theta$ the missing
poles of this kind lie in at most $1/\theta$ residue classes (Corollary~\ref{cor:residues}). The
residue class of $c_{\pole}$ is determined by the local placement at $v$, and each class has
probability at most $2/q_v$ by Lemma~\ref{lem:model}(3). So for each such $\chi$ the probability
that $c_{\pole}$ is missing is at most $2/(\theta q_v)$. By Tonelli's theorem this part contributes at
most $2\,\nu_v(e)/(\theta q_*)$.
\end{enumerate}
In (1) and (3), for fixed $\chi$ and $v$, only the law of the local placement at $v$ is used; no
independence between the global placement and the local placements at the other places is needed.
Now sum over $v\in\mathcal P$, using Lemma~\ref{lem:constants}; then over the six namings, using
$\sum_{\text{namings}}\sum_v\nu_v(e)=\sum_v\alpha_v\le1$; and finally over the $432$ triples. With
$1/(\theta q_*)=\theta$ and $1/q_*=\theta^2\le\theta/4$ we find that the expectation of the right side
of \eqref{eq:supported} is at most
\[
    432\,\bigl(6\cdot32\,\theta+6\,\theta^2+2\,\theta\bigr)+432\,\eps\ \le\ 432\cdot196\,\theta+432\,\eps .
\]

\emph{Conclusion.} Take expectations in \eqref{eq:split} and let $j\to\infty$, using bounded
convergence for the finitely many $v\in\mathcal P$:
\[
   4\ \le\ \sum_{v\in\mathcal P}\bE_v\,\nu_v(\hatOdd)+432\cdot196\,\theta+648\,\eps .
\]
The terms of the sum are nonnegative, so we may sum over all finite places. Letting $\eps\to0$ and
noting that $432\cdot196=84\,672<2^{17}$ we obtain \eqref{eq:target}.
This proves (L3) and completes the proof of Theorem~\ref{thm:local}. \qed

\appendix

\section{No finite color class}\label{sec:finite}

We prove Proposition~\ref{prop:nofinite}. The F-decompositions of curves given by linear
polynomials described in Remark~\ref{rem:linear} have one color class consisting of a single point,
so this case must be excluded by means of the forbidden pattern. The difficulty is that a coloring with a single point of color
$\colB$ is an arbitrary function on the rays through that point; we need two averaging lemmas to find
the pattern.

\subsection{Sets of amplitudes}
\begin{lemma}\label{lem:amp}
Let $S$ be a random subset of $\kx$, defined on a probability space, whose law is invariant under
multiplication by every $r\in\kx$. There is a subsequence of $(\theta_n)$, which may be chosen to
work for countably many such random sets at once and may be replaced by any further subsequence,
such that almost surely:
\begin{enumerate}
\item the frequencies $\alpha=\lim\theta_n(S)$ and $\lim\theta_n(S^{-1})$ exist along the subsequence
and are equal; $\alpha=0$ only if $S=\emptyset$ and $\alpha=1$ only if $S=\kx$;
\item for every mean $M$ on bounded functions on $k$ obtained as a limit of the $\theta_n$ along a
non-principal ultrafilter on the subsequence, if $\emptyset\ne S\ne\kx$ then
\begin{equation}\label{eq:normsets}
    \sup_{\Pi}\ M\Bigl(\bigcup_{(x,y)\in\Pi}\frac{S-x}{y-x}\Bigr)=1,
\end{equation}
the supremum being over finite sets $\Pi$ of pairs $(x,y)\in\kx\times\kx$ with exactly one of $x,y$ in
$S$.
\end{enumerate}
\end{lemma}
Here $(S-x)/(y-x)$ is the image of $S$ under the affine map sending $x\mapsto0$, $y\mapsto1$. Such
a mean $M$ is invariant under all affine bijections of $k$.

A random subset of $\kx$ is a measurable map $\omega\mapsto S(\omega)$ from a
probability space to $\{0,1\}^{\kx}$, and its law is the image measure.
For a non-principal ultrafilter $\mathfrak U$ on the indices of the subsequence,
the mean $M$ assigns to a bounded function $\varphi$ on $k$ the number
\[
     M(\varphi)=\lim_{n\to\mathfrak U}\ \sum_{x\in k}\theta_n(x)\,\varphi(x).
\]
This positive linear functional satisfies $M(1)=1$ and defines a finitely additive
probability measure $M(B)=M(\ind_B)$ on all subsets of $k$. Its invariance under
affine bijections follows from the asymptotic invariance of the $\theta_n$.
We write $M_h$ when the variable is $h$.
\begin{proof}
Work on $\{0,1\}^{\kx}$ with the law of $S$. Multiplication acts on this space
by measure-preserving bijections. We can pull any set of full measure back to the
original probability space by $\omega\mapsto S(\omega)$.

Let $\cI$ be the $\sigma$-field of invariant events. For every finite Boolean
combination $B=B(S)$ of the sets $rS$ $(r\in\kx)$, Lemma~\ref{lem:met} gives
\[
   \theta_n(B)=\sum_x\theta_n(x)[1\in B(x^{-1}S)]
        \longrightarrow\prb(1\in B\mid\cI)\qquad\text{in }L^2 .
\]
The frequencies $\theta_n(B^{-1})=\sum_x\theta_n(x)[1\in B(xS)]$ have the same
limit. Choose a common subsequence giving almost sure convergence for all $B$
and all the random sets under consideration, by (S3) of \S\ref{ss:five}.

In particular $\alpha=\prb(1\in S\mid\cI)=\prb(r\in S\mid\cI)$ for every $r\in\kx$
by invariance. Integrating $\alpha$ on $\{\alpha=0\}$ and $1-\alpha$ on $\{\alpha=1\}$
gives
\[
   \prb(\alpha=0,\ r\in S)=0,\qquad
   \prb(\alpha=1,\ r\notin S)=0 .
\]
Since $\kx$ is countable this proves (1). For (2), fix a sample satisfying these
conclusions with $0<\alpha<1$. Both $S$ and its complement are then infinite.

Let $\mathcal K$ be the Hilbert space obtained from the bounded functions on $k$ with the semi-norm
$(M\abs\varphi^2)^{1/2}$: divide by the functions of semi-norm zero and complete. (This is the GNS
construction for $M$.) It carries the unitary operators $(T_x\varphi)(z)=\varphi(z+x)$ and
$(U_h\varphi)(z)=\varphi(hz)$, with $U_rT_s=T_{s/r}U_r$. Let $f=\ind_S$, let $P_0$ be the projection onto
the $T$-invariant vectors and $P_0^\times$ the projection onto the $U$-invariant vectors; they
commute.

\emph{(i) $P_0^\times f=\alpha\ind_k$, and $M_h\ip{U_hw}{\xi}=\ip{P_0^\times w}{\xi}$ for all $w,\xi$.} For a
F\o lner set $E$ of $\kx$, expanding the square and using the choice of the sample,
\[
  \Bigl\lVert\frac1{\abs E}\sum_{h\in E}U_hf-\alpha\Bigr\rVert^2
       =\bE\Bigl(\Bigl\lvert\frac1{\abs E}\sum_{h\in E}[h\in S]-\alpha\Bigr\rvert^2\ \Big|\ \cI\Bigr),
\]
and the right side tends to $0$ in expectation along a F\o lner sequence, hence almost surely along
a subsequence (we include this in the choice of the sample). By Lemma~\ref{lem:met} in $\mathcal K$
the left side tends to $\norm{P_0^\times f-\alpha}^2$. The second statement holds for invariant $w$ and
for $w=U_rw'-w'$ by invariance of $M$, hence for all $w$.

\emph{(ii) The vector $\xi$.} Suppose the supremum in \eqref{eq:normsets} is $1-\kappa<1$. Enumerate
the admissible pairs and let $C_n$ be the complement of the union over the first $n$ pairs. The
indicators $\ind_{C_n}$ decrease and $\norm{\ind_{C_n}-\ind_{C_m}}^2=M(C_n)-M(C_m)$ for $n<m$, so they converge in
$\mathcal K$ to a vector $\xi\ge0$ with $\ip{\ind_k}\xi\ge\kappa>0$. If $(x,y)$ is admissible then
$\varphi\cdot\ind_{C_n}=0$ for large $n$ where $\varphi$ is the indicator of $(S-x)/(y-x)$, so
\begin{equation}\label{eq:xi}
     \ip{\ind_{(S-x)/(y-x)}}{\xi}=0\qquad\text{for every admissible pair }(x,y).
\end{equation}
\emph{(iii) A compact operator.} For $w\in\mathcal K$ let $(Cw)(h)=\ip{U_hw}\xi$, a bounded function of
$h\in\kx$, viewed in $\mathcal K$. Then $CU_r=U_rC$. For a finite orthonormal family $(w_i)$, Bessel's
inequality for the orthonormal family $(U_hw_i)_i$ gives
$\sum_i\norm{Cw_i}^2=M_h\sum_i\abs{\ip{U_hw_i}\xi}^2\le\norm\xi^2$. So $C$ is a Hilbert--Schmidt operator; in particular it is compact.

\emph{(iv) Claim: if $D$ is compact and commutes with all $U_r$ then $\norm{DT_x(f-P_0f)}\to0$ as $x$
leaves every finite subset of $k$.} By the spectral theorem for compact self-adjoint operators, we may
approximate $D^*D$ in norm by finitely many of its spectral
projections times eigenvalues. Work in the complexification of $\mathcal K$. Each eigenspace for a positive eigenvalue is finite dimensional and
$U$-invariant, so it has a basis of common eigenvectors $a$ of the $U_r$. For such $a$ let
$a'=a-P_0a$, which is either zero or again a common eigenvector. Then $\ip{T_sa'}{a'}=\ip{U_rT_sa'}{U_ra'}=\ip{T_{s/r}a'}{a'}$ is
independent of $s\ne0$, and its average over $s$ is $\ip{P_0a'}{a'}=0$. So the translates of $a'$ are
orthogonal, and $\ip{T_x(f-P_0f)}a=\ip f{T_{-x}a'}\to0$ by Bessel's inequality.

\emph{(v) Conclusion.} Let $K_x=CT_xf$ and $\kappa_0=CP_0f$, a real function. By (iv) for $C$,
$\norm{K_x-\kappa_0}\to0$. By (iv) for $C^*$,
\[
   M_h\,\kappa_0(h)\bigl(f(y+h)-f(x+h)\bigr)=\ip{C^*(T_yf-T_xf)}{P_0f}\longrightarrow0
\]
as $x,y$ leave finite sets. Now let $x\in S$ and $y\in\kx\setminus S$. For $h\ne-x$ with $x+h\notin S$ the
pair $(x,x+h)$ is admissible and $K_x(h)=\ip{\ind_{(S-x)/h}}\xi=0$ by \eqref{eq:xi}; for $h\ne-y$ with
$y+h\in S$ the pair $(y,y+h)$ is admissible and $K_y(h)=0$. Hence
\[
     M_h\bigl[K_x(h)(1-f(x+h))+K_y(h)f(y+h)\bigr]=0 .
\]
Letting $x\in S$ and $y\notin S$ leave finite sets and replacing $K_x,K_y$ by $\kappa_0$ we obtain
$M_h\kappa_0(h)=0$. But by (i), $M_h\kappa_0(h)=\ip{P_0^\times P_0f}\xi=\ip{P_0(\alpha\ind_k)}\xi
=\alpha\ip{\ind_k}\xi>0$. This contradiction proves \eqref{eq:normsets}.
\end{proof}

\subsection{Directions}\label{ss:directions}
We use the multidimensional Szemer\'edi theorem of Furstenberg and Katznelson \cite{furstenberg1978ergodic} in its
finite form: \emph{for every finite $F\subset\bZ^r$ and $\delta>0$ there is $N_0$ such that for
$N\ge N_0$ every subset of a box of side $N$ in $\bZ^r$ of density at least $\delta$ contains a set
$a+mF$ with $a\in\bZ^r$ and an integer $m\ge1$.} This follows from \cite[Theorem~A]{furstenberg1978ergodic} by the usual
compactness argument (the Furstenberg correspondence principle). If it failed for some $F$ and $\delta$, there would be subsets $A_N$ of boxes of
side $N$, for infinitely many $N$, of density at least $\delta$ and containing no set $a+mF$.
Choose $U_N$ uniformly in the box containing $A_N$ and take a subsequential weak limit of the laws
of $A_N-U_N$ \cite[Theorem~16.3]{kallenberg2002foundations}. The limit is a probability measure on $\{0,1\}^{\bZ^r}$ invariant under all
translations, for which the event $A=\{0\text{ belongs to the set}\}$ has probability at least
$\delta$. By \cite[Theorem~A]{furstenberg1978ergodic}, applied to $A$ and the commuting translations by the elements of
$F$, there is $m\ge1$ such that with positive probability the random set contains $mF$. This is an
event depending on finitely many coordinates, so $mF\subseteq A_N-U_N$ with positive probability
for some $N$. Then $A_N$ contains a translate of $mF$, a contradiction.

\begin{lemma}\label{lem:dir}
Let $(I,J)$ be a pair of disjoint random subsets of $k$, defined on a measure space $(Y,\nu)$ which
may be infinite, whose joint law is invariant under $\Aff(k)$. Suppose that
$\nu(I\cap F\ne\emptyset,\ J\cap F\ne\emptyset)\le C\abs F$ for every finite $F\subset k$, and that $I,J$ are both
nonempty on a set of positive measure. Then on a set of positive measure with $0\in I$ and $1\in J$,
at least one of the sets
\[
     \{1/j:\ j\in J\},\qquad\{1/(i-1):\ i\in I\}
\]
contains an affine image of every finite subset of $k$.
\end{lemma}
Here ``random subsets defined on $(Y,\nu)$'' are measurable maps $I,J\colon Y\to\{0,1\}^k$, and the
invariance of their joint law means that $\nu\{(I,J)\in B\}=\nu\{(gI,gJ)\in B\}$ for every Borel set
$B\subseteq\{0,1\}^k\times\{0,1\}^k$ and every $g\in\Aff(k)$.
\begin{proof}
Work on $\{0,1\}^k\times\{0,1\}^k$ with the joint law of $(I,J)$, still denoted by
$\nu$. The affine group acts here by $(I,J)\mapsto(gI,gJ)$. A set of positive
measure on this space pulls back to a set of the same measure in $Y$.
By double transitivity the event $\{0\in I,1\in J\}$ has positive measure, at most $2C$.
If the lemma fails there are a finite $F_0\subset k$ and a subset $W$ of this event,
of positive measure, on which neither set contains an affine image of $F_0$.

Fix a basis of $k$ over $\bQ$, let $V$ be a large box of integer combinations of the basis, $N=\abs V$,
and $D_0=V-V$, so $\abs{D_0}=O(N)$. For $i\ne j$ in $V$ let $W_{ij}$ be the image of $W$ under
$\xi\mapsto i+(j-i)\xi$. Let $b=\abs{I\cap V}$, $d=\abs{J\cap V}$. We claim
\begin{equation}\label{eq:dircount}
     \sum_{i\ne j}\int_{W_{ij}}(b+d)\,d\nu=o(N^3).
\end{equation}
By invariance, $\int_{W_{ij}}d\,d\nu$ is the integral over $W$ of the number of $l\in V$ with
$(l-i)/(j-i)\in J$. Put $r=l-i$, $s=j-i$; both are nonzero elements of $D_0$, and for given $(r,s)$
there are at most $N$ triples. For fixed $r$ the set of $s\in D_0$ with $s/r\in\{1/j':j'\in J\}$ contains no
set $a+mF_1$, where $F_1$ is a fixed integer multiple of $F_0$ in the lattice; by the finite
Szemer\'edi theorem it has $o(N)$ elements, uniformly on $W$. This bounds the contribution of $d$ by
$\nu(W)\cdot O(N)\cdot o(N)\cdot N$. For $b$ use $r=l-j$, $s=j-i$ and the second set.

Now sample each point of $V$ with probability $1/h$, $2\le h\le N$. Where $b+d\le h$ the sample contains
exactly one point of $I$ and exactly one of $J$ with probability at least $bd/(4h^2)$, and by
hypothesis the expected mass of the event that it meets both is at most $CN/h$. So
$\int_{\{b+d\le h\}}bd\,d\nu\le4ChN$. The number of pairs $(i,j)$ with $(I,J)\in W_{ij}$ is at most $bd$. With
$h=\epsilon N$ and \eqref{eq:dircount},
\[
    N(N-1)\,\nu(W)=\sum_{i\ne j}\nu(W_{ij})\le4C\epsilon N^2+\frac1{\epsilon N}\,o(N^3),
\]
which is impossible for small $\epsilon$ and large $N$.
\end{proof}

\subsection{Proof of Proposition~\ref{prop:nofinite}}
\emph{A class with $2\le m<\infty$ points is impossible.} Suppose $\colB$ occurs exactly $m$ times on
$W_1$. Fix one of these points $x$ and finitely many lines through $x$ containing the others and a
point of each of the colors $\colC,\colD$. The event that $\chi(x)=\colB$, that $\colC,\colD$ occur on these lines
and that the number of points of color $\colB$ on them is at least $2$ and at most $m$ has finite
measure (Lemma~\ref{lem:lone}(a)) and is invariant under $L_x$. As in the proof of
Lemma~\ref{lem:transversal}, transitivity of $L_x$ on each punctured line forces it to be null.

\emph{A class with one point is impossible on $\Odd$.} Suppose that on a part of $\Odd$ of positive
measure the color $\colB$ occurs exactly once on $W_1$. This point belongs to the placement; translate
it to $0$. By Lemma~\ref{lem:odd}(2) and the line rule there are two rays through $0$, with
non-horizontal directions, one carrying exactly the colors $\colA,\colC$ and one exactly $\colA,\colD$. We show
that the event
\[
   Y_0=\{0\text{ is the only point of color }\colB\text{ on }W_1\},
\]
on which the target scalars $L_0$ act, cannot contain two such rays on a set of positive measure.

\emph{Frequencies.} Index the non-horizontal directions by $i\in k$, the ray being $\kx(t-i)$. For
$i\ne j$ the event $E_{ij}\subseteq Y_0$ that $\colC$ occurs on the ray $i$ and $\colD$ on the ray $j$ is
$L_0$-invariant with $\nu(E_{ij})\le1$ (Lemma~\ref{lem:lone}(a)). Discard null $E_{ij}$
and equip each remaining $E_{ij}$ with the probability $\nu|_{E_{ij}}/\nu(E_{ij})$.
The sets of amplitudes $\{x\in\kx:\chi(x(t-i))=\colC\}$, and likewise those for other
colors and rays, have multiplication-invariant laws. Apply Lemma~\ref{lem:amp} to
these countably many sets. We obtain a subsequence of $(\theta_n)$ along
which, almost surely on $\bigcup E_{ij}$, every color has a frequency on every ray, equal to that of
the inverted amplitudes, and positive if the color occurs on the ray. Fix an affine-invariant mean
$M$ along this subsequence.

\emph{Directions.} For rational $\eta\in(0,\frac12)$ let $I$ be the set of $i$ such that the ray $i$
carries $\colA$ and $\colC$, both with frequency $>\eta$, and $J$ the same with $\colD$ instead of $\colC$; off the
union of the events $E_{ij}$, where the frequencies need not exist, put $I=J=\emptyset$. The sets
$I,J$ are disjoint by the line rule. Their joint law on $Y_0$ is invariant under $\Aff(k)$, acting through the
substitutions $t\mapsto at+b$: these commute with $L_0$, preserve the union of the $E_{ij}$, permute
the rays by an affine map of the indices, and multiply the amplitudes on a ray by a constant, which
does not change frequencies. By Lemma~\ref{lem:lone}(a),
$\nu(I\cap F\ne\emptyset,\ J\cap F\ne\emptyset)\le\abs F$. For suitable $\eta$ both are nonempty on a set of
positive measure. By Lemma~\ref{lem:dir} and an affine change of indices, exchanging $\colC$ and $\colD$ if
necessary, there is a coloring satisfying all the almost sure statements above together with the
following. There is $i_0\in I$ such that, with
\[
     u=t-i_0,\qquad v_l=1+lu\quad(l\in k),
\]
the set $J'$ of $l$ for which the ray $\kx v_l$ carries $\colA$ and $\colD$ with frequencies $>\eta$ contains
an affine image of every finite subset of $k$. (The ray $j$ is $\kx v_l$ with $l=-1/(j-i_0)$.) Fix this
coloring and put
\[
    S=\{x\in\kx:\chi(xu)=\colC\},\qquad T_l=\{r\in\kx:\chi(v_l/r)=\colD\}.
\]
So $\emptyset\ne S\ne\kx$, and $M(T_l^{-1})\le1-\eta$ and $M(T_l)>\eta$ for $l\in J'$.

\emph{Finding the pattern.} Let $\Pi$ be a finite set of pairs $(x,y)\in\kx\times\kx$ with exactly one
entry in $S$, and put $p=1/x$, $q=1/y$ for each pair. \emph{Claim: there are $i\in J'$, $r\in T_i$ and
$\delta\ne0$ with $r'=r+\delta\in T_i$ such that for every pair in $\Pi$}
\begin{equation}\label{eq:real}
    a:=\frac\delta{p-q},\qquad j:=i+a\in J',\qquad s:=r+ap=r'+aq\in T_j .
\end{equation}
To see this let $\Gamma_1,\Gamma_2\subset k$ be the groups generated by the numbers $1/(p-q)$, resp.\ by
$1$ and the numbers $p/(p-q)$, and consider in $\Gamma_1\times\Gamma_2\cong\bZ^r$ the finite set
\[
     F=\{(0,0),\ (0,1)\}\cup\Bigl\{\Bigl(\frac1{p-q},\frac p{p-q}\Bigr):(x,y)\in\Pi\Bigr\}.
\]
Let $B_1\subset\Gamma_1$, $B_2\subset\Gamma_2$ be large boxes. There is an affine map
$n\mapsto\alpha_0+\beta_0n$ with $\beta_0\ne0$ and $\alpha_0+\beta_0B_1\subseteq J'$. For $l\in J'$ and
$n_2\in B_2$ the mean over $c\in k$ of $[c+\beta_0n_2\in T_l]$ is $M(T_l)>\eta$. So, averaging over $c$
with the mean $M$, we find $c$ such that the set of $(n_1,n_2)\in B_1\times B_2$ with
$c+\beta_0n_2\in T_{\alpha_0+\beta_0n_1}$ has density at least $\eta$. By the Szemer\'edi theorem it contains $(n_1,n_2)+mF$ for some integer
$m\ge1$. Then $i=\alpha_0+\beta_0n_1$, $r=c+\beta_0n_2$ and $\delta=\beta_0m$ satisfy \eqref{eq:real}.

Given \eqref{eq:real}, put
\[
   U=\frac s{apq}\,u,\qquad V=\frac s{rr'}\,v_i,\qquad\lambda=\frac{aq}s,\qquad\mu=\frac{ap}s .
\]
Then $1-\lambda=r'/s$, $1-\mu=r/s$ and
\begin{gather*}
  \lambda U=\frac up=xu,\quad\mu U=\frac uq=yu,\quad(1-\lambda)V=\frac{v_i}r,\quad(1-\mu)V=\frac{v_i}{r'},\\
  \lambda\mu U+(1-\lambda)(1-\mu)V=\frac{v_j}s .
\end{gather*}
The last three points have color $\colD$, and of $xu,yu$ one has color $\colC$ and the other $\colA$. After
exchanging $\lambda$ and $\mu$ if necessary, these are six entries of the pattern \eqref{eq:k4} with
center $0$. Now let $z\in S$, and let $\eta'=z\,apq/s$, so that $\eta'U=zu$ has color $\colC$; for all but
four values of $z$, $\eta'\notin\{0,1,\lambda,\mu\}$. By Proposition~\ref{prop:k4} the point $(1-\eta')V$ is
not $\colA$. It lies on the ray $\kx v_i$, which carries only $\colA$ and $\colD$; so it has color $\colD$, that is,
\[
    \frac{s-apq\,z}{rr'}=\frac{r+\delta-\delta\,\frac{z-x}{y-x}}{rr'}\ \in\ T_i^{-1}.
\]
Thus the fixed affine bijection $\phi(\xi)=(r+\delta-\delta\xi)/(rr')$ maps $(S-x)/(y-x)$ into
$T_i^{-1}$, up to four points, \emph{for every pair of $\Pi$}. Hence
\[
    M\Bigl(\bigcup_{(x,y)\in\Pi}\frac{S-x}{y-x}\Bigr)\le M\bigl(\phi^{-1}(T_i^{-1})\bigr)=M(T_i^{-1})\le1-\eta .
\]
As $\Pi$ was arbitrary this contradicts \eqref{eq:normsets}. \qed

\section{The arithmetic tests}\label{sec:adeles}

We prove Theorem~\ref{thm:tests} by sampling from boxes in the adeles of $k$.
We compare two ways of choosing the sizes of the samples. For a character
involving $m$ places, $1\le m<\infty$, the limiting energy $K_2$ is $3^{-m}$
when the levels controlling the sizes are independent across places, and
$\frac13$ when each sample has one level common to all places.
Under the exact identity the two experiments have the same limiting integral.
This excludes $2\le m<\infty$ almost surely. We draw no conclusion about the
characters with $m=\infty$.

For instance, let $m=2$. At each place compare the levels of three independent
samples $a,b,b'$. With $J$ levels the probability of a tie at either place is
$O(1/J)$. When the levels are distinct, only the case in which $a$ has the
highest level at both places contributes in the limit. The other terms cancel
on averaging (Lemma~\ref{lem:third}). With independent levels the two orderings
are independent, giving a limiting energy of $\frac13\cdot\frac13=\frac19$.
With common levels the orderings agree, giving $\frac13$. For $m=1$ the two
limits are both $\frac13$, and for the trivial character they are both $1$.

\subsection{Reduction to characters}
Let $\widehat X$ be the (compact) dual group of the discrete group $\kx$. Extend every
$\eta\in\widehat X$ by $\eta(0)=0$. For a finite set $S$ of places let $\widehat X_S\subseteq\widehat X$ be the
set of restrictions to $\kx$ of continuous characters of $\prod_{v\in S}k_v^\times$; by weak approximation
the restriction map is injective. Let
\[
   m(\eta)=\min\{\abs S:\eta\in\widehat X_S\}\in\{0,1,2,\dots\}\cup\{\infty\}.
\]
The sets $\widehat X_S$ are countable unions of compact sets, so $m$ is a Borel function. For a
finitely supported probability $\rho$ on $k$ and $\lambda\in k\setminus\{0,1\}$ let
\[
   K_2(\rho,\eta)=\bE_a\bigl\lvert\bE_b\,\eta(b-a)\bigr\rvert^2,\qquad
   K_{3,\lambda}(\rho,\eta)=\bE_{b,c}\bigl\lvert\bE_a\,\eta(a-\lambda b-(1-\lambda)c)\bigr\rvert^2,
\]
where $a,b,c$ are independent and each has distribution $\rho$. For a finite set $F$, we write
$K(F,\eta)$ when $\rho$ is uniform on $F$.

\begin{proposition}[Scalar tests]\label{prop:scalar}
\begin{enumerate}
\item Let $\sigma_1,\dots,\sigma_r$ be finite positive measures on $\widehat X$ and $K^{(i)}$ energies
as above. If $\sum_i\int K^{(i)}(F,\eta)\,d\sigma_i(\eta)\ge\delta$ for all sufficiently large $F$, then
$\sum_i\sigma_i\{m<\infty\}\ge\delta$.
\item If $\sigma$ is a probability measure on $\widehat X$ and
$\int K_2(F,\eta)\,d\sigma(\eta)=\frac13(1-\abs F^{-2})$ for all finite $F\ne\emptyset$, then
$\sigma\{2\le m<\infty\}=0$.
\end{enumerate}
\end{proposition}

To see why characters appear, suppose first that the Hilbert space is finite
dimensional and complex, passing to the complexification if necessary.
The commuting unitary operators $D(r)$, $r\in\kx$, have a common orthonormal basis of eigenvectors
$e_j$, with $D(r)e_j=\eta_j(r)e_j$ for characters $\eta_j$ of $\kx$. For $f=\sum_jc_je_j$ we get
\[
    \ip{D(r)f}f=\sum_j\abs{c_j}^2\,\eta_j(r),\qquad E_2(F;D,f)=\sum_j\abs{c_j}^2\,K_2(F,\eta_j).
\]
The measure $\sigma_f=\sum_j\abs{c_j}^2\delta_{\eta_j}$ on $\widehat X$ is the spectral measure of $f$. In
general the spectral theorem replaces the sum by an integral over $\widehat X$, and the energy can
still be studied one character at a time.

\begin{proof}[Proof of Theorem~\ref{thm:tests} from Proposition~\ref{prop:scalar}]
By the spectral theorem for locally compact abelian groups
\cite[Theorem~4.45]{folland2016harmonic-analysis}, there is a projection-valued measure $E$ on $\widehat X$ with
$D(r)=\int\eta(r)\,dE(\eta)$; let $\sigma_f=\ip{E(\cdot)f}f$. Expanding the squares,
$E_2(F;D,f)=\int K_2(F,\eta)\,d\sigma_f$ and likewise for $E_{3,\lambda}$ (the convention $D(0)=0$ matches
$\eta(0)=0$). We claim that for a finite set $S$
\[
     \mathcal C_S(D)=\text{range of }E(\widehat X_S).
\]
(If the Hilbert space is real, pass to its complexification.) If $\sigma_f$ is carried by $\widehat X_S$ then
$\norm{D(r)f-f}^2=\int\abs{\eta(r)-1}^2d\sigma_f\to0$ as $r\to1$ in the $S$-topology, by dominated
convergence. Conversely the representation on $\mathcal C_S(D)$ extends to a strongly continuous
representation of the locally compact group $\prod_{v\in S}k_v^\times$ (Lemma~\ref{lem:complete}), whose
spectral measure lives on the dual of that group; its image under restriction to $\kx$ is a
spectral measure for the representation of $\kx$ on $\mathcal C_S(D)$, so by uniqueness it is the
restriction of $E$.

By Corollary~\ref{cor:places}(1), $P(D)=E(\{m<\infty\})$; and the closed span of the $\mathcal C_v(D)$
is the range of $E(\{m\le1\})$. So Proposition~\ref{prop:scalar}(1) for the measures $\sigma_{f_i}$ gives
Theorem~\ref{thm:tests}(1), and Proposition~\ref{prop:scalar}(2) for $\sigma_f$ gives
$P(D)f=E(\{m\le1\})f$, which is Theorem~\ref{thm:tests}(2).
\end{proof}

\subsection{From sets to weighted samples}
\begin{lemma}\label{lem:weighted}
Let $\rho_n$ be finitely supported probabilities on $k$ whose largest atom tends to $0$. Under the
hypothesis of Proposition~\ref{prop:scalar}(1),
\[
   \liminf_n\sum_i\int K^{(i)}(\rho_n,\eta)\,d\sigma_i\ge\delta .
\]
Under the hypothesis of (2), $\int K_2(\rho_n,\eta)\,d\sigma\to\frac13$.
\end{lemma}
\begin{proof}
Draw $N\ge3$ independent samples from $\rho_n$ and let $F$ be the set of their values. If $a_n$ is
the largest atom of $\rho_n$, the samples are distinct except with probability at most
$\binom N2a_n$, which tends to $0$ as $n\to\infty$; the energies are bounded by $1$, so this event
contributes $o(1)$ below. Expanding $K_2(F,\eta)$ as a sum over triples
of indices $(\alpha,\beta,\beta')$: the $N(N-1)(N-2)$ triples of distinct indices have expectation
$K_2(\rho_n,\eta)$ each, the $N(N-1)$ triples with $\beta=\beta'\ne\alpha$ contribute $1$ each when the
sampled values are distinct, and the others contribute $0$. So
\[
   \bE\,K_2(F,\eta)=\frac{(N-1)(N-2)}{N^2}\,K_2(\rho_n,\eta)+\frac{N-1}{N^2}+o(1)
\]
uniformly in $\eta$ as $n\to\infty$. Under (2), integrating gives
\[
   \tfrac13(1-N^{-2})=\frac{(N-1)(N-2)}{N^2}\int K_2(\rho_n,\eta)\,d\sigma+\frac{N-1}{N^2}+o(1),
\]
that is, $\int K_2(\rho_n,\eta)\,d\sigma\to\frac13$. Under (1) the same expansion (also for $K_{3,\lambda}$, with four
indices) gives $\bE K(F,\eta)=K(\rho_n,\eta)+O(1/N)+o(1)$; let $n\to\infty$ and then $N\to\infty$.
\end{proof}

\subsection{Lattice measures in the adeles}
Let $\bA$ be the adele ring of $k$ with a Haar measure $dx$, and $D=[k:\bQ]$. For $n\ge1$ embed $k$
in $\bA$ by
\[
    j_n(b)_v=b/n\ \ (v\mid\infty),\qquad j_n(b)_v=b\ \ (v\nmid\infty).
\]
For a suitable constant $c_k$ the measures $\Lambda_n=c_kn^{-D}\sum_{b\in k}\delta_{j_n(b)}$ converge vaguely
to $dx$. Test on products of a continuous compactly supported function on $k\otimes\bR$ and
the indicator of a coset of $\prod_{v\nmid\infty}\mathfrak p_v^{e_v}$ ($e_v=0$ for almost all $v$).
By strong approximation \cite[Theorem~1.5]{platonov1994algebraic-groups}, the coset meets $k$
in a translate of a fractional ideal. The ideal is a lattice in $k\otimes\bR$, so we get a Riemann sum.

A density $w$ on $\bA$ is \emph{admissible} if it is nonnegative, bounded, compactly supported,
continuous off a closed null set, and $\int w\,dx=1$. Then $\Lambda_n(w)\to1$, so for large $n$ it defines probabilities
$\rho_n(b)=w(j_n(b))/\sum_{b'}w(j_n(b'))$ on $k$, whose largest atom is $O(n^{-D})$. For $\eta\in\widehat X$ let
\[
     \Lambda_n^\eta=c_kn^{-D}\sum_{b\in\kx}\eta(b)\,\delta_{j_n(b)} .
\]
These complex measures are dominated by $\Lambda_n$. Apply
\cite[Theorem~A2.3(ii)]{kallenberg2002foundations} to the positive and negative parts of their real and
imaginary parts. Every subsequence thus has a further subsequence along which
$\Lambda^\eta_n\to f\,dx$ vaguely, with $\abs f\le1$ by domination.

\begin{lemma}\label{lem:limits}
Let $f\,dx$ be such a limit.
\begin{enumerate}
\item[\textup{(a)}] $f(ux)=\eta(u)f(x)$ almost everywhere, for every $u\in\kx$.
\item[\textup{(b)}] Either $f=0$, or $\abs f$ is a nonzero constant and there is a continuous
character $\Theta$ of the idele group with $f(ux)=\Theta(u)f(x)$ almost everywhere for every idele
$u$. Then $\Theta|_{\kx}=\eta$, and $\Theta$ is the same for all nonzero limits.
\item[\textup{(c)}] If $f\ne0$ then, for a finite set $S$ of places, $f(x)=f_0(x^S)\prod_{v\in S}\Theta_v(x_v)$, where
$\Theta_v=\Theta|_{k_v^\times}$, $x^S$ denotes the coordinates outside $S$, and $\abs{f_0}\le1$.
\item[\textup{(d)}] If $m(\eta)=\infty$ and $f\ne0$ then $\Theta_v$ is non-trivial for infinitely many
$v$.
\item[\textup{(e)}] If $\eta=\prod_{v\in S_0}\eta_v|_{\kx}$ with continuous characters $\eta_v$ of
$k_v^\times$, then on $\bA\setminus\{0\}$ we have $\Lambda_n^\eta=\epsilon_n\prod_{v\in S_0}\eta_v(x_v)\cdot\Lambda_n$ with constants
$\abs{\epsilon_n}=1$.
\item[\textup{(f)}] Along the subsequence, for an admissible $w$,
\begin{align*}
  K_2(\rho_n,\eta)&\longrightarrow\int w(a)\Bigl\lvert\int w(a+z)f(z)\,dz\Bigr\rvert^2da,\\
  K_{3,\lambda}(\rho_n,\eta)&\longrightarrow\iint w(b)w(c)\Bigl\lvert\int w(z+\lambda b+(1-\lambda)c)f(z)\,dz\Bigr\rvert^2db\,dc .
\end{align*}
\end{enumerate}
\end{lemma}
\begin{proof}
(a) Multiplication by $u\in\kx$ preserves $dx$ (product formula) and $j_n(ub)=uj_n(b)$, so the image
of $\Lambda_n^\eta$ under it is $\eta(u)^{-1}\Lambda_n^\eta$.

(b) By (a), $\abs f$ is invariant under $\kx$. By the theorem of Lagarias and Neshveyev \cite{lagarias2014ergodicity} the
action of $\kx$ on $\bA$ by multiplication is ergodic; so $\abs f$ is constant. If $f\ne0$ and $u$ is an
idele, $f(ux)/f(x)$ is $\kx$-invariant, hence a constant $\Theta(u)$ of modulus one. Since
multiplication by an idele preserves the class of Haar measure, $\Theta$ is a homomorphism. It is
continuous: for a compact set $Q$ of positive measure the map $u\mapsto f(u\,\cdot)|_Q$ is continuous
into $L^1(Q)$ (approximate $f$ by continuous functions on a larger compact set), and
$f(u\,\cdot)=\Theta(u)f$. Finally $\Theta(u)=\eta(u)$ for $u\in\kx$ by (a). The ratio of two
nonzero limits is $\kx$-invariant, hence constant.

(c) Off the null set where some $x_v=0$, the function $f(x)\prod_{v\in S}\Theta_v(x_v)^{-1}$ is invariant
under every element of $\prod_{v\in S}k_v^\times$, almost everywhere. By Fubini's theorem in the
multiplier $u$ and the coordinates $x_S$, and the change of variables $(x_S,u)\mapsto(x_S,ux_S)$
(off zero, additive and multiplicative Haar measures are equivalent), for almost all values of the
remaining coordinates the function takes the same value at almost every pair of points $x_S$.

(d) If $\Theta_v$ is trivial for $v\notin S_0$, then $\Theta=\prod_{v\in S_0}\Theta_v$ on the ideles with
finitely many components different from $1$, which are dense; so $\eta=\Theta|_{\kx}\in\widehat X_{S_0}$.

(e) For $b\ne0$, $\prod_{v\in S_0}\eta_v(j_n(b)_v)=\eta(b)\prod_{v\in S_0,\,v\mid\infty}\eta_v(1/n)$. (The atom
of $\Lambda_n$ at $0$ has mass $c_kn^{-D}\to0$ and plays no role in the limits.)

(f) Since $j_n$ is additive and $k$-linear,
$K_2(\rho_n,\eta)=\Lambda_n(w)^{-3}\int d\Lambda_n(a)\,w(a)\,\bigl\lvert\int w(a+z)\,d\Lambda_n^\eta(z)\bigr\rvert^2$. This is $\Lambda_n(w)^{-3}$ times the
integral of $w(a)w(a+z)w(a+z')$ against $\Lambda_n\otimes\Lambda_n^\eta\otimes\overline{\Lambda_n^\eta}$. Write
$\Gamma_n$ for this product measure and $\Delta_n=\Lambda_n^{\otimes3}$. On continuous functions with
compact support $\Gamma_n$ converges to $\Gamma=dx\otimes f\,dx\otimes\bar f\,dx$ (approximate by sums of
products) and $\Delta_n$ converges to $\Delta=dx^{\otimes3}$. Since $\abs{\Gamma_n}\le\Delta_n$, the four
measures $\Delta_n\pm\operatorname{Re}\Gamma_n$ and $\Delta_n\pm\operatorname{Im}\Gamma_n$ are positive, and
their limits are absolutely continuous with respect to $\Delta$. For positive measures vague
convergence implies convergence of the integrals of bounded functions with compact support that are
continuous off a null set of the limit. This follows by approximation from
\cite[Theorem~A2.3(iii)]{kallenberg2002foundations}. Apply this to the four measures and to $\Delta_n$, and
subtract. Since also $\Lambda_n(w)\to1$, this gives the limit of $K_2$. The same argument applies to
$K_{3,\lambda}$, with $z=a-\lambda b-(1-\lambda)c$ and the measure
$\Lambda_n\otimes\Lambda_n\otimes\Lambda_n^\eta\otimes\overline{\Lambda_n^\eta}$ in the variables $(b,c,z,z')$.
\end{proof}

\subsection{Samples of very different sizes}
Fix integers $J,M\ge1$. For a place $v$ let $w_v=w_v^{J,M}$ be the density on $k_v$ of the following
random element: choose a \emph{level} $j$ uniformly in $\{1,\dots,J\}$; if $v$ is finite, choose the
valuation uniformly in $-2Mj+\{1,\dots,M\}$ and the unit part uniformly; if $v$ is archimedean, choose
the logarithm of the absolute value uniformly in $2Mj+[0,M]$ and the sign or argument uniformly.
Thus elements of different levels have very different sizes: the ratio of their absolute values is
at most $q_v^{-M}$, resp.\ $e^{-M}$. For a continuous character $\theta$ of $k_v^\times$ let
$K_2(w_v,\theta)=\int w_v(a)\abs{\int w_v(a+z)\theta(z)dz}^2da$ and similarly $K_{3,\lambda}(w_v,\theta)$.

\begin{lemma}\label{lem:third}
If $\theta$ is non-trivial then for every $J$
\[
    \limsup_{M\to\infty}\,\Bigl\lvert K_2(w_v^{J,M},\theta)-\frac13\Bigr\rvert\le\frac{10}J,\qquad
    \limsup_{M\to\infty}\,\Bigl\lvert K_{3,\lambda}(w_v^{J,M},\theta)-\frac12\Bigr\rvert\le\frac{10}J .
\]
More generally let $S$ be a finite set of places and $\theta=\bigotimes_{v\in S}\theta_v$ a character of
$\prod_{v\in S}k_v^\times$ with at least one non-trivial factor. If each sample has \emph{one level common
to all places of $S$}, the other choices being independent, then the corresponding energy $K_2$
satisfies the same bound. For the trivial character all these energies equal $1$.

We say that such an energy \emph{tends to} $\frac13$ (resp.\ $\frac12$) \emph{as $M\to\infty$ and then
$J\to\infty$}.
\end{lemma}
\begin{proof}
First, the expectation of $\theta(x)$ over a sample $x$ of a given level tends to $0$ as
$M\to\infty$, uniformly in the level: if $\theta$ is non-trivial on the units (or on the arguments)
it vanishes; otherwise $\theta(x)$ is a non-trivial character of the valuation (or of
$\log\abs x$) and its average over $M$ consecutive values (an interval of length $M$) is $O(1/M)$.
Second, if $x,x'$ have levels $j>j'$ then $\theta(x-x')=\theta(x)\theta(1-x'/x)$ and
$\theta(1-x'/x)\to1$ uniformly as $M\to\infty$.

$K_2$ is the expectation of $\theta(b-a)\overline{\theta(b'-a)}$ over independent samples $a,b,b'$. Up
to an event of probability at most $3/J$ the three levels are distinct, and then each of the three
has the largest level with probability $\frac13$. If the level of $a$ is the largest,
the integrand is $\theta(-a)\overline{\theta(-a)}=1$ up to a uniformly small error. If the level of $b$ is
the largest, the integrand is $\theta(b)$ times a quantity that is, up to a uniformly small error,
independent of $b$; its expectation tends to $0$. The same holds if $b'$ is the largest. The
exceptional event contributes at most its probability. So in the limit $M\to\infty$ the energy
differs from $\frac13$ by at most $\frac43\cdot\frac3J$. In $K_{3,\lambda}$ there are four
samples $b,c,a,a'$, their levels are distinct up to probability $6/J$, and the integrand is close to
$1$ when the largest level belongs to $b$ or $c$ (the coefficients $\lambda,1-\lambda$ are fixed and
nonzero), while its expectation tends to $0$ when it belongs to $a$ or $a'$.

With a common level, if $a$ has the largest level the integrand is close to $1$ at every place. If
$b$ has the largest level, the integrand is $\prod_v\theta_v(b_v)$ times a quantity nearly independent
of $b$, and given the level the $b_v$ are independent; so the expectation tends to $0$ because one
$\theta_v$ is non-trivial.
\end{proof}

\subsection{Proof of Proposition~\ref{prop:scalar}}
Fix an increasing sequence $S_1\subset S_2\subset\cdots$ of finite sets of places containing the archimedean
ones and exhausting all places. For $S=S_l$ and $J,M\ge1$ consider two admissible densities on $\bA$:
\begin{align*}
   w^{\rm ind}&=\bigotimes_{v\in S}w_v^{J,M}\otimes\ind_{\prod_{v\notin S}\cO_v},\\
   w^{\rm same}&=\text{the same with one level common to all }v\in S,
\end{align*}
normalized to total mass one, and the corresponding probabilities $\rho_n^{\rm ind},\rho_n^{\rm same}$ on
$k$. Write $\limsup^*$ for the iterated upper limit
$\limsup_{l}\limsup_{J}\limsup_{M}\limsup_{n}$ and $\liminf_*$ for the iterated lower limit.

\begin{lemma}\label{lem:pointwise}
For every $\eta\in\widehat X$, with $m=m(\eta)$ and $3^{-\infty}=2^{-\infty}=0$:
\begin{enumerate}
\item $\limsup^*K_2(\rho_n^{\rm ind},\eta)\le3^{-m}$ and $\limsup^*K_{3,\lambda}(\rho_n^{\rm ind},\eta)\le2^{-m}$;
\item if $1\le m<\infty$ then $\liminf_*K_2(\rho_n^{\rm same},\eta)\ge\frac13$; if $m=0$ then
$K_2(\rho_n^{\rm same},\eta)$ and $K_2(\rho_n^{\rm ind},\eta)$ both tend to $1$.
\end{enumerate}
\end{lemma}
\begin{proof}
Let $m<\infty$ and $\eta=\prod_{v\in S_0}\eta_v$ with $\abs{S_0}=m$ and all $\eta_v$ non-trivial. For
$S\supseteq S_0$, Lemma~\ref{lem:limits}(e),(f) show that $K(\rho_n,\eta)$ converges, for every admissible
$w$, to the energy of the function $\prod_{v\in S_0}\eta_v(x_v)$ for the density $w$. For $w^{\rm ind}$
this is $\prod_{v\in S_0}K(w_v,\eta_v)$, which tends to $3^{-m}$, resp.\ $2^{-m}$, as $M\to\infty$ and
then $J\to\infty$, by Lemma~\ref{lem:third}. For $w^{\rm same}$ and $m\ge1$ the $K_2$ energy tends to $\frac13$ by the second part of that
lemma. For $m=0$ all energies tend to $1$.

Let $m=\infty$. Along any sequence of $n$ there is a subsequence with $\Lambda_n^\eta\to f\,dx$. If
$f=0$ the energies tend to $0$ by Lemma~\ref{lem:limits}(f). If $f\ne0$, let $\Theta$ be the character
of Lemma~\ref{lem:limits}(b), which does not depend on the subsequence, and let $S'\subseteq S$ be the set
of $v\in S$ with $\Theta_v$ non-trivial. By Lemma~\ref{lem:limits}(c),(f) and the product form of
$w^{\rm ind}$, the limit of $K_2(\rho_n^{\rm ind},\eta)$ is at most $\prod_{v\in S'}K_2(w_v,\Theta_v)$. Hence
$\limsup_nK_2(\rho^{\rm ind}_n,\eta)\le\prod_{v\in S'}K_2(w_v,\Theta_v)$, which tends to $3^{-\abs{S'}}$ as
$M\to\infty$, $J\to\infty$. By Lemma~\ref{lem:limits}(d), $\abs{S'}\to\infty$ as $l\to\infty$. The same
argument applies to $K_{3,\lambda}$.
\end{proof}

\begin{proof}[Proof of Proposition~\ref{prop:scalar}]
The energies are continuous functions of $\eta$ with values in $[0,1]$.

(1) By Lemma~\ref{lem:weighted}, $\delta\le\liminf_n\sum_i\int K^{(i)}(\rho^{\rm ind}_n,\eta)\,d\sigma_i$ for all
$l,J,M$. Applying the reverse Fatou lemma four times and Lemma~\ref{lem:pointwise}(1),
\[
   \delta\le\sum_i\int\limsup\nolimits^*K^{(i)}(\rho_n^{\rm ind},\eta)\,d\sigma_i(\eta)\le\sum_i\sigma_i\{m<\infty\}.
\]
(2) Let $H_n(\eta)=1+K_2(\rho_n^{\rm same},\eta)-K_2(\rho_n^{\rm ind},\eta)\ge0$. By
Lemma~\ref{lem:weighted}, $\int H_n\,d\sigma\to1$ for all $l,J,M$. By Fatou's lemma, applied four times,
$\int H_*\,d\sigma\le1$ where $H_*=\liminf_*H_n$. By Lemma~\ref{lem:pointwise},
\[
    H_*(\eta)\ \ge\ \begin{cases}1&m(\eta)\in\{0,1,\infty\},\\[2pt] 1+\frac13-3^{-m(\eta)}\ge\frac{11}9&2\le m(\eta)<\infty.\end{cases}
\]
Since $\sigma$ is a probability measure and $H_*\ge1$ everywhere, $H_*=1$ almost everywhere; so
$\sigma\{2\le m<\infty\}=0$.
\end{proof}

\section{Background from measure theory and probability}\label{sec:background}

This appendix is addressed to readers who do not use probability in their daily work. It
contains a dictionary (\S\ref{ss:dictionary}), recalls conditional expectation (\S\ref{ss:condexp}),
isolates five elementary arguments which are used repeatedly in the paper, each time in a
compressed form (\S\ref{ss:five}), and lists standard names and references (\S\ref{ss:names}). The
measure theory and probability used here can be found in \cite{williams1991probability}, which is
gentle, and in \cite{kallenberg2002foundations}, which is comprehensive.

\subsection{A dictionary}\label{ss:dictionary}
The following table translates the probabilistic terms that carry the argument, with the nearest
notion from algebraic geometry or representation theory.

\begingroup\small
\begin{longtable}{@{}>{\raggedright\arraybackslash}p{.27\linewidth}>{\raggedright\arraybackslash}p{.35\linewidth}>{\raggedright\arraybackslash}p{.30\linewidth}@{}}
\toprule
Term & Meaning & Analog\\\midrule
\endhead
\bottomrule
\endfoot
almost surely & outside a null set for the measure in use & at a very general point\\
$\sigma$-field $\cF$ (\S\ref{sec:cond}) & events determined by a given family of functions &
  a subfield of the function field, given by a dominant rational map $X\dashrightarrow Y$\\
conditional expectation $\bE(Y\mid\cF)$ (\S\ref{ss:condexp}) & orthogonal projection onto
  $L^2(\cF)$ & normalized trace for a generically finite dominant map in characteristic zero\\
conditionally independent given $\cF$ & independent after conditioning, see \eqref{eq:condind} &
  independent fiber by fiber\\
$P_0(U)$ (Lemma~\ref{lem:met}) & the projection onto the invariant vectors, computed by averaging &
  the Reynolds operator\\
lattice $\mathcal L$ and its support $Z(\mathcal L)$ (Lemma~\ref{lem:lattice}) & a closed subspace
  stable under $f\mapsto\abs f$; the smallest set carrying all $f\in\mathcal L$ & a linear system and
  the complement of its base locus\\
vectors continuous at $v$, $\mathcal C_v(U)$ (\S\ref{sec:tools}) &
  largest subspace on which the action extends continuously to $k_v$ or $k_v^\times$ &
  compare smooth vectors, for which the stabilizer must be open\\
$\rho=f^2\nu$ (\S\ref{ss:setting}) & probability equivalent to $\nu|_X$ &
  a choice of trivialization by a positive section\\
possible, certain color (\S\ref{ss:setting}) & $p_i(x)>0$, resp.\ $p_i(x)=1$ &
  positive conditional frequency, resp.\ conditional frequency one, for $x\in W_n$\\
law, weak limit of laws & image measure, limit tested on bounded continuous functions &
  compactness of the space of probability measures on a compact metrizable space\\
\end{longtable}
\endgroup
The first analogy concerns countable exceptions. Just as one may impose countably
many very general conditions at once, countably many almost sure assertions
hold simultaneously.

For the trace analogy, take a generically finite dominant map $X\dashrightarrow Y$
in characteristic zero. Write $L$ and $F$ for the function fields of $X$ and
$Y$. The normalized trace $[L:F]^{-1}\operatorname{Tr}_{L/F}$ is an $F$-linear
projection onto $F$. For a Galois cover with group $G$ it is the average
$\frac1{\abs G}\sum_{g\in G}g$ over the group. Linearity over the functions on the
base corresponds to Lemma~\ref{lem:condexp}(2).

\subsection{Conditional expectation}\label{ss:condexp}
Let $(X,\mathcal B,\rho)$ be a probability space and $\cF\subseteq\mathcal B$ a $\sigma$-field. The
$\cF$-measurable functions in $L^2(\rho)$ form a closed subspace $L^2(X,\cF,\rho)$.

\begin{definition}\label{def:condexp}
The \emph{conditional expectation} $\bE_\rho(Y\mid\cF)$ of $Y\in L^2(\rho)$ is the orthogonal projection
of $Y$ onto $L^2(X,\cF,\rho)$. Equivalently, it is the $\cF$-measurable function in $L^2(\rho)$, unique
up to null sets, such that
\begin{equation}\label{eq:condexp}
     \int M\,\bE_\rho(Y\mid\cF)\,d\rho=\int MY\,d\rho\qquad\text{for every bounded $\cF$-measurable }M .
\end{equation}
The \emph{conditional probability} of an event $E$ is $\rho(E\mid\cF)=\bE_\rho(\ind_E\mid\cF)$. Two
events $E,E'$, or their indicators, are \emph{conditionally independent given $\cF$} if
$\rho(E\cap E'\mid\cF)=\rho(E\mid\cF)\,\rho(E'\mid\cF)$, that is, if for every bounded $\cF$-measurable $M$
\begin{equation}\label{eq:condind}
     \int M\,\ind_E\ind_{E'}\,d\rho=\int M\,\rho(E\mid\cF)\,\rho(E'\mid\cF)\,d\rho .
\end{equation}
\end{definition}

\begin{examplestar}[Finite partitions]
Let $\cF$ be generated by a partition $X=B_1\sqcup\dots\sqcup B_m$ into sets of positive probability.
The $\cF$-measurable functions are the functions which are constant on each block, and
\[
    \bE_\rho(Y\mid\cF)=\frac1{\rho(B_j)}\int_{B_j}Y\,d\rho\qquad\text{and}\qquad
    \rho(E\mid\cF)=\frac{\rho(E\cap B_j)}{\rho(B_j)}\qquad\text{on }B_j .
\]
So a conditional expectation is a function, with a possibly different value on each block: the
average over the block. Two events are conditionally independent given $\cF$ if they are
independent within every block. They may still be dependent on the whole space.
\end{examplestar}

\begin{lemma}\label{lem:condexp}
Let $Y\in L^2(\rho)$, let $E$ be an event, and let $M$ be a bounded $\cF$-measurable function.
\begin{enumerate}
\item If $Y\ge0$ then $\bE_\rho(Y\mid\cF)\ge0$. In particular $0\le\rho(E\mid\cF)\le1$.
\item $\bE_\rho(MY\mid\cF)=M\,\bE_\rho(Y\mid\cF)$.
\item $\rho(E\cap A)=\int_A\rho(E\mid\cF)\,d\rho$ for every $A\in\cF$.
\item Let a countable group act on $X$ preserving $\rho$, and let $\cI$ be the $\sigma$-field of
invariant sets. Then $\bE_\rho(\,\cdot\mid\cI)$ is the projection $P_0$ onto the invariant vectors of
$L^2(\rho)$.
\end{enumerate}
\end{lemma}
\begin{proof}
(1) $L^2(X,\cF,\rho)$ is a closed lattice, and the projection onto a closed lattice is positive, by
the proof of Lemma~\ref{lem:lattice}(2). Moreover $\bE_\rho(1\mid\cF)=1$. (2) The function
$M\,\bE_\rho(Y\mid\cF)$ is $\cF$-measurable and satisfies \eqref{eq:condexp} for $MY$. (3) Take $Y=\ind_E$
and $M=\ind_A$ in \eqref{eq:condexp}. (4) Every $\cI$-measurable function is invariant.
Conversely, for an invariant $L^2$ vector choose a representative. The sets where
it differs from any of its translates have measure zero. Since the group is
countable, their union and all its translates together form an invariant null set.
Setting the representative equal to zero there gives an invariant function, hence
an $\cI$-measurable one.
\end{proof}

Why pass to probability measures? Since $\nu$ is infinite, $1\notin L^2(\nu)$, and
indicators of events need not belong to $L^2(\nu)$ either. Passing to an equivalent
probability on the relevant subset puts every bounded observable in $L^2$, so that
we can use the projection formula above. In \S\ref{ss:statrows} we use the invariant
probability $\mu$. Part (4) of the lemma and Lemma~\ref{lem:met} then compute the
conditional expectation by averaging. In \S\ref{ss:setting} we use $\rho=f^2\nu$.

Conditional expectation of integrable functions also makes sense for an infinite
measure when its restriction to the conditioning $\sigma$-field is $\sigma$-finite,
by the Radon--Nikodym theorem. In fact this condition holds on both subsets here.
In \S\ref{ss:statrows} take the positive invariant unit vector $f$ on $Z_0(T)$
from \S\ref{ss:supports}. Its superlevel sets $\{f>1/j\}$ are invariant, have mass at most
$j^2$ and exhaust the support up to a null set. In \S\ref{ss:setting} the same sets
belong to $\cF$. Indeed, for $a>0$ the vector $(f-a)_+$ is continuous since
truncation is $1$-Lipschitz, fixes zero and commutes with the action. The closed
lattice of continuous vectors therefore contains
\[
   f\ind_{\{f>a\}}=\lim_{m\to\infty}\min\bigl(f,m(f-a)_+\bigr)
   \qquad\text{in }L^2(\nu)
\]
by dominated convergence. Thus $\{f>a\}\in\cF$ by the proof of Lemma~\ref{lem:factor}.

\subsection{Five standard arguments}\label{ss:five}
The following arguments are used many times. We state them once, together with the places where
they occur.

\smallskip\noindent\textbf{(S1) Sampling.}
Let $E\subseteq\Om$ be an event and $\pi\colon E\to[0,1]$ measurable. Let $F'$ be a
random object on an auxiliary probability space. For each value of $F'$ let
$Q(F')\subseteq\Om$ be an event such that $[\chi\in Q(F')]$ is jointly measurable
in the coloring and the auxiliary outcome. This is automatic for a discrete $F'$
with countably many values. If $\prb(\chi\in Q(F'))\ge\pi(\chi)$ for $\nu$-almost
every $\chi\in E$, then
\[
     \int_E\pi\,d\nu\ \le\ \bE\,\nu\bigl(Q(F')\bigr).
\]
Indeed, by Tonelli's theorem, $\bE\,\nu(Q(F'))=\int\prb(\chi\in Q(F'))\,d\nu(\chi)$. Typically $F'$ is a
random subset of a finite set, each point being kept independently with a fixed probability; the
mass of $Q(F')$ is bounded by Lemma~\ref{lem:count} or Lemma~\ref{lem:lone}; and $\pi(\chi)$ is a lower bound
for the probability that the sample contains exactly one point of each of two colors.
\emph{Used in} Lemmas~\ref{lem:lone}, \ref{lem:dens}, \ref{lem:constants}, \ref{lem:dir} and
Propositions~\ref{prop:goodside}, \ref{prop:conf}.

\smallskip\noindent\textbf{(S2) Null sets.}
Let $(Y,\lambda)$ be a $\sigma$-finite measure space, in practice a product of copies of $\cO_v$ with
Haar measure, and let $B\subseteq\Om\times Y$ be measurable. If for every $y\in Y$ the set of $\chi$ with
$(\chi,y)\in B$ is $\nu$-null, then for $\nu$-almost every $\chi$ the set of $y$ with $(\chi,y)\in B$ is
$\lambda$-null. Indeed, by Tonelli's theorem the hypothesis implies that $B$ is a null set for the
product measure, and this implies the conclusion. In this way a rule which holds almost surely
for each fixed choice of points, such as (L1), may be applied to points sampled
independently of $\chi$, with $\lambda$ their joint law. Independence matters.
For example, the diagonal in $[0,1]^2$ has Lebesgue-null sections but a pair of
identical uniform samples lies on it with probability one. To ensure that $B$ is
measurable we require joint measurability of $(\chi,x)\mapsto\hat\chi(x)$.
\emph{Used in} the remarks after Theorem~\ref{thm:local} and in
Propositions~\ref{prop:mixed}, \ref{prop:small}.

\smallskip\noindent\textbf{(S3) Subsequences.}
If $Y_n\to Y$ in $L^2$, or only in measure, with respect to a finite measure, then a subsequence
converges almost everywhere. Given countably many such sequences, one subsequence serves for all
of them (diagonal argument). For the $\sigma$-finite measure $\nu$ one applies this on countably
many sets of finite mass which cover the space. \emph{Used in} Lemmas~\ref{lem:base},
\ref{lem:possible}, \ref{lem:ext}, \ref{lem:amp} and Proposition~\ref{prop:noarch}.

\smallskip\noindent\textbf{(S4) Second moments.}
Let $I_1,\dots,I_m$ be indicators on a probability space which are pairwise conditionally
independent given a $\sigma$-field $\cF$, and let $p_j=\bE(I_j\mid\cF)$. Then
\[
    \Bigl\lVert\frac1m\sum_{j=1}^m(I_j-p_j)\Bigr\rVert_2^2=\frac1{m^2}\sum_{j=1}^m\bE\,p_j(1-p_j)\ \le\ \frac1{4m}.
\]
Indeed, for $j\ne l$ we have $\bE\,(I_j-p_j)(I_l-p_l)=0$ by \eqref{eq:condind} and \eqref{eq:condexp}, and
$\bE\,(I_j-p_j)^2=\bE\,p_j(1-p_j)$ because $I_j^2=I_j$. These identities still hold
with the same $p_j$ after conditioning on any event $E\in\cF$ of positive probability.
In \eqref{eq:condind} and \eqref{eq:condexp} simply replace $M$ by $M\ind_E/\prb(E)$.
When $\cF$ is trivial the $p_j$ are numbers, and the estimate and Chebyshev's
inequality give the weak law of large numbers for pairwise independent indicators.
\emph{Used, exactly or in a variant, in} Lemmas~\ref{lem:mixing}, \ref{lem:rows}, \ref{lem:possible},
\ref{lem:horcert}, Proposition~\ref{prop:certain} and Corollary~\ref{cor:residues}.

\smallskip\noindent\textbf{(S5) Commuting projections.}
Let $m,r\ge1$ be integers, let $P_1,\dots,P_m$ be commuting orthogonal projections
on a Hilbert space, and let $P$ be an orthogonal projection. Suppose that
$P_{j_1}\cdots P_{j_{r+1}}=P$ whenever the indices $j_1,\dots,j_{r+1}$ are distinct.
Then for every vector $\xi$
\[
    \sum_{j=1}^m\bigl(\norm{P_j\xi}^2-\norm{P\xi}^2\bigr)\le r\,\norm\xi^2 ,
\]
and for vectors $x_1,\dots,x_m$ with $P_ix_i=x_i$ and $Px_i=0$ we have
$\norm{\sum_i x_i}^2\le r\sum_i\norm{x_i}^2$. For $m\le r$ the first bound follows
from contractivity and the second from Cauchy--Schwarz. Suppose $m>r$. Decompose
the space into the joint eigenspaces $H_J$, $J\subseteq\{1,\dots,m\}$, where $P_j$
acts on $H_J$ as the identity if $j\in J$ and as zero
otherwise. The projection $P$ is the identity on $H_J$ if $\abs J\ge r+1$, and zero otherwise. So
$\xi-P\xi$ has components only in the $H_J$ with $\abs J\le r$. As $P_jP=P$, the left side is equal to
$\sum_j\norm{P_j(\xi-P\xi)}^2$, which counts the squared norm of each of these components at most $r$
times. For the second assertion, $x_i$ has components only in the $H_J$ with $i\in J$ and
$\abs J\le r$; in each of them at most $r$ of the $x_i$ have a nonzero component, and the
Cauchy--Schwarz inequality applies. \emph{Used in} Lemma~\ref{lem:fluct} $(r=3)$ and
Proposition~\ref{prop:indep} $(r=n)$.

\subsection{Standard names and further reading}\label{ss:names}
The representation of $\bG$ on $L^2(\nu)$ is the \emph{Koopman representation} of the action.
Lemma~\ref{lem:met} is the \emph{mean ergodic theorem} of von Neumann in the version
for countable abelian groups. Lemma~\ref{lem:rec} is a form of the \emph{Poincar\'e
recurrence theorem}. Lemma~\ref{lem:contract} is a version of the \emph{Mautner phenomenon}.

A \emph{factor} is described by an invariant sub-$\sigma$-field modulo null sets.
For instance, the $\cF$ of Lemma~\ref{lem:factor} is invariant under $\mathcal G$.
If $E\in\cF$ and $g\in\mathcal G$, the vector $g(f\ind_E)=(gf)\ind_{gE}$ is
continuous. Since $gf$ is another admissible choice of the positive unit vector
on $X$, the lemma gives $gE\in\cF$. The action preserves the measure class of
$\rho$, although it need not preserve $\rho$ itself.

On a compact metrizable space every sequence of probability measures has a
weakly convergent subsequence. This special case of \emph{Prokhorov's theorem}
\cite[Theorem~16.3]{kallenberg2002foundations} is used in Lemma~\ref{lem:fluct},
Proposition~\ref{prop:certain} and \S\ref{ss:directions}. The compactness argument
at the beginning of \S\ref{ss:directions} is the \emph{Furstenberg correspondence
principle}. The Hilbert space $\mathcal K$ in the proof of Lemma~\ref{lem:amp} is
obtained by the \emph{GNS construction} for the mean $M$.

For the ergodic theory of actions which preserve a probability measure (conditional
expectations, factors, actions of amenable groups) see \cite{einsiedler2011ergodic}. For infinite
invariant measures, where recurrence may fail and the space splits into a conservative and a
dissipative part, see \cite{aaronson1997infinite}. For conditional expectation as an orthogonal
projection see \cite[\S9.4]{williams1991probability}.

\section{An explicit curve outside the F-cone}\label{sec:effective}
\newcommand{\cost}{\operatorname{cost}}
\newcommand{\Reg}{\operatorname{Reg}}

For the prime $p=2^{1279}-1$ we specify all the marks directly.
Besides $\infty$ they are the polynomials given by all integer
matrices in a prescribed box.

We outline a finite proof. It follows the strategy of the main text,
replacing the passage to an invariant measure and the limiting arguments
by finite tests with quantitative error bounds. We omit much of the
bookkeeping. The full proofs and Lean sources are available in the
repository cited in Section~\ref{sec:intro}.

Lean proves directly that the height equations \eqref{eq:finiteheights}
for this box admit no nonnegative solution
(\texttt{ConcreteF.fixed\_not\_decomposed}). This part needs no
moduli-space assumptions. With the standard geometric inputs of
Section~\ref{sec:geo}, \texttt{ConcreteF.counterexample} gives the
closed immersion, nonmembership in the F-cone and the divisor
degrees in \S\ref{ss:eff-divisor}. Some intermediate arguments and estimates in Lean
differ from those in the following outline.

\subsection{The statement}\label{ss:eff-statement}
For a function $f$ and an integer $q\ge0$ write $f^{[q]}$ for the $q$-fold composition of $f$ with
itself, so that $f^{[0]}$ is the identity. Put
\[
   \sigma_0(x)=2^{2^{2^{x^{20}}}},\qquad \sigma_1(x)=\sigma_0^{[x^x]}(x),\qquad x_0=2^{2^{4096}} .
\]
Let $T$ be a nondecreasing function on the integers $x\ge x_0$ with $T(x)\ge x$. Define functions
$\Psi_j[T]$ of the same kind by
\begin{equation}\label{eq:Psi}
\begin{aligned}
  \Psi_0[T](x)&=(\sigma_1\circ T\circ\sigma_1)^{[\sigma_1(x)+1]}(x),\\
  \Psi_{j+1}[T](x)&=\bigl(\Psi_j^{[\sigma_1(x)+1]}[T]\bigr)(x)\qquad(j\ge0).
\end{aligned}
\end{equation}
In the second formula $x$ is fixed: one applies the operation $U\mapsto\Psi_j[U]$ to $T$ exactly
$\sigma_1(x)+1$ times and evaluates the resulting function at $x$. Finally let
\begin{equation}\label{eq:B}
       B=\Psi_{10^6}[\mathrm{id}](x_0).
\end{equation}
This integer is not to be confused with the color $\colB$.

\begin{theorem}\label{thm:effective}
Let $p=2^{1279}-1$, let $k=\bQ(\zeta_{3p})$ and $d_k=[k:\bQ]=2(p-1)$, and let $B$ be the integer
\eqref{eq:B}. Let $L_B\subset k[t]$ be the list of the polynomials $z_A$ given by the integer
matrices $A$ with $d_k$ rows, $B+1$ columns and entries of absolute value at most $B$:
\begin{equation}\label{eq:box}
   z_A(t)=\sum_{j=0}^{B}\Bigl(\,\sum_{i=0}^{d_k-1}a_{ij}\,\zeta_{3p}^{\,i}\Bigr)t^j,\qquad
   A=(a_{ij})\in\{-B,\dots,B\}^{d_k\times(B+1)} .
\end{equation}
Then the class of the curve $c_{L_B}\colon\bP^1\to\oM_{0,n}$ of \S\ref{ss:lists}, where
$n=1+(2B+1)^{d_k(B+1)}$, does not lie in the F-cone.
\end{theorem}

The number $p$ is the Mersenne prime with exponent $1279$: the Lucas--Lehmer sequence $s_0=4$,
$s_{i+1}=s_i^2-2\bmod p$ has $s_{1277}=0$. Since $p>2^{816}$, the field $k$ is one of the fields of
Theorem~\ref{thm:main}. By Lemma~\ref{lem:field} it contains the primitive cube root of unity
$\zeta=\zeta_{3p}^{\,p}$, has no real place, and has $q_v\ge p>2^{816}$ at every finite place $v$. The
powers $1,\zeta_{3p},\dots,\zeta_{3p}^{d_k-1}$ form a basis of $k$ over $\bQ$. So different matrices give
different polynomials, and $L_B$ has $(2B+1)^{d_k(B+1)}$ elements. It contains $0$, $1$ and $t$. As
for $c_m$, the map $c_{L_B}$ is a closed embedding and meets the interior.

By Lemma~\ref{lem:forget}, the curve $c_L$ lies outside the F-cone for every list $L\supseteq L_B$.
Hence, for this $p$, the conclusion of Theorem~\ref{thm:main} holds for every $m$ with
$L_B\subseteq\{z_1,\dots,z_m\}$, and Corollary~\ref{cor:zero} holds for every
$n\ge1+(2B+1)^{d_k(B+1)}$.

The definition of $B$ uses only integer arithmetic and iteration. It involves no test of
membership in an F-cone. The integer $B$ is very large: already $\sigma_1(x_0)$ is an exponential
tower of height greater than $x_0$, and each $\Psi_{j+1}$ iterates the operation $\Psi_j$ on
functions. The form of \eqref{eq:Psi} reflects the structure of the proof and is explained in
\S\ref{ss:eff-box}. The index $10^6$ is a convenient upper bound for a count made there.

\subsection{Finite lists in place of the measure}\label{ss:eff-finite}
Let $L$ be a list with $\abs L\ge3$. A \emph{solution} on $L$ is a function $w\ge0$ on the colorings
of $L$ in which all three active colors occur, such that
\begin{equation}\label{eq:finiteheights}
      w(R_S)=\ell(S)\qquad\text{for every }S\subseteq L\text{ with }\abs S\ge3 .
\end{equation}
Here $w(E)$ is the sum of the weights of the colorings in $E$. By Lemma~\ref{lem:psiF}, the proof
of Proposition~\ref{prop:height} and Remark~\ref{rem:F1F2}, the class $[c_L]$ lies in the F-cone if
and only if there is a solution on $L$. Thus Theorem~\ref{thm:effective} says that a certain finite
system of linear equations has no nonnegative solution. A solution may be assumed invariant under
permutations of $\colB,\colC,\colD$.

Let $w$ be a solution on $L$. The facts (F2)--(F7) of \S\ref{ss:facts} hold for $w$ whenever
the labels involved belong to $L$, with ``almost surely'' replaced by ``for every coloring of
positive weight''. Indeed, their proofs in Section~\ref{sec:geo} use only F-decompositions of finite
lists. For the forbidden pattern, $L$ must contain the eight labels of \eqref{eq:k4} and the
auxiliary label $x+UV/(U+V)$ from the proof of Proposition~\ref{prop:k4}.

A general element of $\bG$ need not preserve $L$, so the action on labels
does not in general induce an action on the colorings of $L$. Yet
Sections~\ref{sec:tools}--\ref{sec:assembly} use the unitary action of
$\bG$ on $L^2(\nu)$ throughout.
The first of the following two devices restores it. The second deals with the choices that depend
on~$\nu$.

\smallskip
\emph{Positions.} Fix a finite list $L_0\subset K$ containing $0,1,t$,
a finite set $\mathcal Q\subset\bG$ containing the identity, and
$\eps>0$. The group $\bG$ is solvable, and one can write down a finite nonempty set
$\mathcal N\subset\bG$, the \emph{core}, such that
\begin{equation}\label{eq:folner}
    \sum_{g\in\mathcal Q}\abs{g\mathcal N\mathbin{\triangle}\mathcal N}\le\eps\,\abs{\mathcal N} .
\end{equation}
In an abelian group take the law of a product of independent uniform
powers of the finitely many test elements over long intervals. Pass through the four abelian factors of
$\bG$, lifting a finite law from the quotient and using the resulting
correction terms as tests in the kernel. A nonempty
level set of the resulting probability weights gives \eqref{eq:folner}
by integrating the boundary sizes over levels. Take $\eps\le1$ for
the applications below, so that $\abs{\mathcal Q\mathcal N}\le
2\abs{\mathcal N}$. Put
\begin{equation}\label{eq:orbitlist}
     L=\{g^{-1}R:\ g\in\mathcal Q\mathcal N,\ R\in L_0\},
\end{equation}
and let $w$ be a solution on $L$. On the product of the set of colorings of $L$ with the group
$\bG$, let $\nu$ be the product of $w$ with counting measure divided
by $\abs{\mathcal N}$. At $(\chi,g)$ read the color of $R$ as
$\chi(g^{-1}R)$ whenever $g^{-1}R\in L$, assigning $\colA$ otherwise.
Every label of $L_0$ is available at every $g\in\mathcal Q\mathcal N$.
The action $h(\chi,g)=(\chi,hg)$ preserves $\nu$ and moves labels
forward as in \eqref{eq:forward}. Unless specified otherwise, restrict
color events to the core.
\begin{itemize}
\item $\nu(R_T)=\ell(T)$ for $T\subseteq L_0$, because heights are invariant under $\bG$. So the
equations \eqref{eq:finiteheights}, and with them (F2)--(F7), hold exactly on the core.
\item Let $E$ be a color condition implying $R_T$, with $\ell(T)=1$,
and include all labels of $E$ and $T$ and their $h$-images in $L_0$, where
$h\in\mathcal Q$. Write $E_{\mathcal N}$ for its restriction to the
core. The translate $h(E_{\mathcal N})$ and the restriction
$(hE)_{\mathcal N}$ agree over $h\mathcal N\cap\mathcal N$.
On each remaining slice in the symmetric difference, the translated
condition implies $R_{hT}$, of mass $1/\abs{\mathcal N}$ on that
slice. Thus
\[
 \nu\bigl(h(E_{\mathcal N})\mathbin{\triangle}(hE)_{\mathcal N}\bigr)
 \le \frac{\abs{h\mathcal N\mathbin{\triangle}\mathcal N}}
           {\abs{\mathcal N}}\le\eps .
\]
\end{itemize}
So the arguments of Sections~\ref{sec:tools}--\ref{sec:assembly} can be carried out in $L^2(\nu)$, at
a cost controlled by \eqref{eq:folner}, provided that the labels and the group elements at which
they are applied form finite sets that are put into $L_0$ and $\mathcal Q$ in advance.

\smallskip
\emph{The order of choices.} In the main text many objects are chosen depending on $\nu$: a
finite set of places that carries most of a mass, a neighborhood on which a vector moves little,
a term of a convergent sequence. In a finite proof $L_0$ and $\mathcal Q$ must be fixed before any
solution $w$ is seen. The rule is the following. A step that needs such a choice is organized as
a finite tree of alternatives. At each node it announces finitely many candidates, for instance a
finite list of multipliers together with a width. It receives the finitely many requests that the
later steps can make for each candidate. It puts the labels and positions needed for \emph{every}
alternative into $L_0$ and $\mathcal Q$. Only afterwards, when $w$ is given, does the proof select one
path through the tree. Limits are replaced by the pigeonhole principle: a quantity with values in
$[0,1]$ that is nondecreasing along $N$ stages increases by at most $1/N$ at one of them. All
tolerances are fixed in advance. The lists are finite because each tree is finite. Their sizes
are the subject of \S\ref{ss:eff-box}.

The table on page~\pageref{tab:finite} summarizes the replacements. As in the formal proof of
Theorem~\ref{thm:nomeasure} (Remark~\ref{rem:lean}), the theorems of \cite{furstenberg1978ergodic} and
\cite{lagarias2014ergodicity} are not used.
\begin{table}[tbp]
\centering\small
\phantomsection\label{tab:finite}
\begin{tabular}{@{}>{\raggedright\arraybackslash}p{.47\linewidth}>{\raggedright\arraybackslash}p{.49\linewidth}@{}}
\toprule
Main text & Finite version\\\midrule
the invariant measure $\nu$ on $\Om$ (Proposition~\ref{prop:measure}) & a solution $w$ on the list
  \eqref{eq:orbitlist}, read at the positions of a core\\\addlinespace[2pt]
``almost surely''; limits; choices depending on $\nu$ & positive weight; finite trees of
  alternatives; pigeonhole\\\addlinespace[2pt]
continuous vectors and the projections $P_S(U)$ (\S\ref{sec:tools}) & points of least norm in
  finite convex hulls\\\addlinespace[2pt]
arithmetic tests by adeles and \cite{lagarias2014ergodicity} (Appendix~\ref{sec:adeles}) & sampling on
  $S$-integers and the product formula\\\addlinespace[2pt]
no finite color class by \cite{furstenberg1978ergodic} (Appendix~\ref{sec:finite}) & the density
  Hales--Jewett theorem with the bounds of \cite{dodos2014simple}\\\addlinespace[2pt]
regular planes and supporting lines (\S\ref{sec:frames}) & certificates $\Reg(S)$; confinement on
  the tested points\\\addlinespace[2pt]
$X_v$, $\hat\chi$ and (L0)--(L2) (Theorem~\ref{thm:local}) & the pieces and the motion estimate of
  Proposition~\ref{prop:efflocal}\\\addlinespace[2pt]
Haar measure on $\cO_v^2$, random placements, weak approximation & counting measure on
  $(\cO_v/\mathfrak p_v^{n_v})^2$; lifts by the Chinese remainder theorem\\\addlinespace[2pt]
missing poles and exact periods (\S\ref{sec:poles}) & finitely many period tests\\\addlinespace[2pt]
$4\le\sum_v\bE_v\nu_v(\hatOdd)+2^{17}q_*^{-1/2}<1$ (\S\ref{ss:mainproof}) & $4\le1+\cost(H)$ for all
  $H$, and $\bE\cost(H)<0.43$\\
\bottomrule
\end{tabular}
\end{table}

\subsection{Finite localization}\label{ss:eff-local}
From now on $k$ is the field of Theorem~\ref{thm:effective}, events are read on a core, and $\nu$ is
the measure of \S\ref{ss:eff-finite} for a solution $w$. A \emph{place} is a finite place of $k$ or a
complex place. We use the maximum of the absolute values of the coefficients as a norm
$\norm{\,\cdot\,}_v$ on $W_n=k[t]_{\le n}$.

For a finite set $S\subset W_1$ let $\Reg(S)$ be the event that $S$ contains three non-collinear
points of each active color. This event increases with $S$. It certifies
regularity of $W_1$. Its failure on a given $S$ alone does not imply
confinement. On the odd event we enlarge the test list and allow a
prescribed exceptional mass to obtain the alternatives in
\S\ref{ss:eff-lower}.

\begin{proposition}[Finite localization]\label{prop:efflocal}
Fix nine points of $W_1$, three non-collinear ones for each active color, and let $E$ be the event
that they have these colors. Fix a rational mass allowance $\eta>0$,
the desired motion error $e>0$, and the further losses for the tests
in (1) and (2). The finite procedure of \S\ref{ss:eff-finite} supplies
the following conclusions, with the requested tests included before
the solution $w$ is given.
\begin{enumerate}
\item Outside a set of mass at most $\eta$, the event $E$ is partitioned
into pieces $E_v$ indexed by a finite set of places. On $E\cap\Rtri$
one can discard the complex places at the prescribed further loss.
\item When comparing two certificates in frames sharing a tested
translation direction, the two indices agree on their overlap up
to the prescribed loss. In particular this applies to $W_1$ and the second plane
$\Phi_2=y+(z-y)W_1$ of \eqref{eq:second}, with the direction $z-y$.
\item \emph{Motion.} For each $v$ prescribe a bounded ball in $k_v^2$,
in particular $\cO_v^2$ at a finite place. There are widths $r_v>0$
such that for the requested finite lists of pairs $X,X'\in W_1$ in
these balls satisfying $\norm{X-X'}_v\le r_v$,
\begin{equation}\label{eq:motion}
   \sum_v\ \max_{(X,X')}\ \nu\bigl(E_v\cap\{\chi(X)\ne\chi(X')\}\bigr)\ \le\ e .
\end{equation}
The maximum over an empty list is zero. A similar estimate holds
for small displacements of any fixed active label.
\end{enumerate}
\end{proposition}
The widths are offered before the lists of pairs are requested. Include
the tests for every offered alternative before choosing $w$. For a
fixed finite union of certificates split the errors among them and use
the first certificate present. The pieces $E_v$ play the role of $X_v$
in Theorem~\ref{thm:local}, and \eqref{eq:motion} is the finite version
of the continuity in probability behind (L0)--(L2). This sum of maxima controls
each comparison separately. It need not give a common exceptional set
outside which all colors are preserved. The estimate suffices because
each individual comparison in \S\ref{ss:eff-upper} uses only a bounded
number of points.

The proof follows Sections~\ref{sec:tools}--\ref{sec:arch}. We indicate how each limiting argument is
replaced.

\smallskip
\emph{(a) Least norm in finite hulls.} Let $D$ be one of the unitary actions by dilations or
translations, $f$ a vector, and $\Xi$ a nonempty finite set of parameters. Let $b_\Xi$ be the point of least
norm in the convex hull of $\{D(z)f:z\in\Xi\}$. As in \eqref{eq:minnorm},
$\norm{u-b_\Xi}^2\le\norm u^2-\norm{b_\Xi}^2$ for every $u$ in this hull. Let $\Xi\subseteq\Xi'$ with
$\norm{b_\Xi}^2-\norm{b_{\Xi'}}^2\le a^2$. Then $b_\Xi$ is within $a$ of $b_{\Xi'}$, and so is
$D(z)b_\Xi$ for every parameter $z$ such that the translate of $\Xi$ by $z$ in the group of
parameters lies in $\Xi'$. Hence these $z$ move $b_\Xi$ by at most $2a$. Such a vector is the finite
substitute for a continuous vector (Lemma~\ref{lem:convex}), and the set of admissible $z$ replaces
a neighborhood of the identity at a finite set of places. For a unit vector $f$ the
squared norm of $b_\Xi$ can change by more than $a^2$ at most $\lfloor a^{-2}\rfloor$ times along a
nested chain. Since several lists may be requested at one stage, one uses a tree of height
$1+\lfloor a^{-2}\rfloor$ in place of a chain. The tree is built before any norm is computed. The
proof descends to a child as long as the squared least norm drops by more than $a^2$.

\smallskip
\emph{(b) Energy and the arithmetic test.} The energy identity of
Proposition~\ref{prop:goodside}(a) holds on the core up to a boundary
error controlled by \eqref{eq:folner}. More generally, on a subevent
of mass at least $\alpha$ of a tricolored triangle, the mean of the
energies at the non-horizontal sides is at least $\Delta=\alpha^3/2^{16}$ for the sampling
laws used below, whose largest atom is sufficiently small. This follows
by sampling, Cauchy--Schwarz and Lemma~\ref{lem:count}. For the finite
version of Theorem~\ref{thm:tests}(1), use the direct sum of the $d$
non-horizontal side actions, with the triangle indicator repeated in each component
and divided by $\sqrt d$. Let $h$ be a vector of norm at most one. If the
convex averages that realize the
least norms on the lists of the children in (a) map $h$ to vectors of squared norm at most $s$,
then the energy of $h$ is at most $d\,(s+60a)$ for one of the tested probability laws on $k$, where
$d\in\{2,3\}$ is the number of non-horizontal sides. The proof samples a density on
a product of local balls along a scaled copy of the ring of $S$-integers. By the product formula
the sampled vector transforms exactly under the tested multipliers. With $a\le\Delta/1024$ one
concludes that, outside a set of mass at most $\alpha$, at least one
of the side components of the selected vector $b$, rescaled by
$\sqrt d$, has value at least $\Delta/4$. This threshold is fixed
before the final lists of multipliers are known.

\smallskip
\emph{(c) One place.} Theorem~\ref{thm:tests}(2) compares two ways of sampling, with a common
size level at all places or with independent levels (see the beginning of
Appendix~\ref{sec:adeles}). Here we use the full horizontal triangle
indicator. The local factors give commuting positive contractions
$P_v$, and the two experiments give the operators
\[
    \tfrac13I+\tfrac23\prod_vP_v\qquad\text{and}\qquad\prod_v\bigl(\tfrac13I+\tfrac23P_v\bigr).
\]
Their difference is
$\sum_{\abs Y\ge2}\bigl(\tfrac13-3^{-\abs Y}\bigr)\prod_{v\in Y}(I-P_v)\prod_{v\notin Y}P_v$, where $Y$ runs
over sets of places, and every coefficient is at least $\frac29$.
The finite energy estimates, using the identity of
Proposition~\ref{prop:goodside}(a), bound the difference of the two
quadratic forms on $b$ by $158a$. The sum of the products indexed by
$\abs Y\ge2$ is a positive contraction. Applied to $b$, it gives a
vector of squared norm at most $(9/2)158a=711a$. Assign the term for
$Y=\varnothing$ to one singleton. The resulting single-place components
$c_v$ satisfy $\sum_v\norm{c_v}^2\le\norm b^2$.

It remains to attach one place to each coloring, with bounds that do not depend on the number
of places. Two facts are used. First, suppose that two disjoint sets of places both control the
translations on the same event. By weak approximation every shift is a sum of two shifts, each
small at one of the sets (compare Corollary~\ref{cor:places}(2)). Averaging gives a function that is
almost invariant under all tested translations. On a regularity certificate this is possible only
on a small mass, by the second moment computation on rows that proves
Proposition~\ref{prop:noinv}. Second, apply a suitable average of translations to the $c_v$, and
let $c'_v$ be the results and $s=\sum_vc'_v$. A clipping estimate keeps
$s$ above a fixed positive threshold on the event under consideration,
up to the allocated loss. If $\abs{c'_v}<s/8$ for all $v$ there, then for
a uniformly random set of places the sums of the $c'_v$ over the set and its
complement both have absolute value at least $s/16$ there, with probability at least $1/6720$. By
the first fact this is rare. Hence some $\abs{c'_v}$ is at least $s/8$, and such a $v$ indexes the
piece $E_v$. The functions $f_v=\abs{c'_v}$ are the \emph{witnesses} of the pieces: $f_v$ is bounded
below on $E_v$, $\sum_v\norm{f_v}^2\le1$, and $f_v$ moves little under the motions tested at $v$. For
part (2) of the proposition, a random division of the places into two sets separates a given
ordered pair of distinct places with probability $\frac14$. So the first fact bounds the total
disagreement between two assignments without a sum over pairs.

\smallskip
\emph{(d) From vectors to colors.} As in Sections~\ref{sec:cond} and~\ref{sec:obs}, small motion of
a function of $\chi$ does not by itself control the color of a point.
At a named point $x$ and for a color $i$ take local averages $p^i_x$
of $[\chi(x+u)=i]$ over small displacements. The averages and the
displacements below may depend on the chart. Use the disjoint union
of the charts with measure $d\rho=f_v^2\,d\nu$ on the copy indexed by
$v$. Then
\[
   \Bigl\lVert\,\frac1m\sum_{j=1}^m[\chi(x+u_j)=i]-p^i_x\Bigr\rVert_{L^2(\rho)}
      \le m^{-1/2}+7\sqrt{\epsilon}
\]
for the requested small shifts $u_j\in W_n$ whose pairwise differences
have degree $n$ in each chart, where $\epsilon$ is the motion tolerance.
In charts allowing only base scalings $t\mapsto at$, require instead
that every coefficient of each difference be nonzero. This replaces
the conditional independence of Proposition~\ref{prop:indep}. With the line rule it shows that three active colors cannot all have
appreciable frequency at three collinear points. A fourth point that has constant cross-ratio with
many nearby triangles at once shows, as in Proposition~\ref{prop:certain}, that the three vertices
of a triangle cannot all fluctuate between their color and $\colA$. Constant quartets then carry the
conclusion from one vertex to the others and from the second plane back to $W_1$. This gives
\eqref{eq:motion}.

\smallskip
\emph{(e) Complex places.} On $\Rtri$ write $s=t+\epsilon'$ with
$\epsilon'>0$ rational and small. Test $R_c=(1-c)s/(s-c)$ on a finite
rational mesh from $c=1+\epsilon'$ to a large $c$. Outside the allowed
exception the two endpoints have the colors of $0$ and $t$, respectively.
At the first change of the indicator $[\chi(R_c)=\chi(t)]$, a constant
quartet and a line test give two nearby points of different active
colors in a common pole plane. Two returns synchronize a subdivision of
the segment between them with a parallel segment. The line rule then
gives a contradiction. Here one needs simultaneous \emph{activity} of
the subdivision points, stronger than what follows from a union bound
using \eqref{eq:motion}. A common finite rational grid bounds the mass
of any failure independently of the number of points requested.

\smallskip
\emph{(f) No finite color class.} The certificates themselves come from the finite form of
Proposition~\ref{prop:nofinite}. Consider a point of color $\colB$ and two non-horizontal rays
through it carrying pairs of colors $\colC,\colA$ and $\colD,\colA$. One can adjoin a finite set in which,
outside an arbitrarily small mass, the color $\colB$ occurs again. If it does not recur often
enough, one obtains a dense set of words, and a combinatorial line in it produces the pattern
\eqref{eq:k4}. The length of the words is bounded by the density Hales--Jewett theorem in the
quantitative form of \cite{dodos2014simple}.

\subsection{Two planes and the lower bound}\label{ss:eff-lower}
Let $T=(x,y,z)$ be a non-collinear triple in $W_1$ with distinct slopes. Let $P=P(x,y,z)$ be the
quadratic fourth point \eqref{eq:quad}, let $g_T=g_{(x;y,z)}$ be the map of \S\ref{sec:assembly} with
$g_T(0,1,t)=(y,z,P)$, and let $c_T=c_{\pole}(x,y,z)=1-(s_x-s_y)/(s_z-s_y)$. By
Lemma~\ref{lem:cover}(b),
\[
    g_T^{-1}x=R_c=\frac{(1-c)\,t}{t-c},\qquad g_T^{-1}W_1=J_c=k+\frac k{t-c}\qquad(c=c_T).
\]
In the coordinates of the second plane, the original plane becomes the plane of functions with
at most a simple pole at $c$, and the common side $yz$ becomes the line of constants.

We use the following finite version of the dichotomy of Section~\ref{sec:frames}.
Fix a placement $H$. For each ordered non-collinear triple $T$ of $H$
prescribe a finite set of probes in $J_{c_T}\setminus k$.
After adjoining finitely many labels, and outside a set of prescribed
small mass, every coloring in $\Odd(H)$ has an
ordered tricolored triple $T$ of points of $H$ with $\chi(P)=\chi(x)$ for which one of the following
holds.
\begin{enumerate}
\item[\textup{(R)}] Both $W_1$ and the second plane $\Phi_2$ have regularity certificates.
\item[\textup{(S)}] $\Phi_2$ has a regularity certificate and, in its coordinates, the probes in
$J_{c_T}$ avoid the colors of $0$ and $1$.
\end{enumerate}
In (S) the probes test confinement of the colors of $y$ and $z$ to
the line $yz$. The assertion is only about the prescribed probes.
In both cases $0,1,t$ are tricolored in the coordinates of $\Phi_2$.

We use the constants
\begin{equation}\label{eq:effconstants}
 Q=2^{816},\qquad e_*=2^{-900},\qquad\gamma=2^{-24},\qquad\delta_*=2^{-30}.
\end{equation}

\emph{Placements.} Let $\mathcal P$ be a finite nonempty set of finite places, let $n_v\ge1$ be
integers, and put $\overline\cO_v=\cO_v/\mathfrak p_v^{n_v}$. Let $m_1,\dots,m_9$ be the columns of
\S\ref{ss:placement}, which satisfy \eqref{eq:unimodular} at every finite place. For each
$v\in\mathcal P$ take all $g\in\GL_3(\overline\cO_v)$ for which the nine
columns $gm_i$ have unit last coordinates and the nine slopes have
pairwise unit differences.
For every choice of one such matrix at each $v\in\mathcal P$, lift the entries simultaneously to the
ring of integers of $k$ by the Chinese remainder theorem, and divide the nine lifted columns by
their last coordinates. This gives a placement $H\subset W_1$.
Use the uniform law on the \emph{tuples of retained matrices}, counting
a placement with its multiplicity. Write $\bE$ for expectation under
this law and $\mathcal T(H)$ for the set of the $6\bigl(\binom93-12\bigr)=432$
ordered non-collinear triples of $H$.

\smallskip
\emph{The cost of a placement.} Let $A_v$, $v\in\mathcal P$, be pairwise disjoint events consisting of
colorings with a regularity certificate on $W_1$, and let $E_v$, $v\in\mathcal P$, be pairwise
disjoint subevents of $\Rtri=R_{\{0,1,t\}}$. They play the roles of $X_v$ and $e_v$ in
Section~\ref{sec:assembly}, but no relation between the two families is required. For $c\in k$
let $M_v(c)\subseteq E_v$ be the event that the period tests of \S\ref{ss:eff-upper} for the pole $c$
succeed. Put
\begin{equation}\label{eq:cost}
 \cost(H)=\sum_{v\in\mathcal P}\Bigl(\nu\bigl(A_v\cap\Odd(H)\bigr)
               +\sum_{T\in\mathcal T(H)}\nu\bigl(M_v(c_T)\bigr)\Bigr).
\end{equation}

\begin{proposition}[Covering]\label{prop:effcover}
The sets $L_0$ and $\mathcal Q$ can be formed so that for every solution $w$ on the list
\eqref{eq:orbitlist} there are $\mathcal P$, $(n_v)$, $(A_v)$, $(E_v)$ and period tests with the
following properties.
\begin{enumerate}
\item The estimate \eqref{eq:motion} holds on the events $A_v$ with $e=e_*$, for all pairs used in
\S\ref{ss:eff-upper} that are congruent modulo $\mathfrak p_v^{n_v}$. The corresponding estimates
hold on the events $E_v$ for small displacements of $0$, $1$ and $t$, with total error $\gamma/8$
for each of the three points and each naming of the colors.
\item For every placement $H$ of the collection,
\begin{equation}\label{eq:lowercover}
                     4\ \le\ 1+\cost(H).
\end{equation}
\end{enumerate}
\end{proposition}
This is the finite form of \eqref{eq:split} and of Lemma~\ref{lem:cover}. The difficulty is
uniformity: a separate set of exceptions for each placement would be too expensive to sum, so one
family of pieces must serve all placements. The proof applies
Proposition~\ref{prop:efflocal} in two nested finite approximations. Write
\[
   g_T=a_T\circ M_t\circ d_T,\qquad a_TR=y+a_0\,R(t-b_0),\quad M_tR=tR,\quad
   d_TR=R\bigl(\tau(t+b_0)\bigr),
\]
where $z-y=a_0\,(t-b_0)$ and $\tau=(P-y)/(z-y)$. At every $v\in\mathcal P$ the parameters of $a_T$ and
$d_T$ are integral and their linear parts are units. So the residue classes of the parameters to a
fixed depth form finite nets for the two factors.

There are $2^{30}$ outer stages with increasing lists starting at
$S_0=\{0,1,t\}$. The event $E(j)=\Rtri\cap\Reg(S_j)$ has mass at most
one. At stage $j$, Proposition~\ref{prop:efflocal} gives the pieces
$E_v$. Keep the finite places in $\mathcal P$, adding an empty piece at a
place above $2$ if needed. Motion of $t$ gives a finite net $D_v$ for
the factors $d_T$, which fix $0$ and $1$. Put
\[
 n'=\sum_v\abs{D_v},\qquad B_{v,d'}=R_{\{0,t,t\,d'(t)\}}\quad(d'\in D_v).
\]
Here $d'(t)$ is the image of the label $t$. Each $B_{v,d'}$ has mass
one since its labels are the images of $0,1,t$ under $M_t d'$.

Inside this outer stage take $2^{30}(n'+1)$ inner stages with increasing
lists $S'_i$ starting at $\{0,1,t\}$. Preliminary place assignments on
$\Reg(S'_i)$ give nets $N_v$ for $a_T$. Assign the pieces $A_v$ on
$\Reg(\bigcup_{v\in\mathcal P}\bigcup_{a\in N_v}a S'_i)$, retaining the indices in $\mathcal P$.
Only now use \eqref{eq:motion} to fix the depths $n_v$ and generate the
placements. For each placement include the inverse images under $a_T$
of the parent certificates from (R) in $S'_{i+1}$. Add the normalized
second-plane certificates from both alternatives, over all inner stages,
to $S_{j+1}$. Retain all previously listed labels.

Once $w$ is given, choose an outer stage with
$\nu(E(j+1)\setminus E(j))\le\delta_*$. Within it choose an inner stage
with
\[
 \sum_v\sum_{d'\in D_v}\nu\bigl(B_{v,d'}\cap
  (\Reg(S'_{i+1})\setminus\Reg(S'_i))\bigr)\le\delta_* .
\]
Indeed, summing the left side over all inner stages gives at most $n'$.
The stages and the pieces are common to all the placements tested
at this stage. The exceptional sets of colorings may depend on $H$.

Fix such an $H$. By Lemma~\ref{lem:odd}, $\nu(\Odd(H))=4$. Outside
the geometric exceptions assign each coloring to one of the $432$
ordered triples $T$. Up to the cost of changing cores,
$\chi'=g_T^{-1}\chi$ lies in $E(j+1)$, hence in $E(j)$ up to loss
$\delta_*$, and then in a piece $E_v$ up to the assignment error.
In (S) the probes and the finite pole argument put $\chi'$ in $M_v(c_T)$
outside the allocated error. In (R), approximating $d_T$ by $d'\in D_v$
puts $a_T^{-1}\chi$ in $B_{v,d'}$, up to the first net error. It has a certificate on $S'_{i+1}$,
so the inner estimate allows us to use $S'_i$. Compare places in the
direction $t$, use the net for $a_T$ to transport this certificate, and
compare again in the direction $z-y$. This puts $\chi$ in $A_v$.
Allowing $\delta_*$ for the initial alternatives and less than
$32\delta_*$ per ordered triple for all other losses, the total is
less than $(1+432\cdot32)\delta_*<1$. This gives \eqref{eq:lowercover}.

\subsection{The upper bound}\label{ss:eff-upper}
\begin{proposition}\label{prop:effupper}
In the situation of Proposition~\ref{prop:effcover}, with $\delta=2^{-20}$ and $h=\delta^4$,
\begin{equation}\label{eq:upper}
 \bE\cost(H)\ \le\ 3024\bigl(147\,\delta+2^{15}h^{-9}e_*\bigr)+9\,e_*
     +432\Bigl(198\,\gamma+\frac2{Q\gamma}\Bigr)\ <\ 0.43 .
\end{equation}
\end{proposition}
The first two terms bound the mean of $\sum_v\nu(A_v\cap\Odd(H))$ by $0.42394$, and the last term
bounds the mean of the sum over the poles by $0.0051$. On the other hand \eqref{eq:lowercover} gives
$\cost(H)\ge3$ for every placement of the same finite collection. This contradiction shows that the
list \eqref{eq:orbitlist} has no solution.

\smallskip
\emph{The regular term.} The finite analogue of the computation in
Section~\ref{sec:local} uses normalized counting measure on
$\overline\cO_v^{\,2}$. Each point gets the color of a chosen integral
lift in $W_1$. Whenever a rule of
Section~\ref{sec:geo} is applied to a configuration in $\overline\cO_v^{\,2}$, the configuration is
lifted to $k$ so that its incidences hold exactly, and the colors of the lifts are compared with
those of the chosen representatives by \eqref{eq:motion}. If $\kappa_v$ denotes the largest mass of a
disagreement in the comparisons requested at $v$, then $\sum_v\kappa_v\le e_*$. For example, the pattern
\eqref{eq:k4} has mass at most $8\kappa_v$ on $A_v$, and
Proposition~\ref{prop:mixed} becomes the statement that its exceptional event has mass at most
$2^{14}h^{-9}\kappa_v$. Here the inequality $q_v\ge2^{16}h^{-10}=2^{816}$ is used, as in
\S\ref{ss:mainproof}. Comparing the nine global labels of $H$ with
their representatives costs at most $9e_*$ in all. Off that exception
the line rule holds on the twelve lines of the placement. For each
of at most $3024$ choices of an ordered non-collinear triple and a
naming, the finite analogues of the six cases in the proof of
Proposition~\ref{prop:small} cost at most
$147\,\delta+2^{15}h^{-9}e_*$ in total.

\smallskip
\emph{The poles.} Work first on the part of $E_v$ with
$\chi(0)=\colC$, $\chi(1)=\colD$, $\chi(t)=\colB$.
For $z_0=0,1$ put $F_{z_0}(r)=[\chi(z_0+r(t-z_0))=\colB]$.
Choose $R'_v=\cO_v/\mathfrak p_v^{n'_v}$ fine enough for the
three anchor estimates of Proposition~\ref{prop:effcover}(1).
Let $\Xi$ consist of one integral lift of every tuple in $\prod_v R'_v$ and put
\[
 Y_v=\{0,1\}\cup
 \left\{\frac{b-i}{j-i}:i,j,b\in\Xi,\ \abs{j-i}_v=1\right\}.
\]
All candidate poles $c=c_T$ have $c,c-1$ units at $v$. Require
\[
 F_{z_0}(r)=F_{z_0}(r+\alpha),\qquad
 \alpha=\frac{y-(1-z_0)}{c-z_0}
\]
for both $z_0$ and every $y\in Y_v$ of the color of $1-z_0$.
Use arguments $r=b_\varrho+s$, where $b_\varrho\in k\cap\cO_v$ represents
$\varrho\in R'_v$, with $b_0=0,b_1=1$. Require the equations for
\emph{every} shift in the support of the following common law.
Put $N=\abs{R'_v}$ and form all carries
$b_\varrho+\alpha-b_{\varrho+\bar\alpha}$ for every candidate
increment at this place and stage, before the colors are known.
They lie in $\mathfrak p_v^{n'_v}$. Take $s$ to be a sum of these carries
with independent uniform coefficients in $\{0,\dots,4N-1\}$, plus a
fixed offset in $k\cap\mathfrak p_v^{n'_v}$ avoiding the finitely many degenerate
quartets. Adding any carry changes this law by at most $1/(4N)$ in
total variation. Define $M_v(c)$ by these tests on each of the six
disjoint namings. Choose the probes in (S) after forming these tests.
A failed equality gives, via the two quartets sharing $x'$ in
Lemma~\ref{lem:period}, a tricolored triangle with nonconstant
displacements in $J_c$ and $W_1$. The finite pole argument excludes
these triangles up to the allocated loss.

Write $\bar F_{z_0}(\varrho)=\bE_s F_{z_0}(b_\varrho+s)$.
Outside a set of mass at most $\gamma$ summed over places for this
naming, $\bar F_{z_0}(1)-\bar F_{z_0}(0)>1/2$ for both $z_0$.
Indeed, the four expected anchor errors sum to at most $4\gamma/8$,
so the assertion follows by Markov's inequality. For each fixed
coloring, $v$ and $z_0$, let $\Pi$ be the additive subgroup of $R'_v$
generated by the residues of the indicated increments from \emph{all}
passing poles. Each generator and its negative change $\bar F_{z_0}$ by at most
$1/(4N)$. If $1\in\Pi$, a shortest path from $0$ to $1$ would have
at most $N-1$ steps, contradicting the gap.

Count the residues of $R'_v$ represented in $Y_v$ by each constant
color. The mass where both proportions are below $\gamma$ is at
most $32\gamma$ per naming, summed over places. Use the sampling
argument of Lemma~\ref{lem:constants} on the common lifts $\Xi$.
When $j-i$ is a unit, $Y_v$ contains the inverse images of $\Xi$ under
$g_{ij}$. For fixed $i,j$ the same map transports all disjoint pieces.
Including these maps in $\mathcal Q$ bounds the enlarged core by twice
its original size. On the remaining part choose $z_0$ so that the color of $1-z_0$ has
proportion at least $\gamma$. The second moment argument of
Corollary~\ref{cor:residues} now gives at most $1/\gamma$ possible
residue classes of passing poles modulo $\mathfrak p_v$.

For a fixed ordered triple, a given residue of $c_T$ has probability
at most $2/q_v$. Indeed, before conditioning, the three columns are
independent uniform columns since the input triple is a basis.
For unit last coordinates and fixed slopes of $y,z$ with unit
difference, the slope of $x$ is uniform. The retention probability
is at least $1-(3+9+36)/q_v>1/2$, by counting singular matrices,
nonunit last coordinates and coinciding slopes modulo $\mathfrak p_v$.
The six namings contribute at most $6(32+1)\gamma=198\gamma$ in
exceptional mass. Since $\sum_v\nu(E_v)\le1$, the other contribution
per triple is at most $2/(Q\gamma)$. This gives the last term of
\eqref{eq:upper}.

\subsection{The size of the box}\label{ss:eff-box}
The preceding subsections produce a finite list $L\subset K$ with no solution. To pass to
polynomials, write each $R\in L\cup\{0,1,t\}$ in lowest terms with
monic denominator and let $Q_0$ be the product of these denominators.
Take $m_0$ to be the product of the positive denominators of all the
rational power-basis coordinates of all coefficients of all $Q_0R$.
Then $U_R=m_0Q_0R\in\bZ[\zeta_{3p}][t]$. Multiplication by $m_0Q_0$ is a
target affine map (\S\ref{ss:lists}), so the list $\{U_R\}$ has no solution either.

\begin{lemma}[The box]\label{lem:box}
The lists of \S\S\ref{ss:eff-finite}--\ref{ss:eff-upper} can be formed so that every $U_R$ has degree
at most $B$ and every coefficient of every $U_R$ has integer coordinates of absolute value at most
$B$ in the basis $1,\zeta_{3p},\dots,\zeta_{3p}^{d_k-1}$. Hence $\{U_R\}\subseteq L_B$.
\end{lemma}
Theorem~\ref{thm:effective} follows: by Lemma~\ref{lem:forget} a solution on $L_B$ would restrict to
a solution on $\{U_R\}$.

The bound reflects the order of the construction. Represent the labels,
positions, pending requests and answers by lists of integers. A size
bound $x\ge x_0$ controls both the length of this record and the
absolute values of its entries. The function $\sigma_0$ bounds the size
after one elementary operation, such as forming all tuples of length at most $x$
from a list of at most $x$ entries. The function $\sigma_1$ allows
$x^x$ successive operations.

Let $T$ bound the size returned by a call, including all retained data.
If the calculations before and after the call each have size bound
$\sigma_1$, the entire step has bound $\sigma_1\circ T\circ\sigma_1$. Thus $\Psi_0[T](x)$
bounds $\sigma_1(x)+1$ such steps. A procedure has \emph{level} $j$
if its output size is at most $\Psi_j[T](x)$ for every $T$ as in
\S\ref{ss:eff-statement}. Before making the next offer we may need to
run the entire remaining construction on the current one. The
size of what it returns is the input for the next offer. Suppose that
a counter of initial height $m\le x$ decreases at every recursive call,
and each node has level at most $j$ when recursive calls are counted
as calls to the supplied procedure. If the leaves also have level at most $j$, the
cost is bounded by $\Psi_j^{[m+1]}[T](x)\le\Psi_{j+1}[T](x)$.

This applies to the alphabet size in the density
Hales--Jewett bound, the height $1+\lfloor a^{-2}\rfloor$ of the tree in
\S\ref{ss:eff-local}(a), and the inner and outer stages of
\S\ref{ss:eff-lower}. The detailed proof assigns the operations to
$47$ rows and justifies an allowance of $256$ levels for each of at
most $10$ groups per row. This gives
$47\cdot10\cdot256=120\,320<10^6$. Since the initial data have size
below $x_0$, we obtain \eqref{eq:B}.

The Lean proof checks the bound by controlling arithmetic depth directly.
Starting with $0,1,t,\zeta_{3p}$, adjoin at each step all sums,
differences, products and quotients of two entries of the current list,
omitting zero denominators. At depth $\Psi_{999999}[\mathrm{id}](x_0)$
a single common nonzero multiplier puts the entire list in $L_B$.
The formal proof checks that this depth suffices for its finite tests.

\subsection{The divisor}\label{ss:eff-divisor}
Since the F-cone is a closed polyhedral cone, Theorem~\ref{thm:effective} is equivalent to the
existence of an F-nef divisor on $\oM_{0,n}$ of negative degree on $c_{L_B}$. Such a divisor can be
written down. Let $\mathcal S$ be the set of subsets $S\subseteq L_B$ with $\abs S\ge3$, and let $H_S$ be
the pull-back of $\psi_\infty$ from $\oM_{0,S\cup\{\infty\}}$, as in Remark~\ref{rem:F1F2}. Thus
$H_S\cdot[c_{L_B}]=\ell(S)$, and for a partition $\pi$ of $L_B\cup\{\infty\}$ into four nonempty parts,
$H_S\cdot F_\pi$ is $1$ if $S$ is disjoint from the part of $\infty$ and meets the other three parts,
and $0$ otherwise. Let $\ell=(\ell(S))_{S}$ and $a_\pi=(H_S\cdot F_\pi)_{S}$ in $\bZ^{\mathcal S}$. For a set
$J$ of $\abs{\mathcal S}-1$ partitions let $b(J)\in\bZ^{\mathcal S}$ be the vector of the signed maximal
minors of the matrix with columns $a_\pi$, $\pi\in J$. It is orthogonal to these columns. For
$u\in\bZ^{\mathcal S}$ put $\lambda(u)=\max(0,-u\cdot\ell)$ if $u\cdot a_\pi\ge0$ for all $\pi$, and
$\lambda(u)=0$ otherwise. Define
\begin{equation}\label{eq:effdivisor}
   D_B=\sum_{J}\ \sum_{\sigma=\pm1}\lambda\bigl(\sigma b(J)\bigr)\sum_{S\in\mathcal S}\sigma\,b(J)_S\,H_S .
\end{equation}

\begin{proposition}\label{prop:effdivisor}
The divisor $D_B$ is integral and F-nef, and
\[
    D_B\cdot[c_{L_B}]=-\sum_{J,\sigma}\lambda\bigl(\sigma b(J)\bigr)^2<0 .
\]
\end{proposition}
\begin{proof}
If $\lambda(u)>0$, then $\sum_Su_SH_S$ has nonnegative degree on every F-curve and degree $-\lambda(u)$
on $c_{L_B}$. This gives the first assertion and the formula. For the strict inequality we must
find $J$ and $\sigma$ with $\lambda(\sigma b(J))>0$. The vectors $a_\pi$ span $\bR^{\mathcal S}$. Indeed, for
$S\in\mathcal S$ take two distinct singletons in $S$ and the remainder
of $S$ as the three active parts, putting all other marks with $\infty$.
The corresponding column has entry $1$ at $S$ and entry $0$ at every
$S'\not\subseteq S$. Ordering by cardinality gives a triangular matrix
with diagonal $1$. Therefore $a=\sum_\pi a_\pi$ is positive on the nonzero vectors of the cone
$\{u:u\cdot a_\pi\ge0\text{ for all }\pi\}$, and the section $u\cdot a=1$ of this cone is a
polytope. By Theorem~\ref{thm:effective} and \eqref{eq:finiteheights}, $\ell$ is not a nonnegative
combination of the $a_\pi$, so $u\cdot\ell$ takes a negative value on the polytope. Its minimum is
attained at a vertex, where $\abs{\mathcal S}-1$ linearly independent constraints $u\cdot a_\pi=0$
hold. If $J$ is the set of these partitions, the vertex is a positive multiple of $b(J)$ or of
$-b(J)$.
\end{proof}
Dividing $D_B$ by $\sum_{J,\sigma}\lambda(\sigma b(J))^2$ gives an F-nef $\bQ$-divisor of degree $-1$
on $c_{L_B}$. The formula \eqref{eq:effdivisor} is exact, but the sizes involved prevent its
evaluation. That its degree is negative is the content of Theorem~\ref{thm:effective}.

\raggedbottom
\section*{Index of notation}
\begin{center}\small
\begin{tabular}{@{}>{\raggedright\arraybackslash}p{.72\linewidth}>{\raggedright\arraybackslash}p{.24\linewidth}@{}}
\toprule
$K=k(t)$; lists; $c_L$; the group $\bG$ & \S\ref{ss:lists}\\
colorings, $\Om$, $\Om_L$, the measure $\nu$ & Proposition~\ref{prop:measure}\\
height $\ell(T)$; events $R_T$, $Q_T$ & Proposition~\ref{prop:height}\\
$W_1=k+kt$, slope, intercept, row, horizontal, frame, affine line & \S\ref{ss:rules}\\
Hesse configuration $\cH$, placement $H$, odd event $\Odd(H)$ & \eqref{eq:hesse}, Lemma~\ref{lem:odd}\\
$k_v$, $\cO_v$, $q_v$, $q_*$, $\Lambda_v$; local placement $\wH$, $\bE_v$ & \S\ref{ss:field}, \S\ref{ss:placement}\\
$X_v$, $\nu_v$, $\hat\chi$ & Theorem~\ref{thm:local}, Definition~\ref{def:Xv}, Lemma~\ref{lem:ext}\\
$\theta_n$; $S$-topology; $\mathcal C_S(U)$, $P_S(U)$, $Z_S(U)$; $Z_0$, $Z_v$, $Z$ & \S\ref{sec:tools}\\
energies $E_2$, $E_{3,\lambda}$ & Theorem~\ref{thm:tests}\\
$T_u$, $L_x$, $V$, $U_c$; tricolored frame, supporting line, confined colors & \S\ref{sec:rows}\\
$\mathbb B$, $S_\ell$, $D_J$, $G_1$; $\cU(\chi)$, $\mathcal S(\chi)$; $\Rtri$, $D_0$, $D_1$, $g_{ij}$ & \S\ref{sec:sides}\\
$\Om_*$; regular frame; $J_c$; $P(x,y,z)$; second plane $\Phi_2$; property (H) & \S\ref{sec:frames}\\
$W_n$, $G_n$; the place of $\chi$; $X_v^{(n)}$ & \S\ref{sec:place}\\
$G_n^*$, general $h$; $\rho$, $\cF$, $I^i_x$, $p_i(x)$; possible, certain & \S\ref{sec:cond}\\
$e_v$, $\alpha_v$, named part & \S\ref{sec:obs}\\
present and missing poles, $V_c$, $F_{z_0}$, $K_i$ & \S\ref{sec:poles}\\
$R_c$, $\mathcal R_M$ & \S\ref{sec:arch}\\
$g_{(x;y,z)}$, $c_{\pole}$, $\cH_v$, $Y^\theta_v$ & \S\ref{sec:assembly}\\
$\widehat X$, $m(\eta)$, $K_2$, $K_{3,\lambda}$, $\Lambda_n$, $\Lambda_n^\eta$ & Appendix~\ref{sec:adeles}\\
conditional expectation $\bE_\rho(\,\cdot\mid\cF)$; the arguments (S1)--(S5) & Appendix~\ref{sec:background}\\
$B$, $L_B$, $\Psi_j$; solutions, positions, core; $\Reg(S)$; $\cost(H)$, $M_v(c)$; $D_B$ & Appendix~\ref{sec:effective}\\
\bottomrule
\end{tabular}
\end{center}

\renewcommand{\listfigurename}{List of figures}
\listoffigures

\renewcommand{\MRhref}[2]{\href{https://mathscinet.ams.org/mathscinet/article?mr=#1}{#2}}

\end{document}